\documentclass[11pt,a4paper]{article}

\usepackage[margin=23mm]{geometry}
\usepackage{microtype}
\usepackage{mathtools,amssymb,amsthm}
\usepackage{enumitem}
\numberwithin{equation}{section}
\allowdisplaybreaks[1]

\usepackage[numbers,sort&compress]{natbib}
\usepackage{xurl}
\usepackage[colorlinks=true,linkcolor=black,citecolor=blue,urlcolor=black]{hyperref}
\usepackage[nameinlink,noabbrev]{cleveref}
\newcommand{\paperkeywords}{nonconvex optimization, box constraints, fixed dimension,
  \mbox{exact second-order oracle}, randomized query complexity, first-order stationarity}
\hypersetup{bookmarksdepth=2,bookmarksopen=true,bookmarksopenlevel=2,
  pdfkeywords={\paperkeywords},
  pdftitle={Randomized Query Complexity for Box-Constrained First-Order Stationarity in Fixed Dimension with an Exact Second-Order Oracle},pdfauthor={Yuwen Sun and Chenglong Bao}}
\newtheorem{theorem}{Theorem}[section]
\newtheorem{lemma}[theorem]{Lemma}
\newtheorem{proposition}[theorem]{Proposition}
\newtheorem{corollary}[theorem]{Corollary}
\theoremstyle{definition}
\newtheorem*{definition}{Definition}
\theoremstyle{plain}
\AddToHook{env/lemma/begin}{\crefalias{theorem}{lemma}}
\AddToHook{env/proposition/begin}{\crefalias{theorem}{proposition}}
\AddToHook{env/corollary/begin}{\crefalias{theorem}{corollary}}

\newcommand{\AnchorAtTheoremHeading}{%
  \LinkTargetOff
  \AddToHookNext{cmd/deferred@thm@head/before}{\LinkTargetOn}%
  \AddToHookNext{cmd/thmhead/before}{\MakeLinkTarget{theorem}}%
}
\AddToHook{env/theorem/begin}{\AnchorAtTheoremHeading}
\AddToHook{env/lemma/begin}{\AnchorAtTheoremHeading}
\AddToHook{env/proposition/begin}{\AnchorAtTheoremHeading}
\AddToHook{env/corollary/begin}{\AnchorAtTheoremHeading}

\title{\large Randomized Query Complexity for Box-Constrained First-Order Stationarity\\
in Fixed Dimension with an Exact Second-Order Oracle}
\author{%
  \setcounter{footnote}{1}%
  Yuwen Sun\thanks{Qiuzhen College, Tsinghua University, Beijing, China
    (\href{mailto:sunyw24@mails.tsinghua.edu.cn}{\texttt{sunyw24@mails.tsinghua.edu.cn}}).}
  \and
  Chenglong Bao\thanks{Corresponding author. Yau Mathematical Sciences Center, Tsinghua University,
    Beijing, China, and Beijing Institute of Mathematical Sciences and
    Applications, Beijing, China (\href{mailto:clbao@tsinghua.edu.cn}{\texttt{clbao@tsinghua.edu.cn}}).}%
}
\date{}

\begin{document}
\maketitle
\vspace{-2\baselineskip}
\begin{abstract}
For an integer $d\ge1$ and $L,\epsilon>0$, we study the problem of finding an
$\epsilon$-approximate first-order stationary point of a function $f$ with an
$L$-Lipschitz Hessian on $[0,1]^d$. We seek a point $\boldsymbol{x}$ in the cube at which the distance from
$-\nabla f(\boldsymbol{x})$ to the normal cone at $\boldsymbol{x}$ is at most $\epsilon$.
Each query at $\boldsymbol{y}\in[0,1]^d$ returns the exact triple $(f(\boldsymbol{y}),\nabla f(\boldsymbol{y}),\nabla^2 f(\boldsymbol{y}))$.
The randomized query complexity is the smallest integer $k$ for which a single
randomized algorithm returns such a point within $k$ queries with probability
at least $2/3$ for every function in this class.
Let $\lambda\coloneqq L\epsilon^{-1}$.
As $\lambda\to\infty$ with $d$ fixed, the randomized query complexity is,
up to positive constant factors depending only on $d$,
$\log\lambda$ for $d=1$, $(\lambda/\log\lambda)^{1/3}$ for $d=2$,
$\lambda^{(12-3\sqrt6)/10}$ for $d=3$, $\lambda^{2-\sqrt2}$ for $d=4$,
and $\lambda^{3d/[2(d+6)]}$ for $d\ge5$.
\end{abstract}

{\small
  \vspace{1.5\baselineskip}
  \setlength{\leftskip}{1.2em}
  \setlength{\rightskip}{1.2em plus 1fil}
  \noindent\textbf{Keywords.}\hspace{.75em}\paperkeywords\par}

\tableofcontents

\section{Introduction}
\label{sec:introduction}

Fix an integer $d\ge1$ and set $\mathcal{Q}_d\coloneqq[0,1]^d$. Let $f$ be a
real-valued $C^2$ function on an open neighborhood of $\mathcal{Q}_d$. We
consider the box-constrained optimization problem
\[
    \min_{\boldsymbol{x}\in\mathcal{Q}_d} f(\boldsymbol{x}).
\]
Unless otherwise specified, we use the Euclidean inner product
$\langle\cdot,\cdot\rangle$, norm $\|\cdot\|$ and distance.
Complexity bounds for constrained problems use several measures of
first-order stationarity~\cite{cartis2012convex,birgin2018constrained}.
Since the gradient can be nonzero at a boundary minimizer, we use the
outward normal cone. For a nonempty closed convex set
$\mathcal{K}_{\mathrm{cvx}}\subseteq\mathbb{R}^d$ and
$\boldsymbol{x}\in\mathcal{K}_{\mathrm{cvx}}$, define
\[
    N_{\mathcal{K}_{\mathrm{cvx}}}(\boldsymbol{x})\coloneqq
    \{\boldsymbol{n}\in\mathbb{R}^d:\langle \boldsymbol{n},\boldsymbol{y}-\boldsymbol{x}\rangle\le0\ \text{for every }\boldsymbol{y}\in \mathcal{K}_{\mathrm{cvx}}\}.
\]
Given $\epsilon>0$, we seek an $\epsilon$-approximate first-order
Karush--Kuhn--Tucker (KKT) point, that is, a point $\boldsymbol{x}\in\mathcal Q_d$
satisfying $\operatorname{dist}(-\nabla f(\boldsymbol{x}),N_{\mathcal{Q}_d}(\boldsymbol{x}))\le\epsilon$.

On $\mathcal Q_d$, the Hessian of $f$ is $L$-Lipschitz in the induced
operator norm. The algorithm knows $L,\epsilon>0$ and accesses $f$ only
through queries at $\boldsymbol{x}\in\mathcal Q_d$, each returning the exact
triple $(f(\boldsymbol{x}),\nabla f(\boldsymbol{x}),\nabla^2 f(\boldsymbol{x}))$.
We seek the least budget within which one randomized algorithm stops and
returns an $\epsilon$-KKT point on each input with probability at least $2/3$
over its internal randomness.
Write $\lambda\coloneqq L\epsilon^{-1}$ and let $\log$ denote the natural logarithm.

In any dimension, unconstrained methods seek $\boldsymbol{x}\in\mathbb R^d$
with $\|\nabla f(\boldsymbol{x})\|\le\epsilon$ given a starting point
$\boldsymbol{x}_0$ and a bound on $f(\boldsymbol{x}_0)-\inf f$.
With Lipschitz gradient and Hessian, accelerated first-order methods
improve on gradient descent~\cite{carmon2017convex,li2022restarted}.
Other work studies iteration and derivative evaluation bounds for
regularized Taylor methods~\cite{nesterov2006cubic,cartis2011adaptive,birgin2017highorder},
Hessian reuse~\cite{doikov2023lazy} and gradient query costs under a budget
of approximate Hessian queries~\cite{adil2025balancing}.
Lower bounds for deterministic first-order methods~\cite{carmon2021firstorder}
and randomized algorithms with access to all derivatives~\cite{carmon2020lower}
allow $d$ to grow as $\epsilon$ decreases.

We next review unconstrained bounds for fixed $d$ as $\epsilon\downarrow0$.
In these results, constants and thresholds may depend on $d$, smoothness
parameters, gap bounds and success probabilities.
For $1$-Lipschitz $f'$ on $\mathbb R$ and $f(0)-\inf f\le1$, randomization
reduces the optimal query count for $|f'(x)|<\epsilon$ using only $f'$ from
order $\epsilon^{-2}$ to order $\epsilon^{-1}$ (probability at least $1/2$ of success
within budget)~\cite{chewi2023stationary}. With values and derivatives,
both orders are $\log(1/\epsilon)$.

For a fixed integer $r\ge1$, consider $f\in C^r(\mathbb R)$ with known
positive bounds on $f(0)-\inf f$ and the H\"older seminorms of $f^{(j)}$
with exponents $\beta_j\in(0,1]$,
$1\le j\le r$. For $\nu\coloneqq r+\beta_r$, the optimal orders with $f'$
alone are $\epsilon^{-\nu/(\nu-1)}$ deterministically and $\epsilon^{-1}$
with randomization (a per-run query cap, success probability at least $1/2$)~\cite{zhou2026onedimensional}.
Values alone give a deterministic logarithmic upper bound, matched by a
randomized lower bound even with values and derivatives through order $r$.

On $\mathbb R^2$, the construction in~\cite{kontogiannis2024secondorder}
gives a deterministic lower bound of order $\epsilon^{-1}$ for
$\|\nabla f(\boldsymbol{x})\|\le\epsilon$ even with exact second-order queries
and absolute bounds on $|f|$ and the Lipschitz constants of $f,\nabla f,\nabla^2 f$.
For $d\ge7$, Zhou, Liu and Suzuki~\cite{zhou2026gradientoptimal}
give a randomized lower bound of order $\epsilon^{-2}$ for joint value and
gradient queries on $\mathbb R^d$ with a $1$-Lipschitz gradient and
$f(\boldsymbol{0})-\inf f\le1$. They cap queries on every run and require
$\|\nabla f(\boldsymbol{x})\|<\epsilon$ with probability at least $1/2$ on each input.

For box constraints, Vavasis~\cite{vavasis1993blackbox} restricts value
and gradient queries to $\mathcal Q_d$ and assumes an $L_1$-Lipschitz
gradient in the maximum norm, $L_1>0$. For $d\ge2$, his deterministic
upper bound for coordinatewise $\epsilon$-KKT search is of order $(L_1/\epsilon)^{2d/(d+2)}$.
Each partial derivative must be at most $\epsilon$ when the corresponding
coordinate is positive and at least $-\epsilon$ when that coordinate is below one.
For fixed $L_1$, his planar construction gives a deterministic lower
bound of order $\epsilon^{-1/2}$.

For $\epsilon$-KKT search by function values on the unit square with a
$1$-Lipschitz gradient in the Euclidean norm, Bubeck and Mikulincer~\cite{bubeck2024trap}
give a deterministic upper bound of order $(\epsilon^{-1}\log(1/\epsilon))^{1/2}$.
Their randomized lower bound on the worst-case expected query count is
$\epsilon^{-1/2}$ up to logarithmic factors. For $d\ge2$ and an $L_1$-Lipschitz
gradient in the Euclidean norm on $\mathcal Q_d$, Hollender and Zampetakis~\cite{hollender2025stationary}
give a deterministic function-value upper bound of order $(L_1/\epsilon)^{(d-1)/2}$.

Zhou, Sugiyama and Suzuki~\cite{zhou2026higherordertrapping} allow queries
on $\mathbb R^d$ for lower-bounded $f\in C^2(\mathbb R^d)$ with an
$L_2$-Lipschitz Hessian, $L_2>0$. Writing $\operatorname{proj}_{\mathcal Q_d}$
for Euclidean projection, they seek $\boldsymbol{z}\in\mathcal Q_d$ satisfying
\[
    \|\boldsymbol{z}-\operatorname{proj}_{\mathcal Q_d}
    (\boldsymbol{z}-\gamma\nabla f(\boldsymbol{z}))\|\le\gamma\epsilon
    \qquad\text{for every }\gamma>0.
\]
For $d\ge2$, values in $\mathcal Q_d$ give a deterministic upper bound of
order $(L_2/\epsilon)^{(d-1)/3}$. For fixed $\rho\in(0,1)$, their randomized
search on $\mathcal Q_2$ succeeds with probability at least $1-\rho$ using
only gradients there, with a per-run bound of $\epsilon^{-2/5}$ up to
logarithmic factors~\cite{zhou2026higherordertrapping}.

In our earlier work~\cite{sunbao2026deterministic}, we obtained
matching bounds for deterministic search with the function class and
exact second-order oracle used here.
For fixed $d$ as $\lambda\to\infty$, the deterministic query complexity of
finding an $\epsilon$-KKT point on $\mathcal Q_d$ is of order
$\log\lambda$ for $d=1$, $\lambda^{1/3}$ for $d=2$,
and $\lambda^{3(d-1)/(2(d+2))}$ for $d\ge3$.

It is natural to ask whether allowing randomized algorithms can reduce
the asymptotic order of the query complexity and, if so, by how much.

\paragraph{Our contributions.}
For every fixed dimension~$d$, we obtain upper and lower bounds on the
randomized query complexity that match up to positive constant factors
as $\lambda\to\infty$. These factors and the threshold depend only on~$d$.
We have formally verified \Cref{result:randomized-complexity} in Lean~4.
The source code is available in the \mbox{supplementary material}.
\begin{itemize}
    \item For $d=1$, the deterministic and randomized query complexities are both of order $\log\lambda$.
    \item For $d=2$, randomization lowers the order from $\lambda^{1/3}$
    to $(\lambda/\log\lambda)^{1/3}$, a gain of order $(\log\lambda)^{1/3}$.
    \item For every fixed $d\ge3$, randomization reduces the exponent of $\lambda$.
    The complexity is of order $\lambda^{(12-3\sqrt6)/10}$ for $d=3$,
    $\lambda^{2-\sqrt2}$ for $d=4$, and $\lambda^{3d/[2(d+6)]}$ for $d\ge5$.
\end{itemize}
\Cref{result:randomized-complexity} gives these fixed-budget rates
for success probability at least $2/3$. For any fixed $p\in(0,1)$,
\Cref{result:expected-query-complexity} extends the rates to success
probability at least $p$ under either a fixed budget or a bound on
the unconditional expected query count on each input. The constants
and thresholds depend only on $d$ and $p$.

\paragraph{Method overview.}
For the upper bounds, we construct searches that succeed for every
input and seed. We bound their expected query counts uniformly over
inputs and truncate them to meet the budget. For $d=1$, we use
deterministic bisection. For $d\ge2$, we use cubically regularized
quadratic Taylor models to score regions and guide descent.
To bound inspection costs, we consider a batch of scores that are independent
given the information available before sampling. We compare
this batch with an independent copy used only for analysis. Averaged over both
samples, the number of scores in the copy strictly below the original
minimum is at most one. For $d=2$, we randomize rectangle sizes at two scales,
scan boundary edges in order of increasing distance from a prediction
line and reuse replies. We count distinct edges using multiscale line
approximation~\cite{schul2007tsp} and a length estimate~\cite{badger2023flat}.
For $d=3,4$, we use successive grids and recurse in nested boxes, resampling
subcells in selected connected components. For $d\ge5$, we use one grid
and, after sufficient descent, search a connected component of cells
scoring below the sample minimum.

For the lower bounds, we fix one finitely supported input law per
parameter choice. We bound success probabilities for all deterministic
algorithms and budgets, then average over the seed. For $d=1$, we count
terminal query histories. For $d\ge2$, we construct a function along a
random path so that all successful outputs lie near its end.
Motivated by~\cite{branzei2026rounds}, we compare inputs sharing a path
prefix. Each query or output check is a test with a path index.
Given the prefix, we bound the expected excess of a fixed test's index
over the prefix length, counting negative differences as zero.
The analysis checks even unqueried outputs at no query cost.
For $d=2$, we draw on paths with low predictability~\cite{benjamini1998unpredictable,haggstrom1998predictability}
to build a random walk in a strip folded into a rectangle.
The strip width and the conditional probabilities of future positions
determine the logarithmic factor. For $d\ge3$, we insert shorter random
paths along a longer one and concatenate their prefixes.

\paragraph{Notation.}
We write $\mathbb Z$ and $\mathbb R$ for the integers and real numbers.
For $a\in\mathbb R$, $\mathbb Z_{\ge a}$ denotes the integers at least $a$.
In particular, $\mathbb Z_{\ge0}$ and $\mathbb Z_{\ge1}$ denote the
nonnegative and positive integers, respectively.
A dyadic scale is $2^i$ for $i\in\mathbb Z$.
Bold italics denote points, vectors and integer multi-indices.
For $\boldsymbol{x}\in\mathbb R^d$ and $1\le i\le d$, we write
$x_i$ or $[\boldsymbol{x}]_i$ for the $i$th coordinate of $\boldsymbol{x}$.
We use $\|\cdot\|$ for the Euclidean norm, $\|\cdot\|_\infty$ for the
maximum norm of a vector or the supremum norm of a function, and
$\langle\cdot,\cdot\rangle$ for the Euclidean inner product.
For a linear map $H$ between Euclidean spaces of positive dimension, set
$\|H\|_{\mathrm{op}}\coloneqq\sup_{\|\boldsymbol{v}\|=1}\|H\boldsymbol{v}\|$.
Write $\boldsymbol{e}_i$ for the $i$th coordinate unit vector.

For a finite set $\mathcal{S}_{\mathrm{fin}}$, we write
$\#\mathcal{S}_{\mathrm{fin}}$ for its cardinality and, if it is nonempty,
$\operatorname{Unif}(\mathcal{S}_{\mathrm{fin}})$ for the uniform law on it.
We write $\mathbf 1_{\mathcal{E}}$ for the indicator of an event $\mathcal{E}$
and $\mathbb P,\mathbb E$ for probability and expectation.
We write $\sqcup$ for disjoint union. For a real-valued function
$g_{\mathrm{aux}}$ on a nonempty set $\mathcal K$, we denote its set of
minimizers on $\mathcal K$ by
$\operatorname*{arg\,min}_{\boldsymbol{x}\in\mathcal K}g_{\mathrm{aux}}(\boldsymbol{x})$.

For real-valued functions $u,v$ with $v\ge0$, we write $u=O_d(v)$ if
$|u|\le C_d v$ for some $C_d>0$. For $u,v\ge0$, we write $u=\Omega_d(v)$
if $u\ge c_d v$ for some $c_d>0$, and $u=\Theta_d(v)$ if both bounds hold.
All comparisons are uniform over the stated range. In a specified
limit they hold beyond a common threshold. Constants and thresholds
depend only on the parameters in the subscript, such as $d$, and are
absolute without a subscript. Generic positive constants
such as $c_d,C_d$ may vary between estimates unless fixed in the statement
under consideration.

Recall that $\mathcal Q_d\coloneqq[0,1]^d$ and
$\lambda\coloneqq L\epsilon^{-1}$ for $L,\epsilon>0$.
For a nonempty set $\mathcal{K}$ in a Euclidean
space, a point $\boldsymbol{z}$ in that space and a map $g$ on $\mathcal{K}$, put
\[
 \operatorname{dist}(\boldsymbol{z},\mathcal{K})\coloneqq\inf_{\boldsymbol{x}\in \mathcal{K}}\|\boldsymbol{z}-\boldsymbol{x}\|,\qquad
 \operatorname{Lip}_{\mathcal{K}}(g)\coloneqq
 \sup_{\substack{\boldsymbol{x},\boldsymbol{y}\in \mathcal{K}\\\boldsymbol{x}\ne \boldsymbol{y}}}\frac{\|g(\boldsymbol{x})-g(\boldsymbol{y})\|}{\|\boldsymbol{x}-\boldsymbol{y}\|},
\]
using the operator norm for matrices and supremum zero for an empty
family of nonnegative quantities. If $\mathcal{K}$ is bounded, put
$\operatorname{diam}(\mathcal{K})\coloneqq\sup_{\boldsymbol{x},\boldsymbol{y}\in \mathcal{K}}\|\boldsymbol{x}-\boldsymbol{y}\|$.
For $i\in\mathbb Z_{\ge1}$, $\mathrm{D}^i f(\boldsymbol{x})$ is the
$i$th derivative of $f$ at $\boldsymbol{x}$. Its norm is the supremum
of the norms of its values on $i$-tuples of unit vectors.
We write $\mathrm{D}f(\boldsymbol{x})[\boldsymbol{v}]$ for the derivative
in direction $\boldsymbol{v}$ and $\nabla_i f(\boldsymbol{x})$ for
the $i$th gradient component.

\section{Problem formulation and main theorem}
\label{sec:problem-setup}

Fix $d\in\mathbb{Z}_{\ge1}$ and $\epsilon>0$. We use the outward normal
cone defined at the start of Section~\ref{sec:introduction}.
For a real-valued function $f$ differentiable on an open neighborhood
of $\mathcal Q_d$, define the stationarity residual at
$\boldsymbol{x}\in\mathcal Q_d$ by
\[
    \chi_f(\boldsymbol{x})\coloneqq\operatorname{dist}(-\nabla f(\boldsymbol{x}),N_{\mathcal{Q}_d}(\boldsymbol{x}))
    =\inf_{\boldsymbol{n}\in N_{\mathcal{Q}_d}(\boldsymbol{x})}\|-\nabla f(\boldsymbol{x})-\boldsymbol{n}\|.
\]
We call $\boldsymbol{x}\in\mathcal Q_d$ an $\epsilon$-KKT point, or an
$\epsilon$-stationary point, if $\chi_f(\boldsymbol{x})\le\epsilon$.

\subsection{Objective class and stationarity residual}
\label{sec:first-order-condition}

We use the operator norm defined under \emph{Notation} in
Section~\ref{sec:introduction} to bound the variation of the Hessian.
We then express $\chi_f(\boldsymbol{x})$ in terms of the gradient
components to test stationarity.

\begin{definition}[Admissible objective functions~\cite{sunbao2026deterministic}]
For $L>0$, the class $\mathcal F_{d,L}$ consists of all real-valued functions
$f$ satisfying the following two conditions.
\begin{enumerate}
    \item $f$ is defined and twice continuously differentiable on an open neighborhood of $\mathcal{Q}_d$.
    \item The Hessian satisfies
          \[
              \|\nabla^2f(\boldsymbol{x})-\nabla^2f(\boldsymbol{y})\|_{\mathrm{op}}
              \le L\|\boldsymbol{x}-\boldsymbol{y}\|\qquad\text{for all }\boldsymbol{x},\boldsymbol{y}\in \mathcal{Q}_d.
          \]
\end{enumerate}
\end{definition}

Fix $L>0$.
At a boundary point, the test must take account of which coordinates
equal zero or one. Let $f\in\mathcal F_{d,L}$,
$\boldsymbol{x}\in \mathcal{Q}_d$ and $i\in\{1,\ldots,d\}$. Define the signed residual vector $G_f(\boldsymbol{x})$ by
\begin{equation}
    [G_f(\boldsymbol{x})]_i\coloneqq
    \begin{cases}
        \min\{0,\nabla_i f(\boldsymbol{x})\}, & x_i=0,   \\
        \nabla_i f(\boldsymbol{x}),           & 0<x_i<1, \\
        \max\{0,\nabla_i f(\boldsymbol{x})\}, & x_i=1.
    \end{cases}
    \label{eq:residual-components}
\end{equation}

The next lemma relates $\|G_f(\boldsymbol{x})\|$ to $\chi_f(\boldsymbol{x})$.
We also ask whether $f$ attains its minimum on $\mathcal Q_d$
and what value $\chi_f$ takes at each minimizer.

\begin{lemma}[Residual and minimizers~{\cite[Lemma~2.1]{sunbao2026deterministic}}]\label{result:residual-and-optimality}
Fix $f\in\mathcal F_{d,L}$. The following two properties hold.
\begin{enumerate}
\item\label{item:residual-norm}
For every $\boldsymbol{x}\in \mathcal{Q}_d$, we have $\chi_f(\boldsymbol{x})=\|G_f(\boldsymbol{x})\|$.
In particular, a point $\boldsymbol{x}\in\mathcal{Q}_d$ is $\epsilon$-stationary
if and only if $\|G_f(\boldsymbol{x})\|\le\epsilon$.
\item\label{item:stationary-minimizers}
The function $f$ attains a minimum on $\mathcal{Q}_d$, and
\[
    \boldsymbol{x}_*\in\operatorname*{arg\,min}_{\boldsymbol{x}\in \mathcal{Q}_d}f(\boldsymbol{x})
    \quad\Longrightarrow\quad G_f(\boldsymbol{x}_*)=0,\quad \chi_f(\boldsymbol{x}_*)=0.
\]
\end{enumerate}
\end{lemma}

\subsection{Randomized query model}
\label{sec:function-class-and-oracle}

To isolate the effect of randomization, we use the same oracle and
query cost for deterministic and randomized algorithms. We first
compare runs of the same deterministic algorithm on different inputs
through their histories of queries and replies. We then specify how
our upper-bound searches break ties. Finally, we let a random seed
select a deterministic algorithm.

\begin{definition}[Deterministic algorithms and query cost~\cite{sunbao2026deterministic}]
The class $\mathcal A^{\mathrm{det}}_{d,L,\epsilon}$ consists of deterministic algorithms specified by the following data and rules.
\begin{enumerate}
    \item \textbf{Input.} The algorithm is given $d\in\mathbb{Z}_{\ge1}$ and $L,\epsilon>0$.

    \item \textbf{Oracle access.} Write $\mathcal L(\mathbb{R}^d,\mathbb{R}^d)$ for the space of linear maps from $\mathbb{R}^d$ to itself.
          We identify each map with its matrix in the standard basis.
          Let $\mathcal Y_d\coloneqq\mathbb{R}\times\mathbb{R}^d\times\mathcal L(\mathbb{R}^d,\mathbb{R}^d)$ be the ambient space for oracle answers.
          The unknown function $f\in\mathcal F_{d,L}$ is accessed only through the oracle
          \[
              \operatorname{Oracle}_f(\boldsymbol{x})\coloneqq\bigl(f(\boldsymbol{x}),\nabla f(\boldsymbol{x}),\nabla^2f(\boldsymbol{x})\bigr),
              \qquad \boldsymbol{x}\in \mathcal{Q}_d.
          \]
          Each oracle query returns this exact triple.

    \item \textbf{State, transition, and execution.} An algorithm $\mathsf{A}$ has a state set
          $\mathcal{S}_{\mathsf{A}}$ and an initial state $\mathsf{s}_{\mathsf{A}}^0\in \mathcal{S}_{\mathsf{A}}$.
          Write $(\mathcal Y_d\to\mathcal S_{\mathsf A})$ for the set of all maps
          from oracle answers to states.
          The algorithm has an arbitrary total transition map
          \[
              \delta_{\mathsf{A}}:\mathcal{S}_{\mathsf{A}}\to \mathcal{Q}_d\sqcup\bigl(\mathcal{Q}_d\times(\mathcal Y_d\to \mathcal{S}_{\mathsf{A}})\bigr).
          \]
          These data may depend on $d,L,\epsilon$ but are fixed independently of the unknown function $f$.

          Execution starts at $\mathsf{s}_{\mathsf{A}}^0$. At a state $\mathsf{s}\in\mathcal S_{\mathsf A}$,
          the algorithm either stops or makes a query. In the latter case the state
          determines both the query point $\boldsymbol{q}_{\mathsf{s}}\in \mathcal{Q}_d$
          and the map $\tau_{\mathsf{s}}:\mathcal Y_d\to\mathcal{S}_{\mathsf{A}}$ before the answer is received.
          The two actions correspond to the two summands,
          \[
              \begin{gathered}
                  \delta_{\mathsf{A}}(\mathsf{s})=\operatorname{stop}(\boldsymbol{x})
                  \qquad \text{with output }\boldsymbol{x}\in \mathcal{Q}_d,\\
                  \delta_{\mathsf{A}}(\mathsf{s})=\operatorname{query}(\boldsymbol{q}_{\mathsf{s}},\tau_{\mathsf{s}})
                  \qquad \text{with next state }\tau_{\mathsf{s}}\bigl(\operatorname{Oracle}_f(\boldsymbol{q}_{\mathsf{s}})\bigr).
              \end{gathered}
          \]
          Stopping at the initial state is allowed, and the output need not have been queried.

          Each query counts once, including repetitions.
          All internal computations have zero query cost and may depend on $f$
          only through the oracle answers received so far.

    \item \textbf{Exact auxiliary minimization.} Let $m_{\mathrm{aux}}\in\mathbb{Z}_{\ge1}$,
          let $\mathcal K\subseteq\mathbb{R}^{m_{\mathrm{aux}}}$ be nonempty and compact, and let
          $g_{\mathrm{aux}}:\mathcal K\to\mathbb{R}$ be continuous. For this operation the algorithm
          must specify $\mathcal K$ explicitly and give an explicit formula for $g_{\mathrm{aux}}$,
          using only the known parameters, previous query points and previous oracle
          answers. The algorithm may obtain
          \[
              \boldsymbol{x}_{\mathrm{aux}}\in\operatorname*{arg\,min}_{\boldsymbol{x}\in \mathcal K}g_{\mathrm{aux}}(\boldsymbol{x}),\qquad
              g_{\mathrm{aux}}(\boldsymbol{x}_{\mathrm{aux}})=\min_{\boldsymbol{x}\in \mathcal K}g_{\mathrm{aux}}(\boldsymbol{x})
          \]
          exactly at zero query cost. If there are several minimizers, the algorithm
          selects one by a fixed deterministic rule using only the same data.
\end{enumerate}
\end{definition}

For the lower bounds, we record the sequence of query points and
oracle replies on each input. We include the empty sequence because
an algorithm may stop without making a query.

\begin{definition}[Query histories~\cite{sunbao2026deterministic}]
Consider an execution of $\mathsf{A}\in\mathcal A^{\mathrm{det}}_{d,L,\epsilon}$
on $f\in\mathcal F_{d,L}$.
For $k\in\mathbb{Z}_{\ge0}$, if the execution reaches $k$ queries,
let $\boldsymbol{x}^{[1]},\ldots,\boldsymbol{x}^{[k]}$ be the first $k$ query points.
The history after these queries is
\[
 \operatorname{Hist}_k(\mathsf{A},f)\coloneqq\bigl((\boldsymbol{x}^{[i]},\operatorname{Oracle}_f(\boldsymbol{x}^{[i]}))\bigr)_{i=1}^k,
\]
with the empty history
$\operatorname{Hist}_0(\mathsf{A},f)\coloneqq()$ for $k=0$.
A history at which the algorithm stops is~\emph{terminal}.
\end{definition}

The transition rule uses the internal state of the algorithm, whereas
the history records only queries and replies. If two runs reach the
same history, can the algorithm still distinguish the inputs when
it chooses its next action?

\begin{lemma}[Deterministic histories~{\cite[Lemma~2.2]{sunbao2026deterministic}}]\label{result:deterministic-histories}
Consider two executions of $\mathsf{A}\in\mathcal A^{\mathrm{det}}_{d,L,\epsilon}$
on $f,g\in\mathcal F_{d,L}$ with the same input parameters.
Fix $k\in\mathbb{Z}_{\ge0}$ such that both executions make at least $k$ queries.
Let $\mathsf{s}_f^k$ and $\mathsf{s}_g^k$ denote the respective states
after the first $k$ queries. Then
\[
    \operatorname{Hist}_k(\mathsf{A},f)=\operatorname{Hist}_k(\mathsf{A},g)
    \quad\Longrightarrow\quad \mathsf{s}_f^k=\mathsf{s}_g^k .
\]
If the histories agree, both executions stop with the same output
or both query the same point next.
\end{lemma}

\paragraph{Selection conventions.}
In the searches for our upper bounds, we break ties between auxiliary
minimizers by coordinate order and ties in a finite list by its
prescribed indexing.

\begin{enumerate}
\item \textbf{Auxiliary minimizers.} For $m_{\mathrm{aux}},\mathcal K,g_{\mathrm{aux}}$ as in the
definition of $\mathcal A^{\mathrm{det}}_{d,L,\epsilon}$, use lexicographic order on the coordinates. Set
    \[
     \mathcal K_0\coloneqq\operatorname*{arg\,min}_{\boldsymbol{x}\in \mathcal K}g_{\mathrm{aux}}(\boldsymbol{x}),\qquad
     \mathcal K_i\coloneqq\left\{\boldsymbol{x}\in \mathcal K_{i-1}:x_i=\min_{\boldsymbol{y}\in \mathcal K_{i-1}}y_i\right\}
     \quad(1\le i\le m_{\mathrm{aux}}).
    \]
    Choose $\boldsymbol{x}_{\mathrm{aux}}\in \mathcal K_{m_{\mathrm{aux}}}$.

    \item \textbf{Finite lists.} For $m_{\mathrm{list}}\in\mathbb Z_{\ge1}$,
    fix the indexing of $(a_j^{\mathrm{list}})_{j=1}^{m_{\mathrm{list}}}$ before selection.
    Given a nonempty set of entries
    $\mathcal B_{\mathrm{sel}}\subseteq\{a_1^{\mathrm{list}},\ldots,a_{m_{\mathrm{list}}}^{\mathrm{list}}\}$,
    choose $a_{j_*}^{\mathrm{list}}$ with
    \[
     j_*\coloneqq\min\{j\in\{1,\ldots,m_{\mathrm{list}}\}:a_j^{\mathrm{list}}\in\mathcal B_{\mathrm{sel}}\}.
\]

For scores $(\sigma_i)_{i=1}^{m_{\mathrm{list}}}$, take
$a_j^{\mathrm{list}}=j$ for $1\le j\le m_{\mathrm{list}}$.
For minimization or maximization, let $\mathcal B_{\mathrm{sel}}$ consist of the indices attaining the minimum or maximum, respectively.
For $m_{\mathrm{box}}\in\mathbb Z_{\ge1}$
and intervals $[a_i,b_i]$ with $a_i\le b_i$, select a longest side of
$\prod_{i=1}^{m_{\mathrm{box}}}[a_i,b_i]$ by the maximization rule with $m_{\mathrm{list}}=m_{\mathrm{box}}$ and $\sigma_i=b_i-a_i$.
\end{enumerate}

To use the first rule for auxiliary minimization, we must check that
each coordinate minimum is attained and that the successive
restrictions select a single point.

\begin{lemma}[Lexicographic minimizer~{\cite[Lemma~2.3]{sunbao2026deterministic}}]\label{result:lexicographic-minimizer}
Let $m_{\mathrm{aux}}\in\mathbb{Z}_{\ge1}$, let $\mathcal K\subseteq\mathbb R^{m_{\mathrm{aux}}}$ be nonempty and compact, and let $g_{\mathrm{aux}}:\mathcal K\to\mathbb R$ be continuous. The sets $\mathcal K_i$ in the selection rule are nonempty and compact for $0\le i\le m_{\mathrm{aux}}$. The set $\mathcal K_{m_{\mathrm{aux}}}$ consists of the unique lexicographically smallest minimizer of $g_{\mathrm{aux}}$ in coordinate order.
\end{lemma}

We now let a random seed select a deterministic algorithm. For a fixed
input, we ask both whether the run succeeds and whether it stops
within a given number of queries.

\begin{definition}[Randomized algorithms, measurable events and query counts]
The class $\mathcal A^{\mathrm{rand}}_{d,L,\epsilon}$ consists of algorithms $\mathsf R$ with the
data, execution rules and measurability requirements below. We define the
query count in terms of the stopping events.
\begin{enumerate}
    \item \textbf{Internal randomness.} Fix a probability space $(\Omega_{\mathsf{R}},\Sigma_{\mathsf{R}},\mathbb P_{\mathsf{R}})$
    and a family $(\mathsf{A}_\omega)_{\omega\in\Omega_{\mathsf{R}}}$, with
    $\mathsf{A}_\omega\in\mathcal A^{\mathrm{det}}_{d,L,\epsilon}$ for every $\omega\in\Omega_{\mathsf{R}}$.
    Set
    \[
       \mathsf{R}\coloneqq\bigl((\Omega_{\mathsf{R}},\Sigma_{\mathsf{R}},\mathbb P_{\mathsf{R}}),(\mathsf{A}_\omega)_{\omega\in\Omega_{\mathsf{R}}}\bigr).
    \]
The space and the family are fixed independently of $f$.
Write $\mathbb E_{\mathsf{R}}$ for expectation under $\mathbb P_{\mathsf{R}}$ and suppress
the subscript $\mathsf{R}$ when clear.

\item \textbf{Execution.} For each $f\in\mathcal F_{d,L}$, draw one seed $\omega$ with law
$\mathbb P_{\mathsf{R}}$ (written $\omega\sim\mathbb P_{\mathsf{R}}$) and run $\mathsf{A}_\omega$ with $\operatorname{Oracle}_f$.
The state set, initial state and transition map of $\mathsf{A}_\omega$ may depend on $\omega$.

\item \textbf{Exact auxiliary minimization.} For each $\omega\in\Omega_{\mathsf R}$,
the rule for exact auxiliary minimization in $\mathcal A^{\mathrm{det}}_{d,L,\epsilon}$
applies to $\mathsf{A}_\omega$. For every $f\in\mathcal F_{d,L}$ and every
$k\in\mathbb Z_{\ge0}$ reached on $f$, the explicit description of $\mathcal K$,
the formula for $g_{\mathrm{aux}}$ and the selection rule at that stage may use
only the known parameters, $\omega$ and $\operatorname{Hist}_k(\mathsf{A}_\omega,f)$.

    \item \textbf{Measurability.} For every $f\in\mathcal F_{d,L}$ and every
    $j\in\mathbb Z_{\ge0}$, define
    \begin{equation}\label{eq:measurable-oracle-events}
       \begin{aligned}
       \mathcal{S}_f(\mathsf{R})&\coloneqq
       \{\omega\in\Omega_{\mathsf{R}}:\mathsf{A}_\omega\text{ stops on }f\text{ with an }\epsilon\text{-stationary point}\},\\
       \mathcal{H}_{f,j}(\mathsf{R})&\coloneqq
       \{\omega\in\Omega_{\mathsf{R}}:\mathsf{A}_\omega\text{ stops on }f\text{ after at most }j\text{ queries}\}.
       \end{aligned}
    \end{equation}
Both events must belong to $\Sigma_{\mathsf{R}}$.

\item \textbf{Query count.} For $f\in\mathcal F_{d,L}$ and $\omega\in\Omega_{\mathsf{R}}$, define the query count by
\[
 N_f(\mathsf{R},\omega)\coloneqq
 \inf\{j\in\mathbb{Z}_{\ge0}:\omega\in \mathcal{H}_{f,j}(\mathsf{R})\},
\]
with $\inf\varnothing\coloneqq+\infty$ if the run never stops.
Write $N_f(\mathsf{R})$ for the map
$\omega\mapsto N_f(\mathsf{R},\omega)$ on $\Omega_{\mathsf{R}}$.
\end{enumerate}
\end{definition}

\paragraph{One-point representation.}
To compare query costs, we represent a deterministic algorithm
$\mathsf{A}\in\mathcal A^{\mathrm{det}}_{d,L,\epsilon}$ by a randomized algorithm
$\mathsf R$ with a single seed. Take
$\Omega_{\mathsf{R}}\coloneqq\{*\}$, $\Sigma_{\mathsf{R}}\coloneqq\nobreak 2^{\Omega_{\mathsf{R}}}$,
$\mathbb P_{\mathsf{R}}[\{*\}]=1$, and $\mathsf{A}_*\coloneqq \mathsf{A}$.

\subsection{Randomized query complexity and main theorem}
\label{sec:complexity-conventions}

For fixed $d,L,\epsilon$, how many queries suffice for a single algorithm to
find an $\epsilon$-stationary point for every $f\in\mathcal F_{d,L}$?
For randomized algorithms we consider both the probability of success
within a given budget and the expected number of queries.

\begin{definition}[Fixed-budget query complexities]
A run on $f\in\mathcal F_{d,L}$ \emph{stops successfully} if it stops and returns an
$\epsilon$-stationary point. For $k\in\mathbb Z_{\ge0}$, the run \emph{succeeds within $k$ queries}
if it stops successfully after at most $k$ queries.
\begin{enumerate}
\item \textbf{Deterministic algorithms.} The worst-case deterministic complexity~\cite{sunbao2026deterministic} is
\[
    T_d^{\mathrm{det}}(\epsilon,L)\coloneqq
    \min\left\{k\in\mathbb{Z}_{\ge0}:
    \begin{array}{c}
        \text{there exists } \mathsf{A}\in\mathcal A^{\mathrm{det}}_{d,L,\epsilon}
        \text{ such that for every } f\in\mathcal F_{d,L},\\
        \mathsf{A}\text{ succeeds on }f\text{ within }k\text{ queries}
    \end{array}\right\}.
\]

\item \textbf{Randomized algorithms.} For $\mathsf{R}\in\mathcal A^{\mathrm{rand}}_{d,L,\epsilon}$,
$f\in\mathcal F_{d,L}$ and $k\in\mathbb Z_{\ge0}$, success within $k$
queries is the event $\mathcal{S}_f(\mathsf{R})\cap \mathcal{H}_{f,k}(\mathsf{R})\in\Sigma_{\mathsf{R}}$. For~$p\in(0,1)$~set
\[
    T_{d,p}^{\mathrm{rand}}(\epsilon,L)
    \coloneqq\min\left\{k\in\mathbb{Z}_{\ge0}:
    \begin{array}{c}
        \text{there exists } \mathsf{R}\in\mathcal A^{\mathrm{rand}}_{d,L,\epsilon}
        \text{ such that for every } f\in\mathcal F_{d,L},\\
        \mathbb P_{\mathsf{R}}[\mathcal{S}_f(\mathsf{R})\cap \mathcal{H}_{f,k}(\mathsf{R})]\ge p
    \end{array}\right\}.
\]
Write $T_d^{\mathrm{rand}}$ for $T_{d,2/3}^{\mathrm{rand}}$.
\end{enumerate}
In both cases we use the convention $\min\varnothing\coloneqq+\infty$.
\end{definition}

For a fixed input, the query count may be infinite. Before taking its
expectation, we check its measurability using the stopping events
in~\eqref{eq:measurable-oracle-events}.

\begin{lemma}\label{result:query-count-measurability}
For each $\mathsf{R}\in\mathcal A^{\mathrm{rand}}_{d,L,\epsilon}$ and
$f\in\mathcal F_{d,L}$, the nonnegative extended-real-valued query count
$N_f(\mathsf{R})$ is measurable, and
$\{N_f(\mathsf{R})\le j\}=\mathcal{H}_{f,j}(\mathsf{R})$ for every $j\in\mathbb Z_{\ge0}$.
\end{lemma}

\Cref{result:query-count-measurability}, proved in
Appendix~\ref{app:query-model}, ensures that the query count has a
well-defined expectation, possibly infinite. For an expected budget, we
impose two separate requirements on each input, one on the probability of
eventual success and one on the unconditional mean query count.

\begin{definition}[Expected query complexity]
For $p\in(0,1)$, set
\[
    T_{d,p}^{\mathrm{exp}}(\epsilon,L)
    \coloneqq\inf\left\{b_{\mathrm{exp}}\in[0,\infty):
    \begin{array}{c}
        \text{there exists } \mathsf{R}\in\mathcal A^{\mathrm{rand}}_{d,L,\epsilon}
        \text{ such that for every } f\in\mathcal F_{d,L},\\
        \mathbb P_{\mathsf{R}}[\mathcal{S}_f(\mathsf{R})]\ge p
        \text{ and }\mathbb E_{\mathsf{R}}[N_f(\mathsf{R})]\le b_{\mathrm{exp}}
    \end{array}\right\},
\]
with $\inf\varnothing\coloneqq+\infty$. The expectation includes unsuccessful runs.
Write $T_d^{\mathrm{exp}}$ for $T_{d,2/3}^{\mathrm{exp}}$.
\end{definition}

We use deterministic algorithms to prove that the two randomized query
complexities are finite and to obtain the upper bound on the interval.
We therefore check how the one-point representation of
Section~\ref{sec:function-class-and-oracle} affects the query count and output on each input.

\begin{lemma}\label{result:one-point-seed}
For every $\mathsf{A}\in\mathcal A^{\mathrm{det}}_{d,L,\epsilon}$, its one-point
representation belongs to $\mathcal A^{\mathrm{rand}}_{d,L,\epsilon}$
and preserves the query count and the output, if any, on each input.
In particular,
\[
T_d^{\mathrm{rand}}(\epsilon,L)\le T_d^{\mathrm{det}}(\epsilon,L).
\]
\end{lemma}

Appendix~\ref{app:query-model} proves \Cref{result:one-point-seed}. For a
general randomized algorithm, the query count can depend on the seed even on
a fixed input. We ask how the order of the query complexity depends on the
required success probability and on the choice between a fixed and an
expected budget.

\begin{proposition}\label{result:expected-query-complexity}
Fix $p\in(0,1)$. For all $d\in\mathbb Z_{\ge1}$ and $L,\epsilon>0$,
the following two properties hold with constants depending only on $p$.
\begin{enumerate}
    \item $T_{d,p}^{\mathrm{rand}}(\epsilon,L)=\Theta_p\bigl(T_{d,2/3}^{\mathrm{rand}}(\epsilon,L)\bigr)$.
    \item $T_{d,p}^{\mathrm{exp}}(\epsilon,L)=\Theta_p\bigl(T_{d,p}^{\mathrm{rand}}(\epsilon,L)\bigr)$.
\end{enumerate}
\end{proposition}

The proof of \Cref{result:expected-query-complexity} uses truncation
to compare query budgets and independent repetitions to raise the
success probability. In the repetition step, the algorithm makes one
query at each output except the last to test for $\epsilon$-stationarity.
The bounds for $p=2/3$ thus give the order of complexity for every
fixed $p\in(0,1)$ under either budget.
Appendix~\ref{app:query-model} gives the proof.

To normalize the fixed-budget complexities to tolerance one, we examine
how rescaling the objective affects the oracle replies and the
residual $\chi_f$ defined at the start of this section.

\begin{proposition}[Normalization, deterministic part from~{\cite[Proposition~2.4]{sunbao2026deterministic}}]\label{result:complexity-normalization}
Fix $d\in\mathbb Z_{\ge1}$ and~$L,\epsilon>0$, and write $\lambda=L\epsilon^{-1}$.
The following two properties hold.
\begin{enumerate}
\item\label{item:normalized-function-and-oracle}
Write $\operatorname{Oracle}_f(\boldsymbol{x})$ for the triple of function value,
gradient and Hessian at $\boldsymbol{x}$. For every real-valued function $f$
twice continuously differentiable on an open neighborhood of $\mathcal{Q}_d$
and every $\boldsymbol{x}\in \mathcal{Q}_d$,
\[
  \begin{gathered}
    \chi_{f/\epsilon}(\boldsymbol{x})=\epsilon^{-1}\chi_f(\boldsymbol{x}),\qquad
    f\in\mathcal F_{d,L}\iff f/\epsilon\in\mathcal F_{d,L/\epsilon},\\
    \operatorname{Oracle}_{f/\epsilon}(\boldsymbol{x})=\epsilon^{-1}\operatorname{Oracle}_f(\boldsymbol{x}).
  \end{gathered}
\]
\item\label{item:normalized-query-complexities}
The fixed-budget query complexities for deterministic and randomized algorithms satisfy
\[
    T_d^{\mathrm{det}}(\epsilon,L)=T_d^{\mathrm{det}}(1,L/\epsilon),\qquad
    T_d^{\mathrm{rand}}(\epsilon,L)=T_d^{\mathrm{rand}}(1,\lambda).
\]
\end{enumerate}
\end{proposition}

For the randomized part of \Cref{result:complexity-normalization},
we simulate each oracle using the other while keeping the seed space
and its law unchanged.
The proof appears at the end of Appendix~\ref{app:query-model}.

The main theorem gives the order of the randomized query complexity
in each fixed dimension. By \Cref{result:complexity-normalization}
(item~\ref{item:normalized-query-complexities}), we can express the rates
in terms of $\lambda$. For $d\ge3$, define the common parameter
$\beta_d$ and the rate exponent $\alpha_d$ by
\[
 \beta_d\coloneqq\max\{(2/d)^{1/2},2/3\},\qquad
 \alpha_d\coloneqq\frac{1}{4/d+\beta_d}.
\]
For $d\in\mathbb Z_{\ge1}$ and $\lambda>1$ define
\[
 r_d^{\mathrm{rand}}(\lambda)\coloneqq
 \begin{cases}
  \log\lambda,&d=1,\\
  (\lambda/\log\lambda)^{1/3},&d=2,\\
  \lambda^{\alpha_d},&d\ge3.
 \end{cases}
\]

\begin{theorem}\label{result:randomized-complexity}
For every integer $d\ge1$, there exist $0<c_d\le C_d<\infty$ and $\lambda_0(d)>1$,
depending only on $d$, such that for all $L,\epsilon>0$ with
$\lambda=L\epsilon^{-1}\ge\lambda_0(d)$,
\[
 c_dr_d^{\mathrm{rand}}(\lambda)\le T_d^{\mathrm{rand}}(\epsilon,L)\le C_dr_d^{\mathrm{rand}}(\lambda).
\]
\end{theorem}

The proof of \Cref{result:randomized-complexity} in
Appendix~\ref{app:completion-of-the-proof} uses the reduction in
Section~\ref{sec:budget-reduction}. For the upper bound, we control
the expected query count on each input for a search that succeeds for every seed.
For the lower bound, we fix a single probability law on finitely many inputs
for each choice of parameters. Under this law, we bound the success
probability of every deterministic algorithm at every query budget.
Appendix~\ref{app:budget-reduction} proves the reduction.
Appendices~\ref{app:finite-sampling}--\ref{app:fixed-grid-search}
develop the search tools, and Appendix~\ref{app:counting-tests}
gives the success probability criterion for $d\ge2$.

Section~\ref{sec:one-dimensional-bounds} treats $d=1$, with the proof
in Appendix~\ref{app:interval-bounds}.
For $d=2$, Appendix~\ref{app:planar-bounds} gives the full algorithm
and proves both estimates stated in Section~\ref{sec:two-dimensional-bounds}.
For $d\ge3$, Section~\ref{sec:higher-dimensional-bounds} describes the grid
searches and the recursive path construction.
Appendix~\ref{app:component-sampling} proves the search guarantees,
first for $d\ge5$ and then for $d=3,4$.
For the lower bound, Appendix~\ref{app:recursive-tubes} constructs a family
of input distributions indexed by scale.
In Appendix~\ref{app:completion-of-the-proof}, we select the scale to meet
the prescribed Hessian Lipschitz bound, verify both estimates on the unit
cube in every dimension and apply the reduction to complete the proof.

\section{A reduction and common tools}
\label{sec:basic-tools}

Section~\ref{sec:budget-reduction} reduces the fixed-budget problem
in each dimension to two estimates.
For $d\ge2$, Sections~\ref{sec:sampling-components-and-descent}
and~\ref{sec:taylor-models-from-queries} give the sampling and descent
estimates used to control the search cost. Section~\ref{sec:prefix-tests}
limits what adaptive queries can reveal about the input and accounts
for the possibility of an unqueried output.

\subsection{Expected search cost and success probability}
\label{sec:budget-reduction}

For the upper bound, we average the query count over seeds at fixed input.
For the lower bound, we average the indicator of success within budget
over a finite family of inputs, using one law for every deterministic
algorithm and budget.

\begin{definition}[Finitely supported input laws]
Let $\mu$ be a probability law on $\mathcal F_{d,L}$.
\begin{enumerate}
\item The law $\mu$ is \emph{finitely supported} if it assigns total mass one to a finite set of functions.
\item For such a law, the \emph{support} consists of the functions of positive mass.
\end{enumerate}
\end{definition}

The next proposition specifies which bounds on these two averages
suffice to establish the fixed-budget rates in \Cref{result:randomized-complexity}.

\begin{proposition}\label{result:budget-reduction}
For $d\in\mathbb Z_{\ge1}$ and $\lambda>1$, use the abbreviation
$r_{\mathrm{rand}}\coloneqq r_d^{\mathrm{rand}}(\lambda)$.
The following implication holds.

\textup{Hypothesis.} For every integer $d\ge1$, there exist a constant $\kappa_d\ge1$
and a common threshold $\lambda_{\mathrm{est}}(d)>1$, both depending only on $d$,
such that the following two conditions hold for all $L,\epsilon>0$
with $\lambda=L\epsilon^{-1}\ge\lambda_{\mathrm{est}}(d)$.
\begin{enumerate}
\item\label{item:always-successful-search}
For each such pair $(L,\epsilon)$, there is an algorithm
$\mathsf{R}_{\mathrm{search}}\in\mathcal A^{\mathrm{rand}}_{d,L,\epsilon}$ that stops successfully
for every $f\in\mathcal F_{d,L}$ and every seed and satisfies
\begin{equation}\label{eq:mean-search-cost}
 \mathbb E_{\mathsf{R}_{\mathrm{search}}}[N_f(\mathsf{R}_{\mathrm{search}})]\le\kappa_d r_{\mathrm{rand}}
 \qquad\text{for every }f\in\mathcal F_{d,L}.
\end{equation}
For $d=1$, $\mathsf{R}_{\mathrm{search}}$ is the one-point representation of a deterministic algorithm.
\item\label{item:finite-hard-law}
For each such pair $(L,\epsilon)$, there is a finitely supported probability law $\mu$
on $\mathcal F_{d,L}$ such that every $\mathsf{A}\in\mathcal A^{\mathrm{det}}_{d,L,\epsilon}$
and every integer $q\ge0$ satisfy
\begin{equation}\label{eq:finite-time-success}
 \mathbb P_{f\sim\mu}[\mathsf{A}\text{ succeeds on }f\text{ within }q\text{ queries}]
 \le \frac{\kappa_d(q+1)}{r_{\mathrm{rand}}}.
\end{equation}
\end{enumerate}

\textup{Conclusion.} \Cref{result:randomized-complexity} holds.
\end{proposition}

In the proof of \Cref{result:budget-reduction}, we truncate the search
and use Markov's inequality to control the loss in success probability.
For the lower bounds, we apply the same input law to every fixed seed
and average over the seed.
Appendix~\ref{app:budget-reduction} gives the proof.

\subsection{Finite sampling and the minimum score}
\label{sec:sampling-components-and-descent}

A search may use earlier observations to choose what to sample next.
We first specify how each draw uses the seed so that we can check
measurability of the success and stopping events. We then estimate
how much a sample can narrow the subsequent search.

\paragraph{Sampling from a finite list.}
Use a seed $(U_i)_{i\ge1}$ of independent uniforms on $[0,1)$.
At draw $i\ge1$ the known parameters, query history and previous draw
outcomes determine an ordered list of $m_{\mathrm{list}}\ge1$ possible outcomes
and their conditional probabilities $(p_j)_{j=1}^{m_{\mathrm{list}}}$. Select~the~index
\[
 \min\left\{j\in\{1,\ldots,m_{\mathrm{list}}\}: U_i<\sum_{h=1}^j p_h\right\}.
\]
Use the seed only through these draw outcomes. On a query history
inconsistent with the rules, stop and return the origin of the unit cube.

Consider a batch of scores that are independent given the information
available before sampling. Their conditional laws may differ. We count
how many scores in an independent copy of the batch fall strictly below
the original minimum. For a common conditional law, we also bound the
expected mass below that minimum.

\begin{lemma}\label{result:independent-scores}
Fix an integer $s\ge1$. Condition throughout on the information available
before sampling. Let $Z_1,\ldots,Z_s$ be conditionally independent
scores in $\mathbb R\cup\{+\infty\}$.
Set $\theta\coloneqq\min_{1\le i\le s} Z_i$. For $u\in\mathbb R\cup\{+\infty\}$,
write the expected number of scores strictly below $u$ in an independent
copy of the sample as $J_{<}(u)\coloneqq\sum_{i=1}^s\mathbb P[Z_i<u]$.
The following two properties hold.
\begin{enumerate}
\item\label{item:independent-score-count}
We have $\mathbb E[J_{<}(\theta)]\le1$.
\item\label{item:identical-score-mass}
If the scores have the same conditional law, then
$\mathbb E[J_{<}(\theta)/s]\le1/(s+1)$. Here $J_{<}(\theta)/s$ is the mass
that this law assigns to scores strictly below $\theta$.
\end{enumerate}
\end{lemma}

In the proof of \Cref{result:independent-scores}, we bound each term
in the expected count by the probability that the corresponding original
score is the unique minimum. These events are disjoint. For a common law,
we use symmetry among the original scores and one extra draw.
Appendix~\ref{app:finite-sampling} verifies measurability for the
sampling rule and then proves \Cref{result:independent-scores}.

\subsection{Scoring and descent by cubic regularization}
\label{sec:taylor-models-from-queries}

We use the value and derivatives at one point both to compare regions
and to choose a point for descent. Since the search may be restricted
to a smaller box, we first specify how to test stationarity there.

\begin{definition}[Boxes, feasible directions and residuals, extending~\cite{sunbao2026deterministic}]
Let $\mathcal{R}=\prod_{i=1}^d[a_i,b_i]$ with $a_i,b_i\in\mathbb R$ and $a_i\le b_i$ for $1\le i\le d$.
\begin{enumerate}
\item \textbf{Boxes.} We call $\mathcal R$ a box in $\mathbb R^d$.
It is nondegenerate if and only if $a_i<b_i$ for every $i\in\{1,\ldots,d\}$.
\item \textbf{Feasible directions.} For $\boldsymbol{x}\in \mathcal{R}$, a vector $\boldsymbol{w}\in\mathbb{R}^d$ is a feasible direction for $\mathcal{R}$ at $\boldsymbol{x}$ if and only if $\boldsymbol{x}+t\boldsymbol{w}\in \mathcal{R}$ for all sufficiently small $t>0$.
\item \textbf{Stationarity residual.} For $\boldsymbol{x}\in \mathcal{R}$ and $g$ differentiable
near $\boldsymbol{x}$, define the residual on $\mathcal R$ by
$\chi_{g,\mathcal{R}}(\boldsymbol{x})\coloneqq\operatorname{dist}(-\nabla g(\boldsymbol{x}),N_{\mathcal{R}}(\boldsymbol{x}))$.
For $f\in\mathcal F_{d,L}$ we use $\chi_{f,\mathcal{Q}_d}=\chi_f$.
\item \textbf{Relative boundary and closure.} For $\mathcal{W}\subseteq \mathcal{R}$ write
$\partial_{\mathcal{R}} \mathcal{W}$ and $\overline {\mathcal{W}}^{\,\mathcal{R}}$ for its boundary and closure relative to $\mathcal{R}$.
\end{enumerate}
\end{definition}

Restricting the search region can introduce a new boundary. To penalize
points near it, we allow the model to include a known continuous term.

\paragraph{Cubic regularization.}
In this construction and in the score and descent estimates below,
$f$ denotes the smooth part of the objective on the current box $\mathcal R$.
Let $M>0$ be known and let $f$ be $C^2$ near $\mathcal{R}$ with $\operatorname{Lip}_{\mathcal{R}}(\nabla^2 f)\le M$.
For a known continuous $B:\mathcal{R}\to\mathbb R$ put $F\coloneqq f+B$.
In an algorithm, $B$ is given explicitly from the available data.
A query at $\boldsymbol{x}_{\mathrm{ref}}\in\mathcal R$ supplies the value, gradient
and Hessian of the smooth part there. Each application specifies how
to obtain this triple from the original oracle. The quadratic Taylor
model is
\[
 T_{\boldsymbol{x}_{\mathrm{ref}}}(\boldsymbol{v})\coloneqq f(\boldsymbol{x}_{\mathrm{ref}})+\langle\nabla f(\boldsymbol{x}_{\mathrm{ref}}),\boldsymbol{v}-\boldsymbol{x}_{\mathrm{ref}}\rangle
 +\tfrac12\langle \boldsymbol{v}-\boldsymbol{x}_{\mathrm{ref}},\nabla^2 f(\boldsymbol{x}_{\mathrm{ref}})(\boldsymbol{v}-\boldsymbol{x}_{\mathrm{ref}})\rangle,\qquad \boldsymbol{v}\in\mathcal{R}.
\]
Use the regularized model
\begin{equation}\label{eq:common-model}
 m_{\boldsymbol{x}_{\mathrm{ref}}}(\boldsymbol{v})\coloneqq T_{\boldsymbol{x}_{\mathrm{ref}}}(\boldsymbol{v})+B(\boldsymbol{v})+\frac M3\|\boldsymbol{v}-\boldsymbol{x}_{\mathrm{ref}}\|^3.
\end{equation}

We use a single minimization of the model over a region for two
purposes. A minimizing point is a candidate for the next descent
step, and the minimum value lets us rank regions.

\begin{definition}[Model scores and representatives]
Fix the model $m_{\boldsymbol{x}_{\mathrm{ref}}}$ in \eqref{eq:common-model} and
an explicit nonempty compact set $\mathcal{K}\subseteq\mathcal{R}$.
\begin{enumerate}
\item The \emph{representative} $\boldsymbol{y}$ of $\mathcal K$ is the lexicographically first
minimizer of $m_{\boldsymbol{x}_{\mathrm{ref}}}$ on $\mathcal K$.
\item The \emph{score} of $\mathcal K$ is the minimum value
$b_{\mathcal{K}}\coloneqq m_{\boldsymbol{x}_{\mathrm{ref}}}(\boldsymbol{y})$.
The notation suppresses the dependence on the model at $\boldsymbol{x}_{\mathrm{ref}}$.
\end{enumerate}
\end{definition}

How does the score compare with $F$ at the representative and at other
points of $\mathcal K$? For descent, we also need to relate the decrease
in $F$ to the residual of the smooth part $f$ alone at the representative.

\begin{lemma}\label{result:score-and-descent}
Let $\boldsymbol{y}$ be the representative of $\mathcal K$ for the model
$m_{\boldsymbol{x}_{\mathrm{ref}}}$ in \eqref{eq:common-model} and put $r\coloneqq\|\boldsymbol{y}-\boldsymbol{x}_{\mathrm{ref}}\|$.
The following two properties hold.
\begin{enumerate}
\item\label{item:upper-score}
For every $\boldsymbol{v}\in \mathcal{K}$,
\begin{equation}\label{eq:score-bracket}
 F(\boldsymbol{y})+\frac{Mr^3}{6}\le b_{\mathcal{K}}\le F(\boldsymbol{v})+\frac M2\|\boldsymbol{v}-\boldsymbol{x}_{\mathrm{ref}}\|^3 .
\end{equation}
\item\label{item:descent-or-success}
Suppose $\boldsymbol{x}_{\mathrm{ref}}\in \mathcal{K}$, $F>F(\boldsymbol{x}_{\mathrm{ref}})$ on $\partial_{\mathcal{R}} \mathcal{K}$, $0\le\rho<\tau$
and $\operatorname{Lip}_{\mathcal{R}}(B)\le\rho$. Put $\tau_{\mathrm{gap}}\coloneqq\tau-\rho$.
Then $F(\boldsymbol{y})\le F(\boldsymbol{x}_{\mathrm{ref}})$ and $\chi_{f,\mathcal{R}}(\boldsymbol{y})\le\rho+3Mr^2/2$.
If $\chi_{f,\mathcal{R}}(\boldsymbol{y})>\tau$, then
\begin{equation}\label{eq:common-decrease}
 r>\left(\frac{2\tau_{\mathrm{gap}}}{3M}\right)^{1/2},\qquad
 F(\boldsymbol{x}_{\mathrm{ref}})-F(\boldsymbol{y})>\frac{\sqrt6\,\tau_{\mathrm{gap}}^{3/2}}{27M^{1/2}} .
\end{equation}
Under the assumptions of this item, the diameter bound
$M\operatorname{diam}(\mathcal{K})^2\le 2\tau_{\mathrm{gap}}/3$ ensures $\chi_{f,\mathcal{R}}(\boldsymbol{y})\le\tau$.
\end{enumerate}
\end{lemma}

The proof of \Cref{result:score-and-descent} uses the Taylor remainder
to compare the model with $F$. Under the boundary condition we can test
feasible directions at the representative. We use the Lipschitz bound
on $B$ to estimate the residual for $f$ and the score bound to estimate
the decrease in $F$. Appendix~\ref{app:local-model} gives the proof.

For $d\ge2$, we use a grid of closed subboxes to restrict the region
of descent. To select a region from a given family of subboxes, we
identify those reachable from a starting subbox through successive
intersections within the family, including contacts at a single corner.

\begin{definition}[Neighboring cells and components]
We call the closed subboxes of a grid \emph{cells}.
\begin{enumerate}
\item Two distinct cells are \emph{neighbors} if they intersect.
\item For a family of cells and a member $\mathcal C$ of that family, the
\emph{component} of $\mathcal C$ consists of all cells reachable from
$\mathcal C$ by zero or more neighbor steps within the family.
\end{enumerate}
\end{definition}

\subsection{Bounding the success probability of deterministic algorithms}
\label{sec:prefix-tests}

In choosing the input law for \Cref{result:budget-reduction} (item~\ref{item:finite-hard-law}),
we must allow each query to depend on earlier replies and the algorithm
to return a point it has never queried. Our analysis treats the queries
and the final output check as tests and tracks how much information
about the input each test requires.

\begin{definition}[Tests and prefix data]
Use a finite probability space with positive atom masses.
\begin{enumerate}
\item \textbf{Inputs and terminal sets.} Each atom $\xi$
specifies a function $f_\xi\in\mathcal F_{d,L}$ and a terminal set
$\mathcal{T}(\xi)\supseteq\{\boldsymbol{x}\in \mathcal{Q}_d:\chi_{f_\xi}(\boldsymbol{x})\le\epsilon\}$.
Distinct atoms may specify the same function.

\item \textbf{Tests.} A test $z$ is a query or an output check at $\boldsymbol{x}\in \mathcal{Q}_d$, or the empty test.
The answer on atom $\xi$ is
\[
  \operatorname{ans}_\xi(z)\coloneqq
  \begin{cases}
    \operatorname{Oracle}_{f_\xi}(\boldsymbol{x}),&z\text{ queries }\boldsymbol{x},\\
    \mathbf 1_{\{\boldsymbol{x}\in \mathcal{T}(\xi)\}},&z\text{ checks output }\boldsymbol{x},\\
    0,&z\text{ is empty}.
  \end{cases}
\]
The algorithm receives only oracle replies. The analysis checks the actual
output for membership in $\mathcal T(\xi)$ at no query cost, even if the point
was never queried. Membership is necessary for success but need not imply
$\epsilon$-stationarity.

\item \textbf{Test indices.} Fix an integer $V\ge1$, the total prefix length. On each atom $\xi$,
assign each test $z$ an index $\iota_\xi(z)\in\{0,\ldots,V\}$.
On every atom, the empty test has index zero and each output check
with answer $1$ has index $V$. The indices need not be minimal.
For fixed $z$, write $\iota(z)$ for the random variable $\xi\mapsto\iota_\xi(z)$.

\item \textbf{Prefixes.} For $b\in\{0,\ldots,V\}$, let $D_b$ be a function on the atoms and
call $D_b(\xi)$ the prefix of length $b$ on $\xi$. A prefix class at
length $b$ consists of the atoms with a given value of $D_b$.
Conditioning on $D_b$ means conditioning on these classes.

\item \textbf{Prefix system.} One datum determines another if agreement on the first implies
agreement on the second for every pair of atoms.
We require $D_{b+1}$ to determine $D_b$ for $b\in\{0,\ldots,V-1\}$
and $D_V$ to determine the answer and index of every test.
The prefix data and the test indices form a \emph{prefix system}
for this family of tests.
\end{enumerate}
\end{definition}

We now use estimates for fixed tests to bound the success probability of a
deterministic algorithm that chooses each query in light of earlier replies.
To measure how far a test index exceeds the current prefix length,
we use the positive part $t_+\coloneqq\max\{t,0\}$ for $t\in\mathbb R$.

\begin{lemma}\label{result:prefix-count}
Fix $C_{\mathrm{exc}}\ge0$. Suppose that the following two conditions hold for every integer $0\le b<V$.
\begin{enumerate}
\item\label{item:prefix-agreement}
\emph{Prefix agreement.} For each fixed test $z$ and atoms $\xi,\xi'$,
\[
 D_b(\xi)=D_b(\xi'),\quad \max\{\iota_\xi(z),\iota_{\xi'}(z)\}\le b
 \quad\Longrightarrow\quad
 (\operatorname{ans}_\xi(z),\iota_\xi(z))=(\operatorname{ans}_{\xi'}(z),\iota_{\xi'}(z)).
\]
\item\label{item:prefix-excess}
\emph{Conditional expected excess.} There is a nonnegative function $c_b^{\mathrm{exc}}$ of $D_b$ with
$\mathbb E[c_b^{\mathrm{exc}}]\le C_{\mathrm{exc}}$ such that for every fixed $z$,
\[
 \mathbb E[(\iota(z)-b)_+\mid D_b]\le c_b^{\mathrm{exc}}.
\]
\end{enumerate}
Then for every deterministic algorithm $\mathsf A$ and every integer $q\ge0$,
the probability over $\xi$ that $\mathsf A$ succeeds on $f_\xi$ within $q$ queries
is at most $4(q+1)C_{\mathrm{exc}}/V$.
\end{lemma}

The proof of \Cref{result:prefix-count} uses prefix agreement to choose
one test on each whole prefix class. This lets us apply the conditional
bound without conditioning further on which runs reach that test.
The extra test in $q+1$ checks the output.
Appendix~\ref{app:counting-tests} gives the proof.

\section{Query complexity for \texorpdfstring{$d=1$}{d=1}}

\label{sec:one-dimensional-bounds}
On the interval we can use the deterministic search for the upper bound.
For the lower bound we can count terminal histories directly.
How many inputs from a single finite family can a deterministic
algorithm solve within a given budget?

\begin{proposition}[Interval bounds, upper bound from~{\cite[Theorem~2.5]{sunbao2026deterministic}} and input family from~{\cite[Lemma~4.1]{sunbao2026deterministic}}]\label{result:interval-bounds}
There are absolute constants $\kappa_{\mathrm{int}}\ge1$ and $\lambda_{\mathrm{int}}>1$ such that
the following two properties hold for all $L,\epsilon>0$ with
$\lambda=L\epsilon^{-1}\ge\lambda_{\mathrm{int}}$.
\begin{enumerate}
\item
\label{item:interval-search} There is a deterministic algorithm that stops successfully on every
$f\in\mathcal F_{1,L}$ after at most $\kappa_{\mathrm{int}}\log\lambda$ queries.
\item\label{item:interval-law}
There is a finitely supported probability law $\mu$ on $\mathcal F_{1,L}$
such that for every deterministic algorithm $\mathsf{A}$ and every integer $q\ge0$,
\[
 \mathbb P_{f\sim\mu}[\mathsf{A}\text{ succeeds on }f\text{ within }q\text{ queries}]
 \le \frac{\kappa_{\mathrm{int}}(q+1)}{\log\lambda}.
\]
\end{enumerate}
\end{proposition}

To apply \Cref{result:budget-reduction}, we take the one-point representation
of the search in \Cref{result:interval-bounds} (item~\ref{item:interval-search}).
By \Cref{result:one-point-seed}, this preserves the query count and output
on every input, giving \eqref{eq:mean-search-cost}.

For \Cref{result:interval-bounds} (item~\ref{item:interval-law}), we draw the
input uniformly from a family with pairwise disjoint sets of successful
outputs. Each fixed query point admits at most three replies. For a fixed
deterministic algorithm, each terminal history determines an output,
queried or not, that can succeed on at most one input. Dividing the number
of terminal histories within budget by the size of the family thus bounds
the success probability.
Appendix~\ref{app:interval-bounds} proves both items.

\section{Query complexity for \texorpdfstring{$d=2$}{d=2}}
\label{sec:two-dimensional-bounds}

We study how the factor $\log\lambda$ enters the planar rate
$r_2^{\mathrm{rand}}(\lambda)$. Section~\ref{sec:planar-search} uses randomly chosen radii
to limit the cost of scanning rectangle boundaries.
Section~\ref{sec:strip-lower-bound} outlines how a random walk in a strip
yields the input law and how much a fixed test can reveal about the walk.

\subsection{Upper bound for \texorpdfstring{$d=2$}{d=2} by scanning rectangle boundaries}
\label{sec:planar-search}

On revisiting a boundary segment, a randomized search may reuse
earlier replies. For sufficiently large $\lambda$, can it exploit this
saving to return a queried $\epsilon$-stationary point for every input
and seed while using $O(r_2^{\mathrm{rand}}(\lambda))$ queries in
expectation on each input?

\begin{proposition}\label{result:planar-search}
For all $L,\epsilon>0$ with $\lambda=L\epsilon^{-1}$ sufficiently large, there is
an algorithm $\mathsf R\in\mathcal A^{\mathrm{rand}}_{2,L,\epsilon}$ with the following two properties.
\begin{enumerate}
\item For every $f\in\mathcal F_{2,L}$ and every seed $\omega\in\Omega_{\mathsf R}$,
the algorithm returns a queried $\epsilon$-stationary point.
\item\label{item:planar-expected-queries}
For every fixed $f\in\mathcal F_{2,L}$, the expected query count over the seed satisfies
$\mathbb E_{\mathsf R}[N_f(\mathsf R)]=O((\lambda/\log\lambda)^{1/3})$ with an absolute constant.
\end{enumerate}
\end{proposition}

We outline the proof of \Cref{result:planar-search}, focusing on the
logarithmic gain. Tile the unit square by equal squares and call each
side a full grid edge. An initial sample sets the reference for successive
target decreases, called depths. We define the edge scores in
Appendix~\ref{app:edge-scores} and give the algorithm in
Appendix~\ref{app:two-searches}. Appendix~\ref{app:planar-returns}
proves termination and correctness for every seed.

Since scans reuse replies, we count distinct edges at each depth.
Each search call fixes a family of cells before drawing a radius that
sets the spacing of a coarser square grid. Within a call, visits to the
same coarse square give the same rectangle.

Given a preceding point, a scan reads boundary edges in order of
increasing distance from the line through the preceding and current
points. If it accepts an edge, all earlier edges are at least as close.
For the main estimate, we fix a call and a coarse square. We compare
the lines used on different visits to that square with a single line
fitted to selected nearby cell centers from the fixed family.
The maximum fitting error and the original grid spacing then bound
the number of distinct edges read.

Appendix~\ref{app:planar-geometry} bounds the sum over squares and scales
of the squared fitting errors divided by the respective radii.
The expected sum at the chosen scale is the average over
$\Theta(\log\lambda)$ equally likely dyadic radii.
In Appendix~\ref{app:planar-cost}, we combine this saving with the
query estimates from Appendices~\ref{app:edge-scores}
and~\ref{app:planar-returns} to complete the proof of
\Cref{result:planar-search}.

\subsection{Lower bound for \texorpdfstring{$d=2$}{d=2} from a random walk in a strip}
\label{sec:strip-lower-bound}

For \Cref{result:budget-reduction} (item~\ref{item:finite-hard-law}),
we seek a single input law under which we can bound the success
probability of every deterministic algorithm at every query budget.
\Cref{result:prefix-count} lets us analyze adaptive queries and the
output check using fixed tests on a walk in a strip.

\begin{proposition}\label{result:strip-law}
There is an absolute constant $\kappa_{\mathrm{pl}}$ with the following property.

For all $L,\epsilon>0$ with $\lambda=L\epsilon^{-1}$ sufficiently large, there is a finitely
supported probability law $\mu$ on $\mathcal F_{2,L}$ such that for every
deterministic algorithm $\mathsf{A}$ and every integer $q\ge0$,
\[
 \mathbb P_{f\sim\mu}[\mathsf{A}\text{ succeeds on }f\text{ within }q\text{ queries}]
 \le \frac{\kappa_{\mathrm{pl}}(q+1)}{r_2^{\mathrm{rand}}(\lambda)},
 \qquad r_2^{\mathrm{rand}}(\lambda)=(\lambda/\log\lambda)^{1/3}.
\]
\end{proposition}

The proof of \Cref{result:strip-law} uses a random walk of $N_{\mathrm{walk}}$
steps in a long strip folded into a rectangle. We modify the function
near the path to confine successful outputs to its end.

Take $V=N_{\mathrm{walk}}$, a sufficiently large power of two. Each step has
an interval along the strip. A query there has index zero or the step
number. An output check returning $1$ has index $V$. For $0\le b<V$,
the prefix of length $b$ reveals the first $b+1$ steps.
To check \Cref{result:prefix-count} (item~\ref{item:prefix-agreement}),
we compare a fixed test on two walks with this prefix and both indices
at most $b$.

For a fixed test, a positive index restricts the walk to at most three
integer positions at the corresponding step. Through step $b+1$ the
excess is at most one. For later steps, we use the conditional probabilities
of these positions to bound the expected excess in
\Cref{result:prefix-count} (item~\ref{item:prefix-excess}).

We obtain $C_{\mathrm{exc}}=O((\log N_{\mathrm{walk}})^{1/2})$. The Hessian Lipschitz
bound is $O(\epsilon N_{\mathrm{walk}}^3/(\log N_{\mathrm{walk}})^{1/2})$.
Appendix~\ref{app:strip-test} chooses the walk length and proves
\Cref{result:strip-law}.

\section{Query complexity for \texorpdfstring{$d\ge3$}{d ≥ 3}}

\label{sec:higher-dimensional-bounds}
In Section~\ref{sec:higher-dimensional-search} we rescale the cube
to work with a fixed bound on the variation of the Hessian.
We use a single grid for $d\ge5$ and a sequence of grids for $d=3,4$.
For the lower bound, the check of a successful output has index $V$, the full
prefix length in Section~\ref{sec:prefix-tests}.
Section~\ref{sec:recursive-tube-law} shows how to make $V$ large while
controlling both the information revealed by a fixed test and the variation
of the Hessian on the unit cube.

\subsection{Upper bound for \texorpdfstring{$d\ge3$}{d ≥ 3} by grid search on a rescaled cube}
\label{sec:higher-dimensional-search}

To narrow the region still to be searched, we need to know how much
the objective can decrease at each stage. We rescale the cube and the
objective to apply the descent estimate of \Cref{result:score-and-descent}
(item~\ref{item:descent-or-success}) with a common Hessian Lipschitz bound.

Fix $d\ge3$ and $\lambda\ge1$. Set $n\coloneqq\lambda^{1/2}$ and call the
rescaled cube $\mathcal{P}\coloneqq[0,n]^d$ the expanded cube. For
$f\in\mathcal F_{d,L}$ and $\boldsymbol{y}\in \mathcal{P}$ define the
rescaled objective by
\[
 f_{\mathrm{sc}}(\boldsymbol{y})\coloneqq\frac{n}{\epsilon}f(\boldsymbol{y}/n).
\]

Recall $\beta_d$ and $\alpha_d$ from Section~\ref{sec:complexity-conventions},
just before \Cref{result:randomized-complexity}.
To express the search cost, define the decrease exponent $c_{\mathrm{dec}}$,
the volume exponent $\nu_{\mathrm{vol}}$ for the subboxes in the search,
the exponent $P_{\mathrm{cost}}$ relating box volume to search cost, and the full-box search
scale $s_*$ by
\begin{equation}\label{eq:search-exponents}
 \begin{gathered}
 c_{\mathrm{dec}}\coloneqq 3\beta_d/2,\qquad \nu_{\mathrm{vol}}\coloneqq d/3,\\
 P_{\mathrm{cost}}\coloneqq2+\nu_{\mathrm{vol}}c_{\mathrm{dec}},\qquad s_*\coloneqq n^{d/P_{\mathrm{cost}}}.
 \end{gathered}
\end{equation}

We need to relate oracle replies and the stopping test on the expanded
cube to those on the unit cube and to express the search scale $s_*$
in terms of $\lambda$.

\begin{lemma}\label{result:expanded-box-scaling}
Fix an integer $d\ge3$, $L,\epsilon>0$ with $\lambda=L\epsilon^{-1}\ge1$, and
$f\in\mathcal F_{d,L}$. The following two properties hold.
\begin{enumerate}
\item\label{item:expanded-oracle-and-residual}
For every $\boldsymbol{y}\in \mathcal{P}$, one oracle reply at $\boldsymbol{y}/n$
gives the value, gradient and Hessian of $f_{\mathrm{sc}}$ at $\boldsymbol{y}$, and
\[
  \nabla^2 f_{\mathrm{sc}}(\boldsymbol{y})=\frac{\nabla^2 f(\boldsymbol{y}/n)}{n\epsilon},\qquad
  \chi_{f_{\mathrm{sc}},\mathcal{P}}(\boldsymbol{y})=\frac{\chi_f(\boldsymbol{y}/n)}\epsilon .
\]
\item\label{item:expanded-smoothness-and-scale}
The Hessian Lipschitz bound on the expanded cube and the search scale satisfy
\[
  \operatorname{Lip}_{\mathcal{P}}(\nabla^2 f_{\mathrm{sc}})\le\frac{L}{n^2\epsilon}=1,\qquad
  s_*=\lambda^{\alpha_d}.
\]
\end{enumerate}
\end{lemma}

Appendix~\ref{app:rescaling-and-fixed-grid-bound} proves \Cref{result:expanded-box-scaling}.
We now specify the grid scales and the order of the cells at each
scale for the two searches on the expanded cube.

\subsubsection*{Grids on the expanded cube}
Choose $0<c_0\le10^{-4}$ depending only on $d$ with
$d^{3/2}c_0^3/6\le1/8$. Use grid origin zero unless specified.
For $a,t>0$ round $a$ down to the largest available scale obtained
by successive halvings of $n$, and define the grid spacing by
\[
 [a]_n\coloneqq\max\{n2^{-i}:i\in\mathbb Z_{\ge0}\text{ and }n2^{-i}\le a\},
 \qquad h_n(t)\coloneqq[c_0 t^{1/3}]_n.
\]

For $h\coloneqq h_n(t)$ and grid origin zero, the cell of index
$\boldsymbol i\in\{0,\ldots,n/h-1\}^d$ is the closed box
$\prod_{j=1}^d[i_jh,(i_j+1)h]$. Order cells lexicographically by
these integer indices. Use the definitions of neighbors and components
from Section~\ref{sec:taylor-models-from-queries}. In particular, cells
that meet only at a corner are neighbors.

For $d\ge5$, the sample minimum and a bound on the model error determine
when we can restrict descent to one component of low-scoring cells.
We also use the sample minimum to bound the expected cost of finding
that component.

\subsubsection*{Fixed-grid search for \texorpdfstring{$d\ge5$}{d ≥ 5}}
\emph{Input.} Fix $d\ge5$, $L,\epsilon>0$ with $\lambda\ge1$ and access to
$\operatorname{Oracle}_f$ for $f\in\mathcal F_{d,L}$. Use $n$, $\mathcal{P}$, $f_{\mathrm{sc}}$ and
$s_*$ from the rescaling above.

\emph{Output.} A point $\boldsymbol{y}\in\mathcal{P}$ queried by the rescaled search
with $\chi_{f_{\mathrm{sc}},\mathcal{P}}(\boldsymbol{y})\le1/2$. The corresponding point
on the unit cube is $\boldsymbol{y}/n$.

\emph{Queries.} Use \Cref{result:expanded-box-scaling} (item~\ref{item:expanded-oracle-and-residual}) for each query
on $\mathcal P$. Form \eqref{eq:common-model} with smooth objective
$f_{\mathrm{sc}}$, $\mathcal R=\mathcal P$, $B=0$ and $M=1$, so $F=f_{\mathrm{sc}}$.
For each cell $\mathcal{C}$ with center $\boldsymbol{x}_{\mathcal{C}}$, use the reply at its center
to compute its score and representative on demand,
\[
 b_{\mathcal{C}}\coloneqq\min_{\boldsymbol{z}\in\mathcal{C}}m_{\boldsymbol{x}_{\mathcal{C}}}(\boldsymbol{z}),\qquad
 \boldsymbol{y}_{\mathcal{C}}\in\operatorname*{arg\,min}_{\boldsymbol{z}\in\mathcal{C}}m_{\boldsymbol{x}_{\mathcal{C}}}(\boldsymbol{z}).
\]

Use the selection conventions of Section~\ref{sec:function-class-and-oracle}
and the sampling rule of Section~\ref{sec:sampling-components-and-descent}.
Reuse cached replies. For cell membership tests keep the original
cell score even after querying its representative. In both comparisons
of the current objective value with a representative's stored score,
keep the current point in a tie.

\emph{Initialization.} Put $u\coloneqq s_*$ and use cells of side $h_n(u)$.
Query the origin $\boldsymbol{v}\coloneqq0$. Let $s$ be the sample size and $N$ the
total number of cells. With the maximum over all cells of this grid, set
\[
 s\coloneqq\lceil u\rceil,\qquad N\coloneqq\frac{n^d}{h_n(u)^d},\qquad
 \Delta_{\mathrm{grid}}\coloneqq\frac M2\max_{\mathcal{C}}\operatorname{diam}(\mathcal{C})^3 .
\]

\emph{Descent step.} Use $\rho=1/4$ and $\tau=1/2$ in
\Cref{result:score-and-descent} (item~\ref{item:descent-or-success}).
At each descent step let $\mathcal K$ be the region for that step.
Form the model at the current point, query its representative on
$\mathcal K$ and make that representative the current point.

\emph{Main steps of the fixed-grid search.}
\begin{enumerate}[beginpenalty=10000]
\item \textbf{Sampling.}
Draw $s$ independent uniform cells $(\mathcal{C}_j)_{j=1}^s$ with replacement
and query their centers. Take the first draw attaining
$\theta_{\mathrm{cell}}\coloneqq\min_{1\le j\le s}b_{\mathcal C_j}$.
For its index $j_*$ set
\[
 \boldsymbol{x}\gets
 \begin{cases}
 \boldsymbol{v},&F(\boldsymbol{v})\le\theta_{\mathrm{cell}},\\
 \boldsymbol{y}_{\mathcal C_{j_*}},&\text{otherwise}.
 \end{cases}
\]
Query $\boldsymbol{x}$ if needed.

\item \textbf{Descent on the cube.}
Starting from $\boldsymbol{x}$, take descent steps on $\mathcal P$.
For the point $\boldsymbol{z}$ reached at each step, return $\boldsymbol{z}$ if
$\chi_{f_{\mathrm{sc}},\mathcal P}(\boldsymbol{z})\le1/2$.
Otherwise continue until
\[
 F(\boldsymbol{z})<\theta_{\mathrm{cell}}-\Delta_{\mathrm{grid}} .
\]

\item \textbf{Component search.}
Use the test $b_{\mathcal C}<\theta_{\mathrm{cell}}$.
Start a queue with the first cell containing $\boldsymbol{z}$, testing it first.
Test the untested neighbors of the front cell in order, appending
each one that passes. Then remove the front cell. Repeat until the
queue is empty, with the total number $N$ of cells as the enumeration
cap. Cache the tests and the component.

Let $\mathcal U$ be the union of the cells accepted in this enumeration
and $\theta_{\mathrm{comp}}$ their least score. Among the cells attaining
$\theta_{\mathrm{comp}}$, take the cell $\mathcal C$ with the
lexicographically smallest integer index. Compare its stored score
with $F(\boldsymbol z)$ by setting
\[
 \boldsymbol{x}\gets
 \begin{cases}
 \boldsymbol{z},&F(\boldsymbol{z})\le\theta_{\mathrm{comp}},\\
 \boldsymbol{y}_{\mathcal C},&\text{otherwise}.
 \end{cases}
\]
Query $\boldsymbol{x}$ if needed.

\item \textbf{Descent on the component.}
Starting from $\boldsymbol{x}$, take descent steps on $\mathcal U$ until the point
$\boldsymbol{y}$ reached satisfies $\chi_{f_{\mathrm{sc}},\mathcal P}(\boldsymbol{y})\le1/2$.
Return $\boldsymbol{y}$.
\end{enumerate}

For the fixed-grid search above ($d\ge5$) and a search with successive
target decreases ($d=3,4$), we ask whether the search on the expanded
cube terminates with the required residual for every seed and how many
queries it uses in expectation over the seed.

\begin{proposition}\label{result:search-on-expanded-box}
For each fixed $d\ge3$ and all $L,\epsilon>0$ with $\lambda=L\epsilon^{-1}\ge1$,
there is a randomized search on $\mathcal{P}$ with the following two properties.
\begin{enumerate}
\item For every $f\in\mathcal F_{d,L}$ and every seed, the search terminates
at a point $\boldsymbol{y}\in\mathcal P$ queried by the rescaled search, with
$\chi_{f_{\mathrm{sc}},\mathcal{P}}(\boldsymbol{y})\le1/2$. The corresponding query to
$\operatorname{Oracle}_f$ is at $\boldsymbol y/n$.
\item The expected query count over the seed is $O_d(s_*)$ uniformly over $f\in\mathcal F_{d,L}$.
\end{enumerate}
\end{proposition}

We outline the proof of \Cref{result:search-on-expanded-box}.
Appendix~\ref{app:rescaling-and-fixed-grid-bound} treats $d\ge5$,
and Appendices~\ref{app:terminal-components}--\ref{app:closing-the-induction}
treat $d=3,4$.
Put $u\coloneqq s_*$. In both searches a sample minimum limits
the expected number of cells to inspect.

\emph{A single grid ($d\ge5$).} Here $c_{\mathrm{dec}}=1$ and
$N=\Theta_d(u^2)$. By \Cref{result:independent-scores}
(item~\ref{item:identical-score-mass}), the expected number of cells
scoring strictly below $\theta_{\mathrm{cell}}$ is at most $N/(s+1)=O_d(u)$.
Unless descent on $\mathcal P$ succeeds, $\boldsymbol z$ lies in a
component of such cells. Rejected neighbors give $F>F(\boldsymbol z)$
on $\partial_{\mathcal P}\mathcal U$. When descent on $\mathcal U$ begins,
the remaining decrease is at most $\Delta_{\mathrm{grid}}=O_d(u)$.

\emph{Successive targets ($d=3,4$).} If we used the single-grid search
on the full cube, its cell count $N$ and sample size $s$ would no longer
satisfy $N/(s+1)=O_d(u)$ since $c_{\mathrm{dec}}>1$.
The algorithm in Appendix~\ref{app:search-induction} uses successive
target decreases to narrow the region for the final fixed-grid search.

We draw $\lceil u\rceil$ cells of side $h_n(u)$ independently and uniformly
with replacement. We minimize each center model over all of $\mathcal P$,
writing $\theta_{\mathrm{cube}}$ for the least of these minima.
We measure decreases from the smaller of $f_{\mathrm{sc}}(0)$ and the value
of $f_{\mathrm{sc}}$ at the representative of $\mathcal P$ for the first
minimizing draw.

The target decrease $t$ doubles from $u$ up to the cap $u^{c_{\mathrm{dec}}}$.
We allow a cell of side $h_n(t)$ if its center model has minimum at
most $\theta_{\mathrm{cube}}-t/2$ on that cell. Once we reach $t$,
every cell at this scale containing the current point passes this test. The shared
sample controls the expected maximum over $t$ of the total volume
of allowed cells (Appendix~\ref{app:initial-grids}).

Between targets we seek further descent in nested boxes. Local samples
can influence which component we enter. Fresh draws within selected
components let us bound the cost conditional on all information
available just before resampling (Appendix~\ref{app:two-component-samples}).

The expected number of allowed cells at the final target is $O_d(u)$.
Unless already successful, we use the $h_n(u)$-grid only in the component
of allowed cells containing the point reached (Appendix~\ref{app:terminal-components}).
Appendices~\ref{app:nested-search-boxes}--\ref{app:closing-the-induction}
establish the search bounds by induction. Applying these bounds to
the full cube completes the proof for $d=3,4$.

\subsection{Lower bound for \texorpdfstring{$d\ge3$}{d ≥ 3} from a recursive path construction}

\label{sec:recursive-tube-law}
We seek a prefix system with large total length $V$ while keeping
$C_{\mathrm{exc}}$ in \Cref{result:prefix-count} (item~\ref{item:prefix-excess})
bounded in terms of $d$ alone. The construction must also control the
Hessian Lipschitz bound as $V$ grows. To express this trade-off, fix $d\ge3$ and put
$\nu\coloneqq2/d$ and
\[
 \delta_{\mathrm{len}}\coloneqq\frac{\beta_d-\nu}{1-\beta_d}>0.
\]
Let the scale $U$ range over powers of two. For the input law and prefix
system we use the Hessian Lipschitz bound from the construction. We later
choose $U$ so that this bound is at most $L$. To justify the output check,
we bound the residual from below outside each atom's terminal set.

\begin{proposition}\label{result:recursive-tube-distribution}
For each fixed integer $d\ge3$, there exist a constant $C_{\mathrm{H},d}>0$
and a threshold for $U$, both depending only on $d$.
For every $\epsilon>0$ and every power of two $U$ above this threshold,
there is a finite probability space with positive atom masses and,
for each atom $\xi$, a $C^3$ function $f_\xi$ on a neighborhood of $\mathcal{Q}_d$
and a closed terminal set $\mathcal{T}(\xi)\subseteq\mathcal{Q}_d$.
The induced law of $f_\xi$ is finitely supported.
The following three properties hold for this construction.
\begin{enumerate}
\item Each function $f$ in the support of the induced law satisfies
\[
 \operatorname{Lip}_{\mathcal{Q}_d}(\nabla^2 f)
 \le C_{\mathrm{H},d}\epsilon U^{\delta_{\mathrm{len}}+3\nu+2\nu \delta_{\mathrm{len}}}.
\]
\item For each atom $\xi$, the stationarity residual of $f_\xi$ is at least
$2\epsilon$ on $\mathcal Q_d\setminus\mathcal T(\xi)$.
\item\label{item:recursive-tube-prefixes}
With $\mathcal{T}(\xi)$ used for the output check on each atom $\xi$,
there is a prefix system on this probability space for which
\Cref{result:prefix-count} (item~\ref{item:prefix-agreement}) and
\Cref{result:prefix-count} (item~\ref{item:prefix-excess}) hold with
$V=\Theta_d(U^{1+\delta_{\mathrm{len}}})$ and $C_{\mathrm{exc}}=O_d(1)$.
\end{enumerate}
\end{proposition}

The proof of \Cref{result:recursive-tube-distribution} inserts shorter
random paths at selected locations along a longer path. In the outer
construction, the total prefix length is the number of insertions times
the common prefix length of the shorter paths. To control derivatives,
we adjust the extent of the modified region in the direction of
motion according to the speed along the path. We randomize the direction
of motion and the start time of each shorter path to limit the probability
that a fixed test detects a later part of the full path.

Appendices~\ref{app:tube-insertion}--\ref{app:tube-scales}
establish the insertion and prefix estimates and set the scales.
We construct the shorter paths recursively in
Appendix~\ref{app:straight-tube-induction}. In Appendix~\ref{app:outer-assembly},
we insert them into a folded strip to obtain the input law on the
unit cube and prove \Cref{result:recursive-tube-distribution}.

In Appendix~\ref{app:completion-of-the-proof}, we complete the proof
of \Cref{result:randomized-complexity} for $d\ge3$. For the upper bound,
we translate the search guarantee of \Cref{result:search-on-expanded-box}
back to the unit cube. For the lower bound, we choose $U$ in
\Cref{result:recursive-tube-distribution} so that the Hessian Lipschitz
bound is at most $L$.

\section{Conclusion}
\label{sec:conclusion}

For functions on $[0,1]^d$ with an $L$-Lipschitz Hessian, we determined the
randomized query complexity of finding an $\epsilon$-stationary point using
an exact second-order oracle. We fix $d$, let $\lambda=L\epsilon^{-1}\to\infty$,
and require success within the query budget with probability at least
$2/3$ on every input.
For $d=1$, a deterministic interval search and a count of terminal histories
give matching bounds of order $\log\lambda$.
For $d=2$, we search rectangle boundaries at random scales and derive the
lower bound from prefixes of a random walk in a folded strip. The resulting
complexity is of order $(\lambda/\log\lambda)^{1/3}$.

For the lower bounds in $d\ge3$, we apply the prefix argument to paths built by recursively
inserting shorter random paths along a longer one. For $d=3,4$, we use
successive grids and search recursively in nested boxes at intermediate stages.
The matching upper bounds are of order $\lambda^{(12-3\sqrt6)/10}$ for $d=3$
and $\lambda^{2-\sqrt2}$ for $d=4$. For $d\ge5$, a single grid suffices to
attain the optimal order $\lambda^{3d/[2(d+6)]}$.
For any fixed success threshold $p\in(0,1)$, all five rates hold for
both the fixed-budget and the expected query complexity of randomized
algorithms, with constants depending only on $d$ and $p$.

\paragraph{AI usage.}
We worked with generative AI tools to explore possible proof strategies,
organize and review the proofs, and write the Lean code for the formalization.
We take full responsibility for the correctness of all results presented in this paper.

\renewcommand{\bibsection}{\section*{\refname}\addcontentsline{toc}{section}{\refname}}
\bibliographystyle{plainnat}
\bibliography{references}

\appendix
\addtocontents{toc}{\protect\setcounter{tocdepth}{0}}
\section{Query budgets and search tools}
\label{app:upper-tools}
\addtocontents{toc}{\protect\setcounter{tocdepth}{1}}
\hypersetup{bookmarksdepth=0}
\addcontentsline{toc}{section}{\appendixname}
\hypersetup{bookmarksdepth=2}
\addtocontents{toc}{\protect\setcounter{tocdepth}{0}}

Appendix~\ref{app:query-model} compares the fixed and expected query budgets.
Appendix~\ref{app:budget-reduction} derives fixed-budget bounds from the two
estimates in Section~\ref{sec:budget-reduction}. We then
justify the sampling rule and prove the score and descent estimates.
The remaining arguments concern restrictions of the search region,
enumeration on grids and the cost of sharing samples across searches.

\subsection{Query counts, budget comparison and normalization}
\label{app:query-model}

We verify measurability of the query count and the properties of the
one-point representation before comparing the two randomized budgets
and proving the normalization stated in Section~\ref{sec:complexity-conventions}.

\begin{proof}[Proof of \Cref{result:query-count-measurability}]
The events $\mathcal{H}_{f,j}(\mathsf{R})$ increase with $j$. Since a nonempty set of
nonnegative integers has a least element, $\{N_f(\mathsf{R})\le j\}=\mathcal{H}_{f,j}(\mathsf{R})$
for every $j\in\mathbb Z_{\ge0}$. Measurability of these events in
\eqref{eq:measurable-oracle-events} gives measurability of the extended query count.
\end{proof}

\begin{proof}[Proof of \Cref{result:one-point-seed}]
Every subset of the one-point space is measurable. Its only seed runs
$\mathsf{A}$ itself, preserving the query count and any output. Thus each feasible
deterministic budget gives success within that budget with probability
one on every input. The inequality follows, including when the deterministic
minimum is $+\infty$.
\end{proof}

\begin{proof}[Proof of \Cref{result:expected-query-complexity}]
Fix $d,L,\epsilon$ and suppress $(\epsilon,L)$ in the complexities.
Both complexities are finite for every $p\in(0,1)$. Indeed, by
\cite[Theorem~2.5]{sunbao2026deterministic}, for $L'\ge L$ with $L'/\epsilon$
sufficiently large in terms of $d$, a deterministic algorithm succeeds
within a finite budget on $\mathcal F_{d,L'}$. Run this algorithm with parameter
$L'$ on $\mathcal F_{d,L}\subseteq\mathcal F_{d,L'}$. By \Cref{result:one-point-seed}, its one-point
representation preserves the query count and output on each input.
It therefore succeeds with probability one, and the same finite budget
bounds the expected query count on every input.

\emph{Truncation.}
For $\mathsf{R}\in\mathcal A^{\mathrm{rand}}_{d,L,\epsilon}$ and $k\in\mathbb Z_{\ge0}$,
let $\mathsf{R}^{[k]}$ run $\mathsf{R}$ on the same seed space, returning $0\in \mathcal{Q}_d$ in place
of query $k+1$ if requested.
For each $f\in\mathcal F_{d,L}$, $N_f(\mathsf{R}^{[k]})=\min\{N_f(\mathsf{R}),k\}$.
The success event is $\mathcal{S}_f(\mathsf{R})\cap \mathcal{H}_{f,k}(\mathsf{R})$ if $\chi_f(0)>\epsilon$
and its union with $\mathcal{H}_{f,k}(\mathsf{R})^c$ otherwise. Thus all events in
\eqref{eq:measurable-oracle-events} are measurable for $\mathsf{R}^{[k]}$.
Truncation preserves every success within $k$ queries and costs at most $k$,
so $T_{d,p}^{\mathrm{exp}}\le T_{d,p}^{\mathrm{rand}}$ for every $p\in(0,1)$.

\emph{Cost of checking outputs.}
To absorb the verification queries in the budget, we first show that
$T_{d,p}^{\mathrm{exp}}\ge p$. For any integer $n\ge2$, choose distinct
$\boldsymbol{z}_1,\ldots,\boldsymbol{z}_n\in(0,1)^d$ and $a>0$ so large that
$a\|\boldsymbol{z}_i-\boldsymbol{z}_j\|>2\epsilon$ for $1\le i<j\le n$.
The functions $f_i(\boldsymbol{x})\coloneqq(a/2)\|\boldsymbol{x}-\boldsymbol{z}_i\|^2$,
$\boldsymbol{x}\in\mathbb R^d$, $1\le i\le n$, have constant Hessians and belong to $\mathcal F_{d,L}$.
At either endpoint of each coordinate the corresponding gradient component
is unchanged in \eqref{eq:residual-components}. Hence \Cref{result:residual-and-optimality} (item~\ref{item:residual-norm})
gives $\chi_{f_i}(\boldsymbol{x})=a\|\boldsymbol{x}-\boldsymbol{z}_i\|$ on $\mathcal Q_d$,
so the sets of $\epsilon$-stationary points are pairwise disjoint.

Fix an algorithm $\mathsf{R}$ with success probability at least $p$ on every input.
Before the first query the algorithm has no information about $f$.
Thus $\mathcal H_0\coloneqq\mathcal H_{f,0}(\mathsf{R})$ is the same for all inputs,
as is the output for each seed in $\mathcal H_0$. The events
$\mathcal S_{f_i}(\mathsf{R})\cap\mathcal H_0$ are therefore disjoint, so
\[
 np\le\sum_{i=1}^n\mathbb P_{\mathsf{R}}[\mathcal S_{f_i}(\mathsf{R})]
 \le 1+n\mathbb P_{\mathsf{R}}[\mathcal H_0^c].
\]
Letting $n\to\infty$ with $\mathsf{R}$ fixed gives
$\mathbb E_{\mathsf{R}}[N_f(\mathsf{R})]\ge\mathbb P_{\mathsf{R}}[\mathcal H_0^c]\ge p$
for every $f$. Thus $T_{d,p}^{\mathrm{exp}}\ge p$ and the integer $T_{d,p}^{\mathrm{rand}}$ is at least one.

\emph{Independent repetitions.}
For a single-run success guarantee $p_{\mathrm{base}}\in(0,1)$ and a target probability
$p_{\mathrm{goal}}\in(0,1)$, choose the least integer $m\ge1$ with
$1-(1-p_{\mathrm{base}})^m\ge p_{\mathrm{goal}}$.
Let $k$ be a feasible budget for $T_{d,p_{\mathrm{base}}}^{\mathrm{rand}}$ and choose a witnessing
algorithm $\mathsf{R}$. Run $\mathsf{R}^{[k]}$ from its initial state on each of
$m$ independent seeds $(\omega_i)_{i=1}^m$ with law $\mathbb P_{\mathsf{R}}$. Query each of the first $m-1$ outputs
once to test for $\epsilon$-stationarity by \Cref{result:residual-and-optimality} (item~\ref{item:residual-norm}).
Return the first that passes, or the last output if none passes.
For each input the total query count on the product space is the measurable sum
\[
 \sum_{i=1}^m N_f(\mathsf{R}^{[k]},\omega_i)+m-1\le mk+m-1 .
\]
Success is the union of the independent coordinate success events,
hence measurable with probability at least $1-(1-p_{\mathrm{base}})^m$. Thus
$T_{d,p_{\mathrm{goal}}}^{\mathrm{rand}}\le mk+m-1\le(2m-1)k$.
Taking $k=T_{d,p_{\mathrm{base}}}^{\mathrm{rand}}$ and using $(p_{\mathrm{base}},p_{\mathrm{goal}})=(p,2/3)$ and $(2/3,p)$
proves the first comparison.

We now pass from an expected budget to a fixed budget by truncation. Take any
feasible expected budget $b_{\mathrm{exp}}$ for $T_{d,p}^{\mathrm{exp}}$ and
a witnessing algorithm $\mathsf{R}$.
To guarantee success probability at least $p_{\mathrm{base}}$ after truncation, take $0<p_{\mathrm{base}}<p$ and set $k\coloneqq\lfloor b_{\mathrm{exp}}/(p-p_{\mathrm{base}})\rfloor$.
For every input, \Cref{result:query-count-measurability} and Markov's inequality give
\[
 \mathbb P_{\mathsf{R}}[\mathcal S_f(\mathsf{R})\cap\mathcal H_{f,k}(\mathsf{R})]
 \ge p-\mathbb P_{\mathsf{R}}[N_f(\mathsf{R})\ge k+1]
 \ge p-\frac{b_{\mathrm{exp}}}{k+1}>p_{\mathrm{base}} .
\]
Taking $p_{\mathrm{base}}=p/2$ and then the infimum over $b_{\mathrm{exp}}$ gives
$T_{d,p/2}^{\mathrm{rand}}\le 2T_{d,p}^{\mathrm{exp}}/p$.
The first comparison at $p/2$ and $p$ proves the second.
\end{proof}

\begin{proof}[Proof of \Cref{result:complexity-normalization}]
Taking $\alpha=\epsilon^{-1}$ in the cited deterministic result gives
the residual scaling, the class equivalence and the deterministic
budget identity.
To simulate $\operatorname{Oracle}_{f/\epsilon}$ from $\operatorname{Oracle}_f$, divide
all three entries of each reply by $\epsilon$. Multiply them by $\epsilon$ for the
reverse simulation.
Keep the parameters of the simulated algorithm and its seed space and law.
For each seed, one query per reply reproduces the entire history, stopping
decision and any output. Since the residual scales with the tolerance,
both events in \eqref{eq:measurable-oracle-events} agree for corresponding
inputs and remain measurable. Thus the feasible randomized budgets agree.
\end{proof}

\subsection{From search cost and success probability to query bounds}
\label{app:budget-reduction}

For the upper bound in the proof of \Cref{result:budget-reduction}, we
truncate the search at a common budget. On each fixed input, we use the
expected query count over seeds to bound the probability of exceeding that
budget. For the lower bound, we apply the deterministic success bound under
the same input law for every fixed seed and then average over seeds.

\begin{proof}[Proof of \Cref{result:budget-reduction}]
Fix $d\ge1$. Since $r_d^{\mathrm{rand}}(\lambda)\to\infty$ as
$\lambda\to\infty$, choose $\lambda_0(d)\ge\lambda_{\mathrm{est}}(d)$
depending only on $d$ so that
$r_{\mathrm{rand}}=r_d^{\mathrm{rand}}(\lambda)\ge8\kappa_d$
whenever $\lambda\ge\lambda_0(d)$. Fix $L,\epsilon>0$ in this range.

Set $C_d\coloneqq3\kappa_d+1$.
Truncate $\mathsf{R}_{\mathrm{search}}$ as in the proof of \Cref{result:expected-query-complexity}
at $k\coloneqq\lceil3\kappa_d r_{\mathrm{rand}}\rceil$ queries.
Since $\mathsf{R}_{\mathrm{search}}$ always succeeds,
\eqref{eq:mean-search-cost} and Markov's inequality give, for every input,
\[
 \mathbb P[\mathcal{S}_f((\mathsf{R}_{\mathrm{search}})^{[k]})]\ge1-\mathbb P[N_f(\mathsf{R}_{\mathrm{search}})>k]\ge1-\frac{\kappa_d r_{\mathrm{rand}}}k\ge\frac23 .
\]
On every input and for every seed the truncated algorithm uses at most
$k$ queries. Since $k\le3\kappa_d r_{\mathrm{rand}}+1\le C_d r_{\mathrm{rand}}$,
we have $k\le\lfloor C_d r_{\mathrm{rand}}\rfloor$.
For $d=1$, the search has a single seed, so \eqref{eq:mean-search-cost}
bounds its deterministic query count by $\kappa_1\log\lambda$ on every input.

For the lower bound, fix the law $\mu$ in \eqref{eq:finite-time-success}.
Let $\mathbb P_{\mu,\mathsf{R}}$ be the joint law of $f\sim\mu$ and
an independent seed of any randomized algorithm $\mathsf{R}$.
For $q\in\mathbb Z_{\ge0}$, integrating \eqref{eq:finite-time-success} over the seed
gives, by finite support and \eqref{eq:measurable-oracle-events},
\begin{equation}\label{eq:joint-success}
 \mathbb P_{\mu,\mathsf{R}}[\mathcal{S}_f(\mathsf{R})\cap \mathcal{H}_{f,q}(\mathsf{R})]
 =\sum_f\mu(\{f\})\,\mathbb P_{\mathsf{R}}[\mathcal{S}_f(\mathsf{R})\cap \mathcal{H}_{f,q}(\mathsf{R})]
 \le\frac{\kappa_d(q+1)}{r_{\mathrm{rand}}}.
\end{equation}
Set $c_d\coloneqq1/(2\kappa_d)$ and $q\coloneqq\lfloor c_dr_{\mathrm{rand}}\rfloor$.
By \eqref{eq:joint-success} and $r_{\mathrm{rand}}\ge8\kappa_d$, the joint
probability of success within $q$ queries is at most
$\frac12+\kappa_d/r_{\mathrm{rand}}<2/3$.
Thus no randomized algorithm succeeds within $q$ queries with probability
at least $2/3$ on every input. Hence
$T_d^{\mathrm{rand}}(\epsilon,L)\ge q+1>c_dr_{\mathrm{rand}}$.
\end{proof}

\subsection{Measurability and counts below the sample minimum}
\label{app:finite-sampling}

For the searches below, we verify the event condition
\eqref{eq:measurable-oracle-events} before estimating how many scores
fall below the sample minimum.

\begin{lemma}
Suppose the only randomness in a search comes from the draws in
Section~\ref{sec:sampling-components-and-descent} and each stopping
run uses finitely many draws.\label{result:finite-draw-measurability} For every fixed input, the success
and stopping events in \eqref{eq:measurable-oracle-events} are measurable.
\end{lemma}
\begin{proof}[Proof of \Cref{result:finite-draw-measurability}]
Fix $f$. Each finite sequence of draw outcomes determines the intervening
queries and auxiliary choices. The seeds yielding a given initial
sequence of outcomes form a measurable cylinder. Both events in
\eqref{eq:measurable-oracle-events} are countable unions of these
cylinders.
\end{proof}

\begin{proof}[Proof of \Cref{result:independent-scores}]
Let $\widehat Z_i$ be mutually independent copies of the respective scores,
independent of the original batch.
Using $\min\varnothing=+\infty$, we have
\[
 \mathbb E[J_{<}(\theta)]
 =\sum_i\mathbb P[\widehat Z_i<\theta]
 \le\sum_i\mathbb P[Z_i<\min_{j\ne i} Z_j]\le1 .
\]
For a common law the extra draw falls below $\theta$ exactly when
it is the unique minimum among the $s+1$ exchangeable scores.
This gives the second bound, including ties.
\end{proof}

\subsection{Taylor bounds and descent on a box}
\label{app:local-model}

The proof of \Cref{result:score-and-descent} uses the Taylor remainder
to bound the model score in \eqref{eq:common-model} and feasible directions
to estimate the residual.
We establish both estimates for boxes that may have fixed coordinates.

\begin{lemma}[Taylor and residual bounds, extending~{\cite[Lemma~3.1]{sunbao2026deterministic}}]\label{result:taylor-and-residual-estimates}
For the box $\mathcal{R}$, the following two properties hold.
\begin{enumerate}
\item Let $M>0$ be known and let $f$ be $C^2$ near $\mathcal R$ with
$\operatorname{Lip}_{\mathcal R}(\nabla^2 f)\le M$. For all
$\boldsymbol{x}_{\mathrm{ref}},\boldsymbol{y}\in\mathcal R$, the Taylor model of
Section~\ref{sec:taylor-models-from-queries} satisfies
\begin{equation}\label{eq:box-taylor-remainder}
 |f(\boldsymbol{y})-T_{\boldsymbol{x}_{\mathrm{ref}}}(\boldsymbol{y})|\le\frac M6\|\boldsymbol{y}-\boldsymbol{x}_{\mathrm{ref}}\|^3,\qquad
 \|\nabla f(\boldsymbol{y})-\nabla T_{\boldsymbol{x}_{\mathrm{ref}}}(\boldsymbol{y})\|\le\frac M2\|\boldsymbol{y}-\boldsymbol{x}_{\mathrm{ref}}\|^2.
\end{equation}
\item\label{item:residual-stability-and-directions}
For $g,h$ differentiable near $\boldsymbol{x}\in \mathcal{R}$,
\[
 |\chi_{g,\mathcal{R}}(\boldsymbol{x})-\chi_{h,\mathcal{R}}(\boldsymbol{x})|\le\|\nabla g(\boldsymbol{x})-\nabla h(\boldsymbol{x})\|.
\]
For the residual of $g$, we also have
\[
 \chi_{g,\mathcal{R}}(\boldsymbol{x})=
 \max\bigl\{-\langle\nabla g(\boldsymbol{x}),\boldsymbol{w}\rangle:
     \|\boldsymbol{w}\|\le1\text{ and }\boldsymbol{x}+t\boldsymbol{w}\in\mathcal{R}\text{ for all sufficiently small }t>0\bigr\}.
\]
\end{enumerate}
\end{lemma}
\begin{proof}[Proof of \Cref{result:taylor-and-residual-estimates}]
For arbitrary boxes, we extend the cited lemma's Taylor estimates
on $\mathcal{Q}_d$ with $L=M$ and its residual estimates on nondegenerate boxes.
Put $\boldsymbol{s}\coloneqq\boldsymbol{y}-\boldsymbol{x}_{\mathrm{ref}}$.
Integration along the closed line segment
$[\boldsymbol{x}_{\mathrm{ref}},\boldsymbol{y}]\subseteq\mathcal{R}$ gives
\[
 \begin{gathered}
 \|\nabla f(\boldsymbol{y})-\nabla T_{\boldsymbol{x}_{\mathrm{ref}}}(\boldsymbol{y})\|
 \le\int_0^1\|(\nabla^2 f(\boldsymbol{x}_{\mathrm{ref}}+t\boldsymbol{s})-\nabla^2 f(\boldsymbol{x}_{\mathrm{ref}}))\boldsymbol{s}\|\,\mathrm{d}t
 \le\frac{M\|\boldsymbol{s}\|^2}2,\\
 |f(\boldsymbol{y})-T_{\boldsymbol{x}_{\mathrm{ref}}}(\boldsymbol{y})|
 \le\int_0^1\|\nabla f(\boldsymbol{x}_{\mathrm{ref}}+t\boldsymbol{s})-\nabla T_{\boldsymbol{x}_{\mathrm{ref}}}(\boldsymbol{x}_{\mathrm{ref}}+t\boldsymbol{s})\|\|\boldsymbol{s}\|\,\mathrm{d}t
 \le\frac{M\|\boldsymbol{s}\|^3}6 .
 \end{gathered}
\]
Distance to $N_{\mathcal{R}}(\boldsymbol{x})$ is $1$-Lipschitz, giving the residual stability estimate.
For the maximum, let $\boldsymbol{u}$ be the signed residual vector for $g$ at $\boldsymbol{x}$.
For $a_i<b_i$ define $u_i$ by \eqref{eq:residual-components} with endpoints $a_i,b_i$ in place of $0,1$.
When $a_i=b_i$ set $u_i=0$, since the normal cone in that coordinate
is $\mathbb R$ and every feasible direction $\boldsymbol{w}$ has $w_i=0$.
For feasible $\boldsymbol{w}$ with $\|\boldsymbol{w}\|\le1$, the coordinate signs give
\[
 -\langle\nabla g(\boldsymbol{x}),\boldsymbol{w}\rangle\le-\langle \boldsymbol{u},\boldsymbol{w}\rangle
 \le\|\boldsymbol{u}\|=\chi_{g,\mathcal{R}}(\boldsymbol{x}).
\]
Equality holds for $\boldsymbol{w}=-\boldsymbol{u}/\|\boldsymbol{u}\|$ if $\boldsymbol{u}\ne0$ and for $\boldsymbol{w}=0$ otherwise.
The endpoint signs make the chosen direction feasible.
\end{proof}

\begin{proof}[Proof of \Cref{result:score-and-descent}]
Since the model is continuous on the nonempty compact set $\mathcal{K}$,
\Cref{result:lexicographic-minimizer} gives the representative.
The model in \eqref{eq:common-model} uses only $B$, $M$ and the reply at $\boldsymbol{x}_{\mathrm{ref}}$.
By \eqref{eq:box-taylor-remainder}, for every $\boldsymbol{v}\in \mathcal{R}$,
\[
 \frac M6\|\boldsymbol{v}-\boldsymbol{x}_{\mathrm{ref}}\|^3\le m_{\boldsymbol{x}_{\mathrm{ref}}}(\boldsymbol{v})-F(\boldsymbol{v})\le\frac M2\|\boldsymbol{v}-\boldsymbol{x}_{\mathrm{ref}}\|^3 .
\]
Applying the lower bound at $\boldsymbol{y}$ and the upper bound at $\boldsymbol{v}\in \mathcal{K}$
gives \eqref{eq:score-bracket} by minimality.

Under the assumptions of \Cref{result:score-and-descent}
(item~\ref{item:descent-or-success}),
$F(\boldsymbol{y})+Mr^3/6\le b_{\mathcal{K}}\le F(\boldsymbol{x}_{\mathrm{ref}})$. Thus $\boldsymbol{y}\notin\partial_{\mathcal{R}} \mathcal{K}$.
For every feasible direction $\boldsymbol{w}$ at $\boldsymbol{y}$ with $\|\boldsymbol{w}\|\le1$,
$\boldsymbol{y}+t\boldsymbol{w}\in \mathcal{K}$ for all sufficiently small $t>0$. Minimality and
$B(\boldsymbol{y}+t\boldsymbol{w})-B(\boldsymbol{y})\le\rho t$ give
\[
 -\langle\nabla T_{\boldsymbol{x}_{\mathrm{ref}}}(\boldsymbol{y}),\boldsymbol{w}\rangle
 \le\rho+Mr\langle \boldsymbol{y}-\boldsymbol{x}_{\mathrm{ref}},\boldsymbol{w}\rangle\le\rho+Mr^2 .
\]
The cubic term has zero derivative at $r=0$.
By \Cref{result:taylor-and-residual-estimates},
\[
 \chi_{f,\mathcal{R}}(\boldsymbol{y})\le\chi_{T_{\boldsymbol{x}_{\mathrm{ref}}},\mathcal{R}}(\boldsymbol{y})+Mr^2/2\le\rho+3Mr^2/2 .
\]
If $\chi_{f,\mathcal{R}}(\boldsymbol{y})>\tau$, then $Mr^2>2\tau_{\mathrm{gap}}/3$ and
\[
 F(\boldsymbol{x}_{\mathrm{ref}})-F(\boldsymbol{y})\ge\frac{Mr^3}{6}>
 \frac M6\left(\frac{2\tau_{\mathrm{gap}}}{3M}\right)^{3/2}
 =\frac{\sqrt6\,\tau_{\mathrm{gap}}^{3/2}}{27M^{1/2}} .
\]
\end{proof}

When a cut adds a known penalty to the objective, we update a stored upper
bound by evaluating the penalty at the corresponding point. We therefore keep
the point and its bound together.

\begin{definition}[Candidate pairs]
For a specified objective $F$ on $\mathcal R$, a \emph{candidate pair}
$(\boldsymbol{v},b)$ consists of a point $\boldsymbol{v}\in\mathcal R$ and a stored
upper bound $b$ satisfying $F(\boldsymbol{v})\le b$.
\end{definition}

\paragraph{Updating bounds and reusing replies.}
For a known addition $\psi:\mathcal{R}\to\mathbb R$ use
\[
 (F,\boldsymbol{v},b)\longmapsto(F+\psi,\boldsymbol{v},b+\psi(\boldsymbol{v})).
\]
Minimize the stored upper bounds in a list. If the starting point $\boldsymbol{x}$
has been queried, give priority to $(\boldsymbol{x},F(\boldsymbol{x}))$ in a tie.

For a grid of closed subboxes, called cells, a membership test based
on a cell's score uses the original score even after a query at the
representative. Reusing a cached reply leaves the query count unchanged.

When one step does not suffice, we use the same region for successive
models.

\paragraph{Repeated descent.}
Under the hypotheses of \Cref{result:score-and-descent}
(item~\ref{item:descent-or-success}), start at $\boldsymbol{x}_0\coloneqq \boldsymbol{x}_{\mathrm{ref}}$.
Measure the cumulative decrease from $F(\boldsymbol{x}_0)$.
For each $i\ge0$ query the representative $\boldsymbol{x}_{i+1}$ of $\mathcal{K}$ for the model at $\boldsymbol{x}_i$.

\begin{corollary}\label{result:repeated-descent}
Under the hypotheses of \Cref{result:score-and-descent}
(item~\ref{item:descent-or-success}), put
$\Delta_{\mathrm{dec}}\coloneqq\sqrt6\,\tau_{\mathrm{gap}}^{3/2}/(27M^{1/2})$.
For every $t\ge0$, the iterates of repeated descent starting from
$\boldsymbol{x}_0=\boldsymbol{x}_{\mathrm{ref}}$ satisfy
\[
 \min\{i\ge1:\chi_{f,\mathcal{R}}(\boldsymbol{x}_i)\le\tau\ \text{or } F(\boldsymbol{x}_i)<F(\boldsymbol{x}_0)-t\}
 \le\lfloor t/\Delta_{\mathrm{dec}}\rfloor+1 .
\]
\end{corollary}
\begin{proof}[Proof of \Cref{result:repeated-descent}]
By \Cref{result:score-and-descent} (item~\ref{item:descent-or-success}),
each step gives $F(\boldsymbol{x}_{i+1})\le F(\boldsymbol{x}_i)$, so we retain
$F>F(\boldsymbol{x}_{i+1})$ on $\partial_{\mathcal{R}} \mathcal{K}$. If none of the first
$\lfloor t/\Delta_{\mathrm{dec}}\rfloor+1$ iterates passes the residual test, summing
the strict decreases in \eqref{eq:common-decrease} over those steps
gives a decrease strictly greater than $t$.
\end{proof}

\subsection{Preserving the strict boundary inequality under restrictions}
\label{app:artificial-faces}

The searches in \Cref{result:planar-search,result:search-on-expanded-box}
restrict the region of descent. We first compare the boundaries of the
original and restricted boxes. We then cut the region
with the ambient box fixed, preserving the strict boundary inequality.
We use the notation of Section~\ref{sec:taylor-models-from-queries}.
For a region $\mathcal{K}\subseteq \mathcal{R}$ we maintain a point $\boldsymbol{v}\in \mathcal{K}$ and a number $b$
such that
\begin{equation}
 F(\boldsymbol{v})\le b,\qquad F>b\quad\text{on }\partial_{\mathcal{R}} \mathcal{K}.\label{eq:strict-boundary}
\end{equation}
For finite subdivisions use lexicographic order on the integer indices,
including coordinate and side indices, unless an order is specified.

To restrict the ambient box, let $\mathcal{C}$ be a closed box containing $\boldsymbol{v}$ and $r_{\mathrm{ext}},\eta>0$. For $\boldsymbol{z}\in \mathcal{R}$ set
\[
 \mathcal{R}'\coloneqq \mathcal{R}\cap(\mathcal{C}+[-r_{\mathrm{ext}},r_{\mathrm{ext}}]^d),\qquad
 B'(\boldsymbol{z})\coloneqq B(\boldsymbol{z})+\eta\operatorname{dist}(\boldsymbol{z},\mathcal{C}).
\]
This includes $\mathcal{C}=\{\boldsymbol{v}\}$. Call a face of $\mathcal{R}'$ new if
the cut is strictly inside $\mathcal{R}$ in that coordinate.

The penalty preserves the strict boundary condition and determines
what a return on a new face guarantees in the original box.

\begin{lemma}\label{result:restricted-box-boundary}
Let $\mathcal{K}\subseteq\mathcal{R}$ be closed and let $\boldsymbol{v}\in\mathcal{K}$ and $b$
satisfy \eqref{eq:strict-boundary}. For the restriction above,
the following two properties hold.
\begin{enumerate}
\item We have
\[
 \partial_{\mathcal{R}'}(\mathcal{K}\cap \mathcal{R}')\subseteq \mathcal{R}'\cap\partial_{\mathcal{R}} \mathcal{K},\qquad
 B'(\boldsymbol{v})=B(\boldsymbol{v}),\qquad B'\ge B,\qquad
 \operatorname{Lip}_{\mathcal{R}}(B'-B)\le\eta .
\]
In particular, \eqref{eq:strict-boundary} holds for $\mathcal{K}\cap\mathcal{R}'$
in $\mathcal{R}'$ with objective $f+B'$ and the same $\boldsymbol{v},b$.
\item\label{item:restricted-box-return}
For every $\boldsymbol{z}\in\mathcal{R}'$ with $(f+B')(\boldsymbol{z})\le b$,
\[
 \begin{cases}
 F(\boldsymbol{z})\le b-\eta r_{\mathrm{ext}},&\boldsymbol{z}\text{ on at least one new face},\\
 N_{\mathcal{R}'}(\boldsymbol{z})=N_{\mathcal{R}}(\boldsymbol{z}),&\boldsymbol{z}\text{ on no new face}.
 \end{cases}
\]
\end{enumerate}
\end{lemma}
\begin{proof}[Proof of \Cref{result:restricted-box-boundary}]
Since $\mathcal{K}$ is closed, every point of
$\partial_{\mathcal{R}'}(\mathcal{K}\cap\mathcal{R}')$ belongs to $\mathcal{K}$.
An interior point of $\mathcal{K}$ relative to $\mathcal{R}$ that lies in $\mathcal{R}'$
remains interior relative to $\mathcal{R}'$. This proves the inclusion.
The distance to $\mathcal{C}$ is nonnegative, vanishes at $\boldsymbol{v}$
and is $1$-Lipschitz. The first property follows.

On a new face, at least one coordinate of $\boldsymbol{z}$ is at distance
$r_{\mathrm{ext}}$ from the corresponding interval of $\mathcal{C}$.
Thus $B'(\boldsymbol{z})-B(\boldsymbol{z})\ge\eta r_{\mathrm{ext}}$.
Off the new faces, the active coordinate bounds at $\boldsymbol{z}$ are the
same in both boxes, so their normal cones agree.
\end{proof}

\paragraph{A single fixed-box cut.}
Keep the ambient box $\mathcal R$ fixed. Assume $\mathcal{K}$ is explicit and compact and satisfies
\eqref{eq:strict-boundary}. If $\boldsymbol{v}$ has been queried, we may take $b=F(\boldsymbol{v})$.
Fix a requested decrease $\beta\ge0$ and a diameter bound $\delta\ge0$.
Cover the cut sections in $\mathcal{K}$ by an ordered list of $m\ge0$ explicit
nonempty compact pieces $(\mathcal{K}_i^{\mathrm{cut}})_{i=1}^m$ of diameter at most $\delta$.
For $m=0$ set $b_{\mathrm{cut}}\coloneqq+\infty$ and keep $(\boldsymbol{v}',b')\coloneqq(\boldsymbol{v},b)$.
For $m>0$, query a fixed $\boldsymbol{x}_i\in \mathcal{K}_i^{\mathrm{cut}}$ for each $1\le i\le m$
(by default the lexicographic minimum). For explicit compact $\mathcal{D}_i^{\mathrm{mod}}$ with
$\mathcal{K}_i^{\mathrm{cut}}\subseteq \mathcal{D}_i^{\mathrm{mod}}\subseteq \mathcal{K}$ set
\[
 b_{\mathrm{cut}}\coloneqq\min\bigl\{m_{\boldsymbol{x}_i}(\boldsymbol{z}):i\in\{1,\ldots,m\}\text{ and }\boldsymbol{z}\in\mathcal{D}_i^{\mathrm{mod}}\bigr\}.
\]
Take the first minimizing index $i$ and the representative $\boldsymbol{y}_*$ of $\mathcal{D}_i^{\mathrm{mod}}$ for the model at $\boldsymbol{x}_i$.
By \eqref{eq:score-bracket},
\begin{equation}\label{eq:cut-score}
 F(\boldsymbol{y}_*)\le b_{\mathrm{cut}},\qquad F(\boldsymbol{z})\ge b_{\mathrm{cut}}-M\delta^3/2
 \quad\text{on every piece}.
\end{equation}
For $\beta>0$, if $b_{\mathrm{cut}}\le b-\beta$, return $(\boldsymbol{y}_*,b_{\mathrm{cut}})$, querying $\boldsymbol{y}_*$
if needed. Otherwise retain $(\boldsymbol{v}',b')\coloneqq(\boldsymbol{v},b)$.
For $\beta=0$ take the pair $(\boldsymbol{v}',b')$ with the smaller upper bound, keeping
$\boldsymbol{v}$ in a tie. Whenever the search continues,
\[
 b'\le b,\qquad F\ge b'-\beta-M\delta^3/2\quad\text{on }\bigcup_i \mathcal{K}_i^{\mathrm{cut}} .
\]
Let $\boldsymbol{v}'\in \mathcal{K}'\subseteq \mathcal{K}$ with $\mathcal{K}'$ compact and
$\partial_{\mathcal{R}} \mathcal{K}'\subseteq\partial_{\mathcal{R}} \mathcal{K}\cup\bigcup_i \mathcal{K}_i^{\mathrm{cut}}$.
For $\psi:\mathcal{R}\to\mathbb R$, by \eqref{eq:cut-score}, \eqref{eq:strict-boundary}
holds on $\mathcal{K}'$ for $F+\psi$ and $(\boldsymbol{v}',b')$
whenever
\[
 \psi\ge0,\qquad\psi(\boldsymbol{v}')=0,\qquad
 \psi>\beta+M\delta^3/2\quad\text{on }\partial_{\mathcal{R}} \mathcal{K}'\setminus\partial_{\mathcal{R}} \mathcal{K} .
\]

Repeated cuts with $\mathcal{R}$ fixed finish the planar search in a small region.

\subsubsection*{Finishing by repeated cuts}
\emph{Input.} Take $d\ge2$, $\tau>0$, $\ell_{\mathrm{init}}\ge0$ and
$\operatorname{Lip}_{\mathcal R}(B)\le\tau/2$. Use an explicit compact region $\mathcal K$,
a pair $(\boldsymbol v,b)$ satisfying \eqref{eq:strict-boundary} and a known
enclosing box of longest side at most $\ell_{\mathrm{init}}$.

\emph{Output.} A queried $\boldsymbol{z}\in\mathcal{K}$ with
$F(\boldsymbol{z})\le b$ and $\chi_{f,\mathcal{R}}(\boldsymbol{z})\le\tau$ for the original objective and box.

\emph{Initialization.} Intersect the enclosing box with $\mathcal{R}$.
Keep the ambient box $\mathcal R$ fixed throughout.

\emph{Cutting loop and final queries.}
\begin{enumerate}[beginpenalty=10000]
\item \textbf{Select the sections.}
Let $r$ be the maximum side length of the enclosing box.
If $dMr^2>\tau/4$, choose a longest side as in
Section~\ref{sec:function-class-and-oracle}. Otherwise proceed to the final queries.
Take the two cut sections at one quarter and three quarters along that side, and set
\[
 \eta\coloneqq\frac{\tau r}{64d\ell_{\mathrm{init}}},\qquad \delta\coloneqq(\eta r/(4M))^{1/3}.
\]

\item \textbf{Cut and update.}
Subdivide each section into boxes, using on each axis the fewest
equal intervals of length at most $\delta/d^{1/2}$. Keep their nonempty
intersections with the current region. Use the fixed-box cut with
$\beta=0$ and all $\mathcal{D}_i^{\mathrm{mod}}$ equal to the region.
Choose the section farther from $\boldsymbol{v}'$ (larger coordinate in a tie).
Intersect the region and the enclosing box with the closed half-space containing $\boldsymbol{v}'$.
Add $\psi(\boldsymbol{z})\coloneqq\eta\|\boldsymbol{z}-\boldsymbol{v}'\|$ to the objective.
Repeat the section selection with the retained pair and the updated
region and enclosing box.

\item \textbf{Final queries.}
Query the retained point and the representative $\boldsymbol{z}$ from \Cref{result:score-and-descent}
(item~\ref{item:descent-or-success}) with $\rho=9\tau/16$.
Return $\boldsymbol z$.
\end{enumerate}

\begin{lemma}\label{result:finishing-cuts}
Let $d\ge2$, $\tau>0$ and $\ell_{\mathrm{init}}\ge0$. Suppose $\operatorname{Lip}_{\mathcal{R}}(B)\le\tau/2$
and let $\mathcal{K}$ be an explicit compact region in $\mathcal{R}$.
Let $(\boldsymbol{v},b)$ be a candidate pair with $\boldsymbol{v}\in\mathcal{K}$.
Assume that $\mathcal K,\boldsymbol v,b$ satisfy \eqref{eq:strict-boundary}.
Suppose $\mathcal{K}$ is contained in a known enclosing box of longest side
at most $\ell_{\mathrm{init}}$. A deterministic procedure using
$O_d(1+(M\ell_{\mathrm{init}}^2/\tau)^{(d-1)/3})$ queries in $\mathcal{K}$ returns a queried point
$\boldsymbol{z}\in \mathcal{K}$ with $F(\boldsymbol{z})\le b$ and $\chi_{f,\mathcal{R}}(\boldsymbol{z})\le\tau$.
\end{lemma}
\begin{proof}[Proof of \Cref{result:finishing-cuts}]
On each new cut
\[
 \psi(\boldsymbol{z})\ge\eta r/4>\eta r/8=M\delta^3/2.
\]
Write $r_i,\eta_i,\delta_i$ for $r,\eta,\delta$ at cut $i$ and
$\ell_{i,j},\ell_{i+1,j}$ for the lengths of side $j$ before and after
that cut, respectively.
For $\alpha>0$ put
$\varPhi_\alpha(i)\coloneqq\sum_{j=1}^d\ell_{i,j}^\alpha$.
The selected side shrinks to at most $3r_i/4$, so
\[
 \varPhi_\alpha(i)-\varPhi_\alpha(i+1)\ge(1-(3/4)^\alpha)r_i^\alpha,\qquad
 \sum_i r_i^\alpha\le\frac{d\ell_{\mathrm{init}}^\alpha}{1-(3/4)^\alpha}
\]
for any finite initial segment of cuts. Since each cut requires $r_i^2>\tau/(4dM)$,
there are finitely many cuts. For $\ell_{\mathrm{init}}>0$, taking $\alpha=1$ gives
$\sum_i\eta_i\le\tau/16$. For $\alpha=(d-1)/3$, the query cost per cut is
$O_d((1+r_i/\delta_i)^{d-1})=O_d((M\ell_{\mathrm{init}}r_i/\tau)^\alpha)$, where
$M\ell_{\mathrm{init}}r_i/\tau>1/(4d)$.
Summing gives $O_d((M\ell_{\mathrm{init}}^2/\tau)^\alpha)$ queries for the cuts.
At termination, including $\ell_{\mathrm{init}}=0$,
the remaining region $\mathcal{K}'$ satisfies
\[
 M\operatorname{diam}(\mathcal{K}')^2\le\tau/4<7\tau/24=\tfrac23(\tau-9\tau/16).
\]
For the final queries, \Cref{result:score-and-descent}
(item~\ref{item:descent-or-success}) with $\rho=9\tau/16$ gives
$\chi_{f,\mathcal{R}}(\boldsymbol{z})\le\tau$. Dropping the added penalties gives $F(\boldsymbol{z})\le b$.
\end{proof}

\subsection{Enumerating a component and locating the boundary of its union}
\label{app:cells-and-boundaries}

When membership requires a test, we enumerate the component of the
starting set up to a prescribed size. If enumeration completes, the
rejected neighbors locate the relative boundary of its union for the next descent.

\begin{definition}[Allowed sets and their connected components]
Let $\mathcal{C}_{\mathrm{all}}$ be a finite family of closed subsets of a box $\mathcal{R}$ such that
$\mathcal{R}=\bigcup_{\mathcal{C}\in\mathcal{C}_{\mathrm{all}}}\mathcal{C}$.
\begin{enumerate}
\item \textbf{Neighbors and maximum degree.} For $\mathcal{C}\in\mathcal{C}_{\mathrm{all}}$, define
\[
 \mathcal N(\mathcal{C})\coloneqq\{\mathcal{C}'\in\mathcal{C}_{\mathrm{all}}:\mathcal{C}'\ne \mathcal{C}\ \text{and }\mathcal{C}'\cap \mathcal{C}\ne\varnothing\},
 \qquad \Delta_{\mathrm{adj}}\coloneqq\max_{\mathcal{C}\in\mathcal{C}_{\mathrm{all}}}\#\mathcal N(\mathcal{C}).
\]

\item \textbf{Allowed sets.} For a membership predicate $a:\mathcal{C}_{\mathrm{all}}\to\{0,1\}$,
the family of allowed sets is
$\mathcal{C}_{\mathrm{allow}}\coloneqq\{\mathcal{C}\in\mathcal{C}_{\mathrm{all}}:a(\mathcal{C})=1\}$.
A membership test evaluates $a(\mathcal{C})$ and accepts $\mathcal{C}$ if and only if $a(\mathcal{C})=1$.

\item \textbf{Connected components.} For $\mathcal{C}_0\in\mathcal{C}_{\mathrm{allow}}$,
write $\operatorname{Comp}(\mathcal{C}_0,\mathcal{C}_{\mathrm{allow}})$ for the connected component
of $\mathcal C_0$ in the intersection graph on $\mathcal{C}_{\mathrm{allow}}$.
\end{enumerate}
\end{definition}

\paragraph{Enumerating a component.}
Given $\mathcal{C}_0\in\mathcal{C}_{\mathrm{allow}}$, fix $m_{\mathrm{cap}}\in\mathbb{Z}_{\ge1}$ and an order on $\mathcal{C}_{\mathrm{all}}$.
Test $\mathcal{C}_0$ and initialize
the queue with $\mathcal{C}_0$. Let $\mathcal{C}_{\mathrm{test}}$ and $\mathcal{C}_{\mathrm{acc}}$ denote the families
of tested and accepted members of $\mathcal{C}_{\mathrm{all}}$, respectively.

While the queue is nonempty, take its first member $\mathcal{C}$ and test
$\mathcal N(\mathcal{C})\setminus\mathcal{C}_{\mathrm{test}}$ in order. Append each newly accepted
neighbor to the queue. Stop immediately if $\#\mathcal{C}_{\mathrm{acc}}>m_{\mathrm{cap}}$.
Otherwise remove $\mathcal{C}$ after its neighbors have been tested.

\begin{lemma}\label{result:cell-component-enumeration}
Whether or not the cap is exceeded, the enumeration uses at most
$1+\Delta_{\mathrm{adj}} m_{\mathrm{cap}}$ membership tests, including the test of $\mathcal{C}_0$.

If the queue empties without exceeding the cap, the following two properties hold.
\begin{enumerate}
\item The family of accepted sets is $\operatorname{Comp}(\mathcal{C}_0,\mathcal{C}_{\mathrm{allow}})$.
\item Put
\[
 \mathcal{U}\coloneqq\bigcup_{\mathcal{C}\in\operatorname{Comp}(\mathcal{C}_0,\mathcal{C}_{\mathrm{allow}})}\mathcal{C}.
\]
For every $\boldsymbol{y}\in\partial_{\mathcal{R}} \mathcal{U}$, there exist $\mathcal{C}\in\operatorname{Comp}(\mathcal{C}_0,\mathcal{C}_{\mathrm{allow}})$
and a tested $\mathcal{C}'\in\mathcal N(\mathcal{C})$ with $\boldsymbol{y}\in \mathcal{C}\cap \mathcal{C}'$ and $a(\mathcal{C}')=0$.
\end{enumerate}
\end{lemma}
\begin{proof}[Proof of \Cref{result:cell-component-enumeration}]
At the start of iteration $j\ge1$ we have $j\le\#\mathcal{C}_{\mathrm{acc}}\le m_{\mathrm{cap}}$.
Each iteration tests at most $\Delta_{\mathrm{adj}}$ neighbors, so
$\#\mathcal{C}_{\mathrm{test}}\le1+\Delta_{\mathrm{adj}} m_{\mathrm{cap}}$.
This proves the cost bound even if the cap is exceeded. If the queue
empties, we also have
\[
 \mathcal{C}_0\in\mathcal{C}_{\mathrm{acc}}\subseteq\operatorname{Comp}(\mathcal{C}_0,\mathcal{C}_{\mathrm{allow}}),\qquad
 \mathcal N(\mathcal{C})\cap\mathcal{C}_{\mathrm{allow}}\subseteq\mathcal{C}_{\mathrm{acc}}\quad(\mathcal{C}\in\mathcal{C}_{\mathrm{acc}}).
\]
The inclusion follows by tracing acceptances back to $\mathcal{C}_0$, and closure
under neighbors in $\mathcal{C}_{\mathrm{allow}}$ gives equality with the component.
Since $\mathcal{C}_{\mathrm{all}}$ is a finite closed cover,
\[
 \overline{\mathcal{R}\setminus \mathcal{U}}^{\,\mathcal{R}}\subseteq
 \bigcup_{\mathcal{C}'\in\mathcal{C}_{\mathrm{all}}\setminus\operatorname{Comp}(\mathcal{C}_0,\mathcal{C}_{\mathrm{allow}})}\mathcal{C}'.
\]
Thus each $\boldsymbol{y}\in\partial_{\mathcal{R}} \mathcal{U}$ belongs to an accepted $\mathcal{C}$ and a $\mathcal{C}'$ outside the component.
Since $\boldsymbol{y}\in \mathcal{C}\cap \mathcal{C}'$, the algorithm tested $\mathcal{C}'$ and found $a(\mathcal{C}')=0$.
\end{proof}

We now apply \Cref{result:cell-component-enumeration} to a grid clipped to a
subbox.
For a grid of closed cubes in $\mathcal{R}$, include corner contacts, so
$\Delta_{\mathrm{adj}}\le3^d-1$. Let $\mathcal{K}$ be a known union of grid cells. In a
full-dimensional box $\mathcal{R}'\subseteq \mathcal{R}$, keep all full-dimensional
intersections of grid cells with $\mathcal{R}'$. These pieces form a finite
closed cover of $\mathcal{R}'$ since they cover its interior off the grid
hyperplanes. Reject pieces from cells outside the list for $\mathcal{K}$
without a query. They lie in $\overline{\mathcal{R}\setminus \mathcal{K}}^{\,\mathcal{R}}$,
since the interiors of their original cells miss $\mathcal{K}$.

Thus the pieces from $\mathcal{K}$ cover $\mathcal{R}'\cap(\mathcal{K}\setminus\partial_{\mathcal{R}} \mathcal{K})$.
For any fully enumerated component with union $\mathcal{U}$ and rejected neighbors
$\mathcal{C}_{\mathrm{rej}}$ from $\mathcal{K}$, \Cref{result:cell-component-enumeration} gives
\[
 \partial_{\mathcal{R}'} \mathcal{U}\subseteq(\mathcal{R}'\cap\partial_{\mathcal{R}} \mathcal{K})\cup
 \bigcup_{\mathcal{C}\in\mathcal{C}_{\mathrm{rej}}} \mathcal{C} .
\]
Indeed a point of $\mathcal{U}$ on a piece rejected without a query lies in
$\mathcal{K}\cap\overline{\mathcal{R}\setminus \mathcal{K}}^{\,\mathcal{R}}=\partial_{\mathcal{R}} \mathcal{K}$.

\subsection{Sharing a sample across search depths}
\label{app:initial-grids}

For \Cref{result:planar-search,result:search-on-expanded-box}, we compare local model scores
with a common sample minimum to bound the number of edge segments eligible
for refinement and the volume of allowed cells.

Use \eqref{eq:common-model} on an explicit nonempty compact set $\mathcal{K}\subseteq \mathcal{R}$.
Let $\mathcal{L}_{\mathrm{lab}}$ be a finite nonempty set of labels, with $\boldsymbol{x}_\ell\in \mathcal{K}$
for $\ell\in\mathcal{L}_{\mathrm{lab}}$. Fix a finite nonempty set of positive depths.
At each such $t$, partition $\mathcal{L}_{\mathrm{lab}}$ into groups
$(\mathcal L_{\mathcal{C}})_{\mathcal{C}\in\mathcal G_t}$ indexed by explicit compact pieces
$\mathcal{C}\subseteq \mathcal{K}$. Each $\mathcal{C}$ contains its group's points and a specified $\boldsymbol{x}_{\mathcal{C}}\in \mathcal{C}$.
For each fixed depth we suppress $t$ in the notation for a piece's
label group, model base point, score and representative.
Assume
\[
 \frac M2\max_{\boldsymbol{z}\in \mathcal{C}}\|\boldsymbol{z}-\boldsymbol{x}_{\mathcal{C}}\|^3\le\frac t4,\qquad
 \frac M2\operatorname{diam}(\mathcal{C})^3<\frac t2 .
\]
With these data fixed, draw $s\ge1$ independent uniform labels
$(\ell_i)_{i=1}^s$ with replacement. For all $\ell\in\mathcal{L}_{\mathrm{lab}}$
and $\mathcal{C}\in\mathcal G_t$ put
\[
 \begin{gathered}
 Z_\ell\coloneqq\min_{\boldsymbol{z}\in \mathcal{K}}m_{\boldsymbol{x}_\ell}(\boldsymbol{z}),\qquad
 \theta_{\mathrm{init}}\coloneqq\min_{1\le i\le s} Z_{\ell_i},\\
 b_{\mathcal{C}}\coloneqq\min_{\boldsymbol{z}\in \mathcal{C}}m_{\boldsymbol{x}_{\mathcal{C}}}(\boldsymbol{z}),\qquad
 \mathcal A_t\coloneqq\{\mathcal{C}\in\mathcal G_t:b_{\mathcal{C}}\le\theta_{\mathrm{init}}-t/2\}.
 \end{gathered}
\]
At depth $t$, the pieces in $\mathcal A_t$ are called \emph{allowed}.

Query $\boldsymbol{x}_{\ell_i}$ for $1\le i\le s$ and keep the representative
of $\mathcal{K}$ for the first draw attaining $\theta_{\mathrm{init}}$.
Query $\boldsymbol{x}_{\mathcal{C}}$ to test a piece only as needed.

\begin{lemma}\label{result:simultaneous-grid-sampling}
With the same $s$ sampled labels used at all depths, the following two properties hold.
\begin{enumerate}
\item\label{item:excluded-cell-bound}
At each depth $t$, every $\mathcal{C}\in\mathcal G_t\setminus\mathcal A_t$ satisfies $\min_{\mathcal{C}} F>\theta_{\mathrm{init}}-3t/4$.
\item Conditional on the information available before sampling,
\[
 \mathbb E\left[\max_t\sum_{\mathcal{C}\in\mathcal A_t}
 \frac{\#\mathcal L_{\mathcal{C}}}{\#\mathcal{L}_{\mathrm{lab}}}\right]\le\frac1{s+1}.
\]
\end{enumerate}
\end{lemma}
\begin{proof}[Proof of \Cref{result:simultaneous-grid-sampling}]
By \Cref{result:score-and-descent} (item~\ref{item:upper-score}),
$\min_{\mathcal{C}} F\ge b_{\mathcal{C}}-t/4$, which gives the first bound for $\mathcal{C}\notin\mathcal A_t$.
For $\mathcal{C}\in\mathcal A_t$ with representative $\boldsymbol{y}_{\mathcal{C}}$ and
$\ell\in\mathcal L_{\mathcal{C}}$, \eqref{eq:score-bracket} gives
\[
 Z_\ell\le F(\boldsymbol{y}_{\mathcal{C}})+\frac M2\operatorname{diam}(\mathcal{C})^3
 < b_{\mathcal{C}}+t/2\le\theta_{\mathrm{init}} .
\]
The maximum is thus at most
$\#\{\ell\in\mathcal{L}_{\mathrm{lab}}:Z_\ell<\theta_{\mathrm{init}}\}/\#\mathcal{L}_{\mathrm{lab}}$.
Apply \Cref{result:independent-scores} (item~\ref{item:identical-score-mass}) to the sampled scores $(Z_{\ell_i})_{i=1}^s$.
\end{proof}

In the grid application, tile $\mathcal{K}$ of volume $V_{\mathcal{K}}>0$ at each depth by
cubes of side $H=H(t)$ with $M d^{3/2}H^3\le3t/4$.
Take $\boldsymbol{x}_{\mathcal{C}}$ to be the center and group the centers of a common
regular refinement by their containing cube. The error term based on the
maximum distance from the center is at most $3t/64$, and the term based on
the diameter is at most $3t/8$. Each group contains a fraction
$H^d/V_{\mathcal{K}}$ of the labels, so
\begin{equation}\label{eq:allowed-volume}
 \mathbb E\left[\max_t H(t)^d\,\#\mathcal A_t\right]\le\frac{V_{\mathcal{K}}}{s+1}.
\end{equation}

\subsection{Query cost of repeated searches on a fixed grid}
\label{app:fixed-grid-search}

For \Cref{result:search-on-expanded-box}, Appendix~\ref{app:rescaling-and-fixed-grid-bound}
uses the fixed-grid search of Section~\ref{sec:higher-dimensional-search}
with a single entry. The terminal search in Appendix~\ref{app:terminal-components}
allows repeated entries into the same grid problem.
We count queries for descent at each entry separately from those
for sampling and membership tests shared across entries.

Fix a constant $K_d>0$ depending only on $d$, common to all grid problems
under consideration. Fix $\mathcal{R},B$ and an explicit union $\mathcal{K}$ of
$N\ge1$ cells of a regular grid.
At each entry assume the queried starting point $\boldsymbol{v}$ satisfies \eqref{eq:strict-boundary}
with $b=F(\boldsymbol{v})$. Let $0\le\rho<\tau$ with $\operatorname{Lip}_{\mathcal{R}}(B)\le\rho$.
Let $\Delta_{\mathrm{dec}}$ be the decrease of \Cref{result:repeated-descent}. For each
cell $\mathcal{C}$ with center $\boldsymbol{x}_{\mathcal{C}}$, use the cell score
$b_{\mathcal{C}}\coloneqq\min_{\boldsymbol{z}\in \mathcal{C}}m_{\boldsymbol{x}_{\mathcal{C}}}(\boldsymbol{z})$ and the corresponding
representative $\boldsymbol{y}_{\mathcal{C}}$ of $\mathcal{C}$. Compute these from the reply at $\boldsymbol{x}_{\mathcal{C}}$ on demand.
With the maximum over the $N$ cells, put
\[
 \Delta_{\mathrm{grid}}\coloneqq\frac M2\max_{\mathcal{C}}\operatorname{diam}(\mathcal{C})^3,\qquad
 k\coloneqq\lfloor\Delta_{\mathrm{grid}}/\Delta_{\mathrm{dec}}\rfloor+1 .
\]
Choose any integer $s\ge1$ with $k\le K_ds$.

\subsubsection*{Fixed-grid search with repeated entries}
\emph{Input.} Use the region, model and sample size above and the
queried starting point $\boldsymbol v$ of this entry.

\emph{Output.} On an uninterrupted entry, return a queried $\boldsymbol z\in\mathcal K$
with $F(\boldsymbol z)\le F(\boldsymbol v)$ and $\chi_{f,\mathcal R}(\boldsymbol z)\le\tau$.

\emph{Queries.} Sample only at the first entry, if any. Within this grid
problem, cache and reuse the sample minimum, its representative, the
membership test results and the enumerated components.

\emph{Main steps.}
\begin{enumerate}[beginpenalty=10000]
\item \textbf{First sample and starting point.}
\emph{At the first entry,} draw $s$ independent uniform cells $(\mathcal{C}_j)_{j=1}^s$
with replacement and query their centers. Keep
$\theta_{\mathrm{cell}}\coloneqq\min_{1\le j\le s} b_{\mathcal{C}_j}$ and the point $\boldsymbol{y}_{\mathcal{C}_j}$
for the first minimizing draw.

\emph{At each entry,} compare this pair with
$(\boldsymbol{v},F(\boldsymbol{v}))$ by their upper bounds. In this comparison
and the one at restart, keep the current point in a tie.
Query the selected point if needed.

\item \textbf{Descent on the union.}
Use repeated descent on $\mathcal K$ from the selected point.
After each step, return the queried point $\boldsymbol z$ if
$\chi_{f,\mathcal R}(\boldsymbol z)\le\tau$. Otherwise proceed to enumeration
if $F(\boldsymbol z)<\theta_{\mathrm{cell}}-\Delta_{\mathrm{grid}}$ and repeat
the descent step if this inequality fails.

\item \textbf{Enumeration and restart.}
Use \Cref{result:cell-component-enumeration} with cap $N$ on cells
with $b_{\mathcal{C}}<\theta_{\mathrm{cell}}$, starting at the first cell containing $\boldsymbol{z}$.
Let $\mathcal U$ be the union of the cells in this component and
$\theta_{\mathrm{comp}}$ their least score. Among the cells attaining
$\theta_{\mathrm{comp}}$, take the cell $\mathcal C$ with the
lexicographically smallest integer index. Compare
$(\boldsymbol y_{\mathcal C},\theta_{\mathrm{comp}})$ with
$(\boldsymbol z,F(\boldsymbol z))$ by their upper bounds.
Query the selected point if needed.

\item \textbf{Final descent.}
Use repeated descent from this point on $\mathcal U$ until
$\chi_{f,\mathcal R}\le\tau$ and return the point reached.
\end{enumerate}

Let $I$ count all entries into this grid problem and $N_{\mathrm{tot}}$ all queries made
by the search over them.

\begin{lemma}\label{result:repeated-grid-search}
There is a search with the following two properties.
\begin{enumerate}
\item At each uninterrupted entry, the search terminates
for every seed and returns a queried $\boldsymbol{z}\in \mathcal{K}$ with
$F(\boldsymbol{z})\le F(\boldsymbol{v})$ and $\chi_{f,\mathcal{R}}(\boldsymbol{z})\le\tau$.
\item For every possibly adaptive sequence of entries into this fixed grid
problem, count any interrupted last entry in $I$.
Then, with expectations in $[0,+\infty]$,
\begin{equation}\label{eq:terminal-grid-cost}
\mathbb E[N_{\mathrm{tot}}]\le
s\mathbb P[I>0]+2(k+1)\mathbb E[I]
+(1+\Delta_{\mathrm{adj}})\frac{N}{s+1}\mathbb P[I>0].
\end{equation}
If, in addition, $\mathbb E[I]<\infty$, then
$\mathbb E[N_{\mathrm{tot}}]=O_d\bigl(s\,\mathbb E[I]+(N/s)\mathbb P[I>0]\bigr)$.
\end{enumerate}
\end{lemma}
\begin{proof}[Proof of \Cref{result:repeated-grid-search}]
The point selected at the start of the first descent has objective
value at most $\min\{F(\boldsymbol{v}),\theta_{\mathrm{cell}}\}$.
By \Cref{result:repeated-descent}, within $k$ steps on $\mathcal{K}$ we find a point with
$\chi_{f,\mathcal{R}}\le\tau$ or reach $\boldsymbol{z}$ with $F(\boldsymbol{z})<\theta_{\mathrm{cell}}-\Delta_{\mathrm{grid}}$. In the latter case
\eqref{eq:score-bracket} gives
\[
 \boldsymbol{z}\in \mathcal{C}\ \Longrightarrow\ b_{\mathcal{C}}\le F(\boldsymbol{z})+\Delta_{\mathrm{grid}}<\theta_{\mathrm{cell}},\qquad
 b_{\mathcal{C}}\ge\theta_{\mathrm{cell}}\ \Longrightarrow\ \min_{\mathcal{C}} F\ge\theta_{\mathrm{cell}}-\Delta_{\mathrm{grid}}>F(\boldsymbol{z}).
\]
For the resulting union $\mathcal{U}$, the strict boundary
inequality on $\mathcal{K}$ and the rejected neighbors give $F>F(\boldsymbol{z})$ on $\partial_{\mathcal{R}} \mathcal{U}$.
Since $\min_{\mathcal{U}} F\ge\theta_{\mathrm{comp}}-\Delta_{\mathrm{grid}}$,
another $k$ steps on $\mathcal{U}$ with $\chi_{f,\mathcal{R}}>\tau$ are impossible.
The objective at the returned point is at most $F(\boldsymbol{v})$.

Let $N_{\mathrm{low}}$ count all cells with $b_{\mathcal{C}}<\theta_{\mathrm{cell}}$, taking $N_{\mathrm{low}}=0$
if $I=0$. We may complete the sample for the estimate if interrupted.
On each run,
\[
N_{\mathrm{tot}}\le s\mathbf{1}_{\{I>0\}}+2(k+1)I+(1+\Delta_{\mathrm{adj}})N_{\mathrm{low}} .
\]
The last term covers the membership tests for cells with $b_{\mathcal{C}}<\theta_{\mathrm{cell}}$ and their neighbors.
At the first entry, \Cref{result:independent-scores} (item~\ref{item:identical-score-mass}) gives conditional
expectation at most $N/(s+1)$ for $N_{\mathrm{low}}$. Thus
$\mathbb E[N_{\mathrm{low}}]\le N\mathbb P[I>0]/(s+1)$. Taking expectations gives
\eqref{eq:terminal-grid-cost}. For unbounded counts, apply the estimate to
finite initial segments, counting the last entry started, and use monotone
convergence. The finite-expectation bound follows from $k\le K_ds$,
$\mathbb P[I>0]\le\mathbb E[I]$ and $\Delta_{\mathrm{adj}}\le3^d-1$.
For adaptively started searches, apply the estimate at the first entry
to each search and sum over searches, using monotone convergence for
unbounded sums.
\end{proof}

\section{The case \texorpdfstring{$d=1$}{d=1} and tools for lower bounds}
\label{app:lower-tools}

We first prove the prefix bound for adaptive tests. On the interval, we use a
deterministic search for the upper bound and count terminal histories for the
lower bound. For \Cref{result:strip-law,result:recursive-tube-distribution}
we bound conditional probabilities for finite walks, fold a strip
into a box and estimate derivatives and residuals there.

\subsection{Bounding success probabilities from prefix data}
\label{app:counting-tests}

To use fixed-test estimates in the proof of \Cref{result:prefix-count}, we
assign positions to the adaptive sequence of tests. The position and index of
each test determine the position of the next.

\begin{proof}[Proof of \Cref{result:prefix-count}]
Fix a deterministic algorithm and an integer $q\ge0$.
Use $N_{\mathrm{slot}}\coloneqq2(q+1)$ slots numbered $0,\ldots,N_{\mathrm{slot}}-1$.
Success within $q$ queries requires skipping at least half the slots.
Prefix agreement lets us bound the expected number skipped using fixed tests.

Follow the queries, check the output immediately upon stopping and
use empty tests thereafter. Start at $i=0$. At slot $i<N_{\mathrm{slot}}$ perform the
next test. With its index $\iota$ move to
\[
 i'\coloneqq\max\{i+1,\lceil N_{\mathrm{slot}}\iota/V\rceil\}.
\]
The test occupies slot $i$ and skips $i'-i-1$ slots. Stop counting upon reaching $N_{\mathrm{slot}}$.

Fix a slot $i<N_{\mathrm{slot}}$ and put $b\coloneqq\lfloor iV/N_{\mathrm{slot}}\rfloor$. Every run reaching
$i$ has all preceding test indices at most $b$ by the update rule.
Two such runs with common $D_b$ start with the same test. At each
occupied slot before $i$, \Cref{result:prefix-count}
(item~\ref{item:prefix-agreement}) gives equal answers and indices
for this common test, hence the same next slot and test.
In particular the tests at $i$ agree.

Use that test $z_i$ on the whole prefix class, or the empty test if no run
arrives. Let $N_i^{\mathrm{skip}}$ count slots skipped from $i$, zero on runs missing $i$.
Since $N_i^{\mathrm{skip}}=(\lceil N_{\mathrm{slot}}\iota(z_i)/V\rceil-i-1)_+$ on arrival, by
\Cref{result:prefix-count} (item~\ref{item:prefix-excess}),
\[
 N_i^{\mathrm{skip}}\le\frac{N_{\mathrm{slot}}}{V}(\iota(z_i)-b)_+,\qquad
 \mathbb E[N_i^{\mathrm{skip}}\mid D_b]\le\frac{N_{\mathrm{slot}}}{V} c_b^{\mathrm{exc}},\qquad
 \mathbb E\left[\sum_{i=0}^{N_{\mathrm{slot}}-1}N_i^{\mathrm{skip}}\right]\le\frac{N_{\mathrm{slot}}^2 C_{\mathrm{exc}}}V.
\]
On success within $q$ queries, we reach $N_{\mathrm{slot}}$ no later than the output check,
whose index is $V$. At most $q+1$ slots are occupied. Hence
\[
 \mathbb P[\text{success within }q\text{ queries}]
 \le\mathbb P\left[\sum_{i=0}^{N_{\mathrm{slot}}-1}N_i^{\mathrm{skip}}\ge N_{\mathrm{slot}}/2\right]
 \le\frac{2N_{\mathrm{slot}}C_{\mathrm{exc}}}V=\frac{4(q+1)C_{\mathrm{exc}}}V .
\]
\end{proof}

To apply the counting bound to query budgets, we pass from atoms
to the input functions they specify.

\begin{corollary}\label{result:prefix-law}
Fix $d\ge1$. Suppose that for every $L,\epsilon>0$ with sufficiently
large $\lambda$, there is a finite probability space satisfying the
hypotheses of \Cref{result:prefix-count} with $C_{\mathrm{exc}}>0$ and
$V/C_{\mathrm{exc}}=\Omega_d(r_d^{\mathrm{rand}}(\lambda))$. Then for each such pair $(L,\epsilon)$,
the law of $f_\xi$ induced by the atom probabilities satisfies the
lower bound hypothesis of \Cref{result:budget-reduction}
(item~\ref{item:finite-hard-law}).
\end{corollary}
\begin{proof}[Proof of \Cref{result:prefix-law}]
For every deterministic algorithm and integer $q\ge0$, the bound
$4(q+1)C_{\mathrm{exc}}/V$ in \Cref{result:prefix-count} gives
\eqref{eq:finite-time-success} with a constant depending only on $d$.
Atoms with the same function can be combined since the execution
depends only on $f$.
\end{proof}

\subsection{Query bounds for \texorpdfstring{$d=1$}{d=1}}
\label{app:interval-bounds}

The upper bound in \Cref{result:interval-bounds} follows from the
deterministic search. For the lower bound, we count terminal histories on the
same input family as in the deterministic case.

\begin{proof}[Proof of \Cref{result:interval-bounds}]
For $d=1$, \cite[Theorem~2.5]{sunbao2026deterministic} gives a deterministic search that succeeds
on every input within $C_1\log\lambda$ queries for $\lambda\ge\lambda_1$,
with absolute constants $C_1>0$ and $\lambda_1>1$.

For the second item, let $L,\epsilon>0$ with $\lambda=L\epsilon^{-1}\ge15360$.
Set $b_{\mathrm{int}}\coloneqq(240\lambda^{-1})^{1/3}$ and
$N\coloneqq\nobreak\lfloor1/(2b_{\mathrm{int}})\rfloor$.
By \cite[Lemma~4.1]{sunbao2026deterministic}, there exist $f_1,\ldots,f_N\in\mathcal F_{1,L}$ such that the sets
$\{x\in\nobreak[0,1]:\chi_{f_i}(x)\le\epsilon\}$, $1\le i\le N$,
are pairwise disjoint and
\[
  \#\{\operatorname{Oracle}_{f_i}(x):1\le i\le N\}\le3
  \qquad\text{for every }x\in[0,1].
\]
By \Cref{result:residual-and-optimality} (item~\ref{item:stationary-minimizers}) each of these sets is nonempty.
Take $\mu$ uniform on $f_1,\ldots,f_N$.

Fix any deterministic algorithm $\mathsf{A}$ and any integer $q\ge0$. Form its tree
of query histories on this family up to depth $q$, retaining earlier
stops as leaves. By \Cref{result:deterministic-histories}, each history
determines the next action. Thus the tree has at most $3^q$ leaves,
including the root alone when $q=0$.
At each leaf where the algorithm stops within budget, the common output succeeds
on at most one input, even if the algorithm never queried that output. Hence
\[
 \mathbb P_{f\sim\mu}[\mathsf{A}\text{ succeeds on }f
     \text{ within }q\text{ queries}]
 \le \min\{1,3^q/N\}.
\]
Since $b_{\mathrm{int}}\le1/4$, we have $N\ge1/(4b_{\mathrm{int}})$ and
$N=\Theta(\lambda^{1/3})$. For $q\le(\log_3 N)/2$ the bound is at most
$N^{-1/2}=O(1/\log\lambda)$. Otherwise $1=O((q+1)/\log\lambda)$.
This proves \eqref{eq:finite-time-success} with an absolute constant
for the same $\mu$ for all algorithms and budgets.

Choose a common absolute constant $\kappa_{\mathrm{int}}\ge1$ and a
common threshold $\lambda_{\mathrm{int}}>1$ for the two items.
\end{proof}

\subsection{Conditional point probabilities for finite walks}
\label{app:finite-walks}

For \Cref{result:strip-law,result:recursive-tube-distribution}, we bound the conditional
point probabilities of future walk states that can affect a fixed test's answer or index.

Fix integers $N\ge4$, $B\ge1$ and choose $0<\alpha_j\le1$ for
$1\le j\le\lceil\log_2 N\rceil$. For each such $j$ set
$m\coloneqq2^j$. On one axis use the dyadic time blocks
\[
 \mathcal{I}\coloneqq\{am+1,\ldots,(a+1)m\}
 \qquad(a\in\mathbb Z,\ 0\le a<\lceil N/m\rceil).
\]
Independently for each time block draw
$U_{\mathcal{I}}\sim\operatorname{Unif}\{-\lfloor m\alpha_j\rfloor,\ldots,\lfloor m\alpha_j\rfloor\}$.
Set $X_{\mathcal{I}}\coloneqq U_{\mathcal{I}}/m$. For $x\in\mathbb R$ and integer $0\le t\le N$ put
\[
\begin{gathered}
 P(x)\coloneqq\tfrac12+\frac{x}{1+2|x|},\qquad
 X_t^{\mathrm{sum}}\coloneqq\sum_{\mathcal{I}\ni t}X_{\mathcal{I}},\qquad
 H_t\coloneqq\left\lfloor\sum_{v=1}^tP(X_v^{\mathrm{sum}})\right\rfloor,\\
 Y_t\coloneqq\operatorname{dist}(t-2H_t,2B\mathbb{Z}).
\end{gathered}
\]
Here $H_0=Y_0=0$. Since $0<P<1$, each increment of $H_t$ is zero
or one. Thus $Y_t$ takes values from $0$ to $B$ with step size one.
For a box use independent copies on all axes updated at every step,
writing $\boldsymbol{Y}_t$ for the resulting vector. For $0\le i\le N$
let $\mathcal{F}_i^{\mathrm{walk}}$ be the $\sigma$-algebra generated by
the walk states through time $i$, namely $(Y_t)_{t=0}^i$ on one axis
or $(\boldsymbol{Y}_t)_{t=0}^i$ on several axes.
Appendix~\ref{app:strip-test} uses the single-axis estimate.
Appendices~\ref{app:straight-tube-induction} and~\ref{app:outer-assembly}
use the estimate for several axes.

\begin{lemma}
\label{result:conditional-walk-probabilities}
The following two properties hold.
\begin{enumerate}[beginpenalty=10000]
\item\label{item:strip-walk}\textup{Strip walk.}
For an integer $k\ge2$, take $N=2^k$, $B=\lfloor128N/(k+1)^{1/2}\rfloor$
and $\alpha\coloneqq1/\lceil(k+1)^{1/2}\rceil$, with $\alpha_j=\alpha$ for all $j$.
For each integer $0\le i\le N$, there is a nonnegative
$\mathcal{F}_i^{\mathrm{walk}}$-measurable random variable $b_i^{\mathrm{walk}}$
satisfying both bounds below. The probability bound holds for every
integer $1\le h\le N-i$ and every $y\in\{0,\ldots,B\}$.
\begin{equation}
\label{eq:strip-probability}
 h\,\mathbb P[Y_{i+h}=y\mid\mathcal{F}_i^{\mathrm{walk}}]\le b_i^{\mathrm{walk}},\qquad
 \mathbb E[b_i^{\mathrm{walk}}]\le560/\alpha .
\end{equation}
We may take $b_N^{\mathrm{walk}}=0$.
\item\label{item:box-walk}\textup{Box walk.}
Let $d_{\mathrm{walk}}\ge2$ be the number of axes. Fix $K_{\mathrm{cmp}}>0$
depending only on $d_{\mathrm{walk}}$, common to all walk lengths and box sizes.
Order the numbers of states on the axes as
$n_1\ge\cdots\ge n_{d_{\mathrm{walk}}}\ge2$ and assume $n_2\ge n_1^{1/2}$.
For $1\le a\le d_{\mathrm{walk}}$, use $B=n_a-1$ and $\alpha_j=1/(j(j+1))$ on axis $a$.
For integers $0\le i<i+h\le N$, put $v_h\coloneqq\log^2(\mathrm e+h)/h$,
$N_{\mathrm{states}}\coloneqq\prod_{a=1}^{d_{\mathrm{walk}}} n_a$.
For every possible walk prefix and specified vector $\boldsymbol{y}$, we obtain
\begin{equation}
 \mathbb P[\boldsymbol{Y}_{i+h}=\boldsymbol{y}\mid\mathcal{F}_i^{\mathrm{walk}}]
 \le C_{d_{\mathrm{walk}}}\prod_{a=1}^{d_{\mathrm{walk}}}(1/n_a+v_h)
 \le C_{d_{\mathrm{walk}}}'\bigl(N_{\mathrm{states}}^{-1}+v_h^{3/2}\bigr).
\label{eq:box-probability}
\end{equation}
If $N\le K_{\mathrm{cmp}}N_{\mathrm{states}}$, the conditional probability in
\eqref{eq:box-probability} is at most
$C_{d_{\mathrm{walk}}}''(1+K_{\mathrm{cmp}})/(1+h)$.
If $n_1v_h\le K_{\mathrm{cmp}}$, the conditional probability in
\eqref{eq:box-probability} is at most
$C_{d_{\mathrm{walk}}}(1+K_{\mathrm{cmp}})^{d_{\mathrm{walk}}}/N_{\mathrm{states}}$.
The constants in these bounds are uniform over all admissible
$i,h$, prefixes and target states.
\end{enumerate}
\end{lemma}
\begin{proof}[Proof of \Cref{result:conditional-walk-probabilities}]
We first count the possibilities on one axis for a future dyadic time block.
For integers $0\le i<i+h\le N$ and $h\ge4$ take
\[
 j\coloneqq\lfloor\log_2(h/2)\rfloor,\qquad
 m\coloneqq2^j\in(h/4,h/2],\qquad
 \mathcal{I}\coloneqq m\lceil i/m\rceil+\{1,\ldots,m\}.
\]
Then $\mathcal{I}\subseteq\{i+1,\ldots,i+h\}$. Fix all integers except $U_{\mathcal{I}}$,
thus fixing the walk prefix. Put $C_t\coloneqq X_t^{\mathrm{sum}}-X_{\mathcal{I}}$ for $t\in \mathcal{I}$ and
$A\coloneqq1+\frac1m\sum_{t\in \mathcal{I}}C_t^2$. For $x\in\mathbb R$ set
\[
 F(x)\coloneqq\sum_{t\in\{1,\ldots,i+h\}\setminus \mathcal{I}}P(X_t^{\mathrm{sum}})
                 +\sum_{t\in \mathcal{I}}P(C_t+x).
\]
Then $H_{i+h}=\lfloor F(U_{\mathcal{I}}/m)\rfloor$. For $|x|\le1$, by
$(3+2|v|)^2\le13(1+v^2)$ for $v\in\mathbb R$ and Cauchy--Schwarz,
\[
 m\ge F'(x)=\sum_{t\in \mathcal{I}}(1+2|C_t+x|)^{-2}\ge m/(13A).
\]
The $L_j\coloneqq2\lfloor m\alpha_j\rfloor+1$ choices thus give
at most $L_j$ consecutive floor values, with at most $1+13A\le14A$
preimages each. For $y\in\{0,\ldots,B\}$, since
\[
 Y_{i+h}=y\quad\Longrightarrow\quad i+h-2H_{i+h}\equiv\pm y\pmod{2B},
\]
at most two classes modulo $B$ are possible for $H_{i+h}$. Hence
\begin{equation}\label{eq:future-block}
 \mathbb P[Y_{i+h}=y\mid (U_{\mathcal{J}})_{\mathcal{J}\ne \mathcal{I}}]
 \le28A(1/B+1/L_j).
\end{equation}

\paragraph{The strip.}
For $0\le i<N$ and $4\le h\le N-i$ use the time block $\mathcal{I}$ above.
Let $\mathcal{F}_i^{\mathrm{block}}\coloneqq\sigma(U_{\mathcal{J}}:\min \mathcal{J}\le i)$. For $i>0$ order
the time blocks $\mathcal{J}_1,\ldots,\mathcal{J}_k$ containing $i$ by decreasing length.
Put $M_0\coloneqq0$ and $M_i\coloneqq\max_{1\le a\le k}
|\sum_{b=1}^a X_{\mathcal{J}_b}|$. For $t\in \mathcal{I}$ the blocks containing $t$ and
starting by $i$ form an initial segment of this chain by nesting.
The other terms of $C_t$ are independent and centered, so
\[
 \mathbb E[C_t^2\mid\mathcal{F}_i^{\mathrm{block}}]\le M_i^2+k\alpha^2\le M_i^2+1 .
\]
For $v>0$, on first reaching absolute partial sum at least $v$,
the remaining sum has probability at least $1/2$ of having the same
weak sign by symmetry and independence. Thus for $i>0$,
\[
 \mathbb P[M_i\ge v]\le2\mathbb P[|X_i^{\mathrm{sum}}|\ge v],\qquad
 \mathbb E[M_i^2]\le2\mathbb E[(X_i^{\mathrm{sum}})^2]\le2 .
\]
In \eqref{eq:future-block} use $\mathcal{F}_i^{\mathrm{walk}}\subseteq\mathcal{F}_i^{\mathrm{block}}$,
$h/B\le1/\alpha$ and $h/L_j\le4/\alpha$. We may take
\[
 b_i^{\mathrm{walk}}\coloneqq\frac{140}{\alpha}\mathbb E[2+M_i^2\mid\mathcal{F}_i^{\mathrm{walk}}]
 \quad (i<N),\qquad b_N^{\mathrm{walk}}\coloneqq0 ,
\]
also covering $1\le h<4$.

\paragraph{Boxes with at least two axes.}
Here $A\le2$ in the block estimate since $\sum_j\alpha_j\le1$.
By \eqref{eq:future-block},
$1/B\le2/n_a$ and $1/L_j\le4j(j+1)/h$, the one-axis conditional
probability is $O(1/n_a+v_h)$, also for $1\le h<4$.
Independence across axes persists given the walk prefix on each axis.
Multiplication gives the product bound in \eqref{eq:box-probability}.
If $v_h\le1/n_1$ multiply all the first terms up to constants.
For $1/n_1<v_h\le1$ the two longest axes give factors at most $2v_h$
and $2v_h^{1/2}$, and the others are bounded. For $v_h>1$ use the
boundedness of $v_h$. If $N\le K_{\mathrm{cmp}}N_{\mathrm{states}}$, use the last
bound in \eqref{eq:box-probability} with $N_{\mathrm{states}}^{-1}\le K_{\mathrm{cmp}}/h$
and the boundedness of $(1+h)v_h^{3/2}$ for $h\ge1$.
If $n_1v_h\le K_{\mathrm{cmp}}$, each factor in the product is at most
$(1+K_{\mathrm{cmp}})/n_a$.
\end{proof}

\subsection{Bounding the conditional expected excess of a test index}
\label{app:joining-prefixes}

Each walk step represents a block of prefix positions.
We use index tail probabilities to bound the conditional expected excess in
\Cref{result:prefix-count} (item~\ref{item:prefix-excess}), then shorten the prefix system.

Take integers $K,V_{\mathrm{blk}}\ge1$ and $K$ blocks of $V_{\mathrm{blk}}$ prefix positions each.
For integers $1\le j\le K$ and $0\le v<V_{\mathrm{blk}}$, put $b\coloneqq(j-1)V_{\mathrm{blk}}+v$.
Assume $D_b$ determines the walk prefix through time $j$ and preserves the
conditional law of the future walk given $\mathcal{F}_j^{\mathrm{walk}}$.
For integers $j<i\le K$ take the maxima over walk states $\boldsymbol{y}$ and set
\[
 \pi_{j,i}\coloneqq\max_{\boldsymbol{y}}\mathbb P[\boldsymbol{Y}_i=\boldsymbol{y}\mid D_b]
                 =\max_{\boldsymbol{y}}\mathbb P[\boldsymbol{Y}_i=\boldsymbol{y}\mid\mathcal{F}_j^{\mathrm{walk}}].
\]

Fix bounds $C_0,M,A_0\ge0$. Each fixed test has index identically zero
or is assigned by its location to a block $i\in\{1,\ldots,K\}$ with
$\iota\le iV_{\mathrm{blk}}$. For $i=j$ assume
$\mathbb E[(\iota-b)_+\mid D_b]\le C_0$. For $i>j$ assume there is a set
$\mathcal{Y}_i^{\mathrm{hit}}$ specified given $D_b$ such that
\[
 \#\mathcal{Y}_i^{\mathrm{hit}}\le M,\qquad
 \mathbb P[\iota>b\mid D_b,\text{entire walk}]
 \le\frac{A_0}{V_{\mathrm{blk}}}\mathbf 1_{\{\boldsymbol{Y}_i\in \mathcal{Y}_i^{\mathrm{hit}}\}}.
\]

\begin{lemma}\label{result:block-prefix-excess}
For every prefix length $b$ as above and every fixed test,
\begin{equation}\label{eq:block-excess}
 \mathbb E[(\iota-b)_+\mid D_b]\le
 \max\left\{C_0,M A_0\sup_{i>j}(1+i-j)\pi_{j,i}\right\},
\end{equation}
with empty supremum zero.
\end{lemma}
\begin{proof}[Proof of \Cref{result:block-prefix-excess}]
If the index is identically zero or $i<j$, then $\iota\le b$.
For $i=j$ use the assumed bound $C_0$. For $i>j$,
\[
 \mathbb E[(\iota-b)_+\mid D_b]
 \le(1+i-j)V_{\mathrm{blk}}\mathbb P[\iota>b\mid D_b]
 \le(1+i-j)M A_0\pi_{j,i}.
\]
\end{proof}

\paragraph{Shortening the prefix system.}
In Appendix~\ref{app:straight-tube-induction} we shorten the system
to leave the last steps of the walk unrevealed at every unfinished prefix.
Suppose the prefix system of length $KV_{\mathrm{blk}}$ satisfies both conditions in
\Cref{result:prefix-count}. To shorten it to any integer length $1\le V\le KV_{\mathrm{blk}}$, use
$\iota'\coloneqq\min\{\iota,V\}$ and reveal all data at $V$. For $b<V$ keep
$D_b$ unchanged. Both conditions persist since
\[
 \{\iota'\le b\}=\{\iota\le b\},\qquad
 \iota'=\iota\ \text{on this event},\qquad (\iota'-b)_+\le(\iota-b)_+.
\]

\subsection{Folding a strip into a physical box}
\label{app:open-folds}

For \Cref{result:strip-law,result:recursive-tube-distribution}, we fold a strip into a box
using coordinates and interpolation intervals common to all atoms and control
the map and its inverse through order three.

To interpolate the turning angles and control derivatives of the tube cutoffs, we use
the smooth transition function from~\cite{sunbao2026deterministic}.
For $t\in[0,1]$, put
\begin{equation}\label{eq:smooth-transition}
 S_3(t)\coloneqq 140\int_0^t v^3(1-v)^3\,\mathrm{d}v
\end{equation}
and extend $S_3$ by $0$ to the left and $1$ to the right.

\begin{lemma}\label{result:transition-bounds}
The function $S_3$ is $C^3$ on $\mathbb R$ and satisfies
$S_3(1-t)=1-S_3(t)$ for all $t\in\mathbb R$. For $t\in[0,1]$,
$S_3'(t)=140t^3(1-t)^3$. With the supremum taken over $\mathbb R$,
$\|S_3''\|_\infty\le27$ and $\|S_3'''\|_\infty\le60$.
\end{lemma}
\begin{proof}[Proof of \Cref{result:transition-bounds}]
On $[0,1]$, integration gives
$S_3(t)=35t^4-84t^5+70t^6-20t^7$.
In particular, $S_3(0)=0$, $S_3(1)=1$ and $S_3'(t)=140t^3(1-t)^3$.
Hence $S_3$ is $C^3$ and
$S_3(1-t)=1-S_3(t)$. For $0\le t\le1$, writing $z\coloneqq1-2t$ gives
$S_3''(t)=105z(1-z^2)^2/4$ and $S_3'''(t)=-105(1-z^2)(1-5z^2)/2$.
Since $-4/5\le1-6z^2+5z^4\le1$, we have
$\|S_3''\|_\infty\le27$ and $\|S_3'''\|_\infty\le60$.
\end{proof}

Fix $d\ge2$.
For $d=2$ take $N,W\ge1$ with $N/W\to\infty$. For $d\ge3$ take an
integer $a_0\to\infty$. In each fold after the first, the length of the curve
produced by the preceding fold becomes the new horizontal scale. Choose the
scale $n$, number $k_0$ of unchanged axes,
number $m_{\mathrm{fold}}$ of folds and radii $R_1,\ldots,R_{m_{\mathrm{fold}}}$ by
\[
 \begin{array}{c|c|c|c|c}
 &n&k_0&m_{\mathrm{fold}}&R_1\\ \hline
 d=2 &(NW)^{1/2}&0&1&W\\
 d\ge3&a_0^2&\lfloor d/2\rfloor&d-1-k_0&n^{d/2-k_0}
 \end{array}
 \qquad R_i\coloneqq1\quad(2\le i\le m_{\mathrm{fold}}).
\]
Keep $k_0$ axes $[-n,n]$ unchanged.

At fold $1\le i\le m_{\mathrm{fold}}$ write $L_i^{\mathrm{fold}}$ for the length of the new plane curve,
starting from $L_0^{\mathrm{fold}}\coloneqq n$. Its horizontal scale and radius are
$A=L_{i-1}^{\mathrm{fold}}$ and $R=R_i$. Write $\beta\coloneqq A/R$ for their ratio.
Use arc length $s$, centerline $\varGamma(s)=(u(s),z_0(s))$, tangent angle
$\vartheta$ and normal offset $\ell_i$. In the last fold set
$L_{\mathrm{fold}}\coloneqq L_{m_{\mathrm{fold}}}^{\mathrm{fold}}$ and use $\beta=L_{m_{\mathrm{fold}}-1}^{\mathrm{fold}}/R_{m_{\mathrm{fold}}}$.
The physical box has one side of length $n$, $m_{\mathrm{fold}}$ sides of
length $64n$ and $k_0$ sides of length $2n$.

\begin{lemma}\label{result:common-folded-coordinates}
For $d=2$, take $N/W$ sufficiently large. For $d\ge3$, take $a_0$ sufficiently large.
Write $(s,\boldsymbol{y})$ for the strip coordinates and $(\boldsymbol{X},z)$ for the physical coordinates,
with $z$ the final height and $\boldsymbol{X}$ the remaining coordinates.
One can choose a single $\gamma>0$ for all folds and atoms and construct
an injective map
$\varPhi(s,\boldsymbol{y})=(\boldsymbol{X},z)$ into the physical box for $0\le s\le L_{\mathrm{fold}}$,
with $d-1$ transverse coordinates $\boldsymbol{y}$ consisting of the unchanged axes and
the offsets $|\ell_i|<2\gamma R_i$, ordered with $y_1=\ell_{m_{\mathrm{fold}}}$.
The image of $\varPhi$ is the folded strip. The following four properties hold.
\begin{enumerate}
\item\label{item:fold-map-derivatives}
The first three derivatives of $\varPhi$ and $\varPhi^{-1}$ are $O_d(1)$.
\item At each fold $1\le i\le m_{\mathrm{fold}}$, with $S=L_i^{\mathrm{fold}}$ and
$\beta=A/R=L_{i-1}^{\mathrm{fold}}/R_i$,
\begin{equation}\label{eq:fold-size}
 8n\beta\le S\le32n\beta,\qquad z_0(S)<50n.
\end{equation}
\item\label{item:last-fold-length}
With $\beta$ now denoting the ratio for the last fold, the final length satisfies
\begin{equation}\label{eq:folded-length}
 L_{\mathrm{fold}}=\Theta_d(n\beta),\qquad
 n\beta=\Theta_d\left(\frac{n^{m_{\mathrm{fold}}+1}}{\prod_{i=1}^{m_{\mathrm{fold}}} R_i}\right),\qquad
 \frac{n^{m_{\mathrm{fold}}+1}}{\prod_{i=1}^{m_{\mathrm{fold}}} R_i}
 =\begin{cases}N,&d=2,\\ n^{d/2},&d\ge3.\end{cases}
\end{equation}
For the last fold, $\beta\to\infty$, $\beta R_{m_{\mathrm{fold}}}\le n+\beta$ and
$(n+\beta)/L_{\mathrm{fold}}\to0$.
\item\label{item:fold-height-and-faces}
In the last fold, $z=z_0(s)+u'(s)\ell_{m_{\mathrm{fold}}}$ and
\[
 \frac{\partial z}{\partial s}=z_0'(s)(1-\vartheta'(s)\ell_{m_{\mathrm{fold}}}),\qquad
 \beta z_0'(s)\ge1,\qquad \beta\frac{\partial z}{\partial s}\ge\frac34 .
\]
There is a family of at most $17n/R_{m_{\mathrm{fold}}}$ subintervals of $[0,L_{\mathrm{fold}}]$
with pairwise disjoint interiors and total length at least $L_{\mathrm{fold}}-27n$.
On each of these intervals the centerline is straight and $\beta z_0'(s)=1$.

On the initial segment, $z=s$ and
$\boldsymbol{X}=X_{\mathrm{base}}(\boldsymbol{y})$ for a transverse map $X_{\mathrm{base}}$ independent of $s$.
The folded strip meets the bottom only on the initial vertical portion
and stays away from the top and the faces of earlier folds,
including both faces perpendicular to each earlier height axis.
\end{enumerate}
\end{lemma}
\begin{proof}[Proof of \Cref{result:common-folded-coordinates}]
For one fold write $\boldsymbol{T}\coloneqq(\cos\vartheta,\sin\vartheta)$ for the unit tangent and
$\boldsymbol{n}\coloneqq(-\sin\vartheta,\cos\vartheta)$ for the unit normal.
Given $n\ge1$, $1\le R\le n$ and $A>0$ with $\beta$ large, put
$\vartheta_0\coloneqq\arcsin(1/\beta)$.
Start at $(A/5,0)$ with a vertical segment of length $10R$.
Turn to angle $\vartheta_0$, then make $\lceil16n/R\rceil$ straight
passes with alternating angles $\vartheta_0,\pi-\vartheta_0$.
Each pass has horizontal displacement of magnitude $A/2$. For each
turn from angle $\vartheta_1$ to $\vartheta_2$, including the first,
use length $R$. At fraction $t\in[0,1]$ of the turn take the angle
\[
 \vartheta_1+(\vartheta_2-\vartheta_1)S_3(t)
\]
with $S_3$ from \eqref{eq:smooth-transition}. Between passes the turn has zero horizontal
displacement by symmetry. Each pass has length $A/(2\cos\vartheta_0)$
and rises by at most $R$. With $p\coloneqq\lceil16n/R\rceil\le17n/R$,
\[
 S=10R+p\left(R+\frac{A}{2\cos\vartheta_0}\right),\qquad
 z_0(S)\le10R+2pR\le44n .
\]
This gives \eqref{eq:fold-size} for large $\beta$.
On each of the $p$ straight passes, $\beta z_0'=\beta\sin\vartheta_0=1$.
Their total length is $S-10R-pR\ge S-27n$ since $R\le n$.
Extend each end segment by $R$ beyond its endpoint. On $(-R,S+R)$,
\[
 z_0'=\sin\vartheta\ge1/\beta>0,\qquad
 |\vartheta^{(j)}|\le C_j R^{-j}\quad (1\le j\le3).
\]
Choose $0<\gamma<1/8$ with $2\gamma C_1\le1/4$. For $|\ell|<2\gamma R$ set
\[
 \varPsi(s,\ell)\coloneqq\varGamma(s)+\ell\boldsymbol{n}(s)=(U_{\mathrm{hor}}(s,\ell),Z_{\mathrm{ht}}(s,\ell)).
\]
Since $|\ell\vartheta'|\le2\gamma C_1\le1/4$, we have
\[
 \frac{\partial \varPsi}{\partial s}=(1-\ell\vartheta')\boldsymbol{T},\qquad \frac{\partial \varPsi}{\partial \ell}=\boldsymbol{n},\qquad
 \frac{\partial Z_{\mathrm{ht}}}{\partial s}=(1-\ell\vartheta')\sin\vartheta\ge\frac{3}{4\beta}>0 .
\]
At fixed height $z$, the offsets satisfying $Z_{\mathrm{ht}}(-R,\ell)<z<Z_{\mathrm{ht}}(S+R,\ell)$
form an interval, possibly empty, since the endpoint heights are affine
in $\ell$. For each such offset there is a unique $s(\ell)$ with $Z_{\mathrm{ht}}(s(\ell),\ell)=z$.
By implicit differentiation,
\[
 \frac{\mathrm d}{\mathrm d\ell}U_{\mathrm{hor}}(s(\ell),\ell)
 =-\frac{\det(\mathrm{D}\varPsi(s,\ell))}{\frac{\partial Z_{\mathrm{ht}}}{\partial s}}=-\frac1{\sin\vartheta}<0 .
\]
Thus $\varPsi$ is injective. The orthogonal columns of $\mathrm{D}\varPsi$ have lengths in
$[3/4,5/4]$, so $\|\mathrm{D}(\varPsi^{-1})\|_{\mathrm{op}}\le4/3$.
Since $\|\mathrm{D}^j\varPsi\|=O(R^{1-j})$ for $1\le j\le3$, differentiating
$\varPsi\circ\varPsi^{-1}=\mathrm{Id}$ twice and three times gives the
same bounds for the inverse.

On $[0,S]$ the horizontal coordinate lies in $[A/5,7A/10]$ up to
an $O(R)$ offset from turns and normals, hence in $(A/10,9A/10)$.
On the initial vertical segment $Z_{\mathrm{ht}}=s$. Thereafter
$(10-2\gamma)R\le Z_{\mathrm{ht}}\le44n+2\gamma R<64n$.

\paragraph{Successive folds.}
Start with $\varPhi_0(u)\coloneqq u$. At step $1\le i\le m_{\mathrm{fold}}$ let
$(U_i^{\mathrm{hor}},Z_i^{\mathrm{ht}})$ be the horizontal and height coordinates
of the planar map at arc length $s$ and normal offset $\ell_i$.
Use the horizontal coordinate as input to the preceding folds and
append the height as the last coordinate. Set
\[
 \varPhi_i(s,\ell_1,\ldots,\ell_i)\coloneqq
 \big(\varPhi_{i-1}(U_i^{\mathrm{hor}}(s,\ell_i),\ell_1,\ldots,\ell_{i-1}),Z_i^{\mathrm{ht}}(s,\ell_i)\big).
\]
Invert $\varPhi_{i-1}$ on the first $i$ coordinates and then invert the
last planar map. This proves injectivity, with the first three derivatives
in both directions $O_d(1)$ since $R_i\ge1$. For $i\ge2$ we have
$U_i^{\mathrm{hor}}>L_{i-1}^{\mathrm{fold}}/10$. By \eqref{eq:fold-size} applied to the preceding fold,
for some absolute $c>0$,
\[
 Z_{i-1}^{\mathrm{ht}}(U_i^{\mathrm{hor}},\ell_{i-1})\ge
 \frac{L_{i-1}^{\mathrm{fold}}R_{i-1}}{10L_{i-2}^{\mathrm{fold}}}-2\gamma R_{i-1}\ge c n.
\]
Thus the fold stays away from earlier faces.

Adjoin the $k_0$ unchanged axes to obtain $\varPhi$. Iterating \eqref{eq:fold-size} with
the tabulated scales gives \eqref{eq:folded-length}.
For one fold, $\beta R_1=n$ and $\beta\to\infty$ by the table.
For two or more folds, $R_{m_{\mathrm{fold}}}=1$ and
\eqref{eq:folded-length} gives $\beta=\Theta_d(n^{d/2-1})$.
In both cases $(n+\beta)/L_{\mathrm{fold}}\to0$.
The last planar map supplies the height, its derivative and the initial
vertical segment.
\end{proof}

We call tube portions without insertions \emph{ordinary}.

\subsection{Residual bounds on ordinary tube portions and rescaling}
\label{app:ordinary-tube}

On ordinary portions, including both ends, we use
\Cref{result:common-folded-coordinates} to bound the first three derivatives
and obtain a lower bound on the residual outside the terminal set.
We then rescale to the unit cube. Appendix~\ref{app:outer-assembly} treats the insertions.

A radial cutoff confines the modification of the background to the tube.

\begin{definition}[Radial cutoff, scalar profile from~\cite{sunbao2026deterministic}]
For $t\in\mathbb R$, put $\varphi(t)\coloneqq1-S_3(2t-1)$.
For $g>0$ and $\boldsymbol{y}\in\mathbb R^{d-1}$, write
\begin{equation}\label{eq:radial-cutoff}
 C_g(\boldsymbol{y})\coloneqq\varphi(\|\boldsymbol{y}\|/g).
\end{equation}
\end{definition}
Thus the radial cutoff $C_g$ equals one up to radius $g/2$ and zero from
radius $g$ onwards. By \eqref{eq:smooth-transition}, the polynomial for $S_3$ on
$[0,1]$ has leading term $35t^4$ at zero. By symmetry, $1-S_3$ vanishes to
order four at $1$. Since $S_3'>0$ on $(0,1)$ and both functions are
constant outside their transition intervals, the endpoint estimates
extend by compactness to all $t\in\mathbb R$. For every such $t$ and $1\le i\le3$,
\begin{equation}\label{eq:cutoff-orders}
 |S_3^{(i)}(t)|=O\bigl(\min\{S_3(t),1-S_3(t)\}^{1-i/4}\bigr),\qquad
 -\varphi'(t)=\Omega\bigl(\min\{\varphi(t),1-\varphi(t)\}^{3/4}\bigr).
\end{equation}
Fix an absolute $c_\varphi>0$ with
$-\varphi'\ge c_\varphi(1-\varphi)^{3/4}$ on $\{\varphi\ge1/4\}$.

Along a moving tube the two longitudinal derivatives may cancel.
The following estimate then supplies a transverse derivative, also
for the insertions in Appendix~\ref{app:recursive-tubes}.
For a function $F$ at a fixed point $\boldsymbol{z}$ write
$\mathrm{D}F[\boldsymbol{v}]$ for $\mathrm{D}F(\boldsymbol{z})[\boldsymbol{v}]$.
The direction $\boldsymbol{v}$ need not be a unit vector.

\begin{lemma}\label{result:cutoff-gradient}
Let $U,V,C$ be differentiable, with $C=\varphi(q)$, and put
$F\coloneqq(1-C)U+CV$. Fix a point where $U>V$ and a direction $\boldsymbol{v}$.
Put $p\coloneqq \mathrm{D}U[\boldsymbol{v}]$ and assume
\[
 \mathrm{D}C[\boldsymbol{v}]=0,\qquad \mathrm{D}V[\boldsymbol{v}]=-1,\qquad p\ge1/2 .
\]
When $0<C<1$, assume that $q$ is differentiable at this point and
that at least one pair $(\boldsymbol{w},a)$, with $\boldsymbol{w}$ a direction and $a>0$, satisfies
\[
 \mathrm{D}V[\boldsymbol{w}]=0,\qquad \mathrm{D}q[\boldsymbol{w}]=1/a,\qquad a|\mathrm{D}U[\boldsymbol{w}]|\le c_\varphi(U-V)/2 .
\]
If $|\mathrm{D}F[\boldsymbol{v}]|<1/8$, or if $C\ge1/4$ and $\mathrm{D}F[\boldsymbol{v}]\ge-1/8$, then
$1/4\le C<1$. In either case, for every pair $(\boldsymbol{w},a)$ with $a>0$
satisfying the three transverse conditions above,
\[
 \mathrm{D}F[\boldsymbol{w}]\ge\frac{c_\varphi}{2}\left(\frac78\right)^{3/4}
              \frac{U-V}{a(1+p)^{3/4}} .
\]
\end{lemma}
\begin{proof}[Proof of \Cref{result:cutoff-gradient}]
Since $\mathrm{D}F[\boldsymbol{v}]=(1-C)(1+p)-1$, both cases give $1-C\ge7/(8(1+p))$.
In the first case $1-C<9/(8(1+p))\le3/4$. Hence $1/4\le C<1$ in
both cases. For any such $(\boldsymbol{w},a)$, use $1-C\le(1-C)^{3/4}$ to obtain
\[
 \mathrm{D}F[\boldsymbol{w}]=(1-C)\mathrm{D}U[\boldsymbol{w}]-(U-V)\varphi'(q)/a
 \ge\frac{c_\varphi}{2}(1-C)^{3/4}\frac{U-V}{a} .
\]
\end{proof}

\paragraph{Background and tube on ordinary portions.}
In strip coordinates $(s,\boldsymbol{y})$ we take $\partial/\partial s$
at fixed $\boldsymbol{y}$ and $\nabla_{\boldsymbol{y}}$ at fixed $s$.
Set $\boldsymbol{X}_*\coloneqq X_{\mathrm{base}}(0)$ on the initial segment.
Let $g>0$ be sufficiently small, possibly tending to zero.
A tilde denotes composition with $\varPhi$, giving the function in strip coordinates.
For $\delta_0,C_{\mathrm{fold}}>0$, $c\ge0$ with $c=0$ for $d=2$, and
$\boldsymbol{\ell}=(\ell_i)_{i=1}^{m_{\mathrm{fold}}}$ put
\[
\begin{gathered}
 \eta_{\mathrm{fold}}(s)\coloneqq S_3\left(\frac{s-2}{C_{\mathrm{fold}}(n+\beta)}\right)
                 S_3\left(\frac{L_{\mathrm{fold}}-2-s}{C_{\mathrm{fold}}(n+\beta)}\right),\qquad
 \omega_{\mathrm{fold}}(\boldsymbol{\ell})\coloneqq\prod_{i=1}^{m_{\mathrm{fold}}}\varphi(|\ell_i|/(\gamma R_i)),\\
 G_0(\boldsymbol{X},z)\coloneqq\beta z+\delta_0(g^2+\|\boldsymbol{X}-\boldsymbol{X}_*\|^2)^{1/2},\qquad
 \widetilde G_0\coloneqq G_0\circ\varPhi,\\
 \widetilde G\coloneqq\widetilde G_0+\eta_{\mathrm{fold}}(s)\omega_{\mathrm{fold}}(\boldsymbol{\ell})
               \big(\beta z_0(s)+c y_1-\widetilde G_0\big).
\end{gathered}
\]
Use the background $G\coloneqq\widetilde G\circ\varPhi^{-1}$ in the folded strip
and $G\coloneqq G_0$ outside.

On each ordinary portion take a constant $H_0$ and put $H\coloneqq H_0-s$ with
$\widetilde G-H=\Theta_d(L_{\mathrm{fold}})$ and $|H_0|=O_d(L_{\mathrm{fold}})$.
For a large fixed $C_*>0$ one may start with $H_0=-C_*L_{\mathrm{fold}}$.
Let $Z(s)\in\mathbb R^{d-1}$ be a $C^3$ transverse center, initially zero, moving only
where $\eta_{\mathrm{fold}}=1$, with $\|Z^{(i)}\|=O_d(g^{1-i})$ for $1\le i\le3$.
Keep its closed $g$-neighborhood inside $\omega_{\mathrm{fold}}=1$ and away from the
end faces of the unchanged axes. Let the final portion start at $s_{\mathrm{end}}$,
with $Z$ constant throughout this portion and $\eta_{\mathrm{fold}}=1$ on $[s_{\mathrm{end}},s_{\mathrm{end}}+1]$.
On each ordinary portion, using its value of $H_0$, set
\begin{equation}
 \widetilde F\coloneqq \widetilde G+(H-\widetilde G)C_g(\boldsymbol{y}-Z(s))(1-S_3(s-s_{\mathrm{end}})).
\label{eq:ordinary-profile}
\end{equation}
Take $F\coloneqq\widetilde F\circ\varPhi^{-1}$ on the tube and $F\coloneqq G$
off it, continuing the initial vertical portion below the bottom.
For a function on a specified region, its support is the closure
in that region of the set where it is nonzero. The closed terminal
set in the physical box is the image under $\varPhi$ of
\begin{equation}\label{eq:closed-terminal-set}
 s_{\mathrm{end}}\le s\le s_{\mathrm{end}}+1,\qquad \|\boldsymbol{y}-Z(s_{\mathrm{end}})\|\le g .
\end{equation}

\begin{lemma}\label{result:ordinary-tube-bounds}
Let $\mathcal{P}$ be the physical box. Fix $\delta_0>0$ sufficiently small,
then $C_{\mathrm{fold}}$ sufficiently large. Given the bound on $\|Z'\|$, fix
$c\ge0$ sufficiently small, with $c=0$ for $d=2$. These choices and the constants in the
bounds on $H_0$, $\widetilde G-H$ and $Z^{(i)}$ for $1\le i\le3$
depend only on $d$.
The following two properties hold for the ordinary portions, including those at both ends.
\begin{enumerate}
\item The restriction of $F$ to each such portion admits a $C^3$ extension to an open neighborhood.
\item There are $C_d,\mu_d>0$, uniform over the scales, $g$ and the atoms,
such that on each ordinary portion, in physical coordinates,
\begin{equation}
 \|\mathrm{D}^i F\|\le C_dL_{\mathrm{fold}} g^{-i}\qquad (1\le i\le3)\label{eq:ordinary-derivatives}
\end{equation}
and $\chi_{F,\mathcal{P}}\ge\mu_d$ at every point of that portion outside the
physical terminal set, the image under $\varPhi$ of \eqref{eq:closed-terminal-set}.
\end{enumerate}
\end{lemma}
\begin{proof}[Proof of \Cref{result:ordinary-tube-bounds}]
The square root in $G_0$ is $1$-Lipschitz in $\boldsymbol{X}$.
By \Cref{result:common-folded-coordinates} (item~\ref{item:fold-map-derivatives}),
fix $M_d>0$ depending only on $d$ such that
$\left\|\frac{\partial\boldsymbol{X}}{\partial s}\right\|\le M_d$ throughout the strip.
Choose $\delta_0>0$ with $\delta_0 M_d\le1/12$ and then take $C_{\mathrm{fold}}$ sufficiently large.
Using \Cref{result:common-folded-coordinates} (items~\ref{item:last-fold-length}
and~\ref{item:fold-height-and-faces}), we obtain
\[
 \begin{gathered}
 \frac{\partial \widetilde G_0}{\partial s}
 \ge \beta\frac{\partial z}{\partial s}-\delta_0\left\|\frac{\partial\boldsymbol{X}}{\partial s}\right\|
 \ge \frac34-\delta_0 M_d\ge\frac23,\\
 |\eta_{\mathrm{fold}}'(\beta z_0+c y_1-\widetilde G_0)|\le C_d
      \frac{\beta R_{m_{\mathrm{fold}}}+n}{C_{\mathrm{fold}}(n+\beta)}
      \le\frac{2C_d}{C_{\mathrm{fold}}},\\
 1/2\le \frac{\partial \widetilde G}{\partial s}\le C_d\beta\quad\text{throughout the strip},\qquad
 \|\nabla_{\boldsymbol{y}}\widetilde G\|\le C_d\beta\quad\text{where }\omega_{\mathrm{fold}}=1 .
 \end{gathered}
\]
Apart from the term with $\eta_{\mathrm{fold}}'$, the derivative
$\frac{\partial \widetilde G}{\partial s}$ is a convex combination of
$\frac{\partial \widetilde G_0}{\partial s}$ and $\beta z_0'$.

The cutoffs are constant near radial origins and match through order three
at the outer edges. The extended folded strip covers the support of $F-G$
near the bottom, and $G$ extends across the other faces. By scaling and
the bounds on $Z$, for $1\le i\le3$,
\[
 \|\mathrm{D}^i(g^2+\|\boldsymbol{X}-\boldsymbol{X}_*\|^2)^{1/2}\|=O_d(g^{1-i}),\qquad
 \|\mathrm{D}^i[C_g(\boldsymbol{y}-Z(s))]\|=O_d(g^{-i}).
\]
The product rule and the bounds for $\varPhi^{-1}$ give \eqref{eq:ordinary-derivatives}.

\paragraph{Descent off the bottom.}
Inside the tube before $s_{\mathrm{end}}$ apply \Cref{result:cutoff-gradient} with
$U=\widetilde G$, $V=H$, $\boldsymbol{v}=(1,Z')$ and $q=\|\boldsymbol{y}-Z(s)\|/g$.
The cutoff $C_{\mathrm{tube}}\coloneqq C_g(\boldsymbol{y}-Z(s))$ is constant along this motion.
When $Z'\ne0$ we have $\widetilde G=\beta z_0+c y_1$ here. Thus
$1/2\le \mathrm{D}\widetilde G(s,\boldsymbol{y})[(1,Z'(s))]\le C_d\beta$ for $c$ sufficiently small,
also when $Z'=0$. For the outward transverse unit direction $\boldsymbol{w}$
where $0<C_{\mathrm{tube}}<1$ we have $a=g$ and
\[
 \frac{g|\mathrm{D}\widetilde G[\boldsymbol{w}]|}{\widetilde G-H}=O_d(g/n),\qquad
 \frac{\widetilde G-H}{g(1+\mathrm{D}\widetilde G[\boldsymbol{v}])^{3/4}}
 =\Omega_d(n\beta^{1/4}/g)
\]
by \eqref{eq:folded-length}. If $|\mathrm{D}\widetilde F[\boldsymbol{v}]|\ge1/8$ use the
decreasing sign of $\boldsymbol{v}$. Otherwise use $-\boldsymbol{w}$.

Off the support of $F-G$, including after the final cutoff, decrease
$\widetilde G$ along negative $s$ within the folded strip, keeping the
unchanged axes fixed. Outside the folded strip use the negative height
direction. These directions are feasible also on the top and side faces where applicable.

\paragraph{Descent at the bottom.}
For $\boldsymbol{y}$ near zero the derivatives $\mathrm{D}X_{\mathrm{base}},(\mathrm{D}X_{\mathrm{base}})^{-1},\mathrm{D}^2X_{\mathrm{base}}$ are uniformly bounded
on a ball of fixed radius. Take $r_d>0$ sufficiently small. For a unit
vector $\boldsymbol{\nu}$ and $0<r\le r_d$, put $\boldsymbol{y}\coloneqq r\boldsymbol{\nu}$. Taylor expansion at zero gives
\[
 \langle X_{\mathrm{base}}(\boldsymbol{y})-\boldsymbol{X}_*,\mathrm{D}X_{\mathrm{base}}(\boldsymbol{y})[\boldsymbol{\nu}]\rangle
 =r\|\mathrm{D}X_{\mathrm{base}}(0)[\boldsymbol{\nu}]\|^2+O_d(r^2)\ge c_d r .
\]
In particular $\|X_{\mathrm{base}}(\boldsymbol{y})-\boldsymbol{X}_*\|=\Theta_d(r)$. The ball image contains a
fixed neighborhood of $\boldsymbol{X}_*$ since its boundary can only come from
the sphere by compactness and local invertibility. Take $g<r_d/4$.

At the bottom $z=s$, $\boldsymbol{X}=X_{\mathrm{base}}(\boldsymbol{y})$ and $Z=0$. For $r\le r_d$ we have
$\frac{\partial \widetilde F}{\partial s}=(1-C_{\mathrm{tube}})(\beta+1)-1$.
Use positive $s$ when $\frac{\partial \widetilde F}{\partial s}<-1/8$.
Otherwise, for $C_{\mathrm{tube}}\ge1/4$ the second case of
\Cref{result:cutoff-gradient} gives the same outward derivative bound.
For $C_{\mathrm{tube}}<1/4$ we have $r\ge g/2$, and the cutoff contributes
nonnegatively to the radial derivative. Hence
\[
 \frac{\partial\widetilde F}{\partial r}\ge\frac{3\delta_0}{4}
 \frac{\langle X_{\mathrm{base}}(\boldsymbol{y})-\boldsymbol{X}_*,\mathrm{D}X_{\mathrm{base}}(\boldsymbol{y})[\boldsymbol{\nu}]\rangle}
 {(g^2+\|X_{\mathrm{base}}(\boldsymbol{y})-\boldsymbol{X}_*\|^2)^{1/2}}\ge c_d .
\]
Use the inward direction. Outside the ball image the horizontal unit direction
toward $\boldsymbol{X}_*$ is feasible by convexity and gives the same bound from $G_0$.

All directions used have bounded physical length. Applying the directional
formula in \Cref{result:taylor-and-residual-estimates} (item~\ref{item:residual-stability-and-directions}) with $\mathcal{R}=\mathcal{P}$ gives
$\chi_{F,\mathcal{P}}\ge\mu_d$ for some $\mu_d>0$ on these portions outside
\eqref{eq:closed-terminal-set}.
\end{proof}

\paragraph{Returning to the unit cube.}
Write the physical box as $\mathcal{P}=\boldsymbol{x}_0+\Lambda\mathcal{Q}_d$ with $\Lambda$ positive diagonal
and smallest and largest entries $m_{\min},m_{\max}$ satisfying $c_d n\le m_{\min}\le m_{\max}\le C_d n$.
Let $\mu_d>0$ depend only on $d$. For $\boldsymbol{x}\in\mathcal{Q}_d$ set
\begin{equation}\label{eq:return-from-fold}
 A_{\mathrm{phys}}(\boldsymbol{x})\coloneqq \boldsymbol{x}_0+\Lambda \boldsymbol{x},\qquad
 f(\boldsymbol{x})\coloneqq\frac{2\epsilon}{m_{\min}\mu_d}F(A_{\mathrm{phys}}(\boldsymbol{x})).
\end{equation}

\begin{lemma}\label{result:folded-box-rescaling}
Suppose the full $C^3$ function $F$ satisfies the third derivative bound
in \eqref{eq:ordinary-derivatives} throughout $\mathcal{P}$ and
$\chi_{F,\mathcal{P}}\ge\mu_d$ outside the physical terminal set,
the image under $\varPhi$ of \eqref{eq:closed-terminal-set}.
Then $f$ in \eqref{eq:return-from-fold} has the following two properties.
\begin{enumerate}
\item\label{item:rescaled-terminal-residual}
For every $\boldsymbol{x}\in\mathcal{Q}_d$ outside the preimage of the terminal set under $A_{\mathrm{phys}}$,
\[
 \chi_f(\boldsymbol{x})\ge\frac{2\epsilon}{\mu_d}\chi_{F,\mathcal{P}}(A_{\mathrm{phys}}(\boldsymbol{x}))\ge2\epsilon .
\]
\item The Hessian satisfies
\begin{equation}\label{eq:folded-smoothness}
 \operatorname{Lip}_{\mathcal{Q}_d}(\nabla^2 f)
 \le\frac{2\epsilon(m_{\max})^3}{m_{\min}\mu_d}\sup_{\mathcal{P}}\|\mathrm{D}^3 F\|
 \le C_d\frac{\epsilon n^2L_{\mathrm{fold}}}{g^3}.
\end{equation}
\end{enumerate}
\end{lemma}
\begin{proof}[Proof of \Cref{result:folded-box-rescaling}]
The map $A_{\mathrm{phys}}$ takes each lower or upper face of $\mathcal{Q}_d$
to the corresponding face of $\mathcal{P}$. By the chain rule, for $1\le i\le d$
the $i$th partial derivative of $F$ at $A_{\mathrm{phys}}(\boldsymbol{x})$ is scaled by
$2\epsilon\Lambda_{ii}/(m_{\min}\mu_d)\ge2\epsilon/\mu_d$.
Since this factor is positive, \eqref{eq:residual-components} gives
the same scaling for the signed residual component. Taking norms
gives the first bound.

By \eqref{eq:return-from-fold}, the third derivative of $f$ has one
factor of $\Lambda$ in each of its three arguments. Integrating along
segments in $\mathcal{Q}_d$ gives the first inequality in \eqref{eq:folded-smoothness}.
The second follows from the assumed third derivative bound and
$c_dn\le m_{\min}\le m_{\max}\le C_dn$.
\end{proof}

\section{Query bounds for \texorpdfstring{$d=2$}{d=2}}
\label{app:planar-bounds}

To prove \Cref{result:planar-search}, we establish termination of the planar
search and bound its expected cost by counting the distinct grid edges read
within each outer or inner call. For \Cref{result:strip-law}, we apply the
adaptive test bound to a walk in a folded strip.

\subsection{Scoring grid edges by selective refinement}
\label{app:edge-scores}

The boundary scans used to prove \Cref{result:planar-search} must detect grid
edges with sufficiently low scores. We use coarse segments to decide where to
refine, then bound the number of fine queries using the initial sample.

Throughout Appendices~\ref{app:edge-scores}--\ref{app:planar-cost},
take $d=2$ and $L,\epsilon>0$ with $\lambda=L\epsilon^{-1}$ sufficiently large.
The scale comparisons hold uniformly over the indicated depths and radii,
with absolute constants and a common absolute threshold for $\lambda$.
Put $f_{\mathrm{norm}}\coloneqq f/\epsilon$. For the initial sample use
\eqref{eq:common-model} with smooth objective $f_{\mathrm{norm}}$,
$\mathcal{R}=\mathcal{Q}_2$, $B=0$ and $M=\lambda$. The target residual is one. Put
\begin{equation}\label{eq:planar-scale}
 \ell_{\lambda}\coloneqq\log\lambda,\qquad n\coloneqq\lambda^{1/3},\qquad
 s_{\mathrm{init}}\coloneqq\lceil n/\ell_{\lambda}^{1/3}\rceil .
\end{equation}

To specify the grid at each target decrease, for $x>0$ put
$\lfloor x\rfloor_2\coloneqq 2^{\lfloor\log_2 x\rfloor}$ and
$h_{\mathrm{pl}}(x)\coloneqq\lfloor (x/\lambda)^{1/3}/2\rfloor_2$. Take
\begin{equation}
\label{eq:planar-grids}
\begin{gathered}
 t_0\coloneqq \ell_{\lambda}^{-1/2},\qquad
 i_{\mathrm{last}}\coloneqq\min\{i\in\mathbb Z_{\ge0}:2^i t_0\ge \ell_{\lambda}^{5/2}\},\qquad
 t\in\{2^i t_0:i\in\mathbb Z,\ 0\le i\le i_{\mathrm{last}}\},\\
 p_{\mathrm{try}}\coloneqq\lfloor n^{-1/12}\rfloor_2,\qquad g\coloneqq p_{\mathrm{try}}^8,\qquad
 h\coloneqq h_{\mathrm{pl}}(g),\qquad H=h_{\mathrm{pl}}(t).
\end{gathered}
\end{equation}
Since $n=\Theta(p_{\mathrm{try}}^{-12})$ and $t,t^{-1}$ are bounded by powers of $\ell_{\lambda}$,
$H/g,h/H\to0$ uniformly over the depths as $\lambda\to\infty$.
Thus $1/g,g/H,H/h$ are positive integers for large $\lambda$.
Tile $\mathcal{Q}_2$ by closed squares of side $g$, called $g$-cells.
For any union $\mathcal{P}$ of these cells use
\[
 \mathcal{E}_{\mathrm{grid}}(\mathcal{P})\coloneqq\{\mathcal{E}\subseteq \mathcal{P}:\mathcal{E}\text{ is a full grid edge and }
                            \mathcal{E}\not\subseteq\partial \mathcal{Q}_2\},\qquad
 g\,\#\mathcal{E}_{\mathrm{grid}}(\mathcal{Q}_2)=2(g^{-1}-1).
\]
List horizontal edges before vertical ones, then lexicographically by
smaller endpoint. For an edge $\mathcal{E}$ and $a\in\{h,H\}$ let $\mathcal I_a(\mathcal{E})$
be its equal subdivision into segments of length $a$ in increasing
coordinate order. For $\mathcal{I}\in\mathcal I_a(\mathcal{E})$ let $\boldsymbol{x}_{\mathcal{I}}$ be its midpoint.

\paragraph{Initial batch.}
Draw $s_{\mathrm{init}}$ independent uniform labels with replacement from
\[
 \{(\mathcal{E},\mathcal{I}):\mathcal{E}\in\mathcal{E}_{\mathrm{grid}}(\mathcal{Q}_2)\text{ and } \mathcal{I}\in\mathcal I_h(\mathcal{E})\}.
\]
Query the sampled midpoints $(\boldsymbol{x}_i)_{i=1}^{s_{\mathrm{init}}}$ in draw order. Put
\[
 \theta_{\mathrm{init}}\coloneqq\min\bigl\{m_{\boldsymbol{x}_i}(\boldsymbol{y}):i\in\{1,\ldots,s_{\mathrm{init}}\}\text{ and }\boldsymbol{y}\in\mathcal{Q}_2\bigr\}.
\]
Keep the representative $\boldsymbol{p}$ from the first draw attaining $\theta_{\mathrm{init}}$.

\paragraph{Segment and edge scores.}
For segments use the same regularized models with $B=0$. Put
\[
 b(\mathcal{I})\coloneqq\min_{\boldsymbol{y}\in \mathcal{I}}m_{\boldsymbol{x}_{\mathcal{I}}}(\boldsymbol{y}),\qquad
 b_{\mathcal{E}}\coloneqq\min_{\mathcal{I}\in\mathcal I_h(\mathcal{E})} b(\mathcal{I}).
\]
Let $\boldsymbol{w}_{\mathcal{E}}$ be the representative attaining $b_{\mathcal{E}}$, breaking ties by
lexicographic order of points and then by segment index.
By \eqref{eq:score-bracket},
\begin{equation}\label{eq:edge-upper-bound}
 \frac{\lambda h^3}{16}\le\frac g{128},\qquad
 f_{\mathrm{norm}}(\boldsymbol{w}_{\mathcal{E}})\le b_{\mathcal{E}}\le f_{\mathrm{norm}}(\boldsymbol{y})+\frac{\lambda h^3}{16}\quad(\boldsymbol{y}\in \mathcal{E}).
\end{equation}
At depth $t$ put
\[
 N_t\coloneqq\#\{(\mathcal{E},\mathcal{I}):\mathcal{E}\in\mathcal{E}_{\mathrm{grid}}(\mathcal{Q}_2),\ \mathcal{I}\in\mathcal I_H(\mathcal{E}),
                  \ \text{and } b(\mathcal{I})\le \theta_{\mathrm{init}}-t/2\}.
\]
Call the $H$-segments counted by $N_t$ eligible, even on unread edges.

\paragraph{Refinement.}
To read $\mathcal{E}$, query its $H$-segment midpoints and then the $h$-segment
midpoints in its eligible segments. Return $(\boldsymbol{w}_{\mathcal{E}},b_{\mathcal{E}})$ if $b_{\mathcal{E}}<\theta_{\mathrm{init}}-t$,
and otherwise record that $b_{\mathcal{E}}\ge \theta_{\mathrm{init}}-t$.

We check that refinement also preserves the prescribed tie rule.

\begin{lemma}\label{result:planar-edge-refinement}
For the common initial sample and the depths in \eqref{eq:planar-grids},
the following two properties hold.
\begin{enumerate}
\item\label{item:planar-edge-read}
At each depth $t$, every $h$-segment contained in an ineligible
$H$-segment has score greater than $\theta_{\mathrm{init}}-t$.
For each $\mathcal{E}\in\mathcal{E}_{\mathrm{grid}}(\mathcal{Q}_2)$, if $b_{\mathcal{E}}<\theta_{\mathrm{init}}-t$,
the refinement procedure returns the same pair
$(\boldsymbol{w}_{\mathcal{E}},b_{\mathcal{E}})$ as a full scan with the prescribed tie rule.
If $b_{\mathcal{E}}\ge\theta_{\mathrm{init}}-t$, the procedure certifies this lower bound.
\item With cached replies, at each depth $t$ the number of coarse queries
is at most $g/H$ per distinct edge read and the total number of fine queries
is at most $(H/h)N_t$. The maximum in the first estimate below ranges
over all depths. The second estimate holds at each depth $t$ with $H=h_{\mathrm{pl}}(t)$.
\begin{equation}\label{eq:refined-segments}
 \mathbb E[\max_t h_{\mathrm{pl}}(t)N_t]\le\frac{g\#\mathcal{E}_{\mathrm{grid}}(\mathcal{Q}_2)}{s_{\mathrm{init}}+1},\qquad
 \frac Hh\,\mathbb E[N_t]\le\frac{C}{s_{\mathrm{init}}gh}.
\end{equation}
\end{enumerate}
\end{lemma}
\begin{proof}[Proof of \Cref{result:planar-edge-refinement}]
Apply \Cref{result:simultaneous-grid-sampling} with $\mathcal{K}=\mathcal{Q}_2$, $s=s_{\mathrm{init}}$,
and $\boldsymbol{x}_{(\mathcal{E},\mathcal{I})}=\boldsymbol{x}_{\mathcal{I}}$. The sample minimum is $\theta_{\mathrm{init}}$. Group all fine labels on each edge by
their containing $H$-segment. The two errors are at most
$\lambda H^3/16$ and $\lambda H^3/2$, respectively, with
$\lambda H^3\le t/8$. Hence $f_{\mathrm{norm}}>\theta_{\mathrm{init}}-3t/4$
on each ineligible segment. By \eqref{eq:score-bracket} each fine score
there is at least the value of $f_{\mathrm{norm}}$ at its representative,
so it exceeds $\theta_{\mathrm{init}}-t$. If $b_{\mathcal{E}}<\theta_{\mathrm{init}}-t$, every
$h$-segment attaining $b_{\mathcal{E}}$ is examined, so the tie rule gives the same
representative. If no examined fine score is below the threshold,
neither is any omitted fine score.

Each edge has $g/H$ coarse segments, each containing $H/h$ of the
$(g/h)\#\mathcal{E}_{\mathrm{grid}}(\mathcal{Q}_2)$ fine labels.
With caching and refinement only in eligible segments, this gives both query counts.
Thus the total fraction in eligible groups at depth $t$ is
$HN_t/(g\#\mathcal{E}_{\mathrm{grid}}(\mathcal{Q}_2))$.
The bound on the expected maximum of these fractions gives the first
inequality in \eqref{eq:refined-segments}. The second follows by fixing $t$
and using $g\#\mathcal{E}_{\mathrm{grid}}(\mathcal{Q}_2)=2(g^{-1}-1)$.
\end{proof}

We next describe how a call uses the edge scores when it adds a penalty to
the objective.
For a nonnegative $B:\mathcal{P}\to\mathbb R$ with $\operatorname{Lip}_{\mathcal{P}}(B)\le1/16$,
put $\varPhi\coloneqq f_{\mathrm{norm}}+B$. For $\mathcal{E}\in\mathcal{E}_{\mathrm{grid}}(\mathcal{P})$,
first score the edge without the penalty. In the finite branch below,
evaluate $B$ at the representative already selected. Set
\begin{equation}\label{eq:penalized-edge}
 \sigma_\varPhi(\mathcal{E})\coloneqq
 \begin{cases}
  b_{\mathcal{E}}+B(\boldsymbol{w}_{\mathcal{E}}),& b_{\mathcal{E}}<\theta_{\mathrm{init}}-t,\\
  +\infty,&b_{\mathcal{E}}\ge \theta_{\mathrm{init}}-t.
 \end{cases}
\end{equation}
For every $z\le \theta_{\mathrm{init}}-t$,
\begin{equation}\label{eq:planar-exclusion}
 \sigma_\varPhi(\mathcal{E})\ge z\quad\Longrightarrow\quad
       \varPhi(\boldsymbol{y})>z-g/8\quad(\boldsymbol{y}\in \mathcal{E}).
\end{equation}
Indeed $\varPhi(\boldsymbol{y})\le z-g/8$ implies by \eqref{eq:edge-upper-bound}
\[
 b_{\mathcal{E}}\le f_{\mathrm{norm}}(\boldsymbol{y})+\frac{\lambda h^3}{16}<\theta_{\mathrm{init}}-t,\qquad
 \sigma_\varPhi(\mathcal{E})\le\varPhi(\boldsymbol{y})+\frac{\lambda h^3}{16}+g/16<z .
\]
The planar search stores candidate pairs $(\boldsymbol{v},b_{\boldsymbol{v}})$ for $f_{\mathrm{norm}}$
on $\mathcal{P}$. The bound $b_{\boldsymbol{v}}\ge f_{\mathrm{norm}}(\boldsymbol{v})$ excludes the penalty and
depends on how $\boldsymbol{v}$ was selected. For an initial bound $b'$ use
\[
 b_{\boldsymbol{v}}\coloneqq\begin{cases}
 b_{\mathcal{E}},&\boldsymbol{v}=\boldsymbol{w}_{\mathcal{E}}\text{ chosen from an edge},\\
 f_{\mathrm{norm}}(\boldsymbol{v}),&\boldsymbol{v}\text{ returned by a finishing procedure},\\
 b',&\boldsymbol{v}\text{ selected initially with bound }b',
 \end{cases}
  \qquad\widehat\varPhi(\boldsymbol{v},b_{\boldsymbol{v}})\coloneqq b_{\boldsymbol{v}}+B(\boldsymbol{v}).
\]
Thus $\widehat\varPhi(\boldsymbol{v},b_{\boldsymbol{v}})\ge\varPhi(\boldsymbol{v})$. The edge pairs $(\boldsymbol{w}_{\mathcal{E}},b_{\mathcal{E}})$ stay
fixed, with $\widehat\varPhi(\boldsymbol{w}_{\mathcal{E}},b_{\mathcal{E}})=\sigma_\varPhi(\mathcal{E})$ when $b_{\mathcal{E}}<\theta_{\mathrm{init}}-t$.

\subsection{Outer and inner calls in the planar search}
\label{app:two-searches}
We describe how an outer step starts an inner call near the prediction line
and when a report from that call leads to an outer boundary scan.
Appendix~\ref{app:planar-returns} verifies the returns and termination.

A side of a subrectangle is \emph{new} if its fixed coordinate lies strictly
between the corresponding endpoints of the ambient rectangle. For the initial
cut and the outer call, the ambient rectangle is $\mathcal{Q}_2$. For an
inner call, it is the rectangle opened by the outer step.

\subsubsection*{Planar search}
\emph{Input.} Take $d=2$, $L,\epsilon>0$ with $\lambda$ sufficiently large and access to
$\operatorname{Oracle}_f$ for $f\in\mathcal F_{2,L}$. Use the normalization, depths and grids
of Appendix~\ref{app:edge-scores}.

\emph{Output.} A queried $\boldsymbol{w}\in\mathcal Q_2$ with
$\chi_{f_{\mathrm{norm}},\mathcal Q_2}(\boldsymbol{w})\le1$.

\emph{Queries.} Use \Cref{result:complexity-normalization} (item~\ref{item:normalized-function-and-oracle}) for queries to
$f_{\mathrm{norm}}$ and the rule in Section~\ref{sec:sampling-components-and-descent}
for draws.
Whenever an edge is read at depth $t$, use the refinement rule of
Appendix~\ref{app:edge-scores}, reusing oracle replies. Compute segment
scores with $B=0$ and apply \eqref{eq:penalized-edge} with the current
penalty. The infinite branch requires no representative.

\emph{Enclosing box for finishing.}
For each application of \Cref{result:finishing-cuts}, use the smallest axis-parallel box
containing the search region and fix $\ell_{\mathrm{init}}$ at its initial longest side
length. Keep the ambient box for the residual test unchanged.

\emph{Initialization.} Draw the initial batch of Appendix~\ref{app:edge-scores}
once and keep its threshold and representative.
With the initial candidate pair $(\boldsymbol{p},\theta_{\mathrm{init}})$ take $\mathcal{D}_{\mathrm{init}}\coloneqq \mathcal{Q}_2\cap(\boldsymbol{p}+[-16t_0,16t_0]^2)$.
Put $\delta\coloneqq(t_0/\lambda)^{1/3}$. Subdivide each new side
into the fewest equal pieces of length at most $\delta$. Use the cut of
Appendix~\ref{app:artificial-faces} with the piece midpoints,
model domain $\mathcal{Q}_2$, $\beta=t_0$ and objective $f_{\mathrm{norm}}$.
If the least model score is at most $\theta_{\mathrm{init}}-t_0$, enter depth $t_0$ with the returned pair.
Otherwise apply \Cref{result:finishing-cuts} in $\mathcal{Q}_2$ on $\mathcal{D}_{\mathrm{init}}$,
starting from $(\boldsymbol{p},\theta_{\mathrm{init}})$ with added penalty
$\|\boldsymbol{y}-\boldsymbol{p}\|/8$ at $\boldsymbol y$ and $\tau=1$, and return the resulting point.
The same applies if the list is empty.

\emph{Outer and inner calls.}
Start each nonterminal depth with the outer search at the incoming pair.
Each call fixes an ambient box $\mathcal{P}$, an objective $\varPhi=f_{\mathrm{norm}}+B$, a closed
search strip $\mathcal{W}\subseteq \mathcal{P}$ containing the incoming point, a number $m$
of edge draws and a radius $r$. For models formed on this ambient box take
$\mathcal{R}=\mathcal{P}$ and $M=\lambda$. Success in $\mathcal{P}$ means returning a queried
point in $\mathcal P$ with $\chi_{f_{\mathrm{norm}},\mathcal{P}}\le1$ and $\varPhi$-value at most
the bound chosen for the starting point during initialization of this call.
An inner call can also return a report.

At depth $t<2^{i_{\mathrm{last}}} t_0$ start with $b_{\boldsymbol{v}}\le \theta_{\mathrm{init}}-t$. The goal is success
in $\mathcal{Q}_2$ or a candidate pair with $b_{\boldsymbol{v}}\le \theta_{\mathrm{init}}-2t$ for the next depth.
Set
\[
 u\coloneqq t/\ell_{\lambda}^{1/4},\qquad
 \theta_{\mathrm{strip}}\coloneqq\frac{1}{\ell_{\lambda}^{1/2}u(1+u)^3}.
\]
In the table, $\mathcal{D}$, $\varPsi$ and
$\mathcal{W}_{\mathrm{in}}$ are the rectangle, objective and search strip supplied by the
outer step in item~\ref{item:open-rectangle} below. Write $R$ and $r_{\mathrm{in}}$
for the outer and inner radii, respectively.
\[
\begin{array}{c|ccccc}
 & \mathcal{P}&\varPhi&\mathcal{W}&m&r\\ \hline
 \text{outer}& \mathcal{Q}_2&f_{\mathrm{norm}}&\mathcal{Q}_2&0&R\in[p_{\mathrm{try}}^3,p_{\mathrm{try}}^2]\\
 \text{inner}& \mathcal{D}&\varPsi&\mathcal{W}_{\mathrm{in}}&
   \lceil(R/g)(\theta_{\mathrm{strip}}/\ell_{\lambda})^{1/3}\rceil&
   r_{\mathrm{in}}\in[p_{\mathrm{try}}^7,p_{\mathrm{try}}^6]
\end{array}
\]

\emph{Initialization of a call.}
For every $\mathcal{E}\in\mathcal{E}_{\mathrm{grid}}(\mathcal{P})$, define the score used for sampling
and retention by restricting \eqref{eq:penalized-edge} to representatives in $\mathcal{W}$,
\[
 s_{\mathcal{W}}(\mathcal{E})\coloneqq
 \begin{cases}
  \sigma_\varPhi(\mathcal{E}),&\sigma_\varPhi(\mathcal{E})<+\infty\text{ and }\boldsymbol{w}_{\mathcal{E}}\in \mathcal{W},\\
  +\infty,&\text{otherwise}.
 \end{cases}
\]
Let $(\boldsymbol{v}_{\mathrm{start}},b_{\boldsymbol{v}_{\mathrm{start}}})$ be the incoming candidate pair.
From the list $\mathcal{E}_{\mathcal{W}}\coloneqq\{\mathcal{E}\in\mathcal{E}_{\mathrm{grid}}(\mathcal{P}):\mathcal{E}\cap \mathcal{W}\ne\varnothing\}$
draw $m$ independent uniform edges with replacement if the list is nonempty.
Otherwise make no draws. Put
$b_0\coloneqq\min\{\widehat\varPhi(\boldsymbol{v}_{\mathrm{start}},b_{\boldsymbol{v}_{\mathrm{start}}}),\min_{\mathrm{batch}}s_{\mathcal{W}}(\mathcal{E})\}$,
with empty minimum $+\infty$. Keep the incoming pair if it attains $b_0$, even in a tie.
Otherwise take $(\boldsymbol{w}_{\mathcal{E}},b_{\mathcal{E}})$ from the first draw attaining $b_0$.
Write $b_{0,\mathrm{out}}$ and $b_{0,\mathrm{in}}$ for $b_0$ in the outer and
inner calls. Denote the selected starting point by $\boldsymbol{v}_0$, so
$\widehat\varPhi(\boldsymbol{v}_0,b_{\boldsymbol{v}_0})=b_0\le \theta_{\mathrm{init}}-t$.
We use $\boldsymbol v_0$ and $b_0$ to decide which cells to retain.

\begin{definition}[Retained cells]
For this call, the selected starting point $\boldsymbol v_0$, the upper bound
$b_0$ on $\varPhi(\boldsymbol v_0)$, the strip $\mathcal W$ and the scores $s_{\mathcal W}$ are fixed.
A $g$-cell $\mathcal C\subseteq\mathcal P$ is \emph{retained} if
\begin{equation}\label{eq:planar-retention}
 \boldsymbol{v}_0\in \mathcal{C}\qquad\text{or}\qquad
 \min_{\mathcal{E}\in\mathcal{E}_{\mathrm{grid}}(\mathcal{C})}s_{\mathcal{W}}(\mathcal{E})<b_0 .
\end{equation}
\end{definition}

This fixes the retained family without testing every cell.

\emph{Radius selection.} Draw the radius
independently and uniformly from the $1+\log_2(1/p_{\mathrm{try}})=\Theta(\ell_{\lambda})$
dyadic powers in its interval. Use one $R$ throughout the depth
and a fresh $r_{\mathrm{in}}$ for each inner call. Then $r/g$ is an integer and,
as $\lambda\to\infty$, uniformly over the nonterminal depths and radii,
\[
 \max\left\{\frac g{r_{\mathrm{in}}},\frac {r_{\mathrm{in}}}R,\frac Rt,\frac g{\theta_{\mathrm{strip}} R}\right\}\to0 .
\]

\emph{Reporting rule.} After initialization the inner call checks every edge it reads,
including cache hits during membership tests, enumeration and scans.
For reports, use $\sigma_\varPhi$ without the strip restriction defining
$s_{\mathcal W}$. Before using the edge for membership or acceptance,
test in order
\begin{equation}\label{eq:outside-report}
 \sigma_\varPhi(\mathcal{E})<b_0,\qquad \boldsymbol{w}_{\mathcal{E}}\notin \mathcal{W} .
\end{equation}
A score of $+\infty$ fails the first test without requiring a
representative. At the first edge meeting both tests, end the inner
call and report $(\boldsymbol w_{\mathcal E},b_{\mathcal E})$ and the
candidate pair at the beginning of the step. In the absence of a
report a membership test for $\mathcal C$ reads every edge of
$\mathcal{E}_{\mathrm{grid}}(\mathcal{C})$ in order. The outer search cannot report since $\mathcal{W}=\mathcal{Q}_2$.

\emph{Finishing rule for a call.}
In either of the following cases apply \Cref{result:finishing-cuts} in $\mathcal{P}$ with $\tau=1$.
For a completed enumeration from $(\boldsymbol{z},b_{\boldsymbol{z}})$, let $\mathcal U$ be the
union of the component cells and all $g$-cells in $\mathcal P$ intersecting them.
For enumeration use $\mathcal{U}$, objective $\varPhi+\|\cdot-\boldsymbol{z}\|/8$ and pair
$(\boldsymbol{z},\widehat\varPhi(\boldsymbol{z},b_{\boldsymbol{z}}))$.

For a scan of a rectangle $\mathcal D$ opened at $\boldsymbol v$ with objective
$\varPsi$ and scan pair $(\boldsymbol y,b_{\boldsymbol y})$, put
$\widehat\varPsi(\boldsymbol{y},b_{\boldsymbol{y}})\coloneqq\widehat\varPhi(\boldsymbol{y},b_{\boldsymbol{y}})+\|\boldsymbol{y}-\boldsymbol{v}\|/16$.
If the scan exhausts its list, use $\mathcal{D}$, objective $\varPsi$
and pair $(\boldsymbol{y},\widehat\varPsi(\boldsymbol{y},b_{\boldsymbol{y}}))$.
In either case return the point to the outer search for an inner
call and as the output for an outer call.

\emph{Steps at a nonterminal depth.}
Initially $\boldsymbol{v}=\boldsymbol{v}_0$ with its stored upper bound and there is no preceding
point $\boldsymbol{x}$. At each new current point, first check $b_{\boldsymbol{v}}\le \theta_{\mathrm{init}}-2t$.
If so, end all searches of this depth and pass the candidate pair to depth $2t$.
Otherwise perform the following operations in order.
\begin{enumerate}
\item \textbf{Enumeration attempt.}\label{item:planar-attempt}
Toss a fresh coin. With probability $p_{\mathrm{try}}$ attempt
enumeration of the component of the first retained cell containing $\boldsymbol{v}$.
Test the at most four containing cells in lexicographic index order until
a retained one is found.
Use \Cref{result:cell-component-enumeration} with cap $r/g$ and
the retention rule \eqref{eq:planar-retention}.
If enumeration completes, finish on $\mathcal U$ as specified above.
If the cap is exceeded or no attempt was made, continue.

\item \textbf{Rectangle and inner search.}\label{item:open-rectangle}
At either level, use the current $\boldsymbol{v}$ and coordinatewise floor to set
\begin{equation}\label{eq:scan-rectangle}
 \mathcal{D}\coloneqq \mathcal{P}\cap\bigl(r\lfloor \boldsymbol{v}/r\rfloor+[-4r,5r]^2\bigr),\qquad
 \varPsi(\boldsymbol{z})\coloneqq\varPhi(\boldsymbol{z})+\|\boldsymbol{z}-\boldsymbol{v}\|/16\quad(\boldsymbol{z}\in \mathcal{P}).
\end{equation}
Both $\mathcal{P}$ and $\mathcal{D}$ are unions of $g$-cells. Use the preceding point of
this call to define the prediction line
\[
 \mathcal{L}_{\mathrm{pred}}\coloneqq\begin{cases}
 \boldsymbol{x}+\mathbb{R}(\boldsymbol{v}-\boldsymbol{x}),&\boldsymbol{x}\text{ present},\\
 \boldsymbol{v}+\mathbb{R}(1,0),&\boldsymbol{x}\text{ absent}.
 \end{cases}
\]
\emph{In an inner step,} $\varPsi$ includes a second distance penalty for the
scan. Take $\boldsymbol{y}=\boldsymbol{v}$ with the same pair and proceed to the scan.

\emph{In an outer step,} keep the current pair, rectangle, objective and
prediction line fixed during the inner call. Denote them here by
$(\boldsymbol{v}_{\mathrm{out}},b_{\boldsymbol{v}_{\mathrm{out}}})$, $\mathcal{D}_{\mathrm{out}}$, $\varPsi_{\mathrm{out}}$ and
$\mathcal{L}_{\mathrm{pred,out}}$. Start the inner search from this pair with
ambient box $\mathcal{D}_{\mathrm{out}}$, objective $\varPsi_{\mathrm{out}}$ and strip
\[
 \mathcal{W}_{\mathrm{in}}\coloneqq\{\boldsymbol{z}\in \mathcal{D}_{\mathrm{out}}:
             \operatorname{dist}(\boldsymbol{z},\mathcal{L}_{\mathrm{pred,out}})\le\theta_{\mathrm{strip}} R\}.
\]
Advancing the depth ends both calls.

\emph{If the inner search succeeds}
at $\boldsymbol{w}$ off the new sides of $\mathcal{D}_{\mathrm{out}}$ in $\mathcal{P}$, return $\boldsymbol{w}$ with
success in $\mathcal{P}$. For success on a new side take $(\boldsymbol{w},b_{\boldsymbol{w}})=(\boldsymbol{w},f_{\mathrm{norm}}(\boldsymbol{w}))$
and go to the update.

\emph{An inner report} gives two pairs $(\boldsymbol{p}',b_{\mathcal E})$ and
$(\boldsymbol y,b_{\boldsymbol y})$. Use the first pair only for an extra
enumeration attempt, with a fresh coin as in item~\ref{item:planar-attempt}.
If the outer call continues, use the second pair, from the start of
the reporting inner step, to set the comparison bound for the scan.
Keep the original outer rectangle, objective and prediction line fixed.

\item \textbf{Boundary scan.}\label{item:scan-edges}
For sets $\mathcal{S},\mathcal{T}$ use $\operatorname{dist}(\mathcal{S},\mathcal{T})\coloneqq
\inf_{\boldsymbol{z}\in \mathcal{S},\boldsymbol{z}'\in \mathcal{T}}\|\boldsymbol{z}-\boldsymbol{z}'\|$, with $\inf\varnothing=+\infty$.
Order the full grid edges $\mathcal{E}$ on the new sides of $\mathcal{D}$ in $\mathcal{P}$ by
increasing $\operatorname{dist}(\mathcal{E},\mathcal{L}_{\mathrm{pred}})$, breaking ties by
edge index. This distance is zero if the signed endpoint distances
straddle zero or one vanishes, and otherwise is the smaller absolute
distance. Read in this order, checking \eqref{eq:outside-report} first.
Accept the first edge satisfying
\begin{equation}
 \sigma_\varPhi(\mathcal{E})\le\widehat\varPsi(\boldsymbol{y},b_{\boldsymbol{y}})-r/8
\label{eq:scan-accept}
\end{equation}
and take $(\boldsymbol{w},b_{\boldsymbol{w}})=(\boldsymbol{w}_{\mathcal{E}},b_{\mathcal{E}})$. If the scan exhausts its list without
accepting an edge, including when the list is empty, finish on $\mathcal{D}$.

\item \textbf{Update.}\label{item:planar-move}
Replace $(\boldsymbol{x},\boldsymbol{v})$ by $(\boldsymbol{v},\boldsymbol{w})$, carry $b_{\boldsymbol{w}}$
and start the next step by checking whether to advance the depth.
\end{enumerate}

\emph{Last depth.}
At $t=2^{i_{\mathrm{last}}}t_0$, use the pair passed to this depth as
$(\boldsymbol v_0,b_{\boldsymbol v_0})$ and set $b_0\coloneqq b_{\boldsymbol v_0}$.
Use the outer retention rule with $\mathcal P=\mathcal W=\mathcal Q_2$
and $\varPhi=f_{\mathrm{norm}}$. Starting from the first retained cell
containing $\boldsymbol v_0$, enumerate its component without a cap and
finish on its union with its neighbors. This step uses neither a
radius draw nor an enumeration coin.

\subsection{Return conditions and termination of the planar search}
\label{app:planar-returns}

We check the stopping rules of Appendix~\ref{app:two-searches} and
show that each update preserves the bound on the objective at the current candidate point.
A bound on the total length of the moves then proves termination
and will also control the query count for scans. Fix a nonterminal depth $t$.
For a finite initial segment of the run at this depth, let $N_{\mathrm{in}}$ count inner calls
and, for $1\le j\le N_{\mathrm{in}}$, let $r_{\mathrm{in},j},M_j$ denote
their radii and step counts. An interrupted step still counts toward $M_j$.
We count a move each time a call executes the update in
item~\ref{item:planar-move} of the nonterminal steps in
Appendix~\ref{app:two-searches}. Let $L_{\mathrm{move}}$ be the sum over
these moves in the segment, counting the radius of the updating call once per
move.

\begin{lemma}\label{result:planar-returns-and-length}
The planar search has the following three properties.
\begin{enumerate}[beginpenalty=10000]
\item In each active call at a nonterminal depth, the current candidate
pair $(\boldsymbol v,b_{\boldsymbol v})$ stored by that call satisfies
\begin{equation}\label{eq:planar-current}
 \boldsymbol{v}\in \mathcal{W},\qquad \boldsymbol{v}\text{ belongs to a retained cell},\qquad
 \varPhi(\boldsymbol{v})\le\widehat\varPhi(\boldsymbol{v},b_{\boldsymbol{v}})\le b_0\le \theta_{\mathrm{init}}-t .
\end{equation}
\item For every finite initial segment of the run at a nonterminal depth, we have
\begin{equation}\label{eq:planar-total-length}
\begin{gathered}
 L_{\mathrm{move}}\le8t+R,\qquad N_{\mathrm{in}}R\le8t+R,\\
 N_{\mathrm{in}}R+\sum_{j=1}^{N_{\mathrm{in}}} r_{\mathrm{in},j}M_j\le L_{\mathrm{move}}+(N_{\mathrm{in}}+1)R\le16t+3R .
\end{gathered}
\end{equation}
\item\label{item:planar-termination-and-return}
For every seed, the full planar search terminates and returns a queried point
$\boldsymbol{w}$ with $\chi_{f_{\mathrm{norm}},\mathcal{Q}_2}(\boldsymbol{w})\le1$.
\end{enumerate}
\end{lemma}
\begin{proof}[Proof of \Cref{result:planar-returns-and-length}]
For the initial cut of Appendix~\ref{app:two-searches}, suppose the
least model score exceeds $\theta_{\mathrm{init}}-t_0$, including an empty list.
Then for $\boldsymbol{y}\in\partial_{\mathcal{Q}_2} \mathcal{D}_{\mathrm{init}}$,
\[
 f_{\mathrm{norm}}(\boldsymbol{y})+\|\boldsymbol{y}-\boldsymbol{p}\|/8>\theta_{\mathrm{init}}-t_0-\lambda\delta^3/2+2t_0>\theta_{\mathrm{init}} .
\]
This justifies the call to \Cref{result:finishing-cuts} on $\mathcal D_{\mathrm{init}}$.
Since $\ell_{\mathrm{init}}\le32t_0$, the initial query count including the sample is
$O(s_{\mathrm{init}}+1+nt_0^{2/3})=O(s_{\mathrm{init}})$.

Equation~\eqref{eq:planar-current} holds initially. In
\eqref{eq:scan-rectangle} each new side is
at least $4r$ from $\boldsymbol{v}$ and $\|\boldsymbol{z}-\boldsymbol{v}\|\le5\sqrt2 r<8r$ for $\boldsymbol{z}\in \mathcal{D}$.

\paragraph{A completed enumeration.}
Suppose enumeration starts from $(\boldsymbol{z},b_{\boldsymbol{z}})$ with $\widehat\varPhi(\boldsymbol{z},b_{\boldsymbol{z}})\le b_0$
and $\boldsymbol{z}$ in a retained cell.
For the enlarged union $\mathcal U$ in Appendix~\ref{app:two-searches},
let $s$ count only the cells of the enumerated component.
Use $\operatorname{diam}_\infty \mathcal{U}\coloneqq\sup_{\boldsymbol{x},\boldsymbol{y}\in \mathcal{U}}\|\boldsymbol{x}-\boldsymbol{y}\|_\infty$,
and take the distance to the empty set to be $+\infty$.
By connectivity and inclusion of all neighbors, including corner contacts,
\[
 \operatorname{diam}_{\infty} \mathcal{U}\le g(s+2),\qquad
 \operatorname{dist}(\boldsymbol{z},\partial_{\mathcal{P}} \mathcal{U})\ge g
\]
with the distance bound vacuous for an empty boundary. Indeed any boundary point belongs to
a cell of $\mathcal{U}$ and an omitted cell by the closed cover. The former is
a rejected neighbor, since no component cell meets an omitted cell.
A coordinate separating these cells gives a grid edge of the neighbor
through the point in $\mathcal{E}_{\mathrm{grid}}(\mathcal{P})$, also for corner contacts.

On any such edge $\sigma_\varPhi(\mathcal{E})\ge b_0$ by rejection of the neighbor
and absence of an inner report. From \eqref{eq:planar-exclusion} it follows that
\[
 \varPhi(\boldsymbol{y})+\|\boldsymbol{y}-\boldsymbol{z}\|/8>b_0-g/8+g/8\ge\widehat\varPhi(\boldsymbol{z},b_{\boldsymbol{z}})
           \qquad(\boldsymbol{y}\in\partial_{\mathcal{P}} \mathcal{U}).
\]

\paragraph{A scan that exhausts its list.}
The inner call starts with the current outer upper bound. For either scan
$\widehat\varPsi(\boldsymbol{y},b_{\boldsymbol{y}})\le\widehat\varPhi(\boldsymbol{v},b_{\boldsymbol{v}})\le \theta_{\mathrm{init}}-t$. If the scan exhausts its list,
\eqref{eq:planar-exclusion} gives
\[
 \varPsi(\boldsymbol{z})>\widehat\varPsi(\boldsymbol{y},b_{\boldsymbol{y}})-r/8-g/8+4r/16>\widehat\varPsi(\boldsymbol{y},b_{\boldsymbol{y}})
       \qquad(\boldsymbol{z}\in\partial_{\mathcal{P}} \mathcal{D}).
\]

\paragraph{Common finishing step.}
The two strict boundary inequalities above justify the respective
applications of \Cref{result:finishing-cuts} in $\mathcal P$ with $\tau=1$.
The total penalty has Lipschitz constant
at most $3/16$. Thus the returned point is queried, has $\chi_{f_{\mathrm{norm}},\mathcal{P}}\le1$
and has $\varPhi$-value at most the respective starting bound.
At a nonterminal depth the enumeration cap gives $s\le r/g$.
For $\mathcal U$ the diameter bound gives $\ell_{\mathrm{init}}\le g(s+2)$.
For $\mathcal D$, \eqref{eq:scan-rectangle} gives $\ell_{\mathrm{init}}\le9r$.
Thus either finish costs $O(1+nr^{2/3})$ queries.

\paragraph{Inner returns and moves.}
Let $\boldsymbol{v}$ be the current outer point and $\varPsi$ the inner objective.
For the two pairs $(\boldsymbol{p}',b_{\mathcal{E}})$ and $(\boldsymbol{y},b_{\boldsymbol{y}})$ in an inner report,
\[
 b_{\mathcal{E}}\le\sigma_\varPsi(\mathcal{E})<b_{0,\mathrm{in}}\le b_{\boldsymbol{v}}\le b_{0,\mathrm{out}}.
\]
Thus $\boldsymbol{p}'$ belongs to a retained outer cell. The extra opportunity to
attempt enumeration at $\boldsymbol{p}'$ either gives success in $\mathcal{Q}_2$ or leaves
the upper bound $\widehat\varPsi(\boldsymbol{y},b_{\boldsymbol{y}})$ for the outer scan unchanged.

For an inner return with success in $\mathcal{D}$ at $\boldsymbol{w}$, let $(\boldsymbol{z},b_{\boldsymbol{z}})$ be the last
inner candidate pair. The finishing inequalities give
$\varPsi(\boldsymbol{w})\le\widehat\varPsi(\boldsymbol{z},b_{\boldsymbol{z}})=b_{\boldsymbol{z}}+\|\boldsymbol{z}-\boldsymbol{v}\|/16$.
Off the new sides, $N_{\mathcal{D}}(\boldsymbol{w})=N_{\mathcal{P}}(\boldsymbol{w})$,
so success in $\mathcal D$ gives success in the outer box $\mathcal P$.
On a new side the distance penalty
gives, for every grid edge $\mathcal{E}$ on this side containing $\boldsymbol{w}$,
\[
 f_{\mathrm{norm}}(\boldsymbol{w})\le \widehat\varPsi(\boldsymbol{z},b_{\boldsymbol{z}})-R/4,\qquad
 b_{\mathcal{E}}\le f_{\mathrm{norm}}(\boldsymbol{w})+\frac{\lambda h^3}{16}<b_{0,\mathrm{out}}.
\]
Thus $\boldsymbol{w}$ lies in a retained outer cell and can serve as the next outer point. If a scan accepts an edge $\mathcal{E}$,
its representative $\boldsymbol{w}$ belongs to $\mathcal{W}$ by the report rule, and by \eqref{eq:scan-accept},
\[
 \widehat\varPhi(\boldsymbol{w},b_{\boldsymbol{w}})=\sigma_\varPhi(\mathcal{E})\le\widehat\varPsi(\boldsymbol{y},b_{\boldsymbol{y}})-r/8<b_0 .
\]
Hence \eqref{eq:planar-retention} applies. This proves
\eqref{eq:planar-current} by induction on the steps, first for an inner call
from any valid start and then for the outer call.

\paragraph{Length of a run at depth $t$.}
Track the stored upper bound on the objective in time order. Entry into
the inner call adds zero penalty and initialization cannot increase the bound.
An inner report leaves it unchanged. For each move its decrease is at least
\[
 \begin{cases}
 r_{\mathrm{in},j}/8,&\text{inner scan in call }j,\\
 R/8,&\text{outer scan from the last inner bound},\\
 R/4,&\text{removing the penalty on a new side}.
 \end{cases}
\]
Each continuing step starts with bound at least $b_{\boldsymbol{v}}>\theta_{\mathrm{init}}-2t$. Since the
initial bound is at most $\theta_{\mathrm{init}}-t$, all moves except possibly the last
use at most $8t$ in radii. Before the $N_{\mathrm{in}}$th inner start, if $N_{\mathrm{in}}>0$,
there have been $N_{\mathrm{in}}-1$ outer moves and the bound is still above $\theta_{\mathrm{init}}-2t$.
Thus $L_{\mathrm{move}}\le8t+R$ and $N_{\mathrm{in}}R\le8t+R$. Each inner call has at most one step
without a move. Consequently
\[
 N_{\mathrm{in}}R+\sum_{j=1}^{N_{\mathrm{in}}} r_{\mathrm{in},j} M_j
 \le N_{\mathrm{in}}R+L_{\mathrm{move}}-(N_{\mathrm{in}}-1)R+\sum_{j=1}^{N_{\mathrm{in}}} r_{\mathrm{in},j}\le L_{\mathrm{move}}+(N_{\mathrm{in}}+1)R .
\]
This proves \eqref{eq:planar-total-length}, including $N_{\mathrm{in}}=0$.
All individual operations are finite, and the radii have a positive
lower bound at fixed $\lambda$. Hence every nonterminal depth ends.
At the last depth the enumeration is uncapped and the grid finite,
so the completed enumeration gives the same return guarantee.
Every final return is queried and has $\chi_{f_{\mathrm{norm}},\mathcal{Q}_2}\le1$.
\end{proof}

\paragraph{Query count at the last depth.}
We now turn to \Cref{result:planar-search}
(item~\ref{item:planar-expected-queries}). We first estimate the size of the
retained outer family at every depth, for use both at the last depth and in
Appendix~\ref{app:planar-cost}.
For any depth let $B_{\mathrm{out}}(t)$ be $g$ times the number of retained outer cells,
zero at an unvisited depth. For each retained outer cell not containing
$\boldsymbol{v}_0$, some grid edge $\mathcal{E}$ satisfies $s_{\mathcal{W}}(\mathcal{E})<b_0$.
By \eqref{eq:penalized-edge} this requires $b_{\mathcal{E}}<\theta_{\mathrm{init}}-t$,
so the edge contains an eligible $H$-segment by
\Cref{result:planar-edge-refinement} (item~\ref{item:planar-edge-read}).
Thus by \eqref{eq:refined-segments},
\begin{equation}\label{eq:outer-retained-length}
 B_{\mathrm{out}}(t)\le g(4+2N_t),\qquad \mathbb E[B_{\mathrm{out}}(t)]=O(1/(s_{\mathrm{init}}H)).
\end{equation}
At the last depth $H=\Theta(\ell_{\lambda}^{5/6}/n)$ and $\mathbb E[B_{\mathrm{out}}(t)]=O(\ell_{\lambda}^{-1/2})$.
If this depth is reached, $gs\le B_{\mathrm{out}}(t)$ for the enumerated
component, so $\ell_{\mathrm{init}}\le B_{\mathrm{out}}(t)+2g$.
Counting coarse queries and finishing by \Cref{result:finishing-cuts},
the expected query count beyond fine queries is
\[
 O\left(1+\frac{\mathbb E[B_{\mathrm{out}}(t)]}{H}
           +n(\mathbb E[B_{\mathrm{out}}(t)]+2g)^{2/3}\right)=O(s_{\mathrm{init}}),
\]
by concavity.

\subsection{Counting distinct grid edges across repeated scans}

\label{app:planar-geometry}
For \Cref{result:planar-search} (item~\ref{item:planar-expected-queries}),
we bound the number of distinct edges read over repeated visits to an
$r$-square using deviations from a line, then sum over scales.
For the retained $g$-cells $\mathcal{C}_{\mathrm{ret}}$ of one call, put
$B_{\mathrm{ret}}(\mathcal{C}_{\mathrm{ret}})\coloneqq g\#\mathcal{C}_{\mathrm{ret}}$. Write $\mathcal{C}_{\mathrm{ret},i}$ for the
connected components of the cell intersection graph, $s_i\coloneqq\#\mathcal{C}_{\mathrm{ret},i}$ and $\boldsymbol{p}_{\mathcal{C}}$
for the center of $\mathcal{C}$. At a dyadic scale $r\ge10g$ call component $i$
small if $s_i\le r/g$ and large otherwise. Write $\boldsymbol{p}_{\mathcal{B}}$ for the center
of an $r$-square $\mathcal{B}$.
Define
\[
\begin{gathered}
 \mathcal{Z}_r\coloneqq\{\boldsymbol{p}_{\mathcal{C}}:\mathcal{C}\in\mathcal{C}_{\mathrm{ret},i}\text{ for some }i
                           \text{ with }s_i>r/g\},\\
 \mathcal G_r\coloneqq\{r\boldsymbol{j}+[0,r]^2:\boldsymbol{j}\in\mathbb{Z}^2\},\qquad
 \mathcal{G}^{\mathrm{near}}_r\coloneqq
 \{\mathcal{B}\in\mathcal G_r:\operatorname{dist}(\mathcal{B},\mathcal{Z}_r)\le2g\}.
\end{gathered}
\]
Thus $\mathcal{G}^{\mathrm{near}}_r=\varnothing$ whenever $\mathcal{Z}_r=\varnothing$.
For each $\mathcal{B}\in\mathcal{G}^{\mathrm{near}}_r$ define the deviation $\delta_{\mathcal{B}}$ and sum over the family,
\[
 \delta_{\mathcal{B}}\coloneqq\min_{\mathcal{L}_0\text{ affine line}}\max\bigl\{\operatorname{dist}(\boldsymbol{p},\mathcal{L}_0):
     \boldsymbol{p}\in\mathcal{Z}_r\text{ and }\|\boldsymbol{p}-\boldsymbol{p}_{\mathcal{B}}\|\le100r\bigr\},
 \qquad E_r\coloneqq\sum_{\mathcal{B}\in\mathcal{G}^{\mathrm{near}}_r}\frac{\delta_{\mathcal{B}}^2}{r}.
\]
For $\mathcal{B}\in\mathcal{G}^{\mathrm{near}}_r$ the maximum is over a nonempty finite set and
the minimum exists by compactness of directions and bounded offsets.
For the proof fix a minimizing line $\mathcal{L}_{\mathcal{B}}$ attaining $\delta_{\mathcal{B}}$ for each such $\mathcal{B}$.

\begin{lemma}\label{result:planar-scan-geometry}
For a fixed retained family, the following two properties hold.
\begin{enumerate}
\item\label{item:planar-square-count}
The count at each dyadic scale $r\ge10g$ and the sum of $E_r$ over all such scales satisfy
\begin{equation}\label{eq:network-energy}
 \#\mathcal{G}^{\mathrm{near}}_r\le C B_{\mathrm{ret}}(\mathcal{C}_{\mathrm{ret}})/r,\qquad
 \sum_{\substack{r\text{ dyadic}\\r\ge10g}}E_r\le C B_{\mathrm{ret}}(\mathcal{C}_{\mathrm{ret}}) .
\end{equation}
\item\label{item:planar-scan-edges}
Fix $\mathcal{P},r$ in one call. Consider a scan that accepts an edge and has a preceding point $\boldsymbol{x}$.
Let $\boldsymbol{v}$ be the current point and $\boldsymbol{w}$ the representative of the accepted edge.
Suppose that each of $\boldsymbol{x},\boldsymbol{v},\boldsymbol{w}$ belongs to a component
of more than $r/g$ retained cells, allowing different components for the
three points. For $\mathcal{B}=r\lfloor \boldsymbol{v}/r\rfloor+[0,r]^2$, we have
$\mathcal{B}\in\mathcal{G}^{\mathrm{near}}_r$. Within this call, the total number of
\emph{distinct} grid edges read by all such scans with the same
$\mathcal{B}$ is $O(1+\delta_{\mathcal{B}}/g)$.

For each such scan, put $\zeta\coloneqq\delta_{\mathcal{B}}+2g$.
For every $\boldsymbol p\in\mathbb R^2$ with $\|\boldsymbol{p}-\boldsymbol{v}\|\le8r$,
\begin{equation}\label{eq:distance-to-prediction}
 \bigl|\operatorname{dist}(\boldsymbol{p},\mathcal{L}_{\mathrm{pred}})-\operatorname{dist}(\boldsymbol{p},\mathcal{L}_{\mathcal{B}})\bigr|
 \le5\zeta .
\end{equation}
\end{enumerate}
\end{lemma}
\begin{proof}[Proof of \Cref{result:planar-scan-geometry}]
For $\mathcal{B}\in\mathcal{G}^{\mathrm{near}}_r$ start from a cell witnessing
$\operatorname{dist}(\mathcal{B},\mathcal{Z}_r)\le2g$. At least $r/g$ cells lie at graph
distance less than $r/g$ from it, since its component has more than
$r/g$ cells. Adjacent centers are at most $\sqrt2g$ apart, so these
centers lie within $r/\sqrt2+2g+\sqrt2r<3r$ of $\boldsymbol{p}_{\mathcal{B}}$. Each center is
counted $O(1)$ times. Thus $\#\mathcal{G}^{\mathrm{near}}_r\le C B_{\mathrm{ret}}(\mathcal{C}_{\mathrm{ret}})/r$.

To bound the sum of $E_r$ over scales, we build networks that are independent
of $r$. Start by joining the centers in each $\mathcal{C}_{\mathrm{ret},i}$
along a spanning tree. In a graph on the indices, independent of $r$, join
$i\ne j$
if some $\mathcal{C}\in\mathcal{C}_{\mathrm{ret},i}$ and $\mathcal{C}'\in\mathcal{C}_{\mathrm{ret},j}$ satisfy
\[
 \|\boldsymbol{p}_{\mathcal{C}}-\boldsymbol{p}_{\mathcal{C}'}\|\le1000g\min\{s_i,s_j\}.
\]
Choose a rooted spanning tree in each component of the graph on the indices.
For each tree edge add a witnessing segment between centers. Write $\mathcal{G}_{\mathrm{net}}$
for the resulting network in each such component and $\mathcal H^1$ for
one-dimensional Hausdorff measure. Charging each added segment
to its child gives
\[
 \sum_{\mathcal{G}_{\mathrm{net}}}\mathcal H^1(\mathcal{G}_{\mathrm{net}})
 \le\sum_i(\sqrt2+1000)gs_i=(\sqrt2+1000)B_{\mathrm{ret}}(\mathcal{C}_{\mathrm{ret}}).
\]
Two centers from distinct $\mathcal{C}_{\mathrm{ret},i},\mathcal{C}_{\mathrm{ret},j}$ contributing to $\delta_{\mathcal{B}}$ are
at distance at most $200r<1000g\min\{s_i,s_j\}$. Thus all centers
defining $\delta_{\mathcal{B}}$ lie in one network.

Each nonsingleton network $\mathcal{G}_{\mathrm{net}}$ is a rectifiable curve.
Use nested maximal $r$-separated nets $\mathcal N_r$ in $\mathcal{G}_{\mathrm{net}}$,
beginning with a singleton above the diameter and extending the net
when $r$ halves. Apply \cite[Theorem~1.3(ii)]{badger2023flat}
in the Euclidean plane with exponent two to $\mathcal{G}_{\mathrm{net}}$ and the closed
balls $\mathcal{B}_{r,\boldsymbol{v}}$ of radius $105r$ centered at $\boldsymbol{v}\in\mathcal N_r$. It gives
\[
 \sum_{r\text{ dyadic}}\sum_{\boldsymbol{v}\in\mathcal N_r}
 \frac{\big(\inf_{\mathcal{L}_0\text{ affine line}}\sup_{\boldsymbol{p}\in\mathcal{G}_{\mathrm{net}}\cap \mathcal{B}_{r,\boldsymbol{v}}}
                       \operatorname{dist}(\boldsymbol{p},\mathcal{L}_0)\big)^2}
      {\operatorname{diam}\mathcal{B}_{r,\boldsymbol{v}}}
 \le C\mathcal H^1(\mathcal{G}_{\mathrm{net}}).
\]
Singletons have zero deviation. A witnessing center within $2g$ of $\mathcal{B}$
has a net point $\boldsymbol{v}$ within $r$, so
$\|\boldsymbol{v}-\boldsymbol{p}_{\mathcal{B}}\|\le r+2g+r/\sqrt2<2r$.
Thus $\mathcal{B}_{r,\boldsymbol{v}}$ covers all the centers defining $\delta_{\mathcal{B}}$.
Each ball accounts for $O(1)$ $r$-squares and has diameter $210r$.
This proves \eqref{eq:network-energy}.

\paragraph{Scans with large components.}
Fix a call and a square $\mathcal B$. For all scans satisfying the
hypotheses of \Cref{result:planar-scan-geometry} (item~\ref{item:planar-scan-edges})
in this square, we use the same minimizing line $\mathcal L_{\mathcal B}$.
Since $\boldsymbol{v}$ belongs to a large component, $\mathcal{B}\in\mathcal{G}^{\mathrm{near}}_r$.
By \eqref{eq:scan-rectangle} the distances from $\boldsymbol{v}$ to $\boldsymbol{x}$ and $\boldsymbol{w}$
lie in $[4r,8r]$. The three points lie within $\zeta$ of $\mathcal{L}_{\mathcal{B}}$ since
their cell centers are within $100r$ of $\boldsymbol{p}_{\mathcal{B}}$. For the smaller angle $\alpha$
between the minimizing line $\mathcal{L}_{\mathcal{B}}$ and the prediction line $\mathcal{L}_{\mathrm{pred}}$,
\[
 \sin\alpha\le\frac{2\zeta}{\|\boldsymbol{v}-\boldsymbol{x}\|}\le\frac{\zeta}{2r}.
\]
Translate $\mathcal{L}_{\mathcal{B}}$ through $\boldsymbol{v}$ by at most $\zeta$. For the two lines through
$\boldsymbol{v}$, the orthogonal projection of $\boldsymbol{p}$ onto either line lies within
$\|\boldsymbol{p}-\boldsymbol{v}\|$ of $\boldsymbol{v}$ and hence within $\|\boldsymbol{p}-\boldsymbol{v}\|\sin\alpha$ of the other line.
The triangle inequality in both directions gives
\[
 \bigl|\operatorname{dist}(\boldsymbol{p},\mathcal{L}_{\mathrm{pred}})-\operatorname{dist}(\boldsymbol{p},\mathcal{L}_{\mathcal{B}})\bigr|
 \le\zeta+\|\boldsymbol{p}-\boldsymbol{v}\|\sin\alpha\le5\zeta\qquad(\|\boldsymbol{p}-\boldsymbol{v}\|\le8r).
\]
The accepted edge contains $\boldsymbol{w}$, so its distance to $\mathcal{L}_{\mathrm{pred}}$ is at
most $6\zeta$. By the scan order each edge read contains a point $\boldsymbol{p}$
with $\operatorname{dist}(\boldsymbol{p},\mathcal{L}_{\mathrm{pred}})\le6\zeta$, hence
$\operatorname{dist}(\boldsymbol{p},\mathcal{L}_{\mathcal{B}})\le11\zeta$ by \eqref{eq:distance-to-prediction}.

If $\zeta>r/12$, the rectangle boundary has $O(r/g)=O(\zeta/g)$ grid edges.
Otherwise let $\boldsymbol{\nu}$ be a unit direction of $\mathcal{L}_{\mathcal{B}}$. On a new
side with fixed coordinate $i$ containing such a point $\boldsymbol{p}$,
\[
 4r\le|p_i-v_i|\le8r|\nu_i|+12\zeta,\qquad |\nu_i|\ge3/8 .
\]
The part of that side within $11\zeta$ of $\mathcal{L}_{\mathcal{B}}$ has length at most
$22\zeta/|\nu_i|$. The rectangle and $\mathcal{L}_{\mathcal{B}}$ are fixed for this $\mathcal{B}$
throughout the call. Thus these intervals meet $O(1+\delta_{\mathcal{B}}/g)$
distinct grid edges in all, including endpoint ties.
\end{proof}

\subsection{Expected query count for the planar search}
\label{app:planar-cost}

\begin{proof}[Proof of \Cref{result:planar-search}]
By \Cref{result:planar-returns-and-length} (item~\ref{item:planar-termination-and-return}),
it remains to bound the expected cost for each input.
Use \eqref{eq:refined-segments} for fine queries at all depths, including the last.
Apart from fine queries, initialization and the last depth cost
$O(s_{\mathrm{init}})$ in expectation by
Appendices~\ref{app:two-searches} and~\ref{app:planar-returns}.

Fix a nonterminal depth $t$. The outer retained family is fixed before we
draw $R$, with
$B_{\mathrm{ret}}(\mathcal{C}_{\mathrm{ret}})=B_{\mathrm{out}}(t)$ in the
notation of Appendix~\ref{app:planar-geometry}.
In inner call $j$ at this depth, with $B_{\mathrm{in}}(j)$ equal to $g$
times the number of retained cells, the order is
\[
 (\mathcal{D},\varPsi,\mathcal{W}_{\mathrm{in}})\quad\longrightarrow\quad
  \text{edge sample}\quad\longrightarrow\quad
 \mathcal{C}_{\mathrm{ret}},\ B_{\mathrm{in}}(j)=g\#\mathcal{C}_{\mathrm{ret}}\quad\longrightarrow\quad r_{\mathrm{in},j} .
\]

The $g$-cells adjacent to the edges in the inner list fit in a rotated rectangle
of length $O(R)$ and width $O(\theta_{\mathrm{strip}} R+g)=O(\theta_{\mathrm{strip}} R)$.
Use the full box when $\theta_{\mathrm{strip}}\ge1$. Thus
\[
 \#\mathcal{E}_{\mathcal{W}}\le C\theta_{\mathrm{strip}} R^2/g^2,\qquad
 B_{\mathrm{in}}(j)\le g(4+2\#\{\mathcal{E}\in\mathcal{E}_{\mathcal{W}}:s_{\mathcal{W}}(\mathcal{E})<b_0\}).
\]
The point $\boldsymbol{v}_0$ accounts for at most four cells and each edge for at
most two. Let $\mathcal{F}_j^{\mathrm{batch}}$ be the information available just before
sampling in inner call $j$. Given $\mathcal{F}_j^{\mathrm{batch}}$ at an actual start,
for a nonempty list $b_0\le\min_{\mathrm{batch}}s_{\mathcal{W}}(\mathcal{E})$. Apply \Cref{result:independent-scores} (item~\ref{item:identical-score-mass}) to
the $m$ scores $s_{\mathcal{W}}(\mathcal{E})$, including ties at $+\infty$. For an empty list
$B_{\mathrm{in}}(j)\le4g$. For each resulting retained family, average over
$r_{\mathrm{in},j}$ using \Cref{result:planar-scan-geometry}
(item~\ref{item:planar-square-count}). Write $E_r^{(j)}$ for the sum $E_r$
defined in Appendix~\ref{app:planar-geometry} for this family. Taking the
conditional expectation given $\mathcal{F}_j^{\mathrm{batch}}$ gives
\begin{equation}\label{eq:inner-family}
\begin{gathered}
 \mathbb E[B_{\mathrm{in}}(j)\mid\mathcal{F}_j^{\mathrm{batch}}]\le
      C\left(g+\frac{\theta_{\mathrm{strip}} R^2}{g m}\right),\\
 \mathbb E[E_{r_{\mathrm{in},j}}^{(j)}\mid\mathcal{F}_j^{\mathrm{batch}}]
 \le \frac{C}{\ell_{\lambda}}\mathbb E[B_{\mathrm{in}}(j)\mid\mathcal{F}_j^{\mathrm{batch}}].
\end{gathered}
\end{equation}

\paragraph{Enumeration and exceptional scans.}
By \eqref{eq:planar-total-length} there are $O(t/R)$ outer steps
and reports, and $\sum_j r_{\mathrm{in},j} M_j=O(t)$.
Give each opportunity to attempt enumeration its index $a$ in time
order, including extra opportunities at reported points. Write $r_a^{\mathrm{try}}$ for
the radius of the call. We use the size classification of
Appendix~\ref{app:planar-geometry} at this radius.
At opportunity $a$ define the two indicators
\[
 I_a^{\mathrm{try}}\coloneqq\mathbf{1}_{\{\text{enumeration is attempted}\}},
 \qquad
 I_a^{\mathrm{small}}\coloneqq\mathbf{1}_{\{\text{the point lies in a small retained component}\}} .
\]
All retained cells containing that point intersect.
Let $h_{a,\mathrm{try}}^-$ record the queries, replies and all draw outcomes strictly before the toss at opportunity $a$.
For the fixed input this record determines the current radius and retained component even if the algorithm has yet to enumerate the component.

When estimating the costs of enumeration attempts and of full boundary scans
involving small components, we condition on reaching this depth and on the
outer radius $R$.
For nonnegative weights $w_a$ determined by $h_{a,\mathrm{try}}^-$,
the fresh coin gives
\[
 \mathbb E\left[\sum_a w_a I_a^{\mathrm{try}}\right]
   =p_{\mathrm{try}}\,\mathbb E\left[\sum_a w_a\right].
\]
Indeed, first sum over finitely many opportunities, assigning zero
weight to missing ones, then use monotone convergence.

By \Cref{result:cell-component-enumeration}, an attempt costs
$O(r_a^{\mathrm{try}}/H)$ queries beyond fine queries. Taking $w_a=r_a^{\mathrm{try}}/H$ gives
expected cost $O(p_{\mathrm{try}} t/H)$ since $\sum_a r_a^{\mathrm{try}}=O(t)$ by
\eqref{eq:planar-total-length}, with at most one report per inner call.
An attempt in a small component ends that call by finishing or reporting.
Put $r_{\mathrm{in},+}\coloneqq p_{\mathrm{try}}^6$. Thus
\[
 \sum_a r_a^{\mathrm{try}} I_a^{\mathrm{small}}I_a^{\mathrm{try}}
 \le R+\sum_{j=1}^{N_{\mathrm{in}}} r_{\mathrm{in},j}\le R+O(t r_{\mathrm{in},+}/R) .
\]
Taking $w_a=r_a^{\mathrm{try}} I_a^{\mathrm{small}}/H$ bounds the expected cost of
scanning full boundaries when a small component contains the preceding
or current point, an accepted representative or the point $\boldsymbol{p}'$ reported
to the outer call by
$O((R+t r_{\mathrm{in},+}/R)/(p_{\mathrm{try}} H))$. Each opportunity accounts for at most
the adjacent moves or its own report. The same bound covers the
first and last scans of each call, including interruption by a report
and exit without another opportunity.

For the remaining scans, the bound on distinct edges in \Cref{result:planar-scan-geometry}
(item~\ref{item:planar-scan-edges}) and the reuse of cached replies give
$O(g/H+\delta_{\mathcal{B}}/H)$ coarse queries per distinct $\mathcal{B}$. Put
$r_{\mathrm{in},-}\coloneqq p_{\mathrm{try}}^7$. There are $O(t/r_{\mathrm{in},-})$
steps in all, so the constant terms and the membership tests locating the starting
cells account for $O(tg/(r_{\mathrm{in},-}H))$ queries. Including at most one finish per call,
the expected query count apart from fine queries, inner samples and the
$\delta_{\mathcal{B}}/H$ terms is bounded by a constant times
\begin{equation}\label{eq:planar-secondary-cost}
 \frac tH\left(p_{\mathrm{try}}+\frac g{r_{\mathrm{in},-}}+\frac R{p_{\mathrm{try}} t}
                   +\frac{r_{\mathrm{in},+}}{p_{\mathrm{try}} R}\right)
 +1+nR^{2/3}+\frac tR(1+n r_{\mathrm{in},+}^{2/3}),
\end{equation}
uniformly in $R$.

For one call with $M_{\mathrm{step}}$ steps let $\mathcal{B}_{\mathrm{scan}}$ consist of
the distinct $r$-squares in the remaining scans. By Cauchy--Schwarz and
\eqref{eq:network-energy},
\[
 \sum_{\mathcal{B}\in\mathcal{B}_{\mathrm{scan}}}\delta_{\mathcal{B}}\le(r\#\mathcal{B}_{\mathrm{scan}}\,E_r)^{1/2},\qquad
 r\#\mathcal{B}_{\mathrm{scan}}\le\min\{r M_{\mathrm{step}},C B_{\mathrm{ret}}(\mathcal{C}_{\mathrm{ret}})\}.
\]

\paragraph{Inner scans.}
Use the step count for each inner call and apply Cauchy--Schwarz across
calls. By \eqref{eq:planar-total-length}, on every run
\[
 \frac1H\sum_{j=1}^{N_{\mathrm{in}}}\sum_{\mathcal{B}\text{ counted in }j}\delta_{\mathcal{B}}
 \le\frac1H\sum_{j=1}^{N_{\mathrm{in}}}(r_{\mathrm{in},j}M_jE_{r_{\mathrm{in},j}}^{(j)})^{1/2}
 \le\frac{C t^{1/2}}H\left(\sum_{j=1}^{N_{\mathrm{in}}} E_{r_{\mathrm{in},j}}^{(j)}\right)^{1/2}.
\]
Conditional on reaching this depth and on $R$, sum \eqref{eq:inner-family}
over the inner calls that actually start, padding with zeros up to the
deterministic $O(t/R)$ bound.
The inner samples use at most $N_{\mathrm{in}}mg/H$ coarse queries. By concavity
and $(\theta_{\mathrm{strip}}/\ell_{\lambda})^{1/3}\le gm/R<(\theta_{\mathrm{strip}}/\ell_{\lambda})^{1/3}+g/R$, the combined
expected query count is bounded by a constant times
\begin{equation}\label{eq:inner-scan-cost}
 \frac tH\left(\frac{gm}R+
       \left(\frac g{R\ell_{\lambda}}+\frac{\theta_{\mathrm{strip}} R}{gm\ell_{\lambda}}\right)^{1/2}\right)
 \le\frac{C t}H\left(\frac gR+\left(\frac g{R\ell_{\lambda}}\right)^{1/2}
                              +(\theta_{\mathrm{strip}}/\ell_{\lambda})^{1/3}\right).
\end{equation}

\paragraph{Outer scans.}
Each outer scan follows an inner report. In a remaining scan the reported
point $\boldsymbol{p}'$ lies in a large outer component within $8R$ of $\boldsymbol{v}$.
Its cell center contributes to $\delta_{\mathcal{B}}$, so
$\operatorname{dist}(\boldsymbol{p}',\mathcal{L}_{\mathcal{B}})\le\delta_{\mathcal{B}}+2g$. Since $\boldsymbol{p}'\notin \mathcal{W}_{\mathrm{in}}$,
\eqref{eq:distance-to-prediction} gives
\[
 \theta_{\mathrm{strip}} R<\operatorname{dist}(\boldsymbol{p}',\mathcal{L}_{\mathrm{pred}})
  \le6(\delta_{\mathcal{B}}+2g),\qquad \delta_{\mathcal{B}}\ge\theta_{\mathrm{strip}} R/12,
\]
using $g/(\theta_{\mathrm{strip}} R)\to0$. Thus
\[
 \sum_{\mathcal{B}\in\mathcal{B}_{\mathrm{scan}}}\delta_{\mathcal{B}}
 \le\min\{(C B_{\mathrm{out}}(t) E_R)^{1/2},12E_R/\theta_{\mathrm{strip}}\}.
\]
With the outer retained family fixed, average over $R$. By
\eqref{eq:network-energy},
$\mathbb E[E_R\mid\mathcal{C}_{\mathrm{ret}}]\le C B_{\mathrm{out}}(t)/\ell_{\lambda}$.
Apply this estimate to the two bounds separately. Then use the unconditional
estimate \eqref{eq:outer-retained-length}, assigning zero to an unvisited
depth. This gives
\begin{equation}\label{eq:outer-scan-cost}
 \mathbb E\left[\frac1H\sum_{\mathcal{B}\in\mathcal{B}_{\mathrm{scan}}}\delta_{\mathcal{B}}\right]\le
 \frac{C}{s_{\mathrm{init}}H^2}\min\left\{\frac1{\ell_{\lambda}^{1/2}},\frac1{\theta_{\mathrm{strip}} \ell_{\lambda}}\right\}.
\end{equation}

\paragraph{Summing the depths.}
By \eqref{eq:planar-grids}, $h=\Theta(g^{1/3}/n)$ and $n=\Theta(p_{\mathrm{try}}^{-12})$, so
\[
 \frac1{ns_{\mathrm{init}}gh}=O(\ell_{\lambda}^{1/3}p_{\mathrm{try}}^{4/3}),\qquad
 \frac1{nR}=O(p_{\mathrm{try}}^9),\qquad \frac gR\le p_{\mathrm{try}}^5 .
\]
We first collect the costs other than the main scan terms.
The radius ranges also give
\[
 \max\left\{\frac g{r_{\mathrm{in},-}},\frac R{p_{\mathrm{try}}},\frac{r_{\mathrm{in},+}}{p_{\mathrm{try}} R},
       R^{2/3},\frac{r_{\mathrm{in},+}^{2/3}}R\right\}\le p_{\mathrm{try}} .
\]
Thus \eqref{eq:planar-secondary-cost}, the bound on fine queries in
\eqref{eq:refined-segments} and the first two terms on the right of
\eqref{eq:inner-scan-cost} contribute $O(np_{\mathrm{try}} \ell_{\lambda}^C)$ per depth to the expected
query count for some absolute $C$, since $t,Hn$ and their inverses are bounded by powers of $\ell_{\lambda}$.
Since $p_{\mathrm{try}}\le\lambda^{-1/36}$, their sum over $O(1+\log \ell_{\lambda})$ depths
divided by $s_{\mathrm{init}}$ tends to zero as $\lambda\to\infty$.

For the remaining terms in \eqref{eq:inner-scan-cost} and
\eqref{eq:outer-scan-cost}, use $t/H=\Theta(nt^{2/3})$,
$t=\ell_{\lambda}^{1/4}u$ and $n\ell_{\lambda}^{-1/3}=\Theta(s_{\mathrm{init}})$. This gives
\[
\begin{aligned}
 \frac tH(\theta_{\mathrm{strip}}/\ell_{\lambda})^{1/3}
   &=\Theta\left(s_{\mathrm{init}}\,\frac{u^{1/3}}{1+u}\right),\\
 \frac1{s_{\mathrm{init}}H^2\ell_{\lambda}^{1/2}}\min\{1,1/(\theta_{\mathrm{strip}} \ell_{\lambda}^{1/2})\}
   &=\Theta\bigl(s_{\mathrm{init}} u^{-2/3}\min\{1,u(1+u)^3\}\bigr).
\end{aligned}
\]
With the same absolute constants at all nonterminal depths, both terms
are $O(s_{\mathrm{init}} u^{1/3})$ for $0<u\le1$ and $O(s_{\mathrm{init}} u^{-2/3})$
for $u\ge1$. Since $u$ doubles from one depth to the next, the two
geometric series sum to $O(s_{\mathrm{init}})$.
Adding the bounds for the initial procedure and the last depth gives
$O(s_{\mathrm{init}})=O((\lambda/\log\lambda)^{1/3})$ by \eqref{eq:planar-scale}.
All draws have finite ranges and the search terminates for every seed,
so \Cref{result:finite-draw-measurability} gives the required measurability.
\end{proof}

\subsection{Lower bound for \texorpdfstring{$d=2$}{d=2} from a folded strip}
\label{app:strip-test}

\begin{proof}[Proof of \Cref{result:strip-law}]
Here $f$ is on the original scale, and $\varPhi$ denotes the folding
map of Appendix~\ref{app:open-folds}.
We verify both prefix conditions for queries and output checks.
For a sufficiently large integer $k$ set $N\coloneqq2^k$ for the walk
length $N_{\mathrm{walk}}$ of Section~\ref{sec:strip-lower-bound} and take the width scale $W\coloneqq128N/(k+1)^{1/2}$.
Use the walk of \Cref{result:conditional-walk-probabilities}
(item~\ref{item:strip-walk}) and the single fold of
\Cref{result:common-folded-coordinates} with $n=(NW)^{1/2}$.
Then $N/W\to\infty$ as $k\to\infty$, and $L_{\mathrm{fold}}\ge8N$ by \eqref{eq:fold-size}.
Use the background of Appendix~\ref{app:ordinary-tube} with $c=0$ and
$\delta_0,C_{\mathrm{fold}}$ fixed as in \Cref{result:ordinary-tube-bounds}.
Fix $0<\sigma<\gamma/4$ and then a sufficiently small $0<g<\sigma/8$,
both independent of $k$ and $\lambda$. Choose
$[s_0,s_0+N+1]\subseteq\{s:\eta_{\mathrm{fold}}(s)=1\}$ common to all walks.
Use the transition $S_3$ from \eqref{eq:smooth-transition}.
For $1\le i\le N$ and $s_0+i-1\le s\le s_0+i$, put $t\coloneqq s-s_0-i+1$ and
\[
 Z(s)\coloneqq\sigma\big((1-S_3(t))Y_{i-1}+S_3(t)Y_i\big).
\]
Keep the center zero before $s_0$ and constant at $\sigma Y_N$
from $s_{\mathrm{end}}\coloneqq s_0+N$ onwards.
Since the walk stays in $[0,W]$ and takes unit steps, the support of
the radial cutoff lies in $\{\omega_{\mathrm{fold}}=1\}$. By
\Cref{result:transition-bounds}, the first three derivatives of the
center are uniformly bounded and match at the endpoints. Apply
\Cref{result:ordinary-tube-bounds} to \eqref{eq:ordinary-profile}
with $H=-C_*L_{\mathrm{fold}}-s$, then scale by \eqref{eq:return-from-fold}.
By \eqref{eq:folded-smoothness}, for an absolute $K_0>0$,
\[
 \operatorname{Lip}_{\mathcal{Q}_2}(\nabla^2 f)\le K_0\epsilon N^3/(k+1)^{1/2}.
\]
For sufficiently large $\lambda$, take the largest integer $k$ with
$K_0 N^3/(k+1)^{1/2}\le\lambda$.
For each atom $\xi$, let $\mathcal{T}_{\mathrm{phys}}$ be the image under $\varPhi$ of
\eqref{eq:closed-terminal-set} and put
$\mathcal{T}(\xi)\coloneqq A_{\mathrm{phys}}^{-1}(\mathcal{T}_{\mathrm{phys}})$.
By \Cref{result:folded-box-rescaling} (item~\ref{item:rescaled-terminal-residual}),
every successful output belongs to $\mathcal{T}(\xi)$.

Use $V\coloneqq N$, $D_b\coloneqq(Y_0,\ldots,Y_{b+1})$ for $0\le b<N$,
and all data at $N$. When $A_{\mathrm{phys}}(\boldsymbol{x})$ lies in the folded strip, use strip
coordinates $(s,y)$ and the following intervals for $s$,
\[
 \mathcal{I}_i\coloneqq[s_0+i-1,s_0+i)\quad(1\le i<N),\qquad
 \mathcal{I}_N\coloneqq[s_{\mathrm{end}}-1,s_{\mathrm{end}}+1].
\]
For a query and an output check at $\boldsymbol{x}$, respectively, use the physical point $A_{\mathrm{phys}}(\boldsymbol{x})$ to set
\[
 \iota_{\mathrm{query}}\coloneqq
 \begin{cases}
 i,&\text{in the strip with }s\in \mathcal{I}_i,\ |y-Z(s)|\le g,\\
 0,&\text{otherwise},
 \end{cases}
 \qquad
 \iota_{\mathrm{out}}\coloneqq N\mathbf1_{\{A_{\mathrm{phys}}(\boldsymbol{x})\in \mathcal{T}_{\mathrm{phys}}\}}.
\]
Outside these intervals the reply is common to all walks,
since the initial center is fixed and the final cutoff removes the tube.
For $i\le b$, $D_b$ fixes the center and its first two derivatives on $\mathcal{I}_i$.
For a query with $s\in \mathcal{I}_i$ and $i>b$, an index at most $b$ forces the background triple.
At the boundary of its support the radial cutoff matches zero through order three.
Output checks with index at most $b<N$ are negative. This proves
\Cref{result:prefix-count} (item~\ref{item:prefix-agreement}).

For \Cref{result:prefix-count} (item~\ref{item:prefix-excess}), we now bound
the conditional expected excess of a fixed test.
Assign a query in $\mathcal{I}_i$ to $i$ and an output check to $N$.
For a fixed test assigned to $i$, a positive index requires
$|y-\sigma Y_i|\le g+\sigma$. This restricts $Y_i$ to at most three
integers, including for the final interval and output checks.
Put $j\coloneqq b+1$ for $0\le b<N$. A test assigned to $i\le j$ has excess at most one.
If $i>j$, use \eqref{eq:strip-probability} and $D_b=(Y_0,\ldots,Y_j)$ to get
\[
 \mathbb E[(\iota-b)_+\mid D_b]\le
 3(i-j+1)b_j^{\mathrm{walk}}/(i-j)\le6b_j^{\mathrm{walk}} .
\]
Tests with index identically zero have zero excess. Thus, with $j=b+1$,
$c_b^{\mathrm{exc}}=1+6b_j^{\mathrm{walk}}$ and $C_{\mathrm{exc}}=1+3360\lceil(k+1)^{1/2}\rceil$
give \Cref{result:prefix-count} (item~\ref{item:prefix-excess}).
Using the explicit value of $C_{\mathrm{exc}}$ and the width $W$, we obtain
\[
 V=N,\qquad C_{\mathrm{exc}}=\Theta((k+1)^{1/2}),\qquad
 \operatorname{Lip}_{\mathcal{Q}_2}(\nabla^2 f)=O(\epsilon N^2 W).
\]
Consecutive values of $2^{3k}/(k+1)^{1/2}$ have ratios bounded above
and bounded away from one. By maximality of $k$, as $\lambda\to\infty$
we have $N^2W=\Theta(\lambda)$ and $k=\Theta(\log\lambda)$.
It follows that $V/C_{\mathrm{exc}}=\Theta((\lambda/\log\lambda)^{1/3})$. Applying
\Cref{result:prefix-count} proves the claim.
\end{proof}

\section{Upper bound for \texorpdfstring{$d\ge3$}{d ≥ 3} by grid search}
\label{app:component-sampling}

After rescaling, one fixed grid suffices to prove
\Cref{result:search-on-expanded-box} for $d\ge5$.
For $d=3,4$, we construct two searches in nested boxes,
bound their costs by sampling within components and verify the exponents
to close the induction.

\subsection{Rescaling for \texorpdfstring{$d\ge3$}{d ≥ 3} and the fixed-grid upper bound for \texorpdfstring{$d\ge5$}{d ≥ 5}}
\label{app:rescaling-and-fixed-grid-bound}

We justify the rescaling and common grid estimates, then prove
\Cref{result:search-on-expanded-box} for $d\ge5$.

\begin{proof}[Proof of \Cref{result:expanded-box-scaling}]
By the chain rule, $\nabla f_{\mathrm{sc}}(\boldsymbol{y})=\nabla f(\boldsymbol{y}/n)/\epsilon$ and
$\nabla^2 f_{\mathrm{sc}}(\boldsymbol{y})=\nabla^2 f(\boldsymbol{y}/n)/(n\epsilon)$. These formulas and
the definition of $f_{\mathrm{sc}}$ use just the reply at $\boldsymbol{y}/n$. Distances in
the argument of $f$ scale by $1/n$, so the Hessian Lipschitz bound
is $L/(n^2\epsilon)=1$. Since $N_{\mathcal{P}}(\boldsymbol{y})=N_{\mathcal{Q}_d}(\boldsymbol{y}/n)$ is a cone,
the distance of the negative gradient to it scales by $1/\epsilon$.
Finally, \eqref{eq:search-exponents} gives $P_{\mathrm{cost}}=2+d\beta_d/2$ and
$d/(2P_{\mathrm{cost}})=\alpha_d$, hence $s_*=\lambda^{\alpha_d}$.
\end{proof}

We use \eqref{eq:search-exponents} throughout this appendix.
To include later searches on subboxes, let $\mathcal{P}\subseteq[0,n]^d$
be the current ambient box. Let $\varPsi:\mathcal{P}\to\mathbb R$ be explicit with
$\varPsi\ge0$ and $\operatorname{Lip}_{\mathcal{P}}(\varPsi)\le1/4$. Put $F\coloneqq f_{\mathrm{sc}}+\varPsi$.
Apply \eqref{eq:common-model} to $f_{\mathrm{sc}}$ with $\mathcal{R}=\mathcal{P}$, $B=\varPsi$
and $M=1$ by \Cref{result:expanded-box-scaling} (item~\ref{item:expanded-smoothness-and-scale}).
The starting point $\boldsymbol{v}\in \mathcal{P}$ is queried. Success in $\mathcal{P}$ means returning
a queried point $\boldsymbol{y}$ in the specified region with
\[
 F(\boldsymbol{y})\le F(\boldsymbol{v}),\qquad\chi_{f_{\mathrm{sc}},\mathcal{P}}(\boldsymbol{y})\le1/2 .
\]
On a known compact region satisfying \eqref{eq:strict-boundary}, use
\eqref{eq:common-decrease} with $M=1$, $\rho=1/4$, $\tau=1/2$.
By \Cref{result:repeated-descent}, direct descent gives success in $\mathcal{P}$
or a decrease $t>0$ in $O_d(1+t)$ queries.

Use $c_0$, $[a]_n$, $h_n(t)$ and the grid conventions of
Section~\ref{sec:higher-dimensional-search}. A box is aligned with the grid
if its faces lie in grid hyperplanes.
For $\lambda\ge1$, since $dc_{\mathrm{dec}}/(3P_{\mathrm{cost}})<1$,
$h_n(t)=\Theta_d(t^{1/3})$ uniformly for $1\le t\le s_*^{c_{\mathrm{dec}}}$.
Ties favor the starting point, then the first draw.

Both applications of \Cref{result:repeated-grid-search} below use cells of
side $h_n(u)$ and $s=\lceil u\rceil$ draws for $1\le u\le s_*$.
Here $\Delta_{\mathrm{grid}}=d^{3/2}h_n(u)^3/2$ since $M=1$.
Since $h_n(u)^3\le c_0^3u$ and the decrease threshold
$\Delta_{\mathrm{dec}}>0$ defined in \Cref{result:repeated-descent} is fixed
here, we can choose $K_d>0$ depending only on $d$ such that every such grid
satisfies
\[
 k=\lfloor\Delta_{\mathrm{grid}}/\Delta_{\mathrm{dec}}\rfloor+1
 \le 1+\frac{d^{3/2}c_0^3 u}{2\Delta_{\mathrm{dec}}}\le K_ds .
\]

\begin{proof}[Proof of \Cref{result:search-on-expanded-box} for $d\ge5$]
The algorithm in Section~\ref{sec:higher-dimensional-search} is the
single-entry case of the search in Appendix~\ref{app:fixed-grid-search}.
Here $\beta_d=2/3$, $c_{\mathrm{dec}}=1$ and $P_{\mathrm{cost}}=2+d/3$. Put $u\coloneqq s_*$.
Take $\mathcal{P}=\mathcal{K}=[0,n]^d$ and $\varPsi=0$, so the boundary
relative to $\mathcal P$ is empty. Start at the queried origin with the
grid and sample size above, minimizing each model on its own cell.
Since $n^d=u^{P_{\mathrm{cost}}}$ and $h_n(u)$
divides $n$, the number of cells is $N=n^d/h_n(u)^d=\Theta_d(u^2)$.
Thus \Cref{result:repeated-grid-search} gives termination on every seed at
a queried point with residual at most $1/2$. With $I=1$,
\eqref{eq:terminal-grid-cost} bounds the expected query count including
the origin by $1+O_d(s+N/s)=O_d(s_*)$.
All draws have finite ranges, so \Cref{result:finite-draw-measurability} applies.
\end{proof}

\subsection{Initial and terminal stages for \texorpdfstring{$d=3,4$}{d=3,4}}
\label{app:terminal-components}

For the rest of this appendix take $d=3,4$.
We first bound the costs of initialization and terminal search.

Fix $1\le u\le s_*$. Let $\mathcal{P}$ be aligned with the grid of side
$h_n(u^{c_{\mathrm{dec}}})$ and let $\mathcal{K}\subseteq \mathcal{P}$ be a known nonempty union
of its cells. Put $V_{\mathcal{K}}\coloneqq\operatorname{vol}_d \mathcal{K}$. At each entry require
the starting point $\boldsymbol{v}\in \mathcal{K}$ to satisfy $F>F(\boldsymbol{v})$ on $\partial_{\mathcal{P}} \mathcal{K}$.
For the first batch put $Y\coloneqq V_{\mathcal{K}}/u^{P_{\mathrm{cost}}-2}$ and set
\begin{equation}\label{eq:volume-charge}
 B_{\mathrm{shared}}(V_{\mathcal{K}},u)\coloneqq\min\{Y/u,Y^{1/2}\}=\frac{Y}{\max\{u,Y^{1/2}\}},
 \qquad s_{\mathrm{init}}\coloneqq\lceil\max\{u,Y^{1/2}\}\rceil .
\end{equation}
The two rates in the shared cost $B_{\mathrm{shared}}(V_{\mathcal{K}},u)$ agree at $V_{\mathcal{K}}=u^{P_{\mathrm{cost}}}$.

Apply \Cref{result:simultaneous-grid-sampling} with $s=s_{\mathrm{init}}$
for all target decreases $t$ in
\[
 \{2^i u:i\in\mathbb Z_{\ge0},\ 2^iu<u^{c_{\mathrm{dec}}}\}\cup\{u^{c_{\mathrm{dec}}}\}
\]
with sides $h_n(t)$. The first batch uses $s_{\mathrm{init}}$ independent
uniform draws with replacement from the $h_n(u)$-cells of $\mathcal K$.
Their center models on $\mathcal K$ give a common minimum
$\theta_{\mathrm{init}}$ and the representative $\boldsymbol v_{\mathrm{init}}$ from
the first minimizing draw. At the final target, we call the cells of side
$h_n(u^{c_{\mathrm{dec}}})$ terminal cells. We use the allowed-cell test of
Appendix~\ref{app:initial-grids} with $t=u^{c_{\mathrm{dec}}}$ and the same
$\theta_{\mathrm{init}}$. At each entry, measure the target decreases
from the smaller of the two queried objective values,
\[
 F_{\mathrm{start}}(\boldsymbol v)\coloneqq\min\{F(\boldsymbol{v}),F(\boldsymbol{v}_{\mathrm{init}})\}\le\min\{F(\boldsymbol{v}),\theta_{\mathrm{init}}\}.
\]

Suppose we reach $\boldsymbol{y}$ with $F(\boldsymbol{y})\le F_{\mathrm{start}}(\boldsymbol v)-u^{c_{\mathrm{dec}}}$. By
\Cref{result:simultaneous-grid-sampling} (item~\ref{item:excluded-cell-bound}), every terminal cell $\mathcal{C}$ of $\mathcal{K}$ that is not allowed satisfies
\[
 \min_{\mathcal{C}} F>\theta_{\mathrm{init}}-3u^{c_{\mathrm{dec}}}/4>F(\boldsymbol{y}).
\]
All cells of $\mathcal K$ containing $\boldsymbol y$ are allowed.
The strict boundary inequality for their component follows from that
on $\mathcal K$ and the bound on rejected neighbors.

For the terminal step of Appendix~\ref{app:search-induction}, use
\Cref{result:cell-component-enumeration} with cached neighbor tests and
\Cref{result:repeated-grid-search} on the $h_n(u)$-grid with $s=\lceil u\rceil$.
Appendix~\ref{app:rescaling-and-fixed-grid-bound} gives $k\le K_ds$ for each component.
The number of subcells per terminal cell satisfies
\[
 \left(\frac{h_n(u^{c_{\mathrm{dec}}})}{h_n(u)}\right)^d
 =\Theta_d\bigl(u^{\nu_{\mathrm{vol}}(c_{\mathrm{dec}}-1)}\bigr),\qquad u^{\nu_{\mathrm{vol}}(c_{\mathrm{dec}}-1)}\le u
\]
since $\nu_{\mathrm{vol}}(c_{\mathrm{dec}}-1)<1$. For a component of $m$ terminal cells
the number $N$ of subcells is therefore at most $C_dmu$.
Per entry into the known union, the initial descent to success or a
decrease of $u$ and the sampling and descent terms for the terminal
grid in \eqref{eq:terminal-grid-cost} together cost $O_d(u)$.
The first batch of $s_{\mathrm{init}}$ draws is charged separately.
Since $N/(s+1)\le C_dm$, the remaining charge, including
enumeration, is $O_d(m)$ in conditional expectation at the first entry
into this component.

Let $I$ count actual entries into the fixed problem, including a possible
interrupted last entry. Given the information available just before the first batch,
\eqref{eq:allowed-volume} bounds the expected number of allowed
terminal cells by $C_d V_{\mathcal{K}}/(s_{\mathrm{init}}u^{\nu_{\mathrm{vol}}c_{\mathrm{dec}}})=C_d Y/s_{\mathrm{init}}$.
Since $Y/s_{\mathrm{init}}\le B_{\mathrm{shared}}(V_{\mathcal{K}},u)$ and $s_{\mathrm{init}}\le1+u+B_{\mathrm{shared}}(V_{\mathcal{K}},u)$,
the expected query count outside the passage from $u$ to $u^{c_{\mathrm{dec}}}$ is at most
a constant times
\begin{equation}\label{eq:initial-terminal-cost}
 u\,\mathbb E[I]+(s_{\mathrm{init}}+Y/s_{\mathrm{init}})\mathbb P[I>0]
 \le C_d\bigl(u\,\mathbb E[I]+B_{\mathrm{shared}}(V_{\mathcal{K}},u)\mathbb P[I>0]\bigr).
\end{equation}
Here $\mathbb P[I>0]\le\mathbb E[I]$. No batch is drawn if $I=0$.
For $u=1$ the two depths coincide.

\subsection{Coupled search bounds for \texorpdfstring{$d=3,4$}{d=3,4}}
\label{app:search-induction}

In \Cref{result:search-on-expanded-box}, the search on a known union at scale
$1\le u\le s_*$ may call a second search for a decrease on cells identified
by membership tests. We bound the costs of both searches by induction
on scale, separating the cost per entry from the cost shared across entries.

Start at an integer recursion depth $r_0>1$. For each integer $r\ge r_0$ use
\[
 \operatorname{Lip}_{\mathcal{P}}(\varPsi)\le\frac14-\frac1{16(r-1)}.
\]
Increase the recursion depth by one only on a strict reduction of scale.
The added penalty at depth $r$ has Lipschitz constant at most $1/(16r^2)$,
within the allowance for $r+1$.

Fix the region, objective, ambient box, scale and membership tests across entries into
one problem. Condition all bounds on the information fixing these data before the first
random choices. The comparison constants for both searches are then uniform over
admissible scales, recursion depths, nested boxes and entry histories. Use fresh draws
at each new sampling step.

Since $\beta_d=(2/d)^{1/2}$ in these dimensions, set
\[
\begin{gathered}
 z_0\coloneqq(1+\beta_d)^{-1},\qquad m_0\coloneqq3/d+\beta_d/2,\qquad
 \delta\coloneqq10^{-3},\qquad a\coloneqq1-\delta,\\
 \gamma\coloneqq\delta/8,\qquad \kappa\coloneqq1+2\gamma,\qquad
 \eta\coloneqq10^{-5},\qquad Z_*\coloneqq r^{4/\gamma}.
\end{gathered}
\]
For the decrease problem let $B_{\mathrm{dec}}$ denote the scale.
The exponents $z_0,m_0$ govern the change of scale and the initial box side,
respectively.
For $1\le B_{\mathrm{dec}}\le s_*$ and
$0\le x\le m_0-1$ (take $x=0$ if $B_{\mathrm{dec}}=1$), put
\begin{equation}\label{eq:allowed-parameters}
\begin{gathered}
 U\coloneqq B_{\mathrm{dec}}^{z_0},\qquad X\coloneqq U^x,\qquad
 \nu_{\mathrm{entry}}\coloneqq1+ax,\qquad S\coloneqq U^{\nu_{\mathrm{entry}}},\\
 H\coloneqq h_n(B_{\mathrm{dec}}^{c_{\mathrm{dec}}}/X),\qquad R\coloneqq[U^{m_0}]_n,\qquad
 \nu_{\mathrm{cell}}\coloneqq1+\nu_{\mathrm{vol}}c_{\mathrm{dec}}-\nu_{\mathrm{vol}}x .
\end{gathered}
\end{equation}
The factor $X$ sets the grid scale through $B_{\mathrm{dec}}^{c_{\mathrm{dec}}}/X$.
Here $\nu_{\mathrm{vol}}c_{\mathrm{dec}} \beta_d=1$, $(1+\beta_d)c_{\mathrm{dec}}=m_0+\beta_d$ and $dm_0=P_{\mathrm{cost}}+1$.
Thus $B_{\mathrm{dec}}^{c_{\mathrm{dec}}-1}=U^{m_0-1}$ and
\[
 H^d=\Theta_d(U^{\nu_{\mathrm{cell}}}),\qquad (R/H)^d=\Theta_d(U^2 X^{\nu_{\mathrm{vol}}}).
\]
Since $(1+\beta_d)c_{\mathrm{dec}}/3<1$ and $d z_0m_0<P_{\mathrm{cost}}$, we have
$H\le U\le U^{m_0}\le n$. In particular $H$ divides $R$.

\paragraph{Data for a decrease on allowed cells.}
Let $\mathcal{P},\mathcal{K}$ be aligned with the grid of side $H$, with $\mathcal{K}\subseteq \mathcal{P}$ a
union of cells. Of these $N_{\mathrm{allow}}$ are allowed, with $N_{\mathrm{allow}}$ possibly unknown.
Fix $K_{\mathrm{test}}>0$ depending only on $d$ such that each membership
test at depth $r$ uses at most $K_{\mathrm{test}}r$ queries, uniformly over all entries.
The initial cost and the increment per reduction of scale are bounded
by constants depending only on $d$.

For a starting point $\boldsymbol{v}\in \mathcal{K}$ take the first cube $\mathcal{C}_{\mathrm{box}}$ of side $R$ containing
$\boldsymbol{v}$ with full-dimensional intersection with $\mathcal{P}$. Set
\[
 \mathcal{P}_{\boldsymbol{v}}\coloneqq \mathcal{P}\cap(\mathcal{C}_{\mathrm{box}}+[-R,R]^d).
\]
The list of cells of $\mathcal{K}$ in $\mathcal{P}_{\boldsymbol{v}}$ is given. Test membership in the
allowed family on demand. Assume
\[
 F>F(\boldsymbol{v})\quad\text{on }\mathcal{P}_{\boldsymbol{v}}\cap
       \left(\partial_{\mathcal{P}} \mathcal{K}\cup\bigcup_{\mathcal{C}'\text{ a cell of }\mathcal{K}\text{ that is not allowed}}\mathcal{C}'\right).
\]

Between the first and last stages the search on a known union
calls the decrease procedure on allowed cells.

\subsubsection*{Search on a known union}
\emph{Input.} Use the data and starting point condition of
Appendix~\ref{app:terminal-components} for scale $1\le u\le s_*$ and
the recursion depth $r$ above.

\emph{Output.} On an uninterrupted call, return a queried point in
$\mathcal K$ giving success in $\mathcal P$.

\emph{Queries.} Use the model and residual test of
Appendix~\ref{app:rescaling-and-fixed-grid-bound} and the sampling rule of
Section~\ref{sec:sampling-components-and-descent}.

\emph{Initialization on the full box.}
In the search of \Cref{result:search-on-expanded-box} for $d=3,4$,
take $r=r_0$, \mbox{$\mathcal{P}=\mathcal{K}=[0,n]^d$}, $\varPsi=0$, $u=s_*$
and query the origin at the only entry. The choice of $r_0$ is justified
in Appendix~\ref{app:closing-the-induction}.

\emph{Steps for a known union.}
\begin{enumerate}
\item \textbf{First batch and membership tests.}
Use the targets and first batch of Appendix~\ref{app:terminal-components}.
\emph{On first entry,} draw the $s_{\mathrm{init}}$ cells of side $h_n(u)$
as specified there, query their centers and minimize each center
model over all of $\mathcal K$. Query $\boldsymbol v_{\mathrm{init}}$ from
the first minimizing draw. For this fixed problem retain the batch,
its minimum $\theta_{\mathrm{init}}$, $\boldsymbol v_{\mathrm{init}}$ and its
$F$-value across entries and all targets $t$.
For the full-box initialization above, $\theta_{\mathrm{init}}$ is
$\theta_{\mathrm{cube}}$ of Section~\ref{sec:higher-dimensional-search}.

\emph{At any depth $t$,} test an $h_n(t)$-cell $\mathcal C$ on demand by querying its
center and using $b_{\mathcal C}\le\theta_{\mathrm{init}}-t/2$, with the model minimized
over $\mathcal C$ as in Appendix~\ref{app:initial-grids}.

\item \textbf{Initial descent.}
\emph{At each entry,} compare the stored $F(\boldsymbol v_{\mathrm{init}})$
with $F(\boldsymbol v)$. Start at the point with the smaller value,
keeping $\boldsymbol v$ in a tie.
With $F_{\mathrm{start}}(\boldsymbol v)$ as in Appendix~\ref{app:terminal-components},
use direct descent on $\mathcal{K}$ until $F\le F_{\mathrm{start}}(\boldsymbol v)-u$
or success in $\mathcal{P}$.
On success end the current search.

\item \textbf{Increasing the target decrease.}
Take $B_{\mathrm{dec}}=u$ and $U=B_{\mathrm{dec}}^{z_0}$ as in \eqref{eq:allowed-parameters}.
Process the listed target decreases $u\le t<u^{c_{\mathrm{dec}}}$ in
increasing order. For each such $t$ we have $U>1$. Put
\[
 X\coloneqq u^{c_{\mathrm{dec}}}/t\in[1,U^{m_0-1}],\qquad x\coloneqq\log_U X.
\]
Keep $F_{\mathrm{start}}(\boldsymbol v)$ fixed throughout this entry. At target $t$ the
current point already satisfies $F\le F_{\mathrm{start}}(\boldsymbol v)-t$. While its
value exceeds $F_{\mathrm{start}}(\boldsymbol v)-\min\{2t,u^{c_{\mathrm{dec}}}\}$, call the
decrease procedure of Appendix~\ref{app:nested-search-boxes} from
the current point at depth $r$ with the membership test at $t$.
The known union supplies each local list. Return on success.
Otherwise use the returned point as the new current point.
For $u=1$ proceed directly from the initial descent to the terminal
component unless the descent has already succeeded.

\item \textbf{Terminal component.}
Upon reaching $\boldsymbol y$ with $F(\boldsymbol y)\le F_{\mathrm{start}}(\boldsymbol v)-u^{c_{\mathrm{dec}}}$,
use \Cref{result:cell-component-enumeration} to enumerate the component
of the allowed terminal cells containing $\boldsymbol y$
and test its neighbors, caching the membership tests.
Subdivide the component to side $h_n(u)$ and use
\Cref{result:repeated-grid-search} with $\lceil u\rceil$ samples.
Return the point found by this search.
\end{enumerate}

The first bound below concerns the decrease procedure on allowed cells. The
second concerns the search on a known union, which may call that procedure
between its initial and terminal stages.

\begin{lemma}\label{result:coupled-search-bounds}
For each $d\in\{3,4\}$, there exist $a_0>0$, an integer $r_0>1$ and $c_1>0$,
all depending only on $d$, such that for every integer $r\ge r_0$
there are two randomized searches, one on allowed cells and one on a known union.

For either search, fix the region, objective, ambient box, scale and
membership tests across entries into one admissible problem.
For every sequence of entries into that problem, each uninterrupted
call terminates for every seed. The success and stopping events are
measurable for both searches. Count all actual entries in $I$, including
a possibly interrupted last entry. In the cost bounds, take expectations
and probabilities conditional on the information fixing the problem data
before the first random choices.
The following two properties hold for the respective searches.
\begin{enumerate}
\item\label{item:allowed-cell-decrease}
On an uninterrupted call, the search on allowed cells returns a queried $\boldsymbol{y}\in \mathcal{P}_{\boldsymbol{v}}\cap \mathcal{K}$
giving success in $\mathcal{P}$ or $F(\boldsymbol{y})\le F(\boldsymbol{v})-c_1 R/r^2$.
Over all $I$ entries, the expected total query count is at most
\begin{equation}\label{eq:allowed-task}
 r^{a_0}\left(S\,\mathbb E[I]+N_{\mathrm{allow}} X^{-\nu_{\mathrm{vol}}-\delta}\right).
\end{equation}
\item\label{item:known-union-success}
On an uninterrupted call, the search on a known union returns a queried
$\boldsymbol{y}\in\mathcal K$ giving success in $\mathcal P$.
For a constant $C_d$ independent of $a_0,r_0$, the expected total query count
over all $I$ entries is at most
\begin{equation}
 \label{eq:known-task} C_d r^{a_0}\left(r^2u\,\mathbb E[I]+B_{\mathrm{shared}}(V_{\mathcal{K}},u)\mathbb P[I>0]\right).
\end{equation}
\end{enumerate}
\end{lemma}

The shared cost in \eqref{eq:allowed-task} depends on $N_{\mathrm{allow}}$,
which the search need not know. Even for a fixed family of allowed cells,
the components that the search enters can depend on the scores sampled
within them. We therefore bound the cost of sampling across components
separately from the cost of resampling on first entry
to a component. Appendix~\ref{app:two-component-samples} gives the sampling
estimate for \Cref{result:coupled-search-bounds} (item~\ref{item:allowed-cell-decrease}).
At each scale, the bound \eqref{eq:known-task} for a known union follows
from the bound \eqref{eq:allowed-task} for allowed cells. To prove the
latter, we handle same-scale successors along each chain of boxes and
invoke induction only at smaller scales
(Appendices~\ref{app:nested-search-boxes}--\ref{app:closing-the-induction}).

\subsection{Table preparation and resampling on first entry}
\label{app:two-component-samples}

For the decrease bound \eqref{eq:allowed-task}, we use tables to sample
within components and obtain a common score threshold.

\begin{definition}[Tables and labels]
Fix a common degree bound depending only on $d$.
\begin{enumerate}
\item \textbf{Positions.} A table has $N\in\mathbb Z_{\ge1}$ positions, of which
$m_{\mathrm{allow}}\in\{0,\ldots,N\}$ are allowed.
\item \textbf{Neighbors.} The undirected neighbor relation on these positions is
known and has degree at most the common bound.
\item \textbf{Labels and scores.} Each allowed position has $n_{\mathrm{lab}}$ labels,
where $n_{\mathrm{lab}}\in\mathbb Z_{\ge1}$ is common to the table. Each label has
a fixed score that can be evaluated on demand.
\end{enumerate}
\end{definition}

In the local grids, each allowed position represents an allowed coarse cell
and its labels represent the subcells of that cell, as specified in
Appendix~\ref{app:nested-search-boxes}.
Within a box process tables by subdivision level, then cube index, and positions
within a table by cell index. For preparation count membership tests and score
evaluations. Fix $0<p_{\mathrm{cap}}\le1$ and real thresholds $1\le b_{\min}\le b_{\max}$.
For integers $1\le m\le b_{\max}$ put
\[
 t_{\mathrm{cap}}(m)\coloneqq\max\{b_{\min},(mb_{\max})^{1/2}\},\qquad m\le t_{\mathrm{cap}}(m)\le b_{\max} .
\]
Using the respective terms of the minimum when $t_{\mathrm{cap}}(m)=b_{\min}$ and when
$t_{\mathrm{cap}}(m)=(mb_{\max})^{1/2}$ gives, for $a_1,a_2\ge0$,
\begin{equation}\label{eq:two-volume-rates}
 \frac{t_{\mathrm{cap}}(m)}m\min\{a_1m,a_2m^{1/2}\}
 \le\max\{a_1b_{\min},a_2 b_{\max}^{1/2}\}.
\end{equation}

Fix finitely many tables before the trials. For each connected component
$\mathcal D$ of allowed positions with $m\coloneqq\#\mathcal D\le b_{\max}$, put
$k_{\mathcal D}\coloneqq\lceil t_{\mathrm{cap}}(m)\rceil$. Count components separately by table,
using the parameters of that table in each summand.

\paragraph{Table preparation.}
Run one independent trial at each table position, even in overlapping tables.
In each trial draw an enumeration cap $M_{\mathrm{cap}}\in\mathbb Z_{\ge0}$ with the
following tail probabilities for integers $m\ge1$,
\[
 \mathbb P[M_{\mathrm{cap}}\ge m]=\begin{cases}
 p_{\mathrm{cap}}/t_{\mathrm{cap}}(m),&1\le m\le\lfloor b_{\max}\rfloor,\\
 0,&m>b_{\max} .
 \end{cases}
\]
If $M_{\mathrm{cap}}>0$, test the position and, if allowed, enumerate its component
by the queue rule of \Cref{result:cell-component-enumeration} with cap $M_{\mathrm{cap}}$.
The membership test bound uses only the degree.
If enumeration completes, draw $k_{\mathcal D}$ independent uniform labels
with replacement from the $mn_{\mathrm{lab}}$ labels of this component $\mathcal D$.
Return the least sampled score and retain the label from the first draw
attaining it in this trial. In all other cases use score $+\infty$.

Let $\theta_{\mathrm{pool}}$ be the minimum of the scores returned by all trials
in all tables prepared together, with empty minimum $+\infty$.
A label in any of these tables is \emph{low} if its score is strictly
below this common threshold $\theta_{\mathrm{pool}}$.

\emph{Expected count for a fixed threshold.}
For the cost analysis, we first fix a threshold $t$ and compute the expected
number of trials in a component of size $m\le b_{\max}$ that return a score
below $t$. We will evaluate the resulting function at the shared threshold
$\theta_{\mathrm{pool}}$.
For every $\mathcal D$ with $m\le b_{\max}$ and $t\in\mathbb R\cup\{+\infty\}$ define
\[
 \begin{aligned}
 p_{\mathcal D}(t)&\coloneqq\frac{\#\{\text{labels of }\mathcal D\text{ with score }<t\}}{mn_{\mathrm{lab}}},\\
 J_{\mathcal D,<}(t)&\coloneqq p_{\mathrm{cap}}\frac{m}{t_{\mathrm{cap}}(m)}
       \bigl(1-(1-p_{\mathcal D}(t))^{k_{\mathcal D}}\bigr).
 \end{aligned}
\]
Thus $J_{\mathcal D,<}(t)$ is the expected number of trials in $\mathcal D$ returning
a score below the fixed threshold $t$.

We charge the choice made on first entry separately from table preparation.

\paragraph{Resampling on first entry.}
For $m\le b_{\max}$, on first entry to $\mathcal D$ in this table,
enumerate $\mathcal D$ fully. Conditional on the history just before
resampling, draw $k_{\mathcal D}$ labels independently and uniformly
with replacement from all $mn_{\mathrm{lab}}$ labels of $\mathcal D$,
using fresh draws. Keep $\theta_{\mathrm{pool}}$ fixed. Use the following
choice now and on every reentry to $\mathcal D$ in this table,
\[
 \begin{cases}
 \text{the whole component},&\text{at least one resampled label is low},\\
 \text{all low labels of }\mathcal D,&\text{otherwise}.
 \end{cases}
\]

\begin{lemma}\label{result:component-resampling-cost}
For the tables and trials described above, the following three properties hold.
\begin{enumerate}
\item The expected number of membership tests and score evaluations in preparing one table is
\begin{equation}\label{eq:sampling-preparation}
 O_d\left(p_{\mathrm{cap}}(N/b_{\min}+m_{\mathrm{allow}})\right).
\end{equation}
\item Summing over all components with $m\le b_{\max}$ in all tables,
with each component counted separately in each table, gives
\begin{equation}\label{eq:pooled-scores}
 \mathbb E\left[\sum_{\mathcal D}J_{\mathcal D,<}(\theta_{\mathrm{pool}})\right]\le1 .
\end{equation}
\item Before the trials, fix nonnegative bounds $A_{\mathcal{D}}^{\mathrm{low}},B_{\mathcal{D}}^{\mathrm{all}}$
for each component $\mathcal D$ with $m\le b_{\max}$, counted separately by table.

\textup{Hypothesis.} At the actual first entry to $\mathcal D$ in its table,
condition on the full history just before resampling, including
$\theta_{\mathrm{pool}}$, and then on each choice of positive conditional probability.
Suppose that, after deducting the expected charges for actual entries,
the conditional expected cost for $\mathcal D$ is at most
$B_{\mathcal{D}}^{\mathrm{all}}$ in the branch using the whole component and at most
$A_{\mathcal{D}}^{\mathrm{low}}$ times the number of low labels in $\mathcal D$ in the branch
using all low labels of $\mathcal D$.

\textup{Conclusion.} The expected sum of the remaining costs is at most
any nonnegative bound fixed before the trials that dominates the following
expression for every such component in every table.
\begin{equation}
 p_{\mathrm{cap}}^{-1}\left(A_{\mathcal{D}}^{\mathrm{low}}n_{\mathrm{lab}}+B_{\mathcal{D}}^{\mathrm{all}}\frac{t_{\mathrm{cap}}(m)}m\right).
\label{eq:component-charges}
\end{equation}
If there are no such components, the sum is zero.
\end{enumerate}
\end{lemma}
\begin{proof}[Proof of \Cref{result:component-resampling-cost}]
We have $\mathbb P[M_{\mathrm{cap}}>0]\le p_{\mathrm{cap}}/b_{\min}$. For an allowed position the expected
number of membership tests of neighbors is $O_d(\mathbb E[M_{\mathrm{cap}}])$, and for $m\le b_{\max}$,
\[
 \mathbb E[M_{\mathrm{cap}}]\le p_{\mathrm{cap}}\sum_{j=1}^{\lfloor b_{\max}\rfloor}(jb_{\max})^{-1/2}
 \le2p_{\mathrm{cap}},\qquad
 k_{\mathcal D}\mathbb P[M_{\mathrm{cap}}\ge m]=\frac{p_{\mathrm{cap}} k_{\mathcal D}}{t_{\mathrm{cap}}(m)}\le2p_{\mathrm{cap}} .
\]
Components with $m>b_{\max}$ require no label score evaluations in these trials.

Conditional on the tables, a trial at each position of $\mathcal D$ returns a
score below fixed $t$ with probability $J_{\mathcal D,<}(t)/m$. Other trials
outside the size limit or at disallowed positions return $+\infty$.
For independent copies $\widehat Z_i$ of the trial scores, independent
also of the batch, \Cref{result:independent-scores} (item~\ref{item:independent-score-count}) gives
\[
 \mathbb E\left[\sum_{\mathcal D}J_{\mathcal D,<}(\theta_{\mathrm{pool}})\right]
 =\sum_i\mathbb P[\widehat Z_i<\theta_{\mathrm{pool}}]\le1 .
\]
This allows ties at $+\infty$. Both sums vanish for an empty batch.

Condition now on the history just before resampling on first entry.
If interrupted, complete the fresh sample for analysis and count
unincurred costs as zero. Write $p\coloneqq p_{\mathcal D}(\theta_{\mathrm{pool}})$
and $k\coloneqq k_{\mathcal D}$. The probability of choosing the whole component
is $1-(1-p)^k$. Since $k\ge t_{\mathrm{cap}}(m)$ and
\[
 kp(1-p)^k\le p\sum_{j=0}^{k-1}(1-p)^j=1-(1-p)^k,
\]
averaging the two conditional bounds gives at most
\[
 A_{\mathcal{D}}^{\mathrm{low}}mn_{\mathrm{lab}}p(1-p)^k+B_{\mathcal{D}}^{\mathrm{all}}\bigl(1-(1-p)^k\bigr)
 \le p_{\mathrm{cap}}^{-1}\left(A_{\mathcal{D}}^{\mathrm{low}}n_{\mathrm{lab}}+B_{\mathcal{D}}^{\mathrm{all}}\frac{t_{\mathrm{cap}}(m)}m\right)J_{\mathcal D,<}(\theta_{\mathrm{pool}}).
\]
After averaging at each actual first entry, include unvisited components
on the right by nonnegativity. Apply the common bound in
\eqref{eq:component-charges} once to the entire sum and use
\eqref{eq:pooled-scores}. Entry counts may depend on both samples.
\end{proof}

\subsection{Descent in nested boxes}
\label{app:nested-search-boxes}

Between targets in Appendix~\ref{app:search-induction} we seek a decrease
in nested boxes. Appendices~\ref{app:translated-local-grids}--\ref{app:three-dimensional-cut}
give the tables and local searches.

\subsubsection*{Decrease on allowed cells}
\emph{Input.} Use the data for a decrease in Appendix~\ref{app:search-induction}
and the parameters in \eqref{eq:allowed-parameters}. The starting point
$\boldsymbol v$ is queried. The list in $\mathcal P_{\boldsymbol v}$ is given.

\emph{Output.} On an uninterrupted call, return a queried
$\boldsymbol{y}\in\mathcal{P}_{\boldsymbol{v}}\cap\mathcal{K}$ giving success in $\mathcal P$
or $F(\boldsymbol{y})\le F(\boldsymbol{v})-c_1 R/r^2$ as in
\Cref{result:coupled-search-bounds} (item~\ref{item:allowed-cell-decrease}).
Use $c_1=\eta/2$ for the initial box.

\emph{Queries.} Test membership on demand. Use fresh draws at new
sampling steps and reuse the data specified below on reentry.

\emph{Initialization.}
If $U^\delta\le Z_*^4$, use direct descent on the known union in the
initial enlarged box $\mathcal P_{\boldsymbol v}$ with penalty
$\eta r^{-2}\operatorname{dist}(\cdot,\mathcal{C}_{\mathrm{box}})$ for success or the required
decrease, and return. Otherwise use the following box procedure.

\emph{Box parameters.} Start with $Z=1$ and set $z\coloneqq\log_U Z$ in each box of the chain.
Take $\ell=0$ initially and $\ell=m_0-c_{\mathrm{dec}}+z$
at successors. Define
\begin{equation}\label{eq:box-succession}
\begin{gathered}
 Z^+\coloneqq\max\{Z_*,Z^\kappa\},\qquad R^*\coloneqq U^{m_0-\ell},
 \qquad\eta_Z\coloneqq\eta r^{-2}Z^{-\gamma},\\
 X'\coloneqq\min\{(Z^+)^\kappa,U^{c_{\mathrm{dec}}-1}\},\qquad
 w\coloneqq h_n(U^{c_{\mathrm{dec}}}/X').
\end{gathered}
\end{equation}
Here $R^*$ is the nominal side and $[R^*]_n$ the actual side.
The successor takes $Z^+$ as its value of $Z$, whereas $X'$ sets the
label side $w$ in this box. At any successor $R^*=U^{c_{\mathrm{dec}}}/Z$.
For the current starting point $\boldsymbol{v}$, choose the first cube $\mathcal{C}_{\mathrm{box}}$ of side
$[R^*]_n$ containing $\boldsymbol{v}$ with full-dimensional intersection with the
parent box $\mathcal{P}$. Write $\mathcal{K},F$ for the parent region and objective. Put
\[
 \begin{gathered}
 \mathcal{P}'\coloneqq \mathcal{P}\cap(\mathcal{C}_{\mathrm{box}}+[R^*]_n\,[-1,1]^d),\qquad
 \mathcal{K}'\coloneqq\bigcup_{\substack{\mathcal{C}'\text{ an }H\text{-cell of }\mathcal{K}\\\mathcal{C}'\subseteq \mathcal{P}'}}\mathcal{C}',\\
 F'\coloneqq F+\eta_Z\operatorname{dist}(\cdot,\mathcal{C}_{\mathrm{box}}),\qquad
 \beta_{\mathrm{box}}\coloneqq\eta_Z[R^*]_n/2 .
 \end{gathered}
\]
The chain of cubes fixes $\mathcal{P}',\mathcal{K}',F'$ and indexes the local tables used below.
Reuse these data at every entry into the same box chain.

\emph{Return condition for a box.}
Seek a queried $\boldsymbol{y}\in \mathcal{K}'$ with
$F'(\boldsymbol{y})\le F'(\boldsymbol{v})=F(\boldsymbol{v})$ satisfying
\[
 \chi_{f_{\mathrm{sc}},\mathcal{P}'}(\boldsymbol{y})\le1/2\qquad\text{or}\qquad F'(\boldsymbol{y})\le F(\boldsymbol{v})-\beta_{\mathrm{box}} .
\]
Return such a point to the calling search. On a new face of
$\mathcal P'$ report a decrease in $F$ to the parent. Off the new
faces the residual test transfers to $\mathcal P$, and any decrease
in $F'$ transfers to $F$.

\emph{Steps in the current box.} Check the return condition after every step.
\begin{enumerate}
\item \textbf{Direct descent or table preparation.}
If $R^*\le S$, use direct descent on $\mathcal{K}'$ until the box returns.
Otherwise the labels of each allowed $H$-cell of $\mathcal K'$ are
its $n_{\mathrm{lab}}\coloneqq(H/w)^d$ subcells of side $w$. Evaluate a
label score only when a trial, a resampling draw or a membership test
requires it. Query the subcell center if its reply is unavailable.
The score is the minimum over the subcell of the model
\eqref{eq:common-model} formed at its center for $F'$.
On first use of this box chain prepare the local tables as in
Appendix~\ref{app:translated-local-grids}. Use one minimum
$\theta_{\mathrm{pool}}$ over the trials in all these tables as in
Appendix~\ref{app:two-component-samples}.

\item \textbf{Starting point.}
If $\theta_{\mathrm{pool}}<+\infty$, take the first trial attaining it in the specified
order. On first use of this box chain query the representative of the subcell
retained by that trial. At each entry choose between this point and $\boldsymbol{v}$ by
the smaller $F'$-value, favoring $\boldsymbol{v}$ in a tie. If no score is finite, keep $\boldsymbol{v}$.
This comparison selects only the starting point for descent.
Keep the original entrance value $F(\boldsymbol v)$ in the return test.

\item \textbf{Successor or descent.}
If the return condition is not met, start from the chosen point and perform
\[
 \begin{cases}
 \text{one successor call with parameter } Z^+,&X'<U^{c_{\mathrm{dec}}-1},\\
 \text{direct descent on }\mathcal{K}'\text{ for success or decrease }U,&X'=U^{c_{\mathrm{dec}}-1}.
 \end{cases}
\]
A successor uses the current scale $B_{\mathrm{dec}}$ and depth $r$.
If the box has not returned, denote the point reached by $\boldsymbol y$.

\item \textbf{Local entries.}
At $\boldsymbol y$ apply the local search of Appendix~\ref{app:local-entrances}.
After each local return, check the box return condition in $\mathcal P'$
for $F'$. If it fails, repeat this step at the returned point, locating
a local cube afresh with the same tables. There is at most one
same-scale successor call per box call.
\end{enumerate}

\begin{proof}[Proof of \Cref{result:coupled-search-bounds}]
We first derive \eqref{eq:known-task} from \eqref{eq:allowed-task} at
the same scale, then prove \eqref{eq:allowed-task}.

For $U^\delta>Z_*^4$, assume both bounds at recursion depth $r+1$ for scales
at most $B_{\mathrm{dec}}^{3/4}$. Appendix~\ref{app:closing-the-induction}
treats direct descent for $U^\delta\le Z_*^4$ and fixes $a_0$ and then $r_0$.

\paragraph{Derivation of the second bound from the first.}
At each intermediate target $t$, take $B_{\mathrm{dec}}=u$ and $U,X,x$
as in Appendix~\ref{app:search-induction}. Recall $Y$ as defined just
before \eqref{eq:volume-charge} and $F_{\mathrm{start}}(\boldsymbol v)\le\theta_{\mathrm{init}}$.
The strict boundary inequality persists and each cell of $\mathcal{K}$ that is not allowed satisfies
$F>\theta_{\mathrm{init}}-3t/4>F_{\mathrm{start}}(\boldsymbol v)-t$.

Since $x\le m_0-1<\beta_d$, we have
\[
 \frac tR=\Theta_d(U^{\beta_d}/X)=\Omega_d(1),\qquad
 \frac{St}R=\Theta_d(u X^{-\delta}),\qquad
 \frac{X^{-\nu_{\mathrm{vol}}-\delta}}{t^{\nu_{\mathrm{vol}}}}=\frac{X^{-\delta}}{u^{P_{\mathrm{cost}}-2}} .
\]
There are $O_d(r^2t/R)$ calls per entry into the known union search at this $t$,
including a possible interruption. Before the first batch, \eqref{eq:allowed-volume}
bounds the conditional expectation of $N_{\mathrm{allow}}$ by $C_d V_{\mathcal{K}}/(s_{\mathrm{init}}t^{\nu_{\mathrm{vol}}})$.
Thus \eqref{eq:allowed-task} bounds the expected query count for these calls by
\[
 C_d r^{a_0} X^{-\delta}
 \left(r^2u\,\mathbb E[I]+\frac{Y}{s_{\mathrm{init}}}\mathbb P[I>0]\right).
\]
Now $\sum_t X^{-\delta}=O_d(1)$ and $Y/s_{\mathrm{init}}\le B_{\mathrm{shared}}(V_{\mathcal{K}},u)$ by
\eqref{eq:volume-charge}. Adding \eqref{eq:initial-terminal-cost}
proves \eqref{eq:known-task} with $C_d$ independent of $a_0,r_0$.

\paragraph{Descent at the current scale.}
We now prove \eqref{eq:allowed-task} for $U^\delta>Z_*^4$.

By grid alignment the supplied list gives precisely the full $H$-cells in $\mathcal{K}'$.
As in Appendix~\ref{app:cells-and-boundaries},
\[
 \mathcal{P}'\cap(\mathcal{K}\setminus\partial_{\mathcal{P}} \mathcal{K})\subseteq \mathcal{K}'\subseteq \mathcal{P}'\cap \mathcal{K},
 \qquad \partial_{\mathcal{P}'}\mathcal{K}'\subseteq \mathcal{P}'\cap\partial_{\mathcal{P}} \mathcal{K} .
\]
In particular $\boldsymbol{v}\in \mathcal{K}'$ by the strict boundary inequality.
For the return test apply \Cref{result:restricted-box-boundary}
(item~\ref{item:restricted-box-return}) with the whole parent box $\mathcal{P}$
as the closed region, whose relative boundary is empty. Take
$b=F(\boldsymbol{v})$, $r_{\mathrm{ext}}=[R^*]_n$ and penalty coefficient $\eta_Z$.
Every returned point $\boldsymbol{y}$ satisfies $F'(\boldsymbol{y})\le F(\boldsymbol{v})$.
Thus on a new face $F(\boldsymbol{y})\le F(\boldsymbol{v})-2\beta_{\mathrm{box}}$.
Off the new faces, success in $\mathcal{P}'$ transfers to $\mathcal{P}$.
Any decrease transfers since $F\le F'$. This gives $c_1=\eta/2$ in the initial box.
The strict boundary inequality and the bound on cells that are not
allowed persist because $F'\ge F$ with equality at $\boldsymbol{v}$.

If $R^*\le S$, direct descent on $\mathcal{K}'$ uses $O_d(S)$ queries and ends the box call.

Initially $Z_*^\kappa<U^{\kappa\delta/4}<U^{c_{\mathrm{dec}}-1}$.
At a successor with a table, $z+ax<c_{\mathrm{dec}}-1$.
Thus $1\le Z\le X'\le U^{c_{\mathrm{dec}}-1}$ whenever we prepare a table.
The sides $w,H,[R^*]_n$ are nested in increasing order.
Indeed $U^{c_{\mathrm{dec}}}/X'\le B_{\mathrm{dec}}^{c_{\mathrm{dec}}}/X$ by \eqref{eq:allowed-parameters} and $x\le m_0-1<\beta_d$,
and $H\le U\le R^*$ before rounding, with $H$ on the dyadic grid.
A successor is called only for $X'<U^{c_{\mathrm{dec}}-1}$, so its $R^*$ exceeds $U$
even when it ends by direct descent.

Direct descent for $X'=U^{c_{\mathrm{dec}}-1}$ uses $O_d(U)$ queries and occurs at most once along a chain.

If the call remains unfinished after the successor, $F'$ has decreased by
at least
\[
 \frac{\eta_{Z^+}}2[U^{c_{\mathrm{dec}}}/Z^+]_n
 \ge\frac{\eta r^{-2}(Z^+)^\gamma}{4}\frac{U^{c_{\mathrm{dec}}}}{X'}
 \ge\frac{\eta r^2}{4}\frac{U^{c_{\mathrm{dec}}}}{X'}
\]
since $X'=(Z^+)^\kappa$ and $Z^+\ge Z_*$. For $X'=U^{c_{\mathrm{dec}}-1}$ the decrease
is at least $U=U^{c_{\mathrm{dec}}}/X'$ if still unfinished. Both exceed $d^{3/2}w^3/3$
for sufficiently large $r_0$, since $w^3\le c_0^3 U^{c_{\mathrm{dec}}}/X'$.
For any label $\mathcal{C}_{\mathrm{sub}}$ of score at least $\theta_{\mathrm{pool}}$, the center
error in \eqref{eq:score-bracket} is at most $d^{3/2}w^3/16$. Thus the
new point $\boldsymbol{y}$ satisfies
\[
 F'(\boldsymbol{y})<\theta_{\mathrm{pool}}-d^{3/2}w^3/3\le\min_{\mathcal{C}_{\mathrm{sub}}}F' .
\]
When $\theta_{\mathrm{pool}}=+\infty$ every label is low. On all $H$-cells
of $\mathcal{K}'$ that are not allowed, $F'>F'(\boldsymbol{y})$ as well. Hence every subcell
of $\mathcal{K}'$ containing $\boldsymbol{y}$ is a low label. These inequalities persist as $F'$
decreases. The same argument applies at each entry. The rest of this box
call uses the same local tables without a further same-scale successor.

\subsection{Selection and preparation of local tables}
\label{app:translated-local-grids}

We continue the proof of \Cref{result:coupled-search-bounds} by estimating
the cost of selecting local cubes and preparing their tables. This cost
enters \eqref{eq:allowed-task} only on first use of each box chain from
Appendix~\ref{app:nested-search-boxes}.
Let $N'_{\mathrm{allow}}$ count the allowed $H$-cells in $\mathcal{K}'$.
We subdivide the box of nominal side $R^*=U^{m_0-\ell}$.
The subdivision level $Q$ measures the reduction from the initial side
$U^{m_0}$, so the reduction from the current box has exponent $Q-\ell$.
Set $\alpha\coloneqq4\log_U Z_*$ for the offset in the initial level and $\zeta\coloneqq3/2-2\delta$. Put
\begin{equation}\label{eq:subdivision-exponents}
\begin{gathered}
 \eta_{\mathrm{cap}}\coloneqq(\nu_{\mathrm{vol}}+\delta)x+\gamma z,\qquad p_{\mathrm{cap}}\coloneqq U^{-\eta_{\mathrm{cap}}},\qquad
 \Delta\coloneqq U^Q,\\
 \nu_{\mathrm{addr}}(Q)\coloneqq2+\nu_{\mathrm{vol}}x-dQ,\qquad
 \mu_{\mathrm{split}}(Q)\coloneqq1+(\nu_{\mathrm{vol}}+1)x/2+\ell/2-\zeta Q,\\
 Q_{\min}\coloneqq\ell+2x/5+\alpha,\qquad
 Q_{\max}\coloneqq\frac{1+(\nu_{\mathrm{vol}}-1)x/2-\ell/2}{d-\zeta},\\
 a_Q\coloneqq[U^{m_0-Q}]_n,\qquad
 R_Q\coloneqq[U^{m_0-(1+\gamma)Q}]_n,\qquad
 s_Q\coloneqq \nu_{\mathrm{entry}}+\ell-\kappa Q,\qquad u_Q\coloneqq U^{s_Q} .
\end{gathered}
\end{equation}
At level $Q$, enlarge each cube of side $a_Q$ by $R_Q$ on each side.
The $H$-cells of this enlargement before clipping are its addresses.
The exponent $\nu_{\mathrm{addr}}(Q)$ controls their number and
$\mu_{\mathrm{split}}(Q)$ sets the subdivision threshold. Start at $Q_{\min}$ and update
$Q\gets\min\{Q_{\max},\kappa Q\}$ until $Q=Q_{\max}$, where these exponents agree.
We will charge each entry at scale $u_Q$ in proportion to the enlargement width.
Appendix~\ref{app:exponent-verification} verifies $Q_{\min}<Q_{\max}$ and, for
$Q_{\min}\le Q\le Q_{\max}$,
\begin{equation}
\label{eq:common-local-bounds}
\begin{gathered}
 \nu_{\mathrm{addr}}(Q)-\mu_{\mathrm{split}}(Q)=(d-\zeta)(Q_{\max}-Q)\ge0,\qquad
 2\mu_{\mathrm{split}}(Q)-\nu_{\mathrm{addr}}(Q)-\eta_{\mathrm{cap}}\ge\delta Q,\\
 s_Q-\mu_{\mathrm{split}}(Q)\ge\ell/2+Q/20,\qquad \nu_{\mathrm{cell}}>\nu_{\mathrm{vol}}c_{\mathrm{dec}}s_Q,\qquad s_Q<3(1+\beta_d)/4 .
\end{gathered}
\end{equation}
Thus $\nu_{\mathrm{addr}}(Q)\ge\mu_{\mathrm{split}}(Q)\ge\eta_{\mathrm{cap}}+\delta Q>0$, $1\le u_Q\le B_{\mathrm{dec}}^{3/4}$ and
$h_n(u_Q^{c_{\mathrm{dec}}})\le H$. As $d(m_0-Q)-\nu_{\mathrm{cell}}=\nu_{\mathrm{addr}}(Q)$ and $\delta/d>\gamma$,
rounding gives $R_Q/H\ge U^{\nu_{\mathrm{addr}}(Q)/d-\gamma Q}/(2c_0)\ge8$.

Write $\Delta_{\min}\coloneqq U^{Q_{\min}}\ge Z_*^4 Z$.
Before the capped last step $\Delta$ increases to $\Delta^\kappa$,
at least doubling. With $\Delta=U^Q$ evaluated at each level $Q$, counting
the last step separately gives, for fixed $b>0$,
\begin{equation}\label{eq:local-scale-sum}
 \sum_Q\Delta^{-b}\le C_b\Delta_{\min}^{-b},\qquad
 \Delta_{\min}^{-\gamma}\le r^{-16}Z^{-\gamma}.
\end{equation}

\paragraph{Random shift.}
Draw the common random shift $\sigma$ uniformly from $\{0,H,\ldots,a_{Q_{\min}}-H\}$.
Translate every local grid in this box by $(\sigma,\ldots,\sigma)$,
keeping the $H$- and $w$-grids fixed. At subdivision level $Q$ take each local cube
$\mathcal{C}$ meeting $\mathcal{P}'$ in full dimension. Its enlargement and address count
before clipping are
\[
 \mathcal{C}+[-R_Q,R_Q]^d,\qquad
 N_Q\coloneqq\left(\frac{a_Q+2R_Q}{H}\right)^d=\Theta_d(U^{\nu_{\mathrm{addr}}(Q)}) .
\]
Reject addresses outside $\mathcal{P}'$ or $\mathcal{K}'$ without querying.
Each child side divides its parent side and the enlargement widths
do not increase. Hence child enlargements lie in the corresponding
parent enlargements even if the rounded grids coincide.

\paragraph{Subdivision test.}
Consider all cubes at $Q_{\min}$, then only the children of cubes that pass the
subdivision test. For $Q<Q_{\max}$ sample
$k_Q\coloneqq\left\lceil6 N_Q(\log\Delta)U^{-\mu_{\mathrm{split}}(Q)}\right\rceil$
addresses uniformly with replacement using independent draws. The subdivision
test passes as soon as a membership test finds an allowed address and fails
if none is found.

\emph{Conditional probabilities.} Let $m_{\mathrm{allow}}(\mathcal{C})$ count the allowed addresses in the enlargement.
For $Q<Q_{\max}$, conditional on the history when the test starts,
\begin{equation}
\label{eq:one-hit-test}\begin{aligned}
 \mathbb P[\text{pass}]&\le k_Q m_{\mathrm{allow}}(\mathcal{C})/N_Q
       \le C_d(\log\Delta)m_{\mathrm{allow}}(\mathcal{C})U^{-\mu_{\mathrm{split}}(Q)},\\
 \mathbb P[\text{fail}]&=(1-m_{\mathrm{allow}}(\mathcal{C})/N_Q)^{k_Q}\le\Delta^{-6}
       \qquad\text{if }m_{\mathrm{allow}}(\mathcal{C})>U^{\mu_{\mathrm{split}}(Q)} .
\end{aligned}
\end{equation}
Here $\nu_{\mathrm{addr}}(Q)\ge\mu_{\mathrm{split}}(Q)$ absorbs the rounding in $k_Q$. The second
bound follows from $(1-m_{\mathrm{allow}}(\mathcal{C})/N_Q)^{k_Q}\le\exp(-k_Qm_{\mathrm{allow}}(\mathcal{C})/N_Q)$.

\paragraph{Table selection.}
On each branch select the enlargement at the first failed subdivision
test or, without a test, at $Q_{\max}$. Use the $H$-cell addresses of the
enlargement before clipping as the table positions in
\Cref{result:component-resampling-cost}, with $N=N_Q$ and
$m_{\mathrm{allow}}=m_{\mathrm{allow}}(\mathcal{C})$. As in
Appendix~\ref{app:nested-search-boxes}, the labels of an allowed $H$-cell are
its subcells of side $w$.
Join intersecting allowed $H$-cells in the enlargement. Each cell has
at most $3^d-1$ neighbors, uniformly over all tables and levels.
Choose $C_*\ge1$ depending only on $d$ with
$N_{Q_{\max}}\le C_*U^{\mu_{\mathrm{split}}(Q_{\max})}$.
For the law of the random cap $M_{\mathrm{cap}}$ use $p_{\mathrm{cap}}$ and
\begin{equation}
\label{eq:enumeration-limits}
 b_{\min}\coloneqq U^{\nu_{\mathrm{addr}}(Q)-\mu_{\mathrm{split}}(Q)}\Delta^\delta,\qquad
 b_{\max}\coloneqq C_* U^{\mu_{\mathrm{split}}(Q)} .
\end{equation}
Here $\nu_{\mathrm{addr}}(Q_{\max})=\mu_{\mathrm{split}}(Q_{\max})$ ensures such a choice of $C_*$.
By \eqref{eq:common-local-bounds}, $1\le b_{\min}\le b_{\max}\le C_*u_Q$.
Condition on the common random shift and the subdivision tests. Then run
independent trials at the table positions for the common threshold $\theta_{\mathrm{pool}}$.

\paragraph{Overlap of the selected enlargements.}
A fixed $H$-cell lies in at most one selected cube before enlargement
and in $O_d(1)$ enlargements at each $Q$. For an extra occurrence,
its center $\boldsymbol{p}$ must be within $R_Q+H$ of a grid hyperplane at subdivision level $Q$.
Write $\mathcal G_Q$ for the union of all these hyperplanes before selection.
Since $a_Q$ divides $a_{Q_{\min}}$, $\sigma$ modulo $a_Q$ is uniform
on the $H$-spaced offsets. A union bound over coordinates gives
\[
 \mathbb P[\operatorname{dist}(\boldsymbol{p},\mathcal G_Q)\le R_Q+H]
 \le C_d\frac{R_Q+2H}{a_Q}\le C_d'\Delta^{-\gamma} .
\]
This event on the full grid bounds extra occurrences regardless of the
subdivision tests. By \eqref{eq:local-scale-sum}, the expected
multiplicity is $O_d(1)$. Hence the allowed-position term in
\eqref{eq:sampling-preparation} accounts for $O_d(p_{\mathrm{cap}} N'_{\mathrm{allow}})$ membership tests
and score evaluations in expectation over all selected tables.

\paragraph{Membership tests during subdivision and at the start of each trial.}
At subdivision level $Q$ the expected numbers of membership tests per
address during subdivision and at the start of a trial are at most
$C_d(\log\Delta) U^{-\mu_{\mathrm{split}}(Q)}$ and $p_{\mathrm{cap}}/b_{\min}$, respectively.
By \eqref{eq:common-local-bounds} and \eqref{eq:enumeration-limits},
\[
 U^{-\mu_{\mathrm{split}}(Q)}\le p_{\mathrm{cap}}/b_{\min}=U^{-\eta_{\mathrm{cap}}-\nu_{\mathrm{addr}}(Q)+\mu_{\mathrm{split}}(Q)}\Delta^{-\delta}.
\]
At $Q=Q_{\min}$ we have $O_d(U^{d(Q-\ell)})$ cubes, each with
$O_d(U^{\nu_{\mathrm{addr}}(Q)})$ addresses. Appendix~\ref{app:exponent-verification} gives
\begin{equation}\label{eq:first-grid-inequality}
 \nu_{\mathrm{entry}}+\eta_{\mathrm{cap}}-\mu_{\mathrm{split}}(Q)-d(Q-\ell)+4\alpha\ge Q/4\qquad(Q=Q_{\min}).
\end{equation}
At this level the expected number of tests of each kind is $O_d(S Z_*^{16} Z^{-\gamma})$ since
$U^{4\alpha}=Z_*^{16}$ and $Z^\gamma\log\Delta\le\Delta^\gamma\log\Delta
=O(\Delta^{1/4})$.

For consecutive $\bar Q,Q$, the sum of the address counts of all children
of one parent is at most
\[
 C_d(a_{\bar Q}/a_Q)^d(a_Q/H)^d\le C_d' U^{\nu_{\mathrm{addr}}(\bar Q)}.
\]
Use the conditional pass probability of the subdivision test in \eqref{eq:one-hit-test}
at each possible parent $\mathcal{C}$. We have $m_{\mathrm{allow}}(\mathcal{C})\le N'_{\mathrm{allow}}$ and, by bounded
overlap, $\sum_{\mathcal{C}} m_{\mathrm{allow}}(\mathcal{C})=O_d(N'_{\mathrm{allow}})$. The expected number of addresses
considered at $Q$ is at most
\[
 C_d N'_{\mathrm{allow}}(\log\Delta) U^{\nu_{\mathrm{addr}}(\bar Q)-\mu_{\mathrm{split}}(\bar Q)}.
\]
Since $d-\zeta<3$ and $Q-\bar Q\le\delta Q/4$,
\[
 \begin{gathered}
 \nu_{\mathrm{addr}}(\bar Q)-\mu_{\mathrm{split}}(\bar Q)\le \nu_{\mathrm{addr}}(Q)-\mu_{\mathrm{split}}(Q)+3\delta Q/4,\\
 U^{\nu_{\mathrm{addr}}(\bar Q)-\mu_{\mathrm{split}}(\bar Q)}p_{\mathrm{cap}}/b_{\min}\le p_{\mathrm{cap}}\Delta^{-\delta/4}.
 \end{gathered}
\]
Hence the expected number of membership tests is
$O_d(p_{\mathrm{cap}} N'_{\mathrm{allow}}(\log\Delta)^2\Delta^{-\delta/4})$.
Sum by \eqref{eq:local-scale-sum}, absorbing the logarithms in half
the exponent. With $O_d(r)$ queries per membership test or score
evaluation, the expected query count for preparing all tables in this
box is bounded, for a polynomial $P_1$ independent of $a_0$, by
\begin{equation}
 P_1(r)(S Z^{-\gamma}+p_{\mathrm{cap}} N'_{\mathrm{allow}}).\label{eq:box-table-cost}
\end{equation}
Only membership tests and score evaluations performed by the algorithm require oracle replies.
In Appendix~\ref{app:closing-the-induction}, we charge
\eqref{eq:box-table-cost} once, on first use of each box chain.

\subsection{Local entries and components above the resampling limit}
\label{app:local-entrances}

We resume the box search of Appendix~\ref{app:nested-search-boxes} at
$\boldsymbol{y}$, bound the sum of the widths over local entries and
account separately for components too large to resample.

\subsubsection*{Local search in a selected cube}
\emph{Input.} Use the current point $\boldsymbol y$, the box data in
Appendix~\ref{app:nested-search-boxes} and the tables of
Appendix~\ref{app:translated-local-grids}.

\emph{Output.} Return a queried point giving success in $\mathcal{P}'$ or a
decrease in $F'$ of at least $\beta_Q\coloneqq\eta_Z R_Q/16$, where $Q$
is the level selected below.

\emph{Queries.} On reentry to the same box chain reuse the tables and threshold,
and within each table reuse the resampling choice for each component.
Compare starting values afresh at every entry.

\emph{Main steps.}
\begin{enumerate}
\item \textbf{Locate the component.}
Choose the first finest local cube containing $\boldsymbol{y}$ with
full-dimensional intersection with $\mathcal{P}'$. Follow its ancestors from the
top to the first selected cube $\mathcal{C}$, at subdivision level $Q$. Put
\[
 \mathcal{P}_{\mathcal{C}}\coloneqq \mathcal{P}'\cap(\mathcal{C}+[-R_Q,R_Q]^d).
\]
Enumerate the component $\mathcal D$ of the first allowed $H$-cell
containing $\boldsymbol{y}$ in the intersection graph of allowed $H$-cells in $\mathcal{P}_{\mathcal{C}}$.
Put
\[
 m\coloneqq\#\mathcal D,\qquad \mathcal{K}_{\mathcal D}\coloneqq
 \bigcup_{\mathcal{C}'\in\mathcal D}\mathcal{C}',\qquad
 \operatorname{vol}_d \mathcal{K}_{\mathcal D}=mH^d .
\]
Test the neighbors and cache the results in this table.

\item \textbf{Choose the region.}
If $m>b_{\max}$, skip resampling and proceed directly to the
whole-component search at scale $u_Q$, including in the initial box for $d=3$.

If $m\le b_{\max}$, resample on first entry to $\mathcal D$ in this
table as in Appendix~\ref{app:two-component-samples}.
Follow the table in Appendix~\ref{app:resampling-choices}.
In the initial box, if the choice is low labels, enumerate the
component of low $w$-cells in $\mathcal K_{\mathcal D}$ containing
$\boldsymbol y$, test its neighbors and cache the tests for $F'$.
In the initial box for $d=3$ with $m\le b_{\max}$, apply
Appendix~\ref{app:three-dimensional-cut} to the selected region
and return the point found.

\item \textbf{Search at a smaller scale.}
This step applies only if the preceding step did not return a point.
For a search confined to $\mathcal{P}_{\mathcal{C}}$ use
\begin{equation}\label{eq:fixed-local-objective}
 F_{\mathcal{C}}\coloneqq F'+(\eta_Z/16)\operatorname{dist}(\cdot,\mathcal{C}).
\end{equation}
\emph{For the whole component,} use the search of Appendix~\ref{app:search-induction}
on $\mathcal K_{\mathcal D}$ at scale $u_Q$.

\emph{For low labels in the initial
box for $d=4$,} use that search on the low component containing
$\boldsymbol y$ at scale $U^{3/5}$. In both cases use $F_{\mathcal C}$
at depth $r+1$ and return the point found.

\emph{For low labels in a successor box,} use the decrease procedure of
Appendix~\ref{app:nested-search-boxes} on $\mathcal K_{\mathcal D}$ with
these labels as allowed cells. Use $F_{\mathcal C}$, scale $U$, depth $r+1$
and the parameters in Appendix~\ref{app:resampling-choices}.
Keep the low-label tests based on $F'$ fixed. Starting at $\boldsymbol y$,
repeat these calls with the same $F_{\mathcal C}$, using each returned
point as the next starting point, until success in $\mathcal P_{\mathcal C}$
or a value at most $F_{\mathcal C}(\boldsymbol y)-\beta_Q$.
Only then remove the local penalty and return the point reached.
\end{enumerate}

\paragraph{Proof of the return guarantee.}
All cells of $\mathcal{K}'$ in $\mathcal{P}_{\mathcal{C}}$ containing $\boldsymbol{y}$ are allowed and belong to
this component. By
Appendix~\ref{app:cells-and-boundaries}, the strict boundary inequality
and the bound on cells that are not allowed give
$F'>F'(\boldsymbol{y})$ on $\partial_{\mathcal{P}_{\mathcal{C}}}\mathcal{K}_{\mathcal D}$.
Here $F_{\mathcal{C}}(\boldsymbol{y})=F'(\boldsymbol{y})$. Apply
\Cref{result:restricted-box-boundary} (item~\ref{item:restricted-box-return})
with the whole parent box $\mathcal{P}'$ as the closed region,
$b=F'(\boldsymbol{y})$, $r_{\mathrm{ext}}=R_Q$ and penalty coefficient $\eta_Z/16$
as in \eqref{eq:fixed-local-objective}. Success on $\mathcal{K}_{\mathcal D}$ in
$\mathcal{P}_{\mathcal{C}}$ for $F_{\mathcal{C}}$ gives success in $\mathcal{P}'$ off the new faces
and a decrease of at least $\beta_Q$ in $F'$ on a new face.
A decrease of $\beta_Q$ in $F_{\mathcal{C}}$ also suffices since $F'\le F_{\mathcal{C}}$.

\paragraph{Cost over local entries.}

Let $I_{\mathrm{loc}}$ count actual local entries in one box call, including a
possibly interrupted last entry. If entry $i$, $1\le i\le I_{\mathrm{loc}}$, occurs
at level $Q$, write $R_i,u_i,\Delta_i$ for the corresponding
values of $R_Q,u_Q,U^Q$. For $I_{\mathrm{loc}}>0$ all
but the last entry have contributed a decrease in $F'$, so
\[
 \frac{\eta_Z}{16}\sum_{i=1}^{I_{\mathrm{loc}}-1}R_i<\frac{\eta_Z[R^*]_n}{2},
 \qquad R_{I_{\mathrm{loc}}}\le R^* .
\]
Since $s_Q+(1+\gamma)Q-\ell=\nu_{\mathrm{entry}}-\gamma Q$, rounding down the widths gives
$u_i\le 2S(R_i/R^*)\Delta_i^{-\gamma}$. Thus, also for $I_{\mathrm{loc}}=0$,
\begin{equation}\label{eq:sum-of-entries}
 \sum_{i=1}^{I_{\mathrm{loc}}} R_i\le9R^*,\qquad
 \sum_{i=1}^{I_{\mathrm{loc}}} u_i\le18S\Delta_{\min}^{-\gamma}.
\end{equation}
Consequently all charges of order $(r+1)^{a_0+2}u_i$ per local entry
sum to $O_d((r+1)^{a_0+2}S\Delta_{\min}^{-\gamma})$ per box call.
This covers the entry term of \eqref{eq:known-task} at any scale
at most $u_i$. For $m\le b_{\max}$ it also covers enumeration and
resampling at the first entry in this table, since
$m\le t_{\mathrm{cap}}(m)\le b_{\max}\le C_d u_i$ by \eqref{eq:common-local-bounds}
and these operations cost $O_d(r u_i)$. We apply this rule to actual
entries inside the expectation and charge shared volume and label
costs separately.

\paragraph{Components larger than the resampling limit.}
For $m>b_{\max}$, apply the induction hypothesis \eqref{eq:known-task}
on $\mathcal{K}_{\mathcal D}$ for $F_{\mathcal{C}}$ at scale $u_Q$ and depth $r+1$.
Reuse the search on reentry to $\mathcal D$ in this table.
Here $h_n(u_Q^{c_{\mathrm{dec}}})\le H$, $\mathcal{P}_{\mathcal{C}}$ is aligned and $u_Q\le B_{\mathrm{dec}}^{3/4}$.
Such components require a failed subdivision test at $Q<Q_{\max}$ with $m_{\mathrm{allow}}(\mathcal{C})>U^{\mu_{\mathrm{split}}(Q)}$.
Fix $Q$ and sum over these components in all selected tables at $Q$.
Together they contain at most $m_{\mathrm{allow}}(\mathcal{C})$ cells per table. Condition
on the common random shift and use \eqref{eq:one-hit-test} at each possible cube
before selecting the tables. Bounded overlap gives
\[
 \mathbb E\left[\sum_{\mathcal D:m>b_{\max}}m\,\middle|\,\sigma\right]
 \le\Delta^{-6}\sum_{\mathcal{C}\text{ at }Q}m_{\mathrm{allow}}(\mathcal{C})
 \le C_d N'_{\mathrm{allow}}\Delta^{-6}.
\]
Since $x\le5Q/2$ and $z\le\ell\le Q$, we have $\eta_{\mathrm{cap}}\le5Q$ and
\[
 \nu_{\mathrm{cell}}+\eta_{\mathrm{cap}}-(P_{\mathrm{cost}}-1)s_Q
 =\delta x+\gamma z+(P_{\mathrm{cost}}-1)(\kappa Q-ax-\ell)\le5Q .
\]
Thus the first enumeration and the term linear in the volume in
\eqref{eq:known-task} together contribute at most
\[
 C_d (r+1)^{a_0+2}p_{\mathrm{cap}} N'_{\mathrm{allow}}\Delta^{5-6}
 = C_d (r+1)^{a_0+2}p_{\mathrm{cap}} N'_{\mathrm{allow}}/\Delta
\]
to the expected query count at subdivision level $Q$. This also covers the initial box for $d=3$.
It remains to bound the costs of the two choices after resampling for
components with $m\le b_{\max}$.

\subsection{Query costs of the two choices after resampling}
\label{app:resampling-choices}

\paragraph{Local search rule.}
For $m\le b_{\max}$, the table gives the operation in
Appendix~\ref{app:local-entrances} for each outcome of resampling in
Appendix~\ref{app:two-component-samples}. If at least one draw is low, we
select the whole component. Otherwise we select all its low labels.
\[
\begin{array}{l|cc}
 \text{Box}&\text{At least one low label drawn}&\text{No low label drawn}\\ \hline
 \text{Initial, }d=3&\text{cut on the }H\text{-grid}&\text{cut on the }w\text{-grid}\\
 \text{Initial, }d=4&\text{search at scale }u_Q&\text{search at scale }U^{3/5}\\
 \text{Successor, }d=3,4&\text{search at scale }u_Q&\text{seek a decrease at scale }U
\end{array}
\]

We bound \eqref{eq:component-charges} for these choices.
Appendix~\ref{app:three-dimensional-cut} treats the cuts.

\paragraph{Whole component.}
In every successor and in the initial box for $d=4$, use the induction
hypothesis \eqref{eq:known-task} on $\mathcal{K}_{\mathcal D}$ in $\mathcal{P}_{\mathcal{C}}$ for $F_{\mathcal{C}}$ at scale
$u_Q$ and recursion depth $r+1$.
Since $\operatorname{vol}_d \mathcal{K}_{\mathcal D}=mH^d$, we can take
$B_{\mathcal{D}}^{\mathrm{all}}=C_d (r+1)^{a_0}B_{\mathrm{shared}}(mH^d,u_Q)$.
By \eqref{eq:two-volume-rates} and \eqref{eq:enumeration-limits},
then by \eqref{eq:ordinary-exponents} in Appendix~\ref{app:exponent-verification},
\begin{equation}\label{eq:whole-component-inequality}
\begin{aligned}
 \frac{B_{\mathcal{D}}^{\mathrm{all}} t_{\mathrm{cap}}(m)}{p_{\mathrm{cap}} m}
 &\le C_d (r+1)^{a_0}
 \max\left\{\begin{gathered}
    \Delta^\delta U^{\eta_{\mathrm{cap}}+\nu_{\mathrm{addr}}(Q)-\mu_{\mathrm{split}}(Q)+\nu_{\mathrm{cell}}-(P_{\mathrm{cost}}-1)s_Q},\\
              U^{\eta_{\mathrm{cap}}+(\mu_{\mathrm{split}}(Q)+\nu_{\mathrm{cell}}-(P_{\mathrm{cost}}-2)s_Q)/2}
 \end{gathered}\right\}\\
 &\le C_d (r+1)^{a_0} S\Delta^{-\delta}.
\end{aligned}
\end{equation}
The term linear in the volume uses $\delta Q$ of the first margin
for $b_{\min}$. The square root of the volume halves the second margin.
Both remaining margins exceed $\delta Q$.

\paragraph{Low labels in the initial box.}
In both dimensions, if no resampled label is low, consider the
component of low $w$-cells containing $\boldsymbol y$ enumerated in
Appendix~\ref{app:local-entrances}.
At each entry the strict boundary inequality on $\mathcal{K}_{\mathcal D}$ or a neighboring
$w$-cell of score at least $\theta_{\mathrm{pool}}$ gives
\[
 F_{\mathcal{C}}\ge F'>F'(\boldsymbol{y})=F_{\mathcal{C}}(\boldsymbol{y})
 \qquad\text{on the component boundary in }\mathcal{P}_{\mathcal{C}} .
\]
In every box $n_{\mathrm{lab}}=(H/w)^d=\Theta_d(U X^{-\nu_{\mathrm{vol}}}(X')^{\nu_{\mathrm{vol}}})$.
Initially $Z=1$ and $X'=Z_*^\kappa$, so
\begin{equation}\label{eq:initial-low-labels}
 p_{\mathrm{cap}}^{-1}n_{\mathrm{lab}}\le C_d U X^\delta (X')^{\nu_{\mathrm{vol}}}\le C_d S Z_*^{\kappa \nu_{\mathrm{vol}}} .
\end{equation}

For $d=4$ apply the induction hypothesis \eqref{eq:known-task} separately
on the union of each such component in $\mathcal{P}_{\mathcal{C}}$ for $F_{\mathcal{C}}$ at recursion depth $r+1$
and scale $u_{\mathrm{low}}\coloneqq U^{3/5}$. Reuse the search on reentry.
Since $Q\le Q_{\max}$, $5\kappa<2(4-\zeta)$ and $0<\alpha<\delta$,
\[
 s_Q\ge1-\frac{\kappa}{4-\zeta}
      +\left(a-\frac{\kappa}{6(4-\zeta)}\right)x>\frac35,\qquad
 \frac{3c_{\mathrm{dec}}}{5}<c_{\mathrm{dec}}-\frac{\kappa\delta}{4}\le c_{\mathrm{dec}}-\log_U X' .
\]
Thus $1\le u_{\mathrm{low}}\le u_Q\le B_{\mathrm{dec}}^{3/4}$ and
$h_n(u_{\mathrm{low}}^{c_{\mathrm{dec}}})$ divides $w$. Thus the entry term fits
\eqref{eq:sum-of-entries}. The low components are disjoint and
each low cell contributes volume $w^4$. Including enumeration and
using the term linear in the volume in \eqref{eq:volume-charge}, we can take
\[
 A_{\mathcal{D}}^{\mathrm{low}}=C_d r+C_d(r+1)^{a_0}\frac{w^4}{u_{\mathrm{low}}^{P_{\mathrm{cost}}-1}} .
\]
Use \eqref{eq:initial-low-labels} for the first term. For the second,
$n_{\mathrm{lab}}w^4=H^4$, $\nu_{\mathrm{vol}}c_{\mathrm{dec}}=\sqrt2<17/12$ and $a\ge\delta$ give
\begin{equation}\label{eq:initial-low-volume}
 \frac{n_{\mathrm{lab}}w^4}{p_{\mathrm{cap}} u_{\mathrm{low}}^{P_{\mathrm{cost}}-1}}
 \le C_d U^{(2/5)(1+\sqrt2)+\delta x}\le C_d S U^{-1/30}.
\end{equation}

\paragraph{Low labels in every successor box.}
For $Z\ge Z_*$ apply the induction hypothesis \eqref{eq:allowed-task} on the whole union $\mathcal{K}_{\mathcal D}$
in $\mathcal{P}_{\mathcal{C}}$ with objective $F_{\mathcal{C}}$ from \eqref{eq:fixed-local-objective}.
Use the low labels as allowed cells. At recursion depth $r+1$ use the primed
parameters of \eqref{eq:allowed-parameters} at the smaller scale $B'_{\mathrm{dec}}\coloneqq U$, with
$x'\coloneqq\log_{U^{z_0}} X'$. Thus
\[
 B'_{\mathrm{dec}}=U\le B_{\mathrm{dec}}^{3/4},\qquad X'\le U^{c_{\mathrm{dec}}-1}=(U^{z_0})^{m_0-1},
 \qquad H'=w,\qquad R'=[U^{z_0m_0}]_n .
\]
Both $\mathcal{K}_{\mathcal D}$ and $\mathcal{P}_{\mathcal{C}}$ are aligned, and enumeration of $\mathcal D$ supplies the
required local lists. Each membership test uses the parent membership test and at most
one additional query at a center.

For every successor box considered here, \eqref{eq:box-succession} gives
$R^*=U^{c_{\mathrm{dec}}}/Z$. Since $1<U^{z_0m_0}\le U^{m_0}\le n$,
rounding down on the grid gives $U^{z_0m_0}/2<R'\le U^{z_0m_0}$.
Using $c_{\mathrm{dec}}-z_0m_0=1-z_0$, we obtain
\[
\frac{U^{1-z_0}}{Z}\le\frac{R^*}{R'}<\frac{2U^{1-z_0}}{Z}.
\]
Appendix~\ref{app:exponent-verification} gives
$m_0(1-z_0)>(1+\gamma)Q$, so monotonicity of the same rounding rule gives $R_Q\ge R'$.

In the loop of Appendix~\ref{app:local-entrances} starting at
$\boldsymbol{y}\in\mathcal C$ with $F_{\mathcal C}$ fixed, every intermediate
starting point $\boldsymbol v$, even outside $\mathcal C$, satisfies
\[
 \begin{gathered}
 F'(\boldsymbol{v})\le F_{\mathcal{C}}(\boldsymbol{v})\le F_{\mathcal{C}}(\boldsymbol{y})=F'(\boldsymbol{y}),\\
 F_{\mathcal{C}}\ge F'>F'(\boldsymbol{y})\quad\text{on }\partial_{\mathcal{P}_{\mathcal{C}}}\mathcal{K}_{\mathcal D}
       \text{ and on cells in }\mathcal{K}_{\mathcal D}\text{ with score }\ge\theta_{\mathrm{pool}} .
 \end{gathered}
\]
Remove the local penalty only after the last return. Each later local
entry starts in $\mathcal{C}$ and gives these inequalities at its own starting value.
The number of allowed cells equals the number of low labels in $\mathcal D$.
Thus $A_{\mathcal{D}}^{\mathrm{low}}=(r+1)^{a_0}(X')^{-\nu_{\mathrm{vol}}-\delta}$ and
\begin{equation}
 p_{\mathrm{cap}}^{-1}n_{\mathrm{lab}} A_{\mathcal{D}}^{\mathrm{low}}\le C_d (r+1)^{a_0}S Z^{\gamma-\delta}
 \le C_d (r+1)^{a_0} S Z^{-\delta/2}
\label{eq:successor-low-labels}
\end{equation}
since $X'\ge Z$ and $a\ge\delta$.

For local entry $i$ taking this branch, each completed decrease in
$F_{\mathcal C}$ is at least $c_1R'/(r+1)^2$. By the stopping rule
in Appendix~\ref{app:local-entrances}, the cumulative decrease from
$F_{\mathcal C}(\boldsymbol y)$ is still less than $\beta_Q$ whenever
a smaller-scale call starts. Thus the number of smaller-scale calls, including
a possibly interrupted last call, is at most
\[
 1+\frac{(r+1)^2\eta_Z R_i}{16c_1 R'}\le C_d(r+1)^2 R_i/R'
\]
since $R_i\ge R'$. Summing the widths by \eqref{eq:sum-of-entries} gives
$\sum_{i=1}^{I_{\mathrm{loc}}}(R_i/R')\le9R^*/R'<18U^{1-z_0}/Z$.
Multiplying by the entry rate $(r+1)^{a_0}U^{z_0}(X')^a$ in
\eqref{eq:allowed-task} bounds the contribution per box call inside
the expectation by a constant depending only on $d$ times
\begin{equation}\label{eq:smaller-entrances}
 (r+1)^{a_0+2}\frac{U^{1-z_0}}{Z}U^{z_0}(X')^a
 \le (r+1)^{a_0+2}S Z^{-\delta/2},
\end{equation}
since $X'\le Z^{\kappa^2}$, $a\kappa^2<1-\delta/2$ and $U\le S$.
In \eqref{eq:sum-of-entries}, we count a decrease in $F'$ only when the
local search returns a decrease of at least $\beta_Q$ to the box search.

\subsection{Layer cut in the initial box for \texorpdfstring{$d=3$}{d=3}}
\label{app:three-dimensional-cut}

For $d=3$, $Z=1$ and $m\le b_{\max}$, we bound \eqref{eq:component-charges}
by testing a layer in the selected region. This yields the required decrease
or leaves one last search.

\subsubsection*{Layer selection and cut}
\emph{Input.} Use the local point $\boldsymbol y$ and the choice for
the initial box in Appendix~\ref{app:resampling-choices}.
Let $\mathcal{K}_{\mathrm{sel}}$ be the selected union and $h_{\mathrm{cut}}$ its cell side.
For the whole component take $\mathcal{K}_{\mathrm{sel}}=\mathcal{K}_{\mathcal D}$ and $h_{\mathrm{cut}}=H$.
Otherwise take $\mathcal{K}_{\mathrm{sel}}$ to be the union of the low component enumerated
in Appendix~\ref{app:local-entrances} and $h_{\mathrm{cut}}=w$.

\emph{Output.} Return a queried point giving a decrease of at least
$\beta_Q$ in $F'$ or success in $\mathcal P'$.

\emph{Main steps.}
\begin{enumerate}
\item \textbf{Select a layer.}
Let $\mathcal I_{\mathcal{C}}$ be the set of integer indices of $h_{\mathrm{cut}}$-cells in $\mathcal{C}$.
For each integer $i\ge0$ let layer $\mathcal{C}_i^{\mathrm{layer}}$ consist of the $h_{\mathrm{cut}}$-cells of $\mathcal{K}_{\mathrm{sel}}$
whose indices $\boldsymbol{a}$ satisfy $\min_{\boldsymbol{b}\in\mathcal I_{\mathcal{C}}}\|\boldsymbol{a}-\boldsymbol{b}\|_\infty=i$.
Since $R_Q/h_{\mathrm{cut}}$ is a power of two at least eight, minimize the layer size, breaking ties by the smallest index,
\[
 i_*\coloneqq\min\operatorname*{arg\,min}_{\substack{i\in\mathbb Z\\ R_Q/(2h_{\mathrm{cut}})\le i<R_Q/h_{\mathrm{cut}}}}\# \mathcal{C}_i^{\mathrm{layer}}.
\]

\item \textbf{Test the faces.}
On first use of $\mathcal K_{\mathrm{sel}}$ in this table, subdivide
each face of each cell of $\mathcal{C}_{i_*}^{\mathrm{layer}}$ by dividing both
sides into the fewest equal intervals producing squares of diameter
at most $\beta_Q^{1/3}$. Query the centers and use the cut of
Appendix~\ref{app:artificial-faces} for $F'$, minimizing on each square.
Cache the selected layer and the model scores.
For the least model score $b_{\mathrm{cut}}$ (empty minimum $+\infty$),
\[
 \begin{cases}
  \text{query and return the representative},& b_{\mathrm{cut}}\le F'(\boldsymbol{y})-\beta_Q,\\
  \text{retain }\boldsymbol{y}\text{ and the union }\mathcal{K}_{\mathrm{keep}}\text{ of layers }i\le i_*,
     & b_{\mathrm{cut}}>F'(\boldsymbol{y})-\beta_Q .
 \end{cases}
\]
On reentry to this selected union in the same table, reuse the layer and
the model scores for $F'$. Compare $b_{\mathrm{cut}}$ anew with
$F'(\boldsymbol y)-\beta_Q$.

\item \textbf{Search the retained union.}
If the union was retained, put $\psi\coloneqq(\eta_Z/4)\operatorname{dist}(\cdot,\mathcal{C})$.
From $\boldsymbol y$ use the known-union search of
Appendix~\ref{app:search-induction} on $\mathcal K_{\mathrm{keep}}$ in
$\mathcal P'$ for $F'+\psi$ at recursion depth $r+1$ and scale
$u_{\mathrm{cut}}\coloneqq U/Z_*$. Return the point found.
\end{enumerate}

\paragraph{Verification of the cut.}
In both cases $F'>F'(\boldsymbol{y})$ on $\partial_{\mathcal{P}_{\mathcal{C}}}\mathcal{K}_{\mathrm{sel}}$.
Each cell containing $\boldsymbol{y}\in \mathcal{C}$ lies in layer zero or one.

The retained union $\mathcal{K}_{\mathrm{keep}}$ stays at least $h_{\mathrm{cut}}$ from each new face of $\mathcal{P}_{\mathcal{C}}$.
Touching cells have layer indices differing by at most one. Hence any
contact between retained and discarded cells, even at a corner, is
on a tested face of layer $i_*$. Some coordinate reaches the outer
edge of the layer, at distance at least $R_Q/2$ from $\mathcal{C}$.
At all other points of $\partial_{\mathcal{P}'}\mathcal{K}_{\mathrm{keep}}$ the strict boundary inequality $F'>F'(\boldsymbol{y})$ holds.
For the penalty in the last step we have
\[
 \psi(\boldsymbol{y})=0,\qquad
 \psi\ge\eta_ZR_Q/8=2\beta_Q>\beta_Q+\beta_Q/2
 \quad\text{on the new boundary}.
\]
By \eqref{eq:cut-score} this gives the strict boundary inequality for $F'+\psi$.
Apply the induction hypothesis \eqref{eq:known-task} at depth $r+1$ and
scale $u_{\mathrm{cut}}$ to the search on $\mathcal{K}_{\mathrm{keep}}$ in $\mathcal{P}'$.
Success in $\mathcal{P}'$
ends the box call, so this search occurs at most once per box call.

We now bound the query costs of testing faces in the selected layer and of
the last search.
At most a fraction $2h_{\mathrm{cut}}/R_Q$ of the cells of $\mathcal{K}_{\mathrm{sel}}$ lie in the selected
layer. The average number of face queries per cell of $\mathcal{K}_{\mathrm{sel}}$ is at most
\[
 C_d\frac{h_{\mathrm{cut}}}{R_Q}\left(1+\frac{h_{\mathrm{cut}}}{(\eta_Z R_Q)^{1/3}}\right)^2
 \le C_d' r^2\left(1+\frac{h_{\mathrm{cut}}^3}{R_Q^{5/3}}\right).
\]
For the whole component ($h_{\mathrm{cut}}=H$) the unit term contributes $O_d(r^2m)$ queries,
covered by \eqref{eq:sum-of-entries} since $m\le b_{\max}\le C_d u_Q$.
For low labels ($h_{\mathrm{cut}}=w$) include enumeration of the low component
and membership tests of its neighbors in the unit term. The query cost per entry
covers locating the component and querying a representative.

Since $t_{\mathrm{cap}}(m)\le b_{\max}$ and $n_{\mathrm{lab}}w^3=H^3$, the remaining
contribution to \eqref{eq:component-charges} is at most
\[
 C_d r^2p_{\mathrm{cap}}^{-1}\left(n_{\mathrm{lab}}+\frac{b_{\max}H^3}{R_Q^{5/3}}\right).
\]
Use \eqref{eq:initial-low-labels} for the first term.
By \eqref{eq:cut-exponents} in Appendix~\ref{app:exponent-verification},
\[
 \frac{b_{\max}H^3}{p_{\mathrm{cap}} R_Q^{5/3}}
 \le C_d U^{\eta_{\mathrm{cap}}+\mu_{\mathrm{split}}(Q)+\nu_{\mathrm{cell}}-5(m_0-(1+\gamma)Q)/3}
 \le C_d S\Delta^{-2\delta}.
\]

Finally $1\le u_{\mathrm{cut}}\le B_{\mathrm{dec}}^{3/4}$ and $h_n(u_{\mathrm{cut}}^{c_{\mathrm{dec}}})\le w$ since
$c_{\mathrm{dec}}>\kappa$ and $X'=Z_*^\kappa$. The retained volume is at most $mH^3$.
By \eqref{eq:cut-exponents}, $\Delta\ge Z_*^4$ and $P_{\mathrm{cost}}<4$,
\[
 \frac{mH^3}{u_{\mathrm{cut}}^{P_{\mathrm{cost}}-1}}
 \le C_d Z_*^{P_{\mathrm{cost}}-1} U^{\mu_{\mathrm{split}}(Q)-x}
 \le C_d S Z_*^{P_{\mathrm{cost}}-1}\Delta^{-1}\le C_d S/Z_* .
\]
Since $u_{\mathrm{cut}}\le S/Z_*$, both terms of \eqref{eq:known-task} for this
last search fit $O_d((r+1)^{a_0+2}S/Z_*)$ per initial call.

\subsection{Verifying the query cost exponents}
\label{app:exponent-verification}

We verify the cost exponents for table preparation and the two
choices after resampling. We use the search, box and subdivision
parameters from \eqref{eq:allowed-parameters}, \eqref{eq:box-succession}
and \eqref{eq:subdivision-exponents}, respectively. The common scale and sampling
bounds are \eqref{eq:common-local-bounds} and \eqref{eq:first-grid-inequality}.
For $Q_{\min}\le Q\le Q_{\max}$ in the initial three-dimensional box we prove
the two bounds used in Appendix~\ref{app:three-dimensional-cut},
\begin{equation}\label{eq:cut-exponents}
\begin{gathered}
 \nu_{\mathrm{entry}}+x-\mu_{\mathrm{split}}(Q)\ge Q,\\
 \nu_{\mathrm{entry}}-\eta_{\mathrm{cap}}-\mu_{\mathrm{split}}(Q)-\nu_{\mathrm{cell}}+5(m_0-(1+\gamma)Q)/3\ge2\delta Q .
\end{gathered}
\end{equation}
For all other boxes we prove the following bounds for the terms in
\eqref{eq:whole-component-inequality} linear in the volume and in its
square root, respectively,
\begin{equation}\label{eq:ordinary-exponents}
\begin{gathered}
 \nu_{\mathrm{entry}}-\eta_{\mathrm{cap}}-\nu_{\mathrm{addr}}(Q)+\mu_{\mathrm{split}}(Q)-\nu_{\mathrm{cell}}+(P_{\mathrm{cost}}-1)s_Q\ge Q/20,\\
 2(\nu_{\mathrm{entry}}-\eta_{\mathrm{cap}})-\mu_{\mathrm{split}}(Q)-\nu_{\mathrm{cell}}+(P_{\mathrm{cost}}-2)s_Q\ge Q/20 .
\end{gathered}
\end{equation}

\paragraph{Range of scales.}
Initially $\ell=z=0$. At successors $\ell=m_0-c_{\mathrm{dec}}+z$ and $z+ax<c_{\mathrm{dec}}-1$.
Thus $0\le z\le\ell$ and $\ell+ax\le m_0-1$. By
\eqref{eq:subdivision-exponents} and $\beta_d=(2/d)^{1/2}$,
\[
 \begin{array}{c|c|c|c}
 d & \beta_d & x+\ell\le(m_0-1)/a & Q_{\max} \\ \hline
 3 & \in (4/5,49/60) & <5/12 & \le2/3-\ell/3 \\
 4 & \in (7/10,17/24) & <1/8 & \le(6+x)/15<5/12
 \end{array}
\]
Since $0<\alpha<\delta$ and $0<d-\zeta<3$,
\[
 (d-\zeta)(Q_{\max}-Q_{\min})
 \ge1-(d-\zeta+1/2)(x+\ell)-3\delta>0 .
\]
At successors $\ell\ge3/d-\beta_d$, so for $d=3$ we have
$\ell>11/60$, $Q_{\max}<109/180$ and $\ell>3Q/10$.
In both dimensions the upper bounds for $\beta_d$ and $Q_{\max}$ at successors give
\[
 m_0(1-z_0)=\frac{1+2/(1+\nu_{\mathrm{vol}}c_{\mathrm{dec}})}{d}>(1+\gamma)Q_{\max} .
\]
Throughout the interval $Q\ge\ell+2x/5$. Thus
\[
 s_Q\le1+3x/5<5/4<3(1+\beta_d)/4,\qquad
 \nu_{\mathrm{cell}}-\nu_{\mathrm{vol}}c_{\mathrm{dec}}s_Q\ge1-(\nu_{\mathrm{vol}}+3\nu_{\mathrm{vol}}c_{\mathrm{dec}}/5)x>0 .
\]

\paragraph{Table preparation.}
The definition of $Q_{\max}$ gives the identity in \eqref{eq:common-local-bounds}.
Since $x\le5Q/2$, $z\le\ell$ and
$\zeta-\kappa-(1/6+\delta)5/2>1/20$,
\[
\begin{gathered}
 2\mu_{\mathrm{split}}(Q)-\nu_{\mathrm{addr}}(Q)-\eta_{\mathrm{cap}}-\delta Q
 =\ell-\gamma z+(\nu_{\mathrm{vol}}-1+\delta)(3Q-x)\ge0,\\
 s_Q-\mu_{\mathrm{split}}(Q)=\ell/2-\bigl((\nu_{\mathrm{vol}}-1)/2+\delta\bigr)x+(\zeta-\kappa)Q
 \ge\ell/2+Q/20 .
\end{gathered}
\]
At $Q=Q_{\min}$ we obtain \eqref{eq:first-grid-inequality} from
\[
\begin{aligned}
 \nu_{\mathrm{entry}}+\eta_{\mathrm{cap}}-\mu_{\mathrm{split}}(Q)-d(Q-\ell)+4\alpha
 &=(\zeta-1/2)\ell+\bigl(1+(\nu_{\mathrm{vol}}-1)/2-2(d-\zeta)/5\bigr)x\\
 &\quad+\gamma z+(4-d+\zeta)\alpha\\
 &\ge3\ell/4+3x/20+\alpha\ge Q/4 .
\end{aligned}
\]

\paragraph{Whole components.}
For $d=3$ only successor boxes remain here.
Let $L_{\mathrm{lin}},L_{\mathrm{root}}$ denote the two left sides of
\eqref{eq:ordinary-exponents}, the latter before division by two.
Using \eqref{eq:subdivision-exponents} gives
\[
\begin{aligned}
 L_{\mathrm{root}}
 &=(\nu_{\mathrm{vol}}c_{\mathrm{dec}}-1/2)\ell-2\gamma z+(\zeta-\nu_{\mathrm{vol}}c_{\mathrm{dec}}\kappa)Q\\
 &\quad+\bigl(P_{\mathrm{cost}}a-(3\nu_{\mathrm{vol}}+1)/2-2\delta\bigr)x,\\
 L_{\mathrm{lin}}-L_{\mathrm{root}}
 &=s_Q-\nu_{\mathrm{entry}}+\eta_{\mathrm{cap}}+2\mu_{\mathrm{split}}(Q)-\nu_{\mathrm{addr}}(Q)\\
 &=2\ell+\gamma z+(1+\nu_{\mathrm{vol}}+\delta)x+(d-3+4\delta-\kappa)Q .
\end{aligned}
\]
In $L_{\mathrm{root}}$ the coefficient of $x$ is positive, $0\le z\le\ell$
and $\nu_{\mathrm{vol}}c_{\mathrm{dec}}<17/12$ gives $\zeta-\nu_{\mathrm{vol}}c_{\mathrm{dec}}\kappa>1/20$.
Hence $L_{\mathrm{root}}\ge Q/20$. The difference is nonnegative for $d=4$.
For $d=3$ we use $\ell>3Q/10$ for successors.
Since $6/5<c_{\mathrm{dec}}<49/40$,
\[
 L_{\mathrm{lin}}\ge
 \left[\left(\frac{27}{10}-2\gamma\right)\frac3{10}
       +\zeta+4\delta-\left(1+\frac{49}{40}\right)\kappa\right]Q>Q/20 .
\]

\paragraph{The initial cut for $d=3$.}
Here $\ell=z=0$ and $\nu_{\mathrm{entry}}+x-\mu_{\mathrm{split}}(Q)=ax+\zeta Q\ge Q$.
For the second bound in \eqref{eq:cut-exponents},
\[
\begin{aligned}
 \nu_{\mathrm{entry}}-\eta_{\mathrm{cap}}-\mu_{\mathrm{split}}(Q)-\nu_{\mathrm{cell}}+5(m_0-(1+\gamma)Q)/3
 &=\frac{6-4c_{\mathrm{dec}}}{9}-2\delta x-\left(\frac16+2\delta+\frac{5\gamma}{3}\right)Q\\
 &\ge\frac{5-4c_{\mathrm{dec}}}{9}-2\delta x-(2\delta+5\gamma/3)Q>2\delta Q .
\end{aligned}
\]
We used $Q\le2/3$, $x<5/12$ and $5-4c_{\mathrm{dec}}=5-2\sqrt6>1/10$.

\subsection{Closing the induction for \texorpdfstring{$d=3,4$}{d=3,4}}
\label{app:closing-the-induction}

To finish \Cref{result:coupled-search-bounds}, we sum box costs to prove
\eqref{eq:allowed-task}, using one geometric series for penalties and repeated coverage.
Appendix~\ref{app:nested-search-boxes} then gives \eqref{eq:known-task}
for the full-box application in \Cref{result:search-on-expanded-box}.

By \eqref{eq:box-succession}, the parameters of successive boxes in a chain satisfy
$Z_0=1$ and $Z_{i+1}=\max\{Z_*,Z_i^\kappa\}$ for $i\ge0$.
Choose $r_0$ large enough that
\[
 4^d \frac{Z_{i+1}^{-\gamma}}{Z_i^{-\gamma}}
 \le 4^d Z_*^{-\gamma(\kappa-1)}\le1/2 .
\]
Consequently
\[
 \sum_{i\ge0}(4^d)^i Z_i^{-\gamma}\le2,\qquad
 2\sum_{i\ge0}\eta_{Z_i}\le\frac{4\eta}{r^2}\le\frac1{16r^2}
 \le\frac1{16(r-1)}-\frac1{16r}.
\]
The second bound covers the box penalties on one path and either local
penalty. Reentry uses the same objective, so each problem at a smaller
scale meets the Lipschitz bound on the total penalty at recursion depth $r+1$.

For $U^\delta\le Z_*^4$, direct descent with the prescribed penalty
in the initial enlarged box of Appendix~\ref{app:nested-search-boxes}
gives success in $\mathcal{P}$ or the required decrease. Since
$R/S\le Z_*^{4(m_0-1)/\delta}$, the query count per entry is at most
a fixed polynomial in $r$ times $S$.

Suppose $U^\delta>Z_*^4$. For each chain $\Gamma$ ending at box $i$, let
$I_\Gamma$ count entries into its last box and $N_{\mathrm{allow},\Gamma}$
count the allowed cells there. Let $N_\Gamma$ count queries in these box
calls, including searches at smaller scales but excluding same-scale
successors and direct descent at the end of a chain. The geometric chain
fixes $N_{\mathrm{allow},\Gamma}$. The run determines $I_\Gamma$ and
$N_\Gamma$. Direct descent uses $O_d(S)$ queries per entry into the original
problem.

Charge \eqref{eq:box-table-cost} at the first use of each chain.
For \eqref{eq:component-charges} use one common bound per box, with
$p_{\mathrm{cap}}=X^{-\nu_{\mathrm{vol}}-\delta}Z_i^{-\gamma}$. By
\eqref{eq:initial-low-labels} and
Appendix~\ref{app:three-dimensional-cut}, low-label enumeration and face tests in the
initial box contribute at most $S$ times a fixed polynomial in $r$ to this bound.
The query costs at recursion depth $r+1$ have the following factors.
\begin{itemize}
\item By \eqref{eq:local-scale-sum}, the factors for
\eqref{eq:sum-of-entries}, \eqref{eq:whole-component-inequality}
and the large components of Appendix~\ref{app:local-entrances} satisfy
\[
 \max\left\{\Delta_{\min}^{-\gamma},\max_Q\Delta^{-\delta},
                    \sum_Q\Delta^{-1}\right\}
 \le C_d r^{-16}Z_i^{-\gamma}.
\]
\item At successors, \eqref{eq:successor-low-labels} and
\eqref{eq:smaller-entrances} use
$Z_i^{-\delta/2}\le Z_*^{-(\delta/2-\gamma)}Z_i^{-\gamma}
=r^{-12}Z_i^{-\gamma}$.
\item In the initial box the last search for $d=3$ contributes the
factor $Z_*^{-1}$. For $d=4$ the volume term in
\eqref{eq:initial-low-volume} contributes $U^{-1/30}$.
Since $U^\delta>Z_*^4$, both are at most $r^{-12}$.
\end{itemize}

Condition at the first call for each problem at a smaller scale and charge
its allowed cell count or volume term there. Keep the actual entry counts
inside the expectation. Since $\mathbb P[I_\Gamma>0]\le\mathbb E[I_\Gamma]$,
for a polynomial $P_2$ independent of $a_0,r_0$ we obtain
\[
 \mathbb E[N_\Gamma]\le
 \bigl(P_2(r)+C_d(r+1)^{a_0+2}r^{-12}\bigr) Z_i^{-\gamma}
 \left(S\,\mathbb E[I_\Gamma]+N_{\mathrm{allow},\Gamma} X^{-\nu_{\mathrm{vol}}-\delta}\mathbb P[I_\Gamma>0]\right).
\]
Each box call starts at most one same-scale successor. A fixed allowed cell
occurs in at most $4^d$ enlarged boxes per parent. Thus for each box index $i$,
\[
 \sum_\Gamma I_\Gamma\le I,\qquad
 \sum_\Gamma N_{\mathrm{allow},\Gamma}\le (4^d)^{i+1} N_{\mathrm{allow}} .
\]
Sum over chains and box indices, including the queries for direct descent.
For unbounded entry or query counts, first sum over finite initial segments
including the last calls started, then use monotone convergence. The expected query count is at most
\[
 \bigl(P_3(r)+C_d(r+1)^{a_0+2}r^{-12}\bigr)
 \left(S\,\mathbb E[I]+N_{\mathrm{allow}} X^{-\nu_{\mathrm{vol}}-\delta}\right)
\]
for a fixed polynomial $P_3$ independent of $a_0,r_0$.
Choose $a_0>\deg P_3$ and then $r_0$ large enough that
\[
 \frac{P_3(r)}{r^{a_0}}+C_d(1+1/r)^{a_0+2}r^{-10}\le1
 \qquad(r\ge r_0).
\]
This proves \eqref{eq:allowed-task} and hence \eqref{eq:known-task}.

Each strict reduction of scale multiplies $\log B_{\mathrm{dec}}$ by at most $3/4$, so
$U^\delta\le Z_*^4$ is reached in finitely many such reductions. At a fixed
scale $Z$ increases to the cutoff, and the subdivisions, samples and enumerations
are finite. Within a call the possible decreases $\beta_Q$ have positive
minimum, so all branches terminate.
\Cref{result:finite-draw-measurability} gives measurability.
\end{proof}

\begin{proof}[Proof of \Cref{result:search-on-expanded-box} for $d=3,4$]
Apply \Cref{result:coupled-search-bounds} (item~\ref{item:known-union-success})
to the full-box initialization of Appendix~\ref{app:search-induction}
with $r=r_0$, $u=s_*$ and one entry at the queried origin.
Since $B_{\mathrm{shared}}(n^d,s_*)=s_*$,
\eqref{eq:known-task} gives the required bound.
\end{proof}

\section{Lower bound for \texorpdfstring{$d\ge3$}{d ≥ 3} from recursive tubes}
\label{app:recursive-tubes}

To prove \Cref{result:recursive-tube-distribution}, we first show how to
insert a shorter tube and bound what a fixed test can reveal about successive
insertions. We then choose the scales, construct straight tubes by induction
and insert them into a folded strip. Rescaling the resulting functions gives
the input law on the unit cube.

\subsection{Inserting a child tube with a prescribed extra drop}
\label{app:tube-insertion}

To compose insertions in \Cref{result:recursive-tube-distribution},
we prescribe the extra drop in the lower line's intercept and control
derivatives where the child tube joins the surrounding tube.
Fix an integer $d\ge3$. Throughout this appendix put
$\nu=2/d$ and $\delta_{\mathrm{len}}=(\beta_d-\nu)/(1-\beta_d)$. Write $s\in\mathbb{R}$ for time,
$\boldsymbol{y}\in\mathbb{R}^{d-1}$ for the transverse coordinate and $\boldsymbol{e}_1$ for the first unit
vector in $\mathbb{R}^{d-1}$. Unless otherwise stated, $\partial/\partial s$
holds $\boldsymbol{y}$ fixed and $\nabla_{\boldsymbol{y}}$ holds $s$ fixed.
Unless a further dependence is specified, comparison constants and
thresholds depend only on $d$ and the choices fixed in terms of $d$.
In a convergence statement the threshold may also depend on the
prescribed positive tolerance.
We first fix the direction of motion. Appendix~\ref{app:transition-tests}
specifies its law, and Appendix~\ref{app:tube-scales} gives the scales
for insertions in straight and folded tubes.

For insertion $i$ fix a center $\boldsymbol{x}\in\mathbb{R}^{d-1}$ and a child start time
$s_i\in\mathbb{R}$. Take the lengths $g,r,b_{\mathrm{end}},b_{\mathrm{short}},w,u,\ell$ to be positive.
Here $g$ is the incoming radius, $r$ the child transverse scale,
$b_{\mathrm{end}}$ the radius at both child ends and $b_{\mathrm{short}}$ the short semiaxis
during motion. The opening uses time unit $w$, the motion ends at
scale $u$, and the child occupies $0\le t\le\ell$ in local time
$t\coloneqq s-s_i$. For intercepts $G_{\mathrm{aff}},H_{\mathrm{aff}}\in\mathbb{R}$
and a fixed small $c>0$ chosen as in Appendix~\ref{app:tube-opening}, set
\[
 G\coloneqq G_{\mathrm{aff}}+s+c\langle \boldsymbol{e}_1,\boldsymbol{y}\rangle,\qquad H\coloneqq H_{\mathrm{aff}}-s .
\]

The incoming tube has radius $g$ and value $G+C_g(\boldsymbol{y}-\boldsymbol{x})(H-G)$
by \eqref{eq:radial-cutoff}.

We choose scales to control derivatives at the joins and during motion.
Appendix~\ref{app:transition-tests} treats the probabilities of hitting
later blocks. Let $W$ be the child scale and $D_{\mathrm{der}}>0$ the
scale for the upper bounds.
Assume $G>H$ on the insertion cylinder
\[
 -6w\le t\le\ell+3g+gu/r,\qquad \|\boldsymbol{y}-\boldsymbol{x}\|\le24u .
\]
Take the infimum and supremum of the gap $G-H$ over this cylinder.
For fixed $d$, impose the following scale conditions as $W\to\infty$.
The bounds and limits must hold uniformly over all insertions and
admissible data at each scale, with a common threshold for each tolerance.
Assume $D_{\mathrm{der}}=\Omega_d(1)$ and
\begin{equation}
\label{eq:transition-sizes}
\begin{gathered}
 b_{\mathrm{end}}\le b_{\mathrm{short}},\qquad w\le\ell/100,\qquad \max\{\ell,u\}=O_d(1),\qquad
 \sup(G-H)=O_d(D_{\mathrm{der}}),\\
 \max\left\{\frac{b_{\mathrm{short}}}g,\frac gr,\frac{r}{\min\{w,u\}},
            \frac{\ell+u}{\inf(G-H)},\frac{b_{\mathrm{short}}(1+u/g)}{\ell}\right\}\to0,\\
 \frac{\ell}{b_{\mathrm{end}}^3}+\frac{\max\{\ell,u\}}{b_{\mathrm{short}}^3}\le C_d\frac{D_{\mathrm{der}}}{g^3},
 \qquad (1+u/g)^{1/4}\le C_d g/b_{\mathrm{short}},\\
 \frac g\ell(1+D_{\mathrm{der}}/\ell)^{3/(4d)}\to0,\qquad \frac{gu}{r^2}\to0 .
\end{gathered}
\end{equation}
For $0\le t\le\ell$ let $P\coloneqq H+3w+2t$ be the upper line of the
child. For a function $h$ on a region $\mathcal D$, use
$\operatorname{supp}_{\mathcal D}h\coloneqq
\overline{\{\boldsymbol{z}\in\mathcal D:h(\boldsymbol{z})\ne0\}}^{\,\mathcal D}$.
For the $C^3$ function $F_{\mathrm{child}}$ take the child support relative to
$\mathcal D_i\coloneqq[s_i,s_i+\ell]\times\mathbb R^{d-1}$ and assume
\[
 |F_{\mathrm{child}}-P|\le C_d\ell,\qquad
 \operatorname{supp}_{\mathcal D_i}(F_{\mathrm{child}}-P)
 \subseteq\{(s,\boldsymbol{y})\in\mathcal D_i:\|\boldsymbol{y}-\boldsymbol{x}\|\le r/4\}.
\]
Let $\boldsymbol{z}_{\mathrm{child}}\in\mathbb{R}^{d-1}$ with $\|\boldsymbol{z}_{\mathrm{child}}-\boldsymbol{x}\|\le r/8$ be the child exit center
and let $\Delta_{\mathrm{child}}\in[0,1/4]$ be deterministic. Near the child entrance and exit assume
$F_{\mathrm{child}}$ is an ordinary tube of radius $b_{\mathrm{end}}$, with centers $\boldsymbol{x},\boldsymbol{z}_{\mathrm{child}}$ and
lower lines $H-w,H-w-\ell\Delta_{\mathrm{child}}$, respectively.
Fix a direction vector $\boldsymbol{d}\in16\boldsymbol{e}_1+[0,1/(4(d-1))]^{d-1}$ without normalizing it.
We omit the insertion index from this vector in a single insertion.

\begin{lemma}\label{result:local-tube-insertion}
For sufficiently large $W$, one can construct $F$ with the following four properties.
\begin{enumerate}
\item\label{item:insertion-joins-and-exit}
The function $F$ matches through order three at all joins. After the
insertion the tube resumes at radius $g$. The exit center
$\boldsymbol{z}_{\mathrm{exit}}\coloneqq \boldsymbol{z}_{\mathrm{child}}+(u-r)\boldsymbol{d}$ lies within $O_d(u)$ of $\boldsymbol{x}$.
\item\label{item:insertion-duration-and-drop}
The extra drop in the intercept of $H$ is
\begin{equation}\label{eq:transition-drop}
 w+\ell\Delta_{\mathrm{child}}+u-r .
\end{equation}
The entire insertion lies in $-6w\le t\le\ell+3g+gu/r$.
The duration and extra drop of the insertion do not depend on
$\boldsymbol{z}_{\mathrm{child}}$ or $\boldsymbol{d}$.
\item\label{item:insertion-derivatives}
On the child support $\operatorname{supp}_{\mathcal D_i}(F_{\mathrm{child}}-P)$, we have
$F=F_{\mathrm{child}}$. Elsewhere in this insertion,
\begin{equation}\label{eq:local-transition-bounds}
 |F-G|\le C_d D_{\mathrm{der}},\qquad
 \|\nabla F\|\ge c_d,\qquad
 \|\mathrm{D}^j F\|\le C_d D_{\mathrm{der}}g^{-j}\quad (1\le j\le3).
\end{equation}
The estimates include mixed derivatives.
\item\label{item:insertion-support}
During the insertion, the support of $F-G$ relative to the product
of the time interval in item~\ref{item:insertion-duration-and-drop} and $\mathbb R^{d-1}$ stays within transverse distance
$24u$ of $\boldsymbol{x}$.
\end{enumerate}
\end{lemma}

We use the following interpolation convention throughout the proof of
\Cref{result:local-tube-insertion} in Appendices~\ref{app:tube-opening}
and~\ref{app:moving-cross-section}.
To interpolate scalars or vectors from $a$ to $b'$,
let $v_{\mathrm{frac}}$ be the fraction of the interval elapsed and use $a+(b'-a)S_3(v_{\mathrm{frac}})$,
with $S_3$ from \eqref{eq:smooth-transition}, extending constantly
outside unless specified otherwise. By \Cref{result:transition-bounds},
all such interpolations match derivatives through order three.
We use \eqref{eq:cutoff-orders} for their derivatives and
\Cref{result:cutoff-gradient} where the two slopes have opposite signs.

\subsection{Opening the tube and joining the child}
\label{app:tube-opening}

\begin{proof}[Proof of \Cref{result:local-tube-insertion}]
We prove \eqref{eq:local-transition-bounds} through the join at the
child entrance. Appendix~\ref{app:moving-cross-section} treats the exit and closing.
Fix small $\kappa>0$ and take $c>0$ sufficiently small relative to
$\kappa$. For the opening radius $R_{\mathrm{open}}$ and cutoff $\eta_{\mathrm{open}}$ put
\[
 \begin{gathered}
 R_{\mathrm{open}}\coloneqq g+(8r-g)S_3((t+6w)/w),\qquad
 \eta_{\mathrm{open}}\coloneqq S_3((t+5w)/w)S_3(-t/w),\\
 V_{\mathrm{open}}(t)\coloneqq2\int_{-2w}^t S_3((v+2w)/w)\,\mathrm{d}v .
 \end{gathered}
\]
Extend $P$ from the child interval and define the cutoff $A$, intermediate
function $M$ and opening of the insertion by
\begin{equation}\label{eq:opening-profile}
\begin{gathered}
 A\coloneqq C_{R_{\mathrm{open}}}(\boldsymbol{y}-\boldsymbol{x}),\qquad
 P\coloneqq H+V_{\mathrm{open}}+\kappa \eta_{\mathrm{open}}(b_{\mathrm{end}}^2+\|\boldsymbol{y}-\boldsymbol{x}\|^2)^{1/2},\\
 M\coloneqq G+A(P-G),\qquad
 F\coloneqq M+S_3((t+4w)/w)C_{b_{\mathrm{end}}}(\boldsymbol{y}-\boldsymbol{x})(H-w-M)\quad(t<0).
\end{gathered}
\end{equation}
By symmetry $V_{\mathrm{open}}(0)=3w$. For $t\ge0$ the formula agrees with
the upper line in Appendix~\ref{app:tube-insertion}, since
\[
 P=H+3w+2t,\qquad \frac{\partial P}{\partial s}=1,\qquad \frac{\partial (H-w)}{\partial s}=-1,\qquad
 P-(H-w)=4w+2t .
\]
For $0\le t\le\ell$ set $F\coloneqq M+F_{\mathrm{child}}-P$. On $\|\boldsymbol{y}-\boldsymbol{x}\|\le4r$
we have $M=P$, so $F=F_{\mathrm{child}}$ throughout a neighborhood of the child
support within this interval. At $t=0$ both formulas match
$M+C_{b_{\mathrm{end}}}(\boldsymbol{y}-\boldsymbol{x})(H-w-P)$ through order three. At $t=\ell$ the lower
line is $H_{\mathrm{child}}\coloneqq H-w-\ell\Delta_{\mathrm{child}}$.

\paragraph{Gradient.}
During the expansion of $R_{\mathrm{open}}$ we have $P=H$. Apply
\Cref{result:cutoff-gradient} to $G,H$ with
$A=\varphi(\|\boldsymbol{y}-\boldsymbol{x}\|/R_{\mathrm{open}})$. Along $\boldsymbol{y}=\boldsymbol{x}+R_{\mathrm{open}} \boldsymbol{z}$ at fixed $\|\boldsymbol{z}\|\le1$,
\[
 R_{\mathrm{open}}'=O(r/w),\qquad
 \mathrm{D}G(s,\boldsymbol{y})[(1,R_{\mathrm{open}}'\boldsymbol{z})]=1+O(r/w),\qquad
 \mathrm{D}H(s,\boldsymbol{y})[(1,R_{\mathrm{open}}'\boldsymbol{z})]=-1 .
\]
Where $0<A<1$, the outward radial derivative of
$\|\boldsymbol{y}-\boldsymbol{x}\|/R_{\mathrm{open}}$ is $1/R_{\mathrm{open}}$, so $a=R_{\mathrm{open}}$. By \eqref{eq:transition-sizes},
$r/w\to0$ and $(G-H)/R_{\mathrm{open}}\ge(G-H)/(8r)\to\infty$.
Since $\|\nabla_{\boldsymbol{y}}G\|=c$, we obtain $\|\nabla F\|\ge c_d$.

Once $R_{\mathrm{open}}=8r$, put $r_{\perp}\coloneqq\|\boldsymbol{y}-\boldsymbol{x}\|$ and first consider $r_{\perp}\le4r$ up to $t=-3w$.
Here $M=P$, $\frac{\partial P}{\partial s}=-1+O_d(r/w)\le-3/4$ and $H-w\le P$.
The weight of $H-w$ is nondecreasing, so $\frac{\partial F}{\partial s}\le-3/4$.

For $-5w\le t<0$ on $4r\le r_{\perp}\le8r$ take $Q_{\mathrm{alt}}=G$.
For $-3w\le t<0$ on $r_{\perp}\le b_{\mathrm{end}}$ take $Q_{\mathrm{alt}}=H-w$.
In either case write $F=w_P P+(1-w_P)Q_{\mathrm{alt}}$ with weights
constant in $s$. For $b_{\mathrm{end}}<r_{\perp}<4r$ we have $w_P=1$.
Since $r_{\perp}=O(r)$ and $r/w\to0$,
\[
 \left|\frac{\partial P}{\partial s}\right|\le5/4,\qquad \left|\frac{\partial F}{\partial s}\right|<1/8\quad\Longrightarrow\quad
 w_P\ge1/3 .
\]
If this cancellation occurs with $\eta_{\mathrm{open}}=1$, then $r_{\perp}\ge b_{\mathrm{end}}/2$.
Indeed, $V_{\mathrm{open}}'$ varies only for $-2w<t<-w$, when the inner core
already follows $H-w$. Thus
\[
 \frac{\partial F}{\partial r_{\perp}}\ge\frac{\kappa r_{\perp}}{3(b_{\mathrm{end}}^2+r_{\perp}^2)^{1/2}}-c
 \ge\frac{\kappa}{3\sqrt5}-c>0 .
\]
If the same cancellation occurs with $\eta_{\mathrm{open}}\ne1$, then
$\left|\frac{\partial P}{\partial s}\right|\ge3/4$ since
$V_{\mathrm{open}}'$ varies only at $\eta_{\mathrm{open}}=1$.
Now $1/8>\left|\frac{\partial F}{\partial s}\right|\ge(3/4)w_P-(1-w_P)$
implies $1-w_P\ge1/4$, so the cutoff gives
\[
 \frac{\partial F}{\partial r_{\perp}}+c\ge c_d
 \begin{cases}
 (G-P)/(8r),&Q_{\mathrm{alt}}=G,\\
 (P-H+w)/b_{\mathrm{end}},&Q_{\mathrm{alt}}=H-w .
 \end{cases}
\]
Both ratios diverge by \eqref{eq:transition-sizes} and $P-H+w\ge w$.
During the child interval off the child support $\frac{\partial F}{\partial s}=\frac{\partial P}{\partial s}=\frac{\partial G}{\partial s}=1$.

\paragraph{Derivatives.}
For $1\le j\le3$,
\[
 \frac{|R_{\mathrm{open}}^{(j)}|}{R_{\mathrm{open}}}\le C_d\frac r{gw^j}\le C_d' g^{-j},
 \qquad
 \|\mathrm{D}^j(b_{\mathrm{end}}^2+\|\boldsymbol{y}-\boldsymbol{x}\|^2)^{1/2}\|\le C_d b_{\mathrm{end}}^{1-j}.
\]
The radial term enters only after full expansion. On the support
of $C_{b_{\mathrm{end}}}(\boldsymbol{y}-\boldsymbol{x})$ after expansion, $M=P$ and $|H-w-P|=O_d(\ell)$.
Using $|\eta_{\mathrm{open}}^{(j)}|=O(w^{-j})$, $|V_{\mathrm{open}}^{(j)}|=O(w^{1-j})$ and
\eqref{eq:transition-sizes}, the product rule gives, off the child support,
\[
 \|\mathrm{D}^jF\|\le C_d(D_{\mathrm{der}}g^{-j}+\ell b_{\mathrm{end}}^{-j})\le C_d' D_{\mathrm{der}}g^{-j}.
\]
The bound on $\sup(G-H)$ and \eqref{eq:opening-profile} give the value bound.

\subsection{Moving the exit and restoring the ordinary tube}
\label{app:moving-cross-section}

We finish the proof of \Cref{result:local-tube-insertion} by moving the
cross section from the child exit and restoring the original radius.
After specifying the motion and bounding the derivatives, we estimate the
gradient separately during the motion and during closing.
First expand the ball at the child exit from radius $b_{\mathrm{end}}$ to $b_{\mathrm{short}}$
over time $g$, allowing equality. Set the motion duration $T_{\mathrm{mov}}\coloneqq gu/r$, so that
$T_{\mathrm{mov}}-g>g$. Use elapsed time $\theta\coloneqq t-\ell-g$
during the motion, $0\le\theta\le T_{\mathrm{mov}}$, and primes for derivatives in $\theta$.
The scale $R$ controls the displacement through $\Delta_R$, and its
rate of change controls the long semiaxis $\rho$. With the clock
$v_{\mathrm{mov}}$, set
\begin{equation}
\label{eq:variable-speed}
\begin{gathered}
 v_{\mathrm{mov}}(\theta)\coloneqq S_3(\theta/g)-S_3\bigl((\theta-(T_{\mathrm{mov}}-g))/g\bigr),\\
 R(\theta)\coloneqq\frac{gu}{g+\int_\theta^{T_{\mathrm{mov}}}v_{\mathrm{mov}}(\tau)\,\mathrm{d}\tau},
 \qquad R'=v_{\mathrm{mov}} R^2/(gu),\\
 \Delta_R\coloneqq R-r,\qquad \rho\coloneqq b_{\mathrm{short}}(1+R').
\end{gathered}
\end{equation}
By symmetry the two ramps of $v_{\mathrm{mov}}$ have total integral $g$. Hence
\[
 \int_0^{T_{\mathrm{mov}}}(1-v_{\mathrm{mov}})\,\mathrm{d}\theta=g,\qquad
 (1/R)'=-v_{\mathrm{mov}}/(gu),\qquad R(0)=r,\quad R(T_{\mathrm{mov}})=u .
\]
Since $v_{\mathrm{mov}}$ extends by zero in $C^3$, $R$ has $C^4$ constant extensions
and $\rho$ matches $b_{\mathrm{short}}$ through order three at both ends.

For the chosen direction of motion $\boldsymbol{d}$, write $\mathrm{Id}$ for the identity on
$\mathbb{R}^{d-1}$ and $\varPi$ for orthogonal projection onto the span of $\boldsymbol{d}$.
During the motion use the following outer and inner centers and cutoffs,
\[
\begin{gathered}
 \boldsymbol{X}_{\mathrm{outer}}\coloneqq \boldsymbol{x}+16\Delta_R \boldsymbol{e}_1,\qquad \boldsymbol{X}_{\mathrm{inner}}\coloneqq \boldsymbol{z}_{\mathrm{child}}+\Delta_R\boldsymbol{d},\qquad
 L_\rho\coloneqq b_{\mathrm{short}}\mathrm{Id}+(\rho-b_{\mathrm{short}})\varPi,\\
 A\coloneqq C_{8R}(\boldsymbol{y}-\boldsymbol{X}_{\mathrm{outer}}),\qquad
 C\coloneqq\varphi(\|L_\rho^{-1}(\boldsymbol{y}-\boldsymbol{X}_{\mathrm{inner}})\|).
\end{gathered}
\]
After the motion keep $R=u$, $\Delta_R=u-r$ and $\boldsymbol{X}_{\mathrm{inner}}=\boldsymbol{z}_{\mathrm{exit}}$. Expand the ball
from $b_{\mathrm{short}}$ to $g$ over time $g$, then close the insertion over time $g$
by reducing the coefficient of $A$ to zero. Closing starts at
$t=\ell+2g+T_{\mathrm{mov}}$. Use the closing cutoff
$\eta_{\mathrm{close}}\coloneqq S_3\bigl((t-(\ell+2g+T_{\mathrm{mov}}))/g\bigr)^d$,
zero before closing. The exit formula, including the first expansion, is
\begin{equation}\label{eq:return-profile}
\begin{gathered}
 P_{\mathrm{exit}}\coloneqq P+\Delta_R,\qquad H_{\mathrm{exit}}\coloneqq H_{\mathrm{child}}-\Delta_R,\\
 M\coloneqq G+(1-\eta_{\mathrm{close}})A(P_{\mathrm{exit}}-G),\qquad F\coloneqq M+C(H_{\mathrm{exit}}-M).
\end{gathered}
\end{equation}
During the two expansions take $C$ to be the ball cutoff centered at
$\boldsymbol{X}_{\mathrm{inner}}$ with the indicated radius, using the corresponding endpoint
values of $R,\Delta_R,\boldsymbol{X}_{\mathrm{outer}},\boldsymbol{X}_{\mathrm{inner}}$. During closing keep $C=C_g(\boldsymbol{y}-\boldsymbol{z}_{\mathrm{exit}})$.
By \eqref{eq:transition-sizes} the total exit time satisfies $(3g+T_{\mathrm{mov}})/r\to0$.
At each fixed time take cutoff supports in $\mathbb R^{d-1}$. For $C$
this is the closed ball of the current radius during expansion and
closing, and the closed ellipsoid $\|L_\rho^{-1}(\boldsymbol{y}-\boldsymbol{X}_{\mathrm{inner}})\|\le1$
during motion. We have $\|\boldsymbol{X}_{\mathrm{inner}}-\boldsymbol{X}_{\mathrm{outer}}\|\le r/8+R-r$ and
\[
 \frac{\rho}R\le\frac{b_{\mathrm{short}}}r+\frac{b_{\mathrm{short}}}g\to0,\qquad
 \frac{\rho}\ell\le\frac{b_{\mathrm{short}}(1+u/g)}\ell\to0 .
\]
Thus the support of $C$ lies in $\{A=1\}$, also during the expansions.
At $t=\ell$ both formulas match $M+C_{b_{\mathrm{end}}}(\boldsymbol{y}-\boldsymbol{z}_{\mathrm{child}})(H_{\mathrm{child}}-M)$ through
order three. At the ends of the motion $L_\rho$ matches
$b_{\mathrm{short}}\mathrm{Id}$ through order three. At the end of closing,
\[
 M=G,\qquad H_{\mathrm{exit}}=H-(w+\ell\Delta_{\mathrm{child}}+u-r).
\]
The extra drop and duration do not depend on $\boldsymbol{z}_{\mathrm{child}},\boldsymbol{d}$.
From the opening through the first expansion, $F-G$ vanishes outside the ball
of radius $8r$ about $\boldsymbol{x}$. Indeed, $b_{\mathrm{end}}\le g\le R_{\mathrm{open}}\le8r$,
the child support lies within $r/4$ of $\boldsymbol{x}$ and the first expansion uses $R=r$.
During motion, the last expansion and closing, \eqref{eq:return-profile} confines
the modification to the support of $A$, within $16\Delta_R+8R\le24R\le24u$ of $\boldsymbol{x}$.
The insertion cylinder is closed, so it contains the relative support of $F-G$.
Also, $\|\boldsymbol{z}_{\mathrm{exit}}-\boldsymbol{x}\|\le r/8+17(u-r)$.

\paragraph{Speed and derivatives.}
For $Y\coloneqq R^2/(gu)\le R/g$ differentiate $R'=v_{\mathrm{mov}}Y$ and then
$Y$ successively. By \eqref{eq:cutoff-orders} on the ramps and
constancy between them, for $1\le j\le3$,
\[
 |v_{\mathrm{mov}}^{(j)}|=O(g^{-j}v_{\mathrm{mov}}^{1-j/4}),\qquad
 |R^{(j)}|=O(Rg^{-j}),\qquad |Y^{(j)}|=O(Yg^{-j}) .
\]
Thus for some absolute $K>0$,
\begin{equation}\label{eq:motion-derivatives}
\begin{gathered}
 |(R')^{(j)}|\le K g^{-j}Yv_{\mathrm{mov}}^{1-j/4},\\
 \frac{|\rho^{(j)}|}{\rho}
 \le K \frac{Y^{j/4}}{g^j}
        \frac{(Yv_{\mathrm{mov}})^{1-j/4}}{1+Yv_{\mathrm{mov}}}
 \le C_d b_{\mathrm{short}}^{-j}.
\end{gathered}
\end{equation}
We used $Y\le u/g$ and \eqref{eq:transition-sizes}.
In particular $|\rho'|\le C_d(1+R')$.

To bound all mixed derivatives, define the ellipsoidal coordinate $\boldsymbol{z}_{\mathrm{ell}}$ by $L_\rho \boldsymbol{z}_{\mathrm{ell}}=\boldsymbol{y}-\boldsymbol{X}_{\mathrm{inner}}$.
Since $\varPi$ is fixed, $\boldsymbol{X}_{\mathrm{inner}}'=\boldsymbol{d}(\rho/b_{\mathrm{short}}-1)$ and
$L_\rho^{-1}\boldsymbol{d}=\boldsymbol{d}/\rho$, \eqref{eq:motion-derivatives} gives
\[
 \|L_\rho^{-1}\|_{\mathrm{op}}\le b_{\mathrm{short}}^{-1},\qquad
 \|L_\rho^{-1}L_\rho^{(j)}\|_{\mathrm{op}}
 +\|L_\rho^{-1}\boldsymbol{X}_{\mathrm{inner}}^{(j)}\|\le C_d b_{\mathrm{short}}^{-j}\quad(1\le j\le3).
\]
On $\|\boldsymbol{z}_{\mathrm{ell}}\|\le1$, differentiate $L_\rho \boldsymbol{z}_{\mathrm{ell}}=\boldsymbol{y}-\boldsymbol{X}_{\mathrm{inner}}$ to total order $j$
and multiply by $L_\rho^{-1}$. Each term involving a derivative
of $\boldsymbol{z}_{\mathrm{ell}}$ of order $j-h<j$ has a factor $L_\rho^{-1}L_\rho^{(h)}$.
Induction gives $\|\mathrm{D}^j\boldsymbol{z}_{\mathrm{ell}}\|\le C_d b_{\mathrm{short}}^{-j}$. For the cutoff $A$
centered at $\boldsymbol{X}_{\mathrm{outer}}$ use $8R\,\mathrm{Id}$ in the same argument, with
$R\ge r>g$ and $\boldsymbol{X}_{\mathrm{outer}}^{(j)}=16R^{(j)}\boldsymbol{e}_1$. As $\varphi$ is constant near zero,
\[
 \|\mathrm{D}^j C\|\le C_d b_{\mathrm{short}}^{-j},\qquad
 \|\mathrm{D}^j A\|\le C_d g^{-j}\quad(1\le j\le3).
\]

Before closing, $M=P_{\mathrm{exit}}$ on the support of $C$ and
$P_{\mathrm{exit}}-H_{\mathrm{exit}}=4w+2t+\ell\Delta_{\mathrm{child}}+2\Delta_R$. This difference is $O_d(\ell)$
on the first expansion and $O_d(\max\{\ell,u\})$ thereafter.
Its derivatives of orders $1\le j\le3$ satisfy the same bounds
multiplied by $g^{-j}$. For a ball expanding from radius $q_0=b_{\mathrm{end}}$ or
$b_{\mathrm{short}}$, the relative radius derivatives are
$O_d(g^{1-j}/q_0)=O_d(q_0^{-j})$.

During closing, the derivatives of order $j$ of $A$, $C$ and
$\eta_{\mathrm{close}}$ are $O_d(g^{-j})$ for $1\le j\le3$.
On the support of $A$, which contains the support of $C$,
both $G-P_{\mathrm{exit}}$ and $H_{\mathrm{exit}}-M$ are $O_d(D_{\mathrm{der}})$. Outside the support of $A$ we have $F=G$.
By \eqref{eq:transition-sizes},
\[
 \|\mathrm{D}^jF\|\le C_d\bigl(D_{\mathrm{der}}g^{-j}+\ell b_{\mathrm{end}}^{-j}
       +\max\{\ell,u\}b_{\mathrm{short}}^{-j}\bigr)\le C_d' D_{\mathrm{der}}g^{-j}\quad(1\le j\le3).
\]
The value bound follows from \eqref{eq:return-profile}.

\paragraph{Gradient on the moving part.}
First consider $0<A<1$ before closing. We have $G-P_{\mathrm{exit}}>0$ by the bound
involving $\inf(G-H)$ in \eqref{eq:transition-sizes}. Put $\boldsymbol{n}_{\mathrm{out}}\coloneqq(\boldsymbol{y}-\boldsymbol{X}_{\mathrm{outer}})/\|\boldsymbol{y}-\boldsymbol{X}_{\mathrm{outer}}\|$,
$\alpha\coloneqq\|\boldsymbol{y}-\boldsymbol{X}_{\mathrm{outer}}\|/(8R)$ and $T_0\coloneqq(G-P_{\mathrm{exit}})(-\varphi'(\alpha))/(8R)$.
Differentiating gives
\[
\begin{gathered}
 \nabla_{\boldsymbol{y}}F=(1-A)c \boldsymbol{e}_1+T_0\boldsymbol{n}_{\mathrm{out}},\\
 \frac{\partial F}{\partial s}=1+AR'-T_0R'(16\langle \boldsymbol{n}_{\mathrm{out}},\boldsymbol{e}_1\rangle+8\alpha).
\end{gathered}
\]
If $\langle \boldsymbol{n}_{\mathrm{out}},\boldsymbol{e}_1\rangle\le-1/2$, then $\frac{\partial F}{\partial s}\ge1$.
Otherwise squaring gives $\|\nabla_{\boldsymbol{y}} F\|\ge((1-A)c+T_0)/2$.
If $\left|\frac{\partial F}{\partial s}\right|<1/2$, then
$24T_0R'>1/2+AR'$, so $R'>0$ and $T_0>A/24$.
Thus $\|\nabla_{\boldsymbol{y}} F\|\ge\min\{c,1/24\}/2$ in this case.

For $A=1$ before closing use \Cref{result:cutoff-gradient} with
$P_{\mathrm{exit}},H_{\mathrm{exit}}$ and cutoff $C$. During motion follow $\boldsymbol{y}=\boldsymbol{X}_{\mathrm{inner}}+L_\rho \boldsymbol{h}$
at fixed $\|\boldsymbol{h}\|\le1$. By $|\rho'|\le C_d(1+R')$,
\[
 \frac{\|(1,\boldsymbol{y}')\|}{1+R'}=O_d(1),\qquad
 \mathrm{D}P_{\mathrm{exit}}(s,\boldsymbol{y})\left[\frac{(1,\boldsymbol{y}')}{1+R'}\right]=1,\qquad
 \mathrm{D}H_{\mathrm{exit}}(s,\boldsymbol{y})\left[\frac{(1,\boldsymbol{y}')}{1+R'}\right]=-1 .
\]
The transverse derivatives of $P_{\mathrm{exit}},H_{\mathrm{exit}}$ vanish. Where $0<C<1$ the
outward unit direction along $L_\rho \boldsymbol{h}$ differentiates
$\|L_\rho^{-1}(\boldsymbol{y}-\boldsymbol{X}_{\mathrm{inner}})\|$ at rate $\|\boldsymbol{h}\|/\|L_\rho \boldsymbol{h}\|$. Thus
\[
 a=\frac{\|L_\rho \boldsymbol{h}\|}{\|\boldsymbol{h}\|}\le\rho,\qquad
 \frac{P_{\mathrm{exit}}-H_{\mathrm{exit}}}{a}\ge\frac{2\ell}{\rho}\longrightarrow\infty .
\]
On the expansions use the actual ball radius $a\le g$ with bounded
speed, $R'=0$ and $\ell/g\to\infty$. This proves the gradient bound
on the support of $C$. Elsewhere in $\{A=1\}$ we have $\frac{\partial F}{\partial s}=\frac{\partial P_{\mathrm{exit}}}{\partial s}\ge1$.

\paragraph{Gradient while closing the insertion.}
During closing, $A$ and $C$ are independent of $s$ and
$\frac{\mathrm d\eta_{\mathrm{close}}}{\mathrm dt}\ge0$.
By \eqref{eq:transition-sizes}, for all sufficiently large $W$ we have
$3g+T_{\mathrm{mov}}\le r$ and $r\le\min\{w,u\}$. Thus
$t\le\ell+3g+T_{\mathrm{mov}}\le\ell+r$ throughout closing.
Wherever $A>0$ during closing, $\|\boldsymbol{y}-\boldsymbol{x}\|\le24u$.
With the infimum taken over the insertion cylinder, $w\le\ell/100$
and \eqref{eq:transition-sizes} give, uniformly at these points,
\[
0\le\frac{P_{\mathrm{exit}}-H}{\inf(G-H)}
=\frac{3w+2t+u-r}{\inf(G-H)}
\le\frac{3(\ell+u)}{\inf(G-H)}
\longrightarrow0\qquad\text{as } W\to\infty .
\]
Hence $G>P_{\mathrm{exit}}$ wherever $A>0$ during closing
for all sufficiently large $W$. Off the support of $C$, \eqref{eq:return-profile} gives
\[
 \frac{\partial F}{\partial s}
 =1+\frac{\mathrm d\eta_{\mathrm{close}}}{\mathrm dt}A(G-P_{\mathrm{exit}})\ge1 .
\]
On the support of $C$ apply \Cref{result:cutoff-gradient} to $M,H_{\mathrm{exit}}$
with $C=C_g(\boldsymbol{y}-\boldsymbol{z}_{\mathrm{exit}})$. Here $A=1$. Put $q_{\mathrm{gap}}\coloneqq(G-P_{\mathrm{exit}})/\ell>0$.
For the positive time direction and the outward transverse radial
direction, \eqref{eq:return-profile} gives
\[
 \frac{\partial M}{\partial s}=1+\ell q_{\mathrm{gap}}\frac{\mathrm d\eta_{\mathrm{close}}}{\mathrm dt},\qquad \frac{\partial H_{\mathrm{exit}}}{\partial s}=-1,\qquad
 \|\nabla_{\boldsymbol{y}}M\|\le c,\qquad M-H_{\mathrm{exit}}\ge\ell(2+q_{\mathrm{gap}}\eta_{\mathrm{close}}).
\]
Thus $a=g$ and $g\|\nabla_{\boldsymbol{y}}M\|/(M-H_{\mathrm{exit}})=O_d(g/\ell)$.
With $\sigma_0\coloneqq1/(4d)$, \eqref{eq:cutoff-orders} gives
$\frac{\mathrm d\eta_{\mathrm{close}}}{\mathrm dt}\le C_d g^{-1}\eta_{\mathrm{close}}^{1-\sigma_0}$. Since
$q_{\mathrm{gap}}\eta_{\mathrm{close}}^{1-\sigma_0}\le(1+q_{\mathrm{gap}})^{\sigma_0}(1+q_{\mathrm{gap}}\eta_{\mathrm{close}})$,
\[
 \frac{M-H_{\mathrm{exit}}}{g(1+\frac{\partial M}{\partial s})^{3/4}}
 \ge c_d\frac{(\ell/g)(1+q_{\mathrm{gap}}\eta_{\mathrm{close}})}
              {(1+(\ell/g)q_{\mathrm{gap}}\eta_{\mathrm{close}}^{1-\sigma_0})^{3/4}}
 \ge c'_d\frac{(\ell/g)^{1/4}}{(1+q_{\mathrm{gap}})^{3/(16d)}} .
\]
The last bound tends to infinity by $q_{\mathrm{gap}}=O_d(D_{\mathrm{der}}/\ell)$ and
\eqref{eq:transition-sizes}. This proves \eqref{eq:local-transition-bounds}.
\end{proof}

\subsection{Verifying the prefix conditions for successive insertions}
\label{app:transition-tests}

For \Cref{result:recursive-tube-distribution} (item~\ref{item:recursive-tube-prefixes}),
we arrange insertions along a walk, prove prefix agreement and bound
a fixed test's conditional expected excess in current and future blocks.
Fix an integer $K_{\mathrm{blk}}\ge1$ and $K_{\mathrm{blk}}$ disjoint ordered time windows,
one per insertion. For $(\boldsymbol{Y}_i)_{i=0}^{K_{\mathrm{blk}}}$ take the first $K_{\mathrm{blk}}$ steps
of a walk of length $N\ge\max\{4,K_{\mathrm{blk}}\}$ from Appendix~\ref{app:finite-walks}.
In each window use the insertion constructed in the proof of
\Cref{result:local-tube-insertion} in Appendices~\ref{app:tube-opening} and~\ref{app:moving-cross-section}.
Index the insertion data by window $i$ for $1\le i\le K_{\mathrm{blk}}$,
suppressing $i$ within a block.
In window $i$ keep the center at $\boldsymbol{x}_i$ before opening and at the
exit center $\boldsymbol{z}_{\mathrm{exit},i}$ after closing. For $1\le i<K_{\mathrm{blk}}$ let $[a_-,a_+]$
be the time interval between windows $i$ and $i+1$. For $s\in[a_-,a_+]$ put
\[
 w_{\mathrm{join}}(s)\coloneqq S_3\left(\frac{2(s-a_-)}{a_+-a_-}-\frac12\right),\qquad
 Z(s)\coloneqq(1-w_{\mathrm{join}}(s))\boldsymbol{z}_{\mathrm{exit},i}+w_{\mathrm{join}}(s) \boldsymbol{x}_{i+1}.
\]
Use the same rule from zero to $\boldsymbol{x}_1$ on a fixed initial interval
and keep the center at $\boldsymbol{z}_{\mathrm{exit},K_{\mathrm{blk}}}$ after the last window.

\paragraph{Random data.}
Fix a perturbation width $\delta_{\mathrm{pert}}>0$ and $N_{\mathrm{mesh}}\in\mathbb{Z}_{\ge1}$.
For each sampling interval $[a_-,a_+]$ specified below, with $a_-<a_+$, draw
uniformly from the $N_{\mathrm{mesh}}+1$ grid points including both
endpoints,
\[
 \left\{a_-+(a_+-a_-)k/N_{\mathrm{mesh}}:k\in\{0,\ldots,N_{\mathrm{mesh}}\}\right\}.
\]
An interval of length $a\ge0$ has probability at most
$a/(a_+-a_-)+N_{\mathrm{mesh}}^{-1}$ on this grid whenever $a_+>a_-$.
Draw the coordinates of $\boldsymbol{x}_i$ about the location prescribed by $\boldsymbol{Y}_i$
and the child start time $s_i$ about a fixed nominal time.
The lengths of these intervals lie between $c_d\delta_{\mathrm{pert}}$ and
$C_d\delta_{\mathrm{pert}}$, with the same positive constants for all blocks,
coordinates and start times. Draw the coordinates of the direction of motion
$\boldsymbol{d}_i$ on the corresponding intervals of $16\boldsymbol{e}_1+[0,1/(4(d-1))]^{d-1}$.

Take all scalar perturbations, all direction coordinates, the relative
child data of each block and the walk to be mutually independent. The law of
$\boldsymbol{z}_{\mathrm{child}}-\boldsymbol{x}_i$ does not depend on $\boldsymbol{x}_i,s_i$ or the affine intercepts.

Let $V_{\mathrm{child}}$ be the common integer prefix length of the children,
$1\le V_{\mathrm{child}}\le W$, and $\iota_{\mathrm{child}}$ the child query index. Assume that each
child satisfies \Cref{result:prefix-count} (item~\ref{item:prefix-agreement})
for its query triples, with conditional expected excess at most a constant
$C_0$ on every unfinished prefix and $\iota_{\mathrm{child}}=0$ for $\|\boldsymbol{y}-\boldsymbol{x}\|>r/4$.
For the rescaled child exit center $\boldsymbol{z}_{\mathrm{child}}$ assume there exists $C_1>0$ such that,
conditional on any such prefix, $\boldsymbol{x}_i$ and $s_i$, for all $r_{\mathrm{ball}}>0$,
\begin{equation}\label{eq:child-exit-ball}
 \sup_{\boldsymbol{y}}\mathbb P[\|\boldsymbol{z}_{\mathrm{child}}-\boldsymbol{y}\|\le r_{\mathrm{ball}}\mid\text{given data}]
 \le C_1(r_{\mathrm{ball}}/r+W^{-3})^{d-1} .
\end{equation}
Here the given data are the unfinished child prefix, the center
$\boldsymbol{x}_i$ and the start time $s_i$. The supremum ranges over all
centers $\boldsymbol{y}\in\mathbb R^{d-1}$.
In addition to \eqref{eq:transition-sizes}, use
\begin{equation}\label{eq:transition-probability-sizes}
\begin{gathered}
 W^{-3}\le b_{\mathrm{short}}/r,\qquad W b_{\mathrm{short}}^{d-1}\le C_d gu r^{d-3},\qquad
 W(g/u)^{d-1}+W(g/\delta_{\mathrm{pert}})^{d-1}\le C_d,\\
 W(\ell r^{d-1}+gu^{d-1})\le C_d \delta_{\mathrm{pert}}^d,\qquad
 N_{\mathrm{mesh}}^{-1}\le C_d\min\{g/\delta_{\mathrm{pert}},b_{\mathrm{short}}/u\}.
\end{gathered}
\end{equation}
In particular $W(b_{\mathrm{short}}/r)^{d-1}\le C_d gu/r^2\to0$.

\paragraph{Data and indices.}
For $1\le i\le K_{\mathrm{blk}}$ let $R_i^{\mathrm{data}}$ consist of the perturbations, direction $\boldsymbol{d}_i$
and full relative child data of block $i$. For $0\le v<V_{\mathrm{child}}$ write
$D_v^{(i)}$ for its child prefix of length $v$. For integers $1\le j'\le K_{\mathrm{blk}}$
and $0\le v'<V_{\mathrm{child}}$ put $b'\coloneqq(j'-1)V_{\mathrm{child}}+v'$ and set
\[
 D_{b'}\coloneqq
 \big((\boldsymbol{Y}_i)_{i=0}^{j'},(R_i^{\mathrm{data}})_{1\le i<j'},\boldsymbol{x}_{j'},s_{j'},D_{v'}^{(j')}\big).
\]
Give all data at $K_{\mathrm{blk}}V_{\mathrm{child}}$. These prefixes are nested since $R_i^{\mathrm{data}}$
determines all relative child prefixes in block $i$. For the prefix
of length $b'$ call $j'$ the current block and $i>j'$ future blocks.
Given $D_{b'}$,
the relative data of the current child have their law given $D_{v'}^{(j')}$
and are independent of $\boldsymbol{d}_{j'}$. The data beyond the walk prefix
$(\boldsymbol{Y}_i)_{i=0}^{j'}$ use only these states and independent draws, so the
future walk retains its law given this walk prefix.

Assign each window to its own block. For $i<K_{\mathrm{blk}}$ include the time
interval between windows $i$ and $i+1$ in block $i$.
At shared endpoints take the part on the right, keeping the terminal set closed.
For the indices we use two covering sets at time $s$. Fix $C_d>0$
large enough for the ball below to cover the modification
by $(1-\eta_{\mathrm{close}})A$ in \eqref{eq:return-profile}. For $1\le i\le K_{\mathrm{blk}}$, in window
$i$ let $\mathcal B_i(s)$ be the closed ball about $\boldsymbol{x}_i$ with radius
\[
 \begin{cases}
 g,&\text{before opening, with center }\boldsymbol{x}_i,\\
 8r,&\text{opening, child and first expansion},\\
 C_dR(\theta),&\text{motion},\\
 C_du,&\text{last expansion and closing}.
 \end{cases}
\]
Take $\mathcal B_i(s)=\varnothing$ at other times. After the child interval
in block $i$ let $\mathcal S_i(s)$ be the closed ball of the current radius
during expansions, the ellipsoid $\|L_\rho^{-1}(\boldsymbol{y}-\boldsymbol{X}_{\mathrm{inner}})\|\le1$
during motion and the closed ball of radius $g$ about the current center
during closing, after closing and between windows. Include the last
interval with constant center and any final cutoff in the last block.
Take $\mathcal S_i(s)=\varnothing$ outside the indicated times.

In the current block the prefix gives the center, start time and child
prefix, leaving the direction of motion unrevealed. During the child
interval evaluate $\iota_{\mathrm{child}}$ at the rescaled point.
The query index $\iota$ is the maximum of zero and the applicable entries
\[
 \begin{array}{c|l}
 \text{index}&\text{condition}\\ \hline
 (i-1)V_{\mathrm{child}}& \boldsymbol{y}\in\mathcal B_i(s)\\
 (i-1)V_{\mathrm{child}}+\iota_{\mathrm{child}}&\text{during the child, }\boldsymbol{y}\in\mathcal B_i(s)\\
 iV_{\mathrm{child}}&\text{after the child, }\boldsymbol{y}\in\mathcal S_i(s) .
 \end{array}
\]
Before the first window the query index is zero and $D_0$ determines $\boldsymbol{x}_1$.
When a terminal set is used, take it as in \eqref{eq:closed-terminal-set}
with center $\boldsymbol{z}_{\mathrm{exit},K_{\mathrm{blk}}}$. An output check has index $K_{\mathrm{blk}}V_{\mathrm{child}}$ on membership
in the terminal set and zero otherwise.

\begin{lemma}\label{result:prefix-tests-for-insertions}
The answers and indices defined above have the following two properties.
\begin{enumerate}[midpenalty=-300]
\item The answers and indices satisfy the prefix agreement condition of
\Cref{result:prefix-count} (item~\ref{item:prefix-agreement}).
\item Suppose there is a bound $K_{\mathrm{states}}$ depending only on $d$
such that for every unfinished prefix $D_{b'}$ and every fixed test in
a future block $i>j'$, the event $\iota>b'$ requires $\boldsymbol{Y}_i$
to lie in a set of at most $K_{\mathrm{states}}$ states determined by
$D_{b'}$ and the test. With the notation of Appendix~\ref{app:joining-prefixes},
assume $\pi_{j',i}\le C_d/(1+i-j')$ for $i>j'$.

Then, for every unfinished prefix $D_{b'}$ and every fixed test,
\[
 \mathbb E[(\iota-b')_+\mid D_{b'}]\le\max\{C_0,C_d'\}.
\]
Here $C_d'$ depends only on $d$, the fixed estimates including
$K_{\mathrm{states}}$, and $C_1$, uniformly over $K_{\mathrm{blk}}$ and $C_0$.
\end{enumerate}
\end{lemma}
\begin{proof}[Proof of \Cref{result:prefix-tests-for-insertions}]
We first verify prefix agreement. Fix a test and compare two atoms with the
same $D_{b'}$ and both indices at most $b'$. The empty test has answer and
index zero.
For an output check, both indices are below $K_{\mathrm{blk}}V_{\mathrm{child}}$, so both answers
and indices are zero. Now consider a query. Before the first window
$D_0$ determines the triple and the query index is zero.
In a future block $i>j'$, $(i-1)V_{\mathrm{child}}>b'$ excludes membership of $\boldsymbol{y}$
in $\mathcal B_i(s)$ or $\mathcal S_i(s)$ on either atom. Both give the
background triple and index zero. For $i<j'$ the prefix determines
the entire block and $\boldsymbol{x}_{i+1}$.

In block $i=j'$, $\boldsymbol{x}_i,s_i$ and the query time determine the stage
of the insertion, $\mathcal B_i(s)$ and the function $M$ where it is used.
During the child interval, inside $\mathcal B_i(s)$ both child indices
are at most $v'$. Apply prefix agreement at $D_{v'}^{(i)}$ and the
common affine change of coordinates. After the child interval,
$\boldsymbol{y}\in\mathcal S_i(s)$ would give $iV_{\mathrm{child}}>b'$. Thus the unknown correction
vanishes through order two, also between windows. By
\eqref{eq:transition-drop} the extra drops from completed insertions
are deterministic. Hence the query triples and indices agree, including
at the joins.

\paragraph{Current block.}
Condition on $D_{b'}$ and fix $(s,\boldsymbol{y})$ in block $j'$. The child start time
$s_{j'}$ fixes the stage at time $s$. Before the child interval the excess
is zero and during it the conditional expected excess is at most $C_0$.
After the child interval,
\[
 (\iota-b')_+\le (V_{\mathrm{child}}-v')\mathbf{1}_{\{\boldsymbol{y}\in\mathcal S_{j'}(s)\}}.
\]
For the first expansion apply \eqref{eq:child-exit-ball} with $r_{\mathrm{ball}}=b_{\mathrm{short}}$.

During motion write $\boldsymbol{d}=\boldsymbol{d}_{j'}$ and let $\varPi$ project orthogonally
onto its span. A hit in $\mathcal S_{j'}(s)$ requires an offset $\boldsymbol{z}_{\mathrm{off}}$ satisfying
\[
 \boldsymbol{y}-\boldsymbol{z}_{\mathrm{child}}=\Delta_R\boldsymbol{d}+\boldsymbol{z}_{\mathrm{off}},\qquad \|\boldsymbol{z}_{\mathrm{off}}\|\le\rho,\qquad
 \|(\mathrm{Id}-\varPi)\boldsymbol{z}_{\mathrm{off}}\|\le b_{\mathrm{short}} .
\]
For a cylinder of length $O_d(\rho)$ and radius $O_d(b_{\mathrm{short}})$, space centers
$b_{\mathrm{short}}$ apart along the axis. The resulting $O_d(\rho/b_{\mathrm{short}})$ balls of
radius $C_db_{\mathrm{short}}$ cover the cylinder. This also holds after scaling.

For $R\le2r$ condition further on $\boldsymbol{d}$. The possible $\boldsymbol{z}_{\mathrm{child}}$ lie in
such a cylinder. By conditional independence, \eqref{eq:child-exit-ball}
and $W^{-3}\le b_{\mathrm{short}}/r$, each ball has probability at most
$C_d C_1(b_{\mathrm{short}}/R)^{d-1}$.

For $R>2r$ condition further on $\boldsymbol{z}_{\mathrm{child}}$. Put $\boldsymbol{h}\coloneqq \boldsymbol{y}-\boldsymbol{z}_{\mathrm{child}}$.
On a hit $\|\boldsymbol{h}\|\ge16\Delta_R-\rho\ge c_d R$ since $\Delta_R\ge R/2$
and $\rho/R\to0$. Thus $\sin\angle(\boldsymbol{h},\boldsymbol{d})\le b_{\mathrm{short}}/\|\boldsymbol{h}\|$.
As $\|\boldsymbol{d}\|\le17$ and $\|\boldsymbol{d}-\boldsymbol{h}/\Delta_R\|\le\rho/\Delta_R$, the
possible directions lie in a cylinder centered at $\boldsymbol{h}/\Delta_R$ with
axis parallel to $\boldsymbol{h}$, length $O_d(\rho/R)$ and radius $O_d(b_{\mathrm{short}}/R)$.
Enclose each covering ball in a coordinate box. Independence of the
coordinates and $N_{\mathrm{mesh}}^{-1}\le C_d b_{\mathrm{short}}/u$ bound its probability by
$C_d'(b_{\mathrm{short}}/R)^{d-1}$.

Removing the extra conditioning and using $\rho/b_{\mathrm{short}}=1+R'\le1+R^2/(gu)$ gives
\begin{equation}\label{eq:moving-hit}
 \mathbb P[\boldsymbol{y}\in\mathcal S_{j'}(s)\mid D_{b'}]
 \le C_d(1+C_1)\left(\frac{b_{\mathrm{short}}}R\right)^{d-1}\left(1+\frac{R^2}{gu}\right)
 \le\frac{C_d'}W .
\end{equation}
Indeed, $d-1\ge2$ and $R\ge r$ bound the two terms by
$(b_{\mathrm{short}}/r)^{d-1}$ and $b_{\mathrm{short}}^{d-1}/(gu r^{d-3})$. Apply
\eqref{eq:transition-probability-sizes}.

For the last expansion, closing, the interval with center $\boldsymbol{z}_{\mathrm{exit}}$ after
closing and any output check there, use the exit center $\boldsymbol{z}_{\mathrm{exit}}=\boldsymbol{z}_{\mathrm{child}}+(u-r)\boldsymbol{d}$.
Since $u-r\ge u/2$ and $b_{\mathrm{short}}\le g$,
\[
 \sup_{\boldsymbol{y}}\mathbb P[\|\boldsymbol{z}_{\mathrm{exit}}-\boldsymbol{y}\|\le2g\mid D_{b'},\boldsymbol{z}_{\mathrm{child}}]\le C_d(g/u)^{d-1}.
\]
Between windows, if $1-w_{\mathrm{join}}(s)\ge1/2$, condition on $\boldsymbol{x}_{j'+1}$ and
use this bound. Otherwise fix the current block and next walk state,
leaving the perturbation of $\boldsymbol{x}_{j'+1}$ independent. The probability of
$\boldsymbol{y}\in\mathcal S_{j'}(s)$ is then $O_d((g/\delta_{\mathrm{pert}})^{d-1})$. Thus the conditional
expected excess in this block is at most $\max\{C_0,C_d'\}$ by these
estimates, \eqref{eq:moving-hit} and $V_{\mathrm{child}}\le W$.

\paragraph{A future block.}
For $i>j'$ condition on $D_{b'}$ and the entire walk.
By \eqref{eq:transition-probability-sizes}, an interval of length $a\ge g$
has probability $O_d(a/\delta_{\mathrm{pert}})$ for $s_i$ or any coordinate of $\boldsymbol{x}_i$.
Before opening, after closing and between windows, fix the relative
displacements and use a perturbation of weight at least $1/2$.
For $\iota>b'$ the resulting bounds by stage are
\[
 \begin{array}{c|c}
 \text{part}&\text{conditional probability up to a constant}\\ \hline
 \text{before opening, after closing or between windows}&(g/\delta_{\mathrm{pert}})^{d-1}\\
 \text{opening through first expansion}&(\ell/\delta_{\mathrm{pert}})(r/\delta_{\mathrm{pert}})^{d-1}\\
 \text{last expansion and closing}&(g/\delta_{\mathrm{pert}})(u/\delta_{\mathrm{pert}})^{d-1} .
 \end{array}
\]

During motion use the entire ball $\mathcal B_i(s)$. With
$\theta=s-s_i-\ell-g$ put $t_{\mathrm{rem}}\coloneqq T_{\mathrm{mov}}-\theta$.
By \eqref{eq:variable-speed}, $0\le v_{\mathrm{mov}}\le1$ and
$\int_0^{T_{\mathrm{mov}}}(1-v_{\mathrm{mov}})\,\mathrm{d}\theta=g$, we have
\[
 R(\theta)=\frac{gu}{g+\int_\theta^{T_{\mathrm{mov}}}v_{\mathrm{mov}}(\tau)\,\mathrm{d}\tau}
 \le\frac{gu}{\max\{g,t_{\mathrm{rem}}\}} .
\]
At fixed $s$, $t_{\mathrm{rem}}$ is a translate of $s_i$. For
$2^jg\le t_{\mathrm{rem}}<2^{j+1}g$ with integer $j\ge0$, the time
probability is $O_d(2^jg/\delta_{\mathrm{pert}})$. Given the start time, the independent
perturbation of $\boldsymbol{x}_i$ gives hit probability $O_d((2^{-j}u/\delta_{\mathrm{pert}})^{d-1})$
since $R\le2^{-j}u$ and $2^{-j}u\ge r>g$ for every nonempty group.
For $0\le t_{\mathrm{rem}}<g$ use $g$ and $u$ in these bounds.
Thus the probability of a hit during motion is at most
\[
 C_d\frac{gu^{d-1}}{\delta_{\mathrm{pert}}^d}\left(1+\sum_{j\ge0}2^{-j(d-2)}\right)
 \le C_d'\frac{gu^{d-1}}{\delta_{\mathrm{pert}}^d}
\]
since $d-1\ge2$. Combining the stages by \eqref{eq:transition-probability-sizes} gives
\[
 \mathbb P[\iota>b'\mid D_{b'},\text{entire walk}]
 \le C_d\left(\frac{\ell r^{d-1}+gu^{d-1}}{\delta_{\mathrm{pert}}^d}+(g/\delta_{\mathrm{pert}})^{d-1}\right)
 \le \frac{C_d'}W .
\]

This conditional probability is zero outside the specified walk states.
Apply \Cref{result:block-prefix-excess} with $V_{\mathrm{blk}}=V_{\mathrm{child}}\le W$.
By \eqref{eq:block-excess} and $\pi_{j',i}\le C_d/(1+i-j')$ we obtain
the claimed bound. Both conditions persist when the prefix system
is shortened as in Appendix~\ref{app:joining-prefixes}.
\end{proof}

\subsection{Scales for insertions in straight tubes and the folded strip}
\label{app:tube-scales}

For \Cref{result:local-tube-insertion,result:prefix-tests-for-insertions},
we choose the child duration to control third derivatives, then check motion
and test bounds for insertions into straight tubes and the folded strip.

\paragraph{Scales.}
Recall $\nu=2/d$ and $\beta_d=\max\{\nu^{1/2},2/3\}$. Set
\begin{equation}\label{eq:recursive-exponents}
\begin{gathered}
 \sigma\coloneqq \beta_d^2-\nu,\qquad \kappa_{\mathrm{blk}}\coloneqq\frac{\beta_d}{1+\beta_d},
 \qquad \alpha_{\ell}\coloneqq(3/d-\beta_d)_+,\\
 \alpha_u\coloneqq\nu-\frac{1}{d-1},\qquad
 \alpha_{\mathrm{tube}}\coloneqq\frac{1-d\alpha_{\ell}+\sigma}{d-1}.
\end{gathered}
\end{equation}
For a sufficiently large real scale $X$, the inner construction uses
$K$ blocks and shortens the prefix system to the length of $K_{\mathrm{keep}}$ blocks, where
\[
 K\coloneqq\lceil X^{\kappa_{\mathrm{blk}}}\rceil,\qquad
 K_{\mathrm{keep}}\coloneqq\left\lfloor K\left(1-\frac1{\log X}\right)\right\rfloor .
\]
The outer row gives the scales for insertions into the folded strip in
Appendix~\ref{app:outer-assembly}. The inner row gives those for insertions
into straight tubes in Appendix~\ref{app:straight-tube-induction}.
Choose the time unit $\tau_{\mathrm{unit}}$, child scale $W$, radius $g$ and derivative
scale $D_{\mathrm{der}}$ by
\begin{equation}\label{eq:insertion-parameters}
\begin{array}{c|cccc}
 &\tau_{\mathrm{unit}}&W&g&D_{\mathrm{der}}\\ \hline
 \text{outer}&1&X&X^{-\nu}&X^{\delta_{\mathrm{len}}}\\
 \text{inner}&1/K&XK_{\mathrm{keep}}/K^2&X^{-\beta_d}&1
\end{array}
\end{equation}
In both cases, scaling space, time and function values by a factor
$\ell>0$ multiplies the child's third derivatives by $\ell^{-2}$.
To match the scale $D_{\mathrm{der}}g^{-3}$, set
\begin{equation}\label{eq:transverse-sizes}
\begin{gathered}
 \ell\coloneqq\left(\frac{g^3W^{3\beta_d}}{D_{\mathrm{der}}}\right)^{1/2},\qquad
 b_{\mathrm{end}}\coloneqq\ell W^{-\beta_d},\qquad
 b_{\mathrm{short}}\coloneqq g\left(\frac{\tau_{\mathrm{unit}}}{D_{\mathrm{der}}}\right)^{1/3},\\
 r\coloneqq\ell W^{-\alpha_{\mathrm{tube}}},\qquad u\coloneqq \tau_{\mathrm{unit}}W^{-\alpha_u},\qquad
 w\coloneqq\frac{\ell}{4W^{\alpha_u}},\qquad N_{\mathrm{mesh}}\coloneqq\lceil X^6\rceil .
\end{gathered}
\end{equation}
Use $\delta_{\mathrm{pert}}\coloneqq1/100$ in the outer construction. In the inner one
choose the perturbation width $\delta_{\mathrm{pert}}$, end margin $\eta$ and spacing $\tau_{\mathrm{step}}$
from the time left after the children,
\[
 \delta_{\mathrm{pert}}\coloneqq\frac{\tau_{\mathrm{unit}}-\ell}{22},\qquad
 \eta\coloneqq K\delta_{\mathrm{pert}},\qquad \tau_{\mathrm{step}}\coloneqq(1-2\eta)\tau_{\mathrm{unit}} .
\]
For both constructions use the common interval bounds of
Appendix~\ref{app:transition-tests} for the start time and center perturbations,
with $N_{\mathrm{mesh}}+1$ equally spaced points including both endpoints.

\begin{lemma}\label{result:admissible-insertion-scales}
Fix $d\ge3$ and let $X\to\infty$. The following three properties hold.
\begin{enumerate}
\item\label{item:common-insertion-estimates}
Both the outer and the inner choices of scales in \eqref{eq:insertion-parameters}
satisfy \eqref{eq:transition-probability-sizes} and all conditions in
\eqref{eq:transition-sizes} that do not involve the gap $G-H$. In both cases
\[
 \frac{\ell}{b_{\mathrm{end}}^3}=\frac{\tau_{\mathrm{unit}}}{b_{\mathrm{short}}^3}=\frac{D_{\mathrm{der}}}{g^3},\qquad
 \frac{u}{\delta_{\mathrm{pert}}}\to0 .
\]
\item\label{item:outer-insertion-scales}
In the outer case, $\ell=W^{-\alpha_{\ell}}$.
\item\label{item:inner-insertion-scales}
In the inner case, the exponents and the end margin satisfy
\[
 \alpha_{\mathrm{tube}}>0,\qquad
 (d-1)(\kappa_{\mathrm{blk}}-\alpha_{\mathrm{tube}})\ge\kappa_{\mathrm{blk}},\qquad
 \eta=\Omega_d\left(\frac1{\log X}\right).
\]
We also have $1\le K_{\mathrm{keep}}<K$, $W=\Theta_d(X^{1-\kappa_{\mathrm{blk}}})$, $\tau_{\mathrm{step}}-\ell=20\delta_{\mathrm{pert}}>0$ and
\begin{equation}\label{eq:exact-child-factor}
 \frac{\ell^{1-i}W^{i\beta_d}}{X^{i\beta_d}}
 =\left(\frac WX\right)^{\beta_d(3-i)/2}\le1\qquad(1\le i\le3).
\end{equation}
\end{enumerate}
\end{lemma}
\begin{proof}[Proof of \Cref{result:admissible-insertion-scales}]
From \eqref{eq:recursive-exponents} we have $(3\beta_d-2)\sigma=0$.
Using $d\nu=2$ gives
\[
 2\alpha_{\ell}=\beta_d(3\beta_d-2),\quad d\alpha_{\ell}=3-\frac2{\beta_d},\quad
 \delta_{\mathrm{len}}=\beta_d+3\sigma,\quad 3\beta_d+2\alpha_{\ell}=\delta_{\mathrm{len}}+3\nu .
\]
For $\alpha_r\coloneqq \alpha_{\ell}+\alpha_{\mathrm{tube}}$, substitution yields
\[
 \begin{gathered}
 (d-1)(\kappa_{\mathrm{blk}}-\alpha_{\mathrm{tube}})-\kappa_{\mathrm{blk}}=\left(\frac{d}{\beta_d(1+\beta_d)}-1\right)\sigma\ge0,\\
 (d-1)(\alpha_{\mathrm{tube}}-\alpha_u)=\beta_d^2-d\alpha_{\ell}=\frac{(1-\beta_d)^2(\beta_d+2)}{\beta_d}>0,\qquad
 (d-1)(\nu-\alpha_r)=\frac{1+(1-\beta_d)^2}{2}.
 \end{gathered}
\]
The difference in the first line vanishes for $d=3,4$, when $\sigma=0$, and is positive for $d\ge5$.
These relations give $0<\alpha_u=(1-\nu)/(d-1)<\alpha_{\mathrm{tube}}<\kappa_{\mathrm{blk}}<\beta_d$ and $\max\{\alpha_u,\alpha_{\ell}\}<\alpha_r<\nu$.

\paragraph{Duration and time margins.}
The two cubic identities follow from \eqref{eq:transverse-sizes}.
In the outer case $\ell=W^{-\alpha_{\ell}}$ by $3\beta_d+2\alpha_{\ell}=\delta_{\mathrm{len}}+3\nu$.
In the inner case
\[
 \frac1{\log X}\le 1-\frac{K_{\mathrm{keep}}}K
 =\frac{\lceil K/\log X\rceil}K\le\frac2{\log X},\qquad
 \frac{KW}X=\frac{K_{\mathrm{keep}}}K .
\]
Hence $W=\Theta_d(X^{1-\kappa_{\mathrm{blk}}})$, $W\le X^{1/(1+\beta_d)}$ and
$W^{\beta_d}\le K=\Theta_d(W^{\beta_d})$.
Now $\ell=(W/X)^{3\beta_d/2}$ gives \eqref{eq:exact-child-factor} and
\[
 K\ell=(K_{\mathrm{keep}}/K)^{3\beta_d/2}K^{1-3\beta_d/2}<1,\qquad
 22\eta=1-K\ell,\qquad \tau_{\mathrm{step}}-\ell=20\delta_{\mathrm{pert}} .
\]
If $d=3,4$, then $\beta_d>2/3$ and $\eta\to1/22$.
If $d\ge5$, then $\beta_d=2/3$ and $22\eta=1-K_{\mathrm{keep}}/K=\Theta(1/\log X)$,
with $\sigma>0$, so $(\log X)^d=O_d(W^\sigma)$ in this case.
Thus $\eta=\Omega_d((\log X)^{-1})$ in the inner construction for every fixed $d\ge3$.
Consequently, in both constructions,
\[
 (\tau_{\mathrm{unit}}/\delta_{\mathrm{pert}})^d=O_d(W^\sigma),\qquad
 \frac{u}{\delta_{\mathrm{pert}}}=\frac{\tau_{\mathrm{unit}}}{\delta_{\mathrm{pert}}}W^{-\alpha_u}\to0 .
\]

\paragraph{Motion and closing.}
Let $\alpha_g\coloneqq\nu$ in the outer case and $\alpha_g\coloneqq \beta_d^2$
in the inner case. By \eqref{eq:insertion-parameters} and the
formula for $K\ell$ in the inner case,
\begin{equation}\label{eq:length-exponents}
 \frac g{\tau_{\mathrm{unit}}}=\Theta_d(W^{-\alpha_g}),\qquad
 \frac\ell{\tau_{\mathrm{unit}}}=\Theta_d(W^{-\alpha_{\ell}}),\qquad
 \frac r{\tau_{\mathrm{unit}}}=\Theta_d(W^{-\alpha_r}).
\end{equation}
Since $\delta_{\mathrm{len}}\ge \beta_d$ and the inner construction has $K\ge W^{\beta_d}$,
\[
 \max\{\ell,u\}\le \tau_{\mathrm{unit}}\le1,\qquad
 \frac{b_{\mathrm{end}}}{b_{\mathrm{short}}}=\left(\frac{\ell}{\tau_{\mathrm{unit}}}\right)^{1/3}\le1,\qquad
 \frac{b_{\mathrm{short}}}g=\left(\frac{\tau_{\mathrm{unit}}}{D_{\mathrm{der}}}\right)^{1/3}\le W^{-\beta_d/3}.
\]
We have $g/r\to0$, $w\le u/4$, $w/\ell\to0$ and $r/w=4W^{\alpha_u-\alpha_{\mathrm{tube}}}\to0$.
As $\beta_d\le\sqrt6/3<8/9$, we have $\alpha_{\ell}<\beta_d/3$. Thus
\[
 \begin{gathered}
 \frac{b_{\mathrm{short}}(1+u/g)}{\ell}
 \le C_d W^{-\beta_d/3}(W^{\alpha_{\ell}-\alpha_g}+W^{\alpha_{\ell}-\alpha_u})\to0,\\
 \frac{b_{\mathrm{short}}}g(1+u/g)^{1/4}
 \le C_d W^{-\beta_d/3+(\alpha_g-\alpha_u)/4}\to0
 \end{gathered}
\]
since $\alpha_g\le \beta_d^2$. For closing, $D_{\mathrm{der}}/\ell=O_d(W^{\delta_{\mathrm{len}}+\alpha_{\ell}})$ and
$d(\alpha_g-\alpha_{\ell})\ge2-d\alpha_{\ell}\ge \delta_{\mathrm{len}}+\alpha_{\ell}>0$. Indeed $\delta_{\mathrm{len}}+\alpha_{\ell}=3/d\le1\le2-d\alpha_{\ell}$
for $d=3,4$, while $\alpha_{\ell}=0$ and $\delta_{\mathrm{len}}=2-3\nu<2$ for $d\ge5$. Hence
\[
 \frac g\ell(1+D_{\mathrm{der}}/\ell)^{3/(4d)}
 \le C_d W^{-(\delta_{\mathrm{len}}+\alpha_{\ell})/(4d)}\to0 .
\]

\paragraph{Motion time and probabilities for the index bounds.}
Since $d-1\ge2$ and $(d-1)\beta_d\ge (d-1)(2/d)^{1/2}\ge 2\sqrt6/3>3/2$,
the exponents
\[
 \begin{aligned}
 \gamma_1&\coloneqq \alpha_g+\alpha_u-2\alpha_r=\alpha_g-\nu+\frac{(1-\beta_d)^2}{d-1},\\
 \gamma_2&\coloneqq (d-1)(\alpha_g+\beta_d/3-\alpha_r)-1-\gamma_1\\
    &=(d-2)(\alpha_g-\nu)+\frac{(d-1)\beta_d}3-\frac12
        +\left(\frac12-\frac{1}{d-1}\right)(1-\beta_d)^2
 \end{aligned}
\]
are positive. By \eqref{eq:length-exponents} and $b_{\mathrm{short}}/g\le W^{-\beta_d/3}$,
\[
 \frac{gu}{r^2}=\Theta_d(W^{-\gamma_1}),\qquad
 \frac{W b_{\mathrm{short}}^{d-1}}{gu r^{d-3}}=O_d(W^{-\gamma_2}).
\]
This completes the estimates in \eqref{eq:transition-sizes}
apart from those involving $G-H$, which we check in each application.

For \eqref{eq:transition-probability-sizes}, use $(d-1)(\nu-\alpha_u)=1$,
$d\alpha_{\ell}+(d-1)\alpha_{\mathrm{tube}}=1+\sigma$ and $\nu+(d-1)\alpha_u=1$ to obtain
\[
 \begin{gathered}
 W(g/u)^{d-1}=\Theta_d(W^{-(d-1)(\alpha_g-\nu)}),\qquad
 W(g/\delta_{\mathrm{pert}})^{d-1}=W(g/u)^{d-1}(u/\delta_{\mathrm{pert}})^{d-1}\to0,\\
 \frac{W\ell r^{d-1}}{\delta_{\mathrm{pert}}^d}=\Theta_d\bigl((\tau_{\mathrm{unit}}/\delta_{\mathrm{pert}})^d W^{-\sigma}\bigr),\qquad
 \frac{Wgu^{d-1}}{\delta_{\mathrm{pert}}^d}=\Theta_d\bigl((\tau_{\mathrm{unit}}/\delta_{\mathrm{pert}})^d W^{-(\alpha_g-\nu)}\bigr).
 \end{gathered}
\]
The last two quantities are bounded since $\tau_{\mathrm{unit}}/\delta_{\mathrm{pert}}=100$ in the
outer case and $\alpha_g-\nu=\sigma$ in the inner case.
Finally $b_{\mathrm{short}}/r\ge b_{\mathrm{end}}/r=W^{\alpha_{\mathrm{tube}}-\beta_d}\ge W^{-3}$. As $\alpha_g\le1$ and
$\alpha_{\ell}+\beta_d=3\beta_d^2/2\le1$,
\[
 \frac g{\delta_{\mathrm{pert}}}\ge\frac g{\tau_{\mathrm{unit}}}\ge c_d W^{-1},\qquad
 \frac{b_{\mathrm{short}}}u\ge\frac{b_{\mathrm{end}}}u\ge c_d W^{-\alpha_{\ell}-\beta_d+\alpha_u}\ge c_d W^{-1}.
\]
The grid bound follows from $N_{\mathrm{mesh}}\ge X^6$ and $W\le X$.
\end{proof}

\subsection{Constructing straight tubes by induction}
\label{app:straight-tube-induction}

Using the inner scales of \Cref{result:admissible-insertion-scales} (item~\ref{item:inner-insertion-scales}),
we construct straight tubes with long prefixes and bound the conditional
probability that the exit center lies in a given ball, as needed for
\Cref{result:recursive-tube-distribution}. We take supports relative to the cylinder
$\mathcal D_{\mathrm{st}}\coloneqq[0,1]\times\mathbb R^{d-1}$. The extension
to a neighborhood is used for derivatives and joins.

\begin{lemma}\label{result:straight-tubes}
There exists a threshold $X_{\min}=X_{\min}(d)>1$ independent of the intercepts.
For every $X\ge X_{\min}$, set $R_X\coloneqq X^{-\alpha_{\mathrm{tube}}}$ and $g\coloneqq X^{-\beta_d}$.
For any $P_*,H_*\in\mathbb R$ with $X^{-1/2}\le P_*-H_*\le40$, put
$P_X(s)\coloneqq P_*+s$ and $H_X(s)\coloneqq H_*-s$.

There is a finite probability space carrying a random function $F_X$
and a random exit center $\boldsymbol{z}_X\in\mathbb R^{d-1}$ of the straight tube.
Each realization of $F_X$ admits a $C^3$ extension to a neighborhood
of $\mathcal D_{\mathrm{st}}$. The following three properties hold.
\begin{enumerate}
\item\label{item:straight-derivatives}
Each realization of $F_X$ satisfies the bounds below throughout the
cylinder $\mathcal D_{\mathrm{st}}$.
\[
\begin{gathered}
 \operatorname{supp}_{\mathcal D_{\mathrm{st}}}(F_X-P_X)
 \subseteq\{(s,\boldsymbol{y})\in\mathcal D_{\mathrm{st}}:\|\boldsymbol{y}\|\le R_X/4\},\\
 |F_X-P_X|\le C_d,\qquad \|\nabla F_X\|\ge c_d,\\
 \|\mathrm{D}^i F_X\|\le C_d X^{i \beta_d}\quad(1\le i\le3).
\end{gathered}
\]
\item\label{item:straight-ends}
The exit center satisfies $\|\boldsymbol{z}_X\|\le R_X/8$.
There is a deterministic total extra drop $0\le\Delta(X)\le1/4$ such that
\[
 F_X=\begin{cases}
 P_X+(H_X-P_X)C_g(\boldsymbol{y})&\text{near }s=0,\\
 P_X+(H_X-\Delta(X)-P_X)C_g(\boldsymbol{y}-\boldsymbol{z}_X)&\text{near }s=1 .
 \end{cases}
\]
The relative random data consist of the exit center $\boldsymbol z_X$ and,
when children are inserted, the walk, the perturbations of the centers
and start times, the directions of motion and the relative random data
of each child in its own coordinates. For fixed $d$ and $X$, the joint
law of these data is the same for every admissible pair $(P_*,H_*)$.
\item\label{item:straight-prefix}
There is an integer $1\le V_{\mathrm{st}}(X)\le X$ with $V_{\mathrm{st}}(X)=\Theta_d(X)$
and a prefix system on this probability space whose tests are restricted
to queries on $\mathcal D_{\mathrm{st}}$. Each query returns the value, gradient and
Hessian of $F_X$ at the queried point.
The system satisfies \Cref{result:prefix-count} (items~\ref{item:prefix-agreement}
and~\ref{item:prefix-excess}) with $c_b^{\mathrm{exc}}\le C_d$ on every unfinished
prefix. Queries with $\|\boldsymbol{y}\|>R_X/4$ have index zero.
For each integer $0\le b<V_{\mathrm{st}}(X)$ and every radius $r_{\mathrm{ball}}>0$,
the conditional law of $\boldsymbol z_X$ given $D_b$ satisfies
\begin{equation}\label{eq:straight-exit}
 \sup_{\boldsymbol{y}}\mathbb P[\|\boldsymbol{z}_X-\boldsymbol{y}\|\le r_{\mathrm{ball}}\mid D_b]
 \le C_d(r_{\mathrm{ball}}/R_X+X^{-3})^{d-1} ,
\end{equation}
where the supremum ranges over all centers $\boldsymbol y\in\mathbb R^{d-1}$.
\end{enumerate}
\end{lemma}

\begin{proof}[Proof of \Cref{result:straight-tubes}]
Since $0<\alpha_u<1/(d-1)\le1/2<\beta_d$, we have
$W^{-1/2}<W^{-\alpha_u}<1$ for every $W>1$. Thus the child intercepts
$(0,-W^{-\alpha_u})$ used here and in Appendix~\ref{app:outer-assembly}
satisfy the gap condition at scale $W$.

Fix small $c_1,c_2>0$ depending only on $d$ with $(d-1)^{1/2}c_2\le1/16$.
Choose $X_{\min}\ge\mathrm e^{12}$ so that $g\le R_X/16$ for $X\ge X_{\min}$.
By \Cref{result:admissible-insertion-scales} (items~\ref{item:common-insertion-estimates} and~\ref{item:inner-insertion-scales}),
we can fix $X_0>X_{\min}$ depending only on $d$, with $\log X_0\ge20$,
such that for $X>X_0$ the inner scales satisfy
\[
 K\ge4,\qquad 1\le K_{\mathrm{keep}}<K,\qquad
 X_{\min}\le W\le X^{1/(1+\beta_d)}\le X^{3/5}<X
\]
and the geometric and scale estimates below hold. Induct on the
number of steps $X\mapsto W$ needed to reach $[X_{\min},X_0]$.

For $X_{\min}\le X\le X_0$ take deterministic data, all indices zero and
\[
 F_X\coloneqq P_X+(H_X-P_X)C_g(\boldsymbol{y}),\qquad
 \Delta(X)\coloneqq0,\quad \boldsymbol{z}_X\coloneqq0,\quad V_{\mathrm{st}}(X)\coloneqq1 .
\]
Since $P_X-H_X\le42$, we have $|F_X-P_X|\le42$ and
$\|\mathrm{D}^i F_X\|\le C_d g^{-i}$ for $1\le i\le3$.
For the gradient use \Cref{result:cutoff-gradient} with $P_X,H_X$,
cutoff $C_g$ and the time and outward radial directions. The slopes
are $1,-1$, the transverse derivatives vanish and
$(P_X-H_X)/g\ge X^{\beta_d-1/2}\ge1$.
In \eqref{eq:straight-exit} the constant $X_0^{3(d-1)}$ suffices.

\paragraph{Windows and centers.}
For $X>X_0$ use the inner scales of
\eqref{eq:insertion-parameters} and \eqref{eq:transverse-sizes}.
Assume the lemma holds at scale $W$. For $1\le i\le K$ put
\[
 t_i\coloneqq\eta+(i-1)\tau_{\mathrm{step}},\qquad
 \mathcal{I}_i\coloneqq[t_i+3\delta_{\mathrm{pert}},t_i+\tau_{\mathrm{step}}-3\delta_{\mathrm{pert}}],\qquad
 s_i\in t_i+[10\delta_{\mathrm{pert}},11\delta_{\mathrm{pert}}].
\]
Use the independent grids of Appendix~\ref{app:transition-tests} for
the child start times, perturbations of the centers $\boldsymbol{x}_i$ and directions of motion.
Since $K\tau_{\mathrm{step}}=1-2\eta$, $\tau_{\mathrm{step}}-\ell=20\delta_{\mathrm{pert}}$ and $w\le u/4\le \delta_{\mathrm{pert}}$,
each insertion lies strictly inside $\mathcal{I}_i$ by
\[
 s_i-6w\ge t_i+4\delta_{\mathrm{pert}},\qquad
 s_i+\ell\le t_i+\tau_{\mathrm{step}}-9\delta_{\mathrm{pert}},\qquad
 \frac{3g+gu/r}{\delta_{\mathrm{pert}}}=\left(\frac{3g}r+\frac{gu}{r^2}\right)\frac r{\delta_{\mathrm{pert}}}\to0 .
\]
Take lattice spacing $v_0\coloneqq c_1\delta_{\mathrm{pert}}$ and
$n_0\coloneqq\lfloor c_2R_X/v_0\rfloor$ states per axis.
By \Cref{result:admissible-insertion-scales} (item~\ref{item:inner-insertion-scales}),
$(d-1)(\kappa_{\mathrm{blk}}-\alpha_{\mathrm{tube}})\ge\kappa_{\mathrm{blk}}>0$.
Since $v_0=c_1\eta/K$ and $0<\eta<1/22$, we obtain
\[
 n_0=\Theta_d(X^{\kappa_{\mathrm{blk}}-\alpha_{\mathrm{tube}}}/\eta)\to\infty,\qquad
 n_0^{d-1}\ge c_d K,\qquad n_0 v_0=\Theta_d(R_X).
\]
Use the walk of
\Cref{result:conditional-walk-probabilities} (item~\ref{item:box-walk})
with $d-1$ axes of $n_0\ge2$ states each and $K$ steps.
Independently of the walk, perturbations and directions, draw
$K$ independent children $F_W^{(i)}$ with intercepts $(0,-W^{-\alpha_u})$
and exit centers $\boldsymbol{z}_W^{(i)}$, $1\le i\le K$. Set $\boldsymbol{z}_{\mathrm{exit},0}\coloneqq0$.
For $1\le i\le K$ take independent coordinate perturbations $\boldsymbol{\zeta}_i$
on the grids of $[-v_0,v_0]$ and use the centers
\[
 \boldsymbol{\zeta}_i\in[-v_0,v_0]^{d-1},\qquad \boldsymbol{x}_i\coloneqq v_0\boldsymbol{Y}_i+\boldsymbol{\zeta}_i,\qquad
 \boldsymbol{z}_{\mathrm{exit},i}\coloneqq \boldsymbol{x}_i+\ell \boldsymbol{z}_W^{(i)}+(u-r)\boldsymbol{d}_i .
\]
As $\ell R_W=r$, $\|\boldsymbol{z}_{\mathrm{exit},i}-\boldsymbol{x}_i\|=O_d(u)$ and $u/v_0\to0$.
Using $\boldsymbol{Y}_0=0$ and $\|\boldsymbol{Y}_i-\boldsymbol{Y}_{i-1}\|\le (d-1)^{1/2}$ yields
\[
 \max_i\|\boldsymbol{x}_i\|\le (d-1)^{1/2} n_0 v_0\le R_X/16,\qquad
 \max_i\|\boldsymbol{x}_i-\boldsymbol{z}_{\mathrm{exit},i-1}\|\le C_d v_0 .
\]
Use the interpolations of Appendix~\ref{app:transition-tests}, the first
on $[\eta,\eta+3\delta_{\mathrm{pert}}]$ and the others between windows on intervals of length $6\delta_{\mathrm{pert}}$. Thus
\[
\|Z^{(h)}\|\le C_d v_0\delta_{\mathrm{pert}}^{-h}\le C_d' \delta_{\mathrm{pert}}^{1-h}
\qquad(1\le h\le3).
\]
By the bounds on the centers and the radii, every point of the ordinary
tubes, the insertion cylinders and the sets used to assign indices satisfies
\[
\|\boldsymbol{y}\|\le\max_{1\le i\le K}\|\boldsymbol{x}_i\|+C_d(v_0+u+g)<R_X/8.
\]
Indeed, $n_0v_0=\Theta_d(R_X)$ and $n_0\to\infty$ give $v_0/R_X\to0$.
Since $u/v_0\to0$ and $g/u\to0$ as $X\to\infty$, for this fixed $C_d$
we take $X_0$ large enough that $C_d(v_0+u+g)<R_X/16$ for all $X>X_0$.

\paragraph{Background and child data.}
Start with $H=H_X$. After each insertion reduce the intercept of $H$ by
\eqref{eq:transition-drop} with $\Delta_{\mathrm{child}}=\Delta(W)$. The total extra
drop is deterministic. Since $r<u$, $w,u\le \delta_{\mathrm{pert}}$ and
$K\ell=1-22\eta$,
\begin{equation}
\label{eq:deterministic-drop}\begin{aligned}
 0\le\Delta(X)&\coloneqq K(w+\ell\Delta(W)+u-r)\\
 &\le K(2\delta_{\mathrm{pert}}+\ell/4)=2\eta+(1-22\eta)/4\le1/4 .
\end{aligned}
\end{equation}
For a small $c>0$ set
\[
 \begin{gathered}
 \omega_{\mathrm{st}}(s)\coloneqq S_3(2s/\eta-1)S_3(2(1-s)/\eta-1),\\
 G\coloneqq P_X+c\langle \boldsymbol{e}_1,\boldsymbol{y}\rangle C_{R_X/4}(\boldsymbol{y})\omega_{\mathrm{st}}(s).
 \end{gathered}
\]
By \Cref{result:admissible-insertion-scales} (item~\ref{item:inner-insertion-scales}),
$\alpha_{\mathrm{tube}}>0$ and $\eta=\Omega_d((\log X)^{-1})$.
Hence $K\eta\to\infty$ and $R_X/\eta=O_d(X^{-\alpha_{\mathrm{tube}}}\log X)\to0$, so
\[
 \left|\frac{\partial G}{\partial s}-1\right|\le C_d cR_X/\eta\to0,\qquad
 \|\mathrm{D}^i(G-P_X)\|\le C_d cR_X^{1-i}\quad(1\le i\le3).
\]
Take $c$ small enough for Appendix~\ref{app:tube-opening} and for
$1/2\le \mathrm{D}G(s,\boldsymbol{y})[(1,Z'(s))]\le2$ on ordinary portions. By
\eqref{eq:deterministic-drop}, $G-H=O_d(1)$. The perturbation in $G$
has absolute value at most $cR_X/4$ by the support of $C_{R_X/4}$.
Since $R_X/\eta\to0$ as $X\to\infty$, we take $X_0$ large enough that
$cR_X/4\le\eta/2$ for $X>X_0$. Using $2s\ge\eta$ when $\omega_{\mathrm{st}}\ne0$ gives
\[
G-H\ge
\begin{cases}
\eta-cR_X/4\ge\eta/2,&\omega_{\mathrm{st}}\ne0,\\
  X^{-1/2},&\omega_{\mathrm{st}}=0 .
 \end{cases}
\]
On insertion cylinder $i$, $s\in\mathcal I_i$ and the cylinder bound above
gives $\|\boldsymbol{y}\|\le R_X/8$. Thus both cutoffs equal one and
$G=P_X+c\langle \boldsymbol{e}_1,\boldsymbol{y}\rangle$.
Since $\ell,u\le1/K$, on every insertion cylinder we have
\[
0\le\frac{\ell+u}{\inf(G-H)}\le\frac{4}{K\eta}\longrightarrow0
\qquad\text{as } X\to\infty .
\]
This verifies the remaining gap condition in \eqref{eq:transition-sizes}
uniformly over the blocks, atoms and allowed intercepts.

In block $i$ extend the incoming line $H$ with slope $-1$. For
$t=s-s_i\in[0,\ell]$ set
\[
 F_{\mathrm{child}}(s,\boldsymbol{y})\coloneqq H(s_i)+3w+\ell F_W^{(i)}(t/\ell,(\boldsymbol{y}-\boldsymbol{x}_i)/\ell).
\]
By the definition of $P$ in Appendix~\ref{app:tube-insertion} and $4w=\ell W^{-\alpha_u}$,
the upper and initial lower lines are
\[
 H(s_i)+3w+t=H(s)+3w+2t=P,\qquad
 H(s_i)+3w-\ell W^{-\alpha_u}-t=H(s)-w .
\]
At the child exit the lower line drops by a further $\ell\Delta(W)$.
The map $(s,\boldsymbol{y})\mapsto(t/\ell,(\boldsymbol{y}-\boldsymbol{x}_i)/\ell)$ is a homeomorphism from
$\mathcal D_i$ to $\mathcal D_{\mathrm{st}}$. Since $F_{\mathrm{child}}-P$ is $\ell>0$ times
the pullback of $F_W^{(i)}-P_W$, its relative support is the inverse
image of the child tube support and lies within $r/4$ of $\boldsymbol{x}_i$.
Off this support the difference vanishes on a relative neighborhood,
with derivatives through order three zero also at the ends by continuity.
The child exit center $\boldsymbol{z}_{\mathrm{child}}$ lies within $r/8$ of $\boldsymbol{x}_i$ and the end radius
is $b_{\mathrm{end}}$. At corresponding points $|F_{\mathrm{child}}-P|=\ell|F_W^{(i)}-P_W|$. The vertical
translation uses only $s_i$ and the prescribed line. Thus
\Cref{result:local-tube-insertion} (items~\ref{item:insertion-joins-and-exit} and~\ref{item:insertion-duration-and-drop}) gives the exit centers $\boldsymbol{z}_{\mathrm{exit},i}$ after
the insertions and the prescribed extra drops. The law of the relative
data does not depend on $P_*,H_*$.

\paragraph{Uniform bounds in the induction.}
Outside insertions set $F_X\coloneqq G+C_g(\boldsymbol{y}-Z(s))(H-G)$.
Apply \Cref{result:cutoff-gradient} to $G,H$ along $(1,Z')$ and the
outward transverse unit direction. The former is bounded, with
$1/2\le \mathrm{D}G(s,\boldsymbol{y})[(1,Z'(s))]\le2$ and $\mathrm{D}H(s,\boldsymbol{y})[(1,Z'(s))]=-1$. Since
\[
 \|\nabla_{\boldsymbol{y}} G\|=O_d(1),\qquad
 \frac{G-H}{g}\ge\min\{\eta X^{\beta_d}/2,X^{\beta_d-1/2}\}\longrightarrow\infty ,
\]
we obtain $\|\nabla F_X\|\ge c_d$.
Derivatives of order $i$ on ordinary portions are $O_d(g^{-i})$ by the product rule
and $g/\delta_{\mathrm{pert}}\to0$. The insertions satisfy \eqref{eq:local-transition-bounds}
off the child support. On that support the gradient is unchanged by
scaling and, if the child bound at order $i$ has constant $C_i$,
\[
 \|\mathrm{D}^i F_X\|\le C_i\ell^{1-i}W^{i \beta_d}\le C_i X^{i \beta_d}
 \qquad(1\le i\le3)
\]
by \eqref{eq:exact-child-factor}. Thus the constants for the base and
the portions outside child supports work at every depth.

Let $M_X$ be the supremum of $|F_X-P_X|$ over points, atoms and
allowed intercepts. The explicit formulas bound this difference off
child supports and $|P-P_X|$ on child intervals by a common $C_d$.
Thus
\[
 M_X\le C_d+\ell M_W,\qquad \ell\le1/2,\qquad M_X\le\max\{42,2C_d\}.
\]
By \Cref{result:local-tube-insertion} (item~\ref{item:insertion-support}),
each insertion modifies $G$ only inside its cylinder. The cylinders and the
ordinary tubes lie in $\|\boldsymbol{y}\|\le R_X/8$, so the cutoff in $G$ gives
the required inclusion for $\operatorname{supp}_{\mathcal D_{\mathrm{st}}}(F_X-P_X)$.
Near the ends $\omega_{\mathrm{st}}=0$ and the centers are constant at
$0,\boldsymbol{z}_X\coloneqq \boldsymbol{z}_{\mathrm{exit},K}$, giving the extension and
\Cref{result:straight-tubes} (item~\ref{item:straight-ends}).

\paragraph{Prefixes and the exit center of the straight tube.}
For all $K$ blocks use Appendix~\ref{app:transition-tests} with
$K_{\mathrm{blk}}=K$ and
$V_{\mathrm{child}}=V_{\mathrm{st}}(W)$. Here we consider only query tests.
We retain all $K$ blocks of the straight tube and shorten only the prefix
system as in Appendix~\ref{app:joining-prefixes} to
\[
 V_{\mathrm{st}}(X)\coloneqq K_{\mathrm{keep}}V_{\mathrm{child}},\qquad
 \iota'\coloneqq\min\{\iota,V_{\mathrm{st}}(X)\}.
\]
Give all data at $V_{\mathrm{st}}(X)$ and keep $D_{b'}$ unchanged for
$0\le b'<V_{\mathrm{st}}(X)$. Queries with $\|\boldsymbol{y}\|>R_X/4$ have index zero.

We first prove \eqref{eq:straight-exit} so that we can fix the
constant $C_1$ in \eqref{eq:child-exit-ball} before choosing the bound
$C_0$ on the conditional expected excess. Fix an unfinished prefix $D_{b'}$. It determines the walk through step $j'\le K_{\mathrm{keep}}$,
leaving $h\coloneqq K-j'\ge\lceil K/\log X\rceil$ steps.
The bound on $R_X/\eta$ gives $n_0=O_d(KR_X\log X)$.
Using \eqref{eq:box-probability} with $v_h=\log^2(\mathrm e+h)/h$ and
the conditional law in Appendix~\ref{app:transition-tests}, we obtain
\[
 \begin{gathered}
 n_0v_h\le\frac{n_0\log^2(\mathrm e+K)\log X}{K}
          \le C_d X^{-\alpha_{\mathrm{tube}}}\log^4 X\to0,\\
 \sup_{\boldsymbol{z}}\mathbb P[\boldsymbol{Y}_K=\boldsymbol{z}\mid D_{b'}]\le C_d(1/n_0+v_h)^{d-1}
       \le C_d' n_0^{-(d-1)}.
 \end{gathered}
\]
The exit center $\boldsymbol{z}_X=\boldsymbol{z}_{\mathrm{exit},K}$ of the straight tube decomposes as
\[
 \boldsymbol{\varXi}_K\coloneqq\ell \boldsymbol{z}_W^{(K)}+(u-r)\boldsymbol{d}_K,\qquad
 \boldsymbol{z}_X=v_0\boldsymbol{Y}_K+\boldsymbol{\zeta}_K+\boldsymbol{\varXi}_K .
\]
Since $j'\le K_{\mathrm{keep}}<K$, the last relative child data and direction are
unrevealed. Given $D_{b'}$ the three terms are independent. Condition
further on $\boldsymbol{\varXi}_K$. Then
\[
 \boldsymbol{z}_X-\boldsymbol{\varXi}_K=v_0\boldsymbol{Y}_K+\boldsymbol{\zeta}_K\in(v_0/N_{\mathrm{mesh}})\mathbb Z^{d-1} .
\]
For a fixed lattice point, each coordinate allows at most three integer
states since $\|\boldsymbol{\zeta}_K\|_\infty\le v_0$. Each state
vector fixes at most one perturbation. Thus the mass per point is at most
$3^{d-1} C_d n_0^{-(d-1)}(N_{\mathrm{mesh}}+1)^{-(d-1)}$. A ball of radius $r_{\mathrm{ball}}>0$ contains at most
$(1+2r_{\mathrm{ball}}N_{\mathrm{mesh}}/v_0)^{d-1}$ lattice points. Uniformly in $\boldsymbol{y}\in\mathbb R^{d-1}$,
\[
 \mathbb P[\|\boldsymbol{z}_X-\boldsymbol{y}\|\le r_{\mathrm{ball}}\mid D_{b'},\boldsymbol{\varXi}_K]
 \le C_d'\left(\frac{r_{\mathrm{ball}}}{n_0v_0}+\frac{1}{n_0N_{\mathrm{mesh}}}\right)^{d-1}
 \le C_d''(r_{\mathrm{ball}}/R_X+X^{-3})^{d-1}
\]
by $n_0v_0=\Theta_d(R_X)$ and $N_{\mathrm{mesh}}\ge X^6$. Average over $\boldsymbol{\varXi}_K$.
Together with the base case this fixes a constant $C_1$ in
\eqref{eq:straight-exit} independent of the child's exit bound.

Given $\boldsymbol{x}_i$, the child start time $s_i$ and an unfinished child prefix, apply
\eqref{eq:straight-exit} at $W$ with radius $r_{\mathrm{ball}}/\ell$ to obtain
\eqref{eq:child-exit-ball} since $\ell R_W=r$.
For a fixed query in a future block $i>j'$, in window $\mathcal{I}_i$ or the
interval immediately after that window in block $i$, the event $\iota>b'$
requires $\|\boldsymbol{y}-v_0\boldsymbol{Y}_i\|\le C_d v_0$
by the step bound. This leaves $O_d(1)$ possible walk states.
Since $n_0^{d-1}\ge c_d K$ with a constant common to all $X>X_0$,
\eqref{eq:box-probability} gives $\pi_{j',i}\le C_d/(1+i-j')$ for $i>j'$. Thus
\Cref{result:prefix-tests-for-insertions} gives prefix agreement and
conditional expected excess at most $\max\{C_0,C_d'(C_1)\}$ for the full
prefix system. Both conditions persist under shortening. Choosing
$C_0\ge C_d'(C_1)$ therefore works at every depth.

\paragraph{Prefix length.}
All draws have finite support. To finish
\Cref{result:straight-tubes} (item~\ref{item:straight-prefix}), take
$c_{\mathrm{len}}\coloneqq1/(2X_0)$ and prove inductively that
\[
 c_{\mathrm{len}}(1+12/\log X)\le V_{\mathrm{st}}(X)/X\le1 .
\]
This holds for $X_{\min}\le X\le X_0$ since $V_{\mathrm{st}}(X)=1$ and
$\log X_{\min}\ge12$. For $X>X_0$ we use $KW/X=K_{\mathrm{keep}}/K$, so
\[
 \frac{V_{\mathrm{st}}(X)}X
 =\left(\frac{K_{\mathrm{keep}}}K\right)^2\frac{V_{\mathrm{st}}(W)}W,\qquad
 0\le1-\left(\frac{K_{\mathrm{keep}}}K\right)^2\le\frac4{\log X}.
\]
The upper bound follows from $K_{\mathrm{keep}}\le K$. For the lower bound,
$W\le X^{3/5}$ and $\log X\ge20$ give
\[
 \left(\frac{K_{\mathrm{keep}}}K\right)^2\left(1+\frac{12}{\log W}\right)
 \ge\left(1-\frac4{\log X}\right)\left(1+\frac{20}{\log X}\right)
 \ge1+\frac{12}{\log X}.\qedhere
\]
\end{proof}

\subsection{Constructing the input law on the unit cube}
\label{app:outer-assembly}

\begin{proof}[Proof of \Cref{result:recursive-tube-distribution}]
We insert the tubes of \Cref{result:straight-tubes} in a common folded strip
and verify both prefix conditions for queries and output checks on
$\mathcal{Q}_d$. Fix $0<c_0\le1$ sufficiently small
depending only on $d$. Let $U\to\infty$ through powers of two and set
\[
 a_0\coloneqq\lceil U^{\delta_{\mathrm{len}}/d}\rceil,\qquad n\coloneqq a_0^2,\qquad
 K_{\mathrm{out}}\coloneqq\lfloor c_0 n^{d/2}\rfloor=\Theta_d(U^{\delta_{\mathrm{len}}}).
\]
Use \Cref{result:common-folded-coordinates} with
$k_0\coloneqq\lfloor d/2\rfloor$ unchanged axes and
$m_{\mathrm{fold}}\coloneqq d-1-k_0$ folds. By \eqref{eq:folded-length},
$L_{\mathrm{fold}}=\Theta_d(n^{d/2})$. Use the outer scales of
\Cref{result:admissible-insertion-scales} (items~\ref{item:common-insertion-estimates}
and~\ref{item:outer-insertion-scales}) in \eqref{eq:insertion-parameters}
and \eqref{eq:transverse-sizes} with $X=W=U$, so $g=U^{-\nu}$,
$\ell=U^{-\alpha_{\ell}}$, $4w=\ell U^{-\alpha_u}$ and $\delta_{\mathrm{pert}}=1/100$.

\paragraph{Time windows.}
Choose $\delta_0$ and then $C_{\mathrm{fold}}$ as in \Cref{result:ordinary-tube-bounds}.
By \Cref{result:common-folded-coordinates} (item~\ref{item:fold-height-and-faces}),
we can select $O_d(n)$ straight passes in the last fold on which $\beta z_0'=1$,
leaving at most $27n$ units of length uncovered.
Intersect these passes with the interval where $\eta_{\mathrm{fold}}=1$
in Appendix~\ref{app:ordinary-tube}, losing $O_d(n+\beta)$ in total length.
Discard intersections of length at most twenty and trim ten units from each end
of the others. The remaining lengths $(L_a^{\mathrm{pass}})_{a=1}^h$ satisfy, for some $C_d>0$,
\[
h=O_d(n),\qquad
0\le L_{\mathrm{fold}}-\sum_{a=1}^h L_a^{\mathrm{pass}}\le C_d(n+\beta).
\]
Since $(n+\beta)/L_{\mathrm{fold}}\to0$ and $L_{\mathrm{fold}}=\Theta_d(n^{d/2})$,
for sufficiently small $c_0$ and all sufficiently large $U$ this gives
\[
\sum_{a=1}^h\lfloor L_a^{\mathrm{pass}}/10\rfloor
\ge\frac{L_{\mathrm{fold}}-C_d(n+\beta)}{10}-h\ge K_{\mathrm{out}} .
\]
From the start of piece $a$ take $\lfloor L_a^{\mathrm{pass}}/10\rfloor$ nominal times
at spacing ten. For the first $K_{\mathrm{out}}$ nominal times $(s_i^0)_{i=1}^{K_{\mathrm{out}}}$ set
\[
 \mathcal{I}_i\coloneqq[s_i^0-2,s_i^0+2],\qquad
 s_i\in s_i^0+[-\delta_{\mathrm{pert}},\delta_{\mathrm{pert}}],
\]
drawing the child start time $s_i$ uniformly on the grid with $N_{\mathrm{mesh}}$ subdivisions.
Since $6w\le3\ell/50$, $\ell\le1$ and $(3g+gu/r)/r\to0$,
each insertion lies inside $\mathcal{I}_i$, where $\beta z_0'=1$.

\paragraph{Walk states and centers.}
Use \Cref{result:conditional-walk-probabilities} (item~\ref{item:box-walk})
with $K_{\mathrm{out}}\ge4$ steps and $d_{\mathrm{walk}}\coloneqq d-k_0\ge2$ axes. Take
$n_a\coloneqq n$ for $1\le a\le k_0$ and $n_{k_0+1}\coloneqq a_0$ for
odd $d$. Then $n_2\ge n_1^{1/2}$ and $\prod_{a=1}^{d_{\mathrm{walk}}} n_a=a_0^d\ge K_{\mathrm{out}}$.
Let $J_{\mathrm{emb}}:\mathbb R^{d_{\mathrm{walk}}}\to\mathbb R^{d-1}$ embed the first
$k_0$ axes in the unchanged coordinates and, for odd $d$, the last
axis in the offset coordinate $\ell_1$ with $R_1=a_0$.
Keep $y_1=\ell_{m_{\mathrm{fold}}}$ as in the folded coordinates.
Fix a small $v_0>0$ independent of $U$. For $1\le i\le K_{\mathrm{out}}$ take
\[
 \boldsymbol{\zeta}_i\in[-v_0,v_0]^{d-1},\qquad \boldsymbol{x}_i\coloneqq v_0J_{\mathrm{emb}} \boldsymbol{Y}_i+\boldsymbol{\zeta}_i,
\]
using the independent grids of Appendix~\ref{app:transition-tests}
in all $d-1$ coordinates, with $2v_0=\Theta_d(\delta_{\mathrm{pert}})$.
At each $\boldsymbol{x}_i$ the unchanged coordinates have absolute value at most
$nv_0$, and $|\ell_a|\le R_av_0$ for $1\le a\le m_{\mathrm{fold}}$.
The insertion cylinders extend $24u$ from the centers $\boldsymbol{x}_i$ and $u/v_0\to0$.
For small $v_0$ we have $R_a v_0+24u<\gamma R_a/2$ on each folded axis
and $nv_0+24u<n$ on each unchanged axis. Thus the cylinders and the
interpolating tubes lie in $\omega_{\mathrm{fold}}=1$ away from the unchanged end faces.

Interpolate from zero starting one unit before the first window.
Since $\|\boldsymbol{Y}_i-\boldsymbol{Y}_{i-1}\|\le d_{\mathrm{walk}}^{1/2}$ and the time intervals between
windows have length at least one, $\|Z^{(a)}\|=O_d(1)=O_d(g^{1-a})$ for $1\le a\le3$.
After the last insertion keep the center at $\boldsymbol{z}_{\mathrm{exit},K_{\mathrm{out}}}$ and use
\eqref{eq:ordinary-profile} with $s_{\mathrm{end}}\coloneqq s_{K_{\mathrm{out}}}^0+4$ for the final cutoff.
We have $\eta_{\mathrm{fold}}=1$ throughout the motion and on $[s_{\mathrm{end}},s_{\mathrm{end}}+1]$.

\paragraph{Insertion and scaling.}
Take $c>0$ sufficiently small for the velocity bound and
Appendix~\ref{app:tube-opening}. On each insertion cylinder both cutoffs equal one,
so $\widetilde G=\beta z_0(s)+cy_1$ and $\frac{\partial \widetilde G}{\partial s}=\beta z_0'(s)=1$.
For fixed large $C_*$ start at $H=-C_*L_{\mathrm{fold}}-s$.
For $U\ge X_{\min}$, we have $U^{-1/2}<U^{-\alpha_u}<1$.
Apply \Cref{result:straight-tubes} at scale $U$ with intercepts
$(0,-U^{-\alpha_u})$ and take independent copies of the resulting
tube as children. In each block scale by $\ell$ and add $H(s_i)+3w$ as in
Appendix~\ref{app:straight-tube-induction}, since $4w/\ell=U^{-\alpha_u}$.
By \Cref{result:straight-tubes} (item~\ref{item:straight-ends}), $0\le\Delta(U)\le1/4$.
Summing \eqref{eq:transition-drop} gives the total extra drop
\[
 K_{\mathrm{out}}(w+\ell\Delta(U)+u-r)=O_d(K_{\mathrm{out}}(\ell+u))=O_d(L_{\mathrm{fold}}).
\]
All intercepts of $H$ on ordinary portions thus have absolute value $O_d(L_{\mathrm{fold}})$.
Since $\widetilde G=O_d(L_{\mathrm{fold}})$ and $C_*$ is large, on every
insertion cylinder $\widetilde G-H=\Theta_d(L_{\mathrm{fold}})=\Theta_d(D_{\mathrm{der}})$.
As $\max\{\ell,u\}\le1$ and $D_{\mathrm{der}}=U^{\delta_{\mathrm{len}}}$, we have
\[
0\le\frac{\ell+u}{\inf(\widetilde G-H)}
\le\frac{C_d}{U^{\delta_{\mathrm{len}}}}\longrightarrow0
\qquad\text{as } U\to\infty
\]
uniformly over all blocks and atoms.

By \Cref{result:local-tube-insertion} (items~\ref{item:insertion-derivatives} and~\ref{item:insertion-support}),
each insertion modifies $\widetilde G$ only inside its cylinder of transverse radius $24u$,
and the local gradient norm is $\Omega_d(1)$ off the child support.
On the child support, scaling preserves the gradient norm, so
\Cref{result:straight-tubes} (item~\ref{item:straight-derivatives}) gives the same lower bound.
For the child derivatives use \eqref{eq:transverse-sizes} to obtain
\[
 \ell^{1-i}U^{i\beta_d}\le\ell^{-2}U^{3\beta_d}=D_{\mathrm{der}}g^{-3}
 =U^{\delta_{\mathrm{len}}+3\nu}\qquad(1\le i\le3).
\]
Write $F$ for the resulting function in physical coordinates and
$\widetilde F\coloneqq F\circ\varPhi$ in strip coordinates. By
\Cref{result:common-folded-coordinates} (item~\ref{item:fold-map-derivatives}) and the chain rule, on the insertions,
\[
 \|\mathrm{D}^3F\|\le C_d\sum_{i=1}^3\|\mathrm{D}^i\widetilde F\|
 \le C_d'L_{\mathrm{fold}} g^{-3},\qquad
 \|\nabla F\|\ge\|\nabla\widetilde F\|/\|\mathrm{D}\varPhi\|_{\mathrm{op}}\ge c_d.
\]
All insertions are interior to the physical box, and \Cref{result:ordinary-tube-bounds}
covers the ordinary portions and faces. The joins match through order
three. For fixed $U$ the finitely many extension domains have open
intersection containing the physical box.

Let $A_{\mathrm{phys}}:\mathcal{Q}_d\to \mathcal{P}$ be the affine map in \eqref{eq:return-from-fold}.
For an atom $\xi$, let $\mathcal{T}_{\mathrm{phys}}$ be the closed terminal set in the
physical box $\mathcal{P}$, the compact image under $\varPhi$ of \eqref{eq:closed-terminal-set} with $Z(s_{\mathrm{end}})=\boldsymbol{z}_{\mathrm{exit},K_{\mathrm{out}}}$.
Use a lower bound $\mu_d>0$ on $\chi_{F,\mathcal{P}}$ off $\mathcal{T}_{\mathrm{phys}}$ common to all atoms
and scales. The preimage $\mathcal{T}(\xi)\coloneqq A_{\mathrm{phys}}^{-1}(\mathcal{T}_{\mathrm{phys}})$
is closed in $\mathcal{Q}_d$ by continuity of $A_{\mathrm{phys}}$.
By \Cref{result:folded-box-rescaling} (item~\ref{item:rescaled-terminal-residual}),
$\chi_f\ge2\epsilon$ on its complement. By \eqref{eq:folded-smoothness},
\[
 \operatorname{Lip}_{\mathcal{Q}_d}(\nabla^2 f)
 \le C_d\epsilon n^2L_{\mathrm{fold}} g^{-3}
 \le C_{\mathrm{H},d}\epsilon U^{\delta_{\mathrm{len}}+3\nu+2\nu \delta_{\mathrm{len}}}.
\]

\paragraph{Queries and output checks.}
The affine map $A_{\mathrm{phys}}$ and value multiplier in \eqref{eq:return-from-fold}
are common to all atoms. For a second atom use primes. Write $\operatorname{Oracle}$
also for the triple of value, gradient and Hessian in strip coordinates.
For $\boldsymbol{x}\in \mathcal{Q}_d$ with $A_{\mathrm{phys}}(\boldsymbol{x})$ in the folded strip, put
$(s,\boldsymbol{y})\coloneqq\varPhi^{-1}(A_{\mathrm{phys}}(\boldsymbol{x}))$. By the chain rule,
\[
 \operatorname{Oracle}_f(\boldsymbol{x})=\operatorname{Oracle}_{f'}(\boldsymbol{x})
 \quad\text{whenever}\quad
 \operatorname{Oracle}_{\widetilde F}(s,\boldsymbol{y})=\operatorname{Oracle}_{\widetilde F'}(s,\boldsymbol{y}).
\]
Give index zero to the empty test and to queries with $A_{\mathrm{phys}}(\boldsymbol{x})$ outside
the folded strip. Inside it use the query indices of
Appendix~\ref{app:transition-tests} with $K_{\mathrm{blk}}=K_{\mathrm{out}}$, taking index zero before the first window.
Take $V_{\mathrm{child}}=V_{\mathrm{st}}(U)$ by \Cref{result:straight-tubes}
(item~\ref{item:straight-prefix}).
At this outer stage, keep all $V_{\mathrm{st}}(U)$ prefix positions in each
of the $K_{\mathrm{out}}$ blocks.
Since $r=\ell U^{-\alpha_{\mathrm{tube}}}$, applying
\eqref{eq:straight-exit} at radius $r_{\mathrm{ball}}/\ell$ gives \eqref{eq:child-exit-ball}.

For an output check at $\boldsymbol{x}$, queried or not, take
$\iota_{\mathrm{out}}\coloneqq K_{\mathrm{out}}V_{\mathrm{st}}(U)\mathbf 1_{\{A_{\mathrm{phys}}(\boldsymbol{x})\in \mathcal{T}_{\mathrm{phys}}\}}$.
A positive output check requires $s_{\mathrm{end}}\le s\le s_{\mathrm{end}}+1$ and $\|\boldsymbol{y}-\boldsymbol{z}_{\mathrm{exit},K_{\mathrm{out}}}\|\le g$.
For an unfinished prefix $D_{b'}$ and a fixed test in a future block
$i>j'$, the event $\iota>b'$ requires $\|\boldsymbol{y}-v_0J_{\mathrm{emb}} \boldsymbol{Y}_i\|\le C_d v_0$,
leaving $O_d(1)$ possible walk states by projection onto the walk axes.
By \eqref{eq:box-probability} and $K_{\mathrm{out}}\le a_0^d$,
$\pi_{j',i}\le C_d/(1+i-j')$ for $i>j'$. Thus
\Cref{result:prefix-tests-for-insertions} gives
\[
 V=K_{\mathrm{out}}V_{\mathrm{st}}(U)=\Theta_d(U^{1+\delta_{\mathrm{len}}}),\qquad c_b^{\mathrm{exc}}\le C_d\quad(0\le b<V).
\]
This establishes both prefix conditions in
\Cref{result:recursive-tube-distribution}
(item~\ref{item:recursive-tube-prefixes}) and completes the proof.
\end{proof}

\section{Proof of the main theorem}
\label{app:completion-of-the-proof}

To obtain the bounds at success probability $2/3$, we verify the two
conditions of \Cref{result:budget-reduction} (items~\ref{item:always-successful-search}
and~\ref{item:finite-hard-law}) on the unit cube in each dimension.

\begin{proof}[Proof of \Cref{result:randomized-complexity}]
For $d=1$, \Cref{result:interval-bounds} (item~\ref{item:interval-search})
gives a deterministic search. Its one-point representation preserves
the query count by \Cref{result:one-point-seed}, giving
\eqref{eq:mean-search-cost} with $r_1^{\mathrm{rand}}(\lambda)=\log\lambda$.
\Cref{result:interval-bounds} (item~\ref{item:interval-law}) gives
\eqref{eq:finite-time-success} with the same rate.

For $d=2$, \Cref{result:planar-search} (item~\ref{item:planar-expected-queries}) gives \eqref{eq:mean-search-cost}
and \Cref{result:strip-law} gives \eqref{eq:finite-time-success},
both with $r_2^{\mathrm{rand}}(\lambda)=(\lambda/\log\lambda)^{1/3}$.

For $d\ge3$, run the search of \Cref{result:search-on-expanded-box}.
By \Cref{result:expanded-box-scaling}, each query on the expanded box
uses one original query. Returning $\boldsymbol{y}/n$ gives
$\chi_f(\boldsymbol{y}/n)=\epsilon\chi_{f_{\mathrm{sc}},\mathcal{P}}(\boldsymbol{y})\le\epsilon/2$.
The expected query count on each input is
$O_d(s_*)=O_d(\lambda^{\alpha_d})$, as required in
\eqref{eq:mean-search-cost}.

For the lower bound when $d\ge3$, we choose the scale $U$ in
\Cref{result:recursive-tube-distribution} to meet the prescribed Hessian
Lipschitz bound. Let $C_{\mathrm{H},d}$ be the constant in that proposition.
Put
$a_{\mathrm{H}}\coloneqq \delta_{\mathrm{len}}+3\nu+2\nu \delta_{\mathrm{len}}$
and take the largest power of two $U$ with $C_{\mathrm{H},d} U^{a_{\mathrm{H}}}\le\lambda$.
For sufficiently large $\lambda$ this $U$ is in the range of the
proposition and its Hessian bound is at most $\epsilon\lambda=L$.
Thus the law is supported on $\mathcal F_{d,L}$. The residual is
at least $2\epsilon$ outside the closed terminal set, so the set
contains every successful output.

Since $(1-\beta_d)\delta_{\mathrm{len}}=\beta_d-\nu$,
\[
 a_{\mathrm{H}}=(1+\delta_{\mathrm{len}})(2\nu+\beta_d)>0,\qquad
 C_{\mathrm{H},d}U^{a_{\mathrm{H}}}\le\lambda<C_{\mathrm{H},d}(2U)^{a_{\mathrm{H}}} .
\]
Thus $V=\Theta_d(U^{1+\delta_{\mathrm{len}}})=\Theta_d(\lambda^{\alpha_d})$ since
$\alpha_d=1/(2\nu+\beta_d)$. The prefix conditions hold for queries
and the output check. Replacing the common bound $C_{\mathrm{exc}}$ by
$\max\{1,C_{\mathrm{exc}}\}=O_d(1)$ gives a positive constant, so
\Cref{result:prefix-law} yields \eqref{eq:finite-time-success}
for the induced input law.

For fixed $d$, take the larger of the two thresholds as
$\lambda_{\mathrm{est}}(d)$ and choose a common $\kappa_d\ge1$.
In each dimension the untruncated search succeeds for every seed.
The finitely supported law is chosen before the algorithm and query
budget. Applying \Cref{result:budget-reduction} now gives both bounds
on $T_d^{\mathrm{rand}}(\epsilon,L)$.
\end{proof}

\addtocontents{toc}{\protect\setcounter{tocdepth}{1}}

\end{document}